\documentclass[11pt,oneside]{report}
\usepackage[T1]{fontenc}
\usepackage{lmodern,amsmath,amssymb,amsthm,mathtools,mathrsfs}
\usepackage[margin=1in]{geometry}
\usepackage{microtype,booktabs,tabularx,array,enumitem,needspace,graphicx}
\usepackage[colorlinks=true,linkcolor=blue,citecolor=blue,urlcolor=blue]{hyperref}
\hypersetup{pdftitle={Local energy finiteness near a two-sphere bubble tree},pdfauthor={Hao Yin}}
\setlist[enumerate]{leftmargin=*,itemsep=4pt,topsep=5pt}
\setlist[itemize]{leftmargin=*,itemsep=3pt,topsep=4pt}
\numberwithin{equation}{section}
\newtheorem{theorem}{Theorem}[chapter]
\newtheorem{conjecture}[theorem]{Conjecture}
\newtheorem{proposition}[theorem]{Proposition}
\newtheorem{lemma}[theorem]{Lemma}
\newtheorem{corollary}[theorem]{Corollary}
\theoremstyle{definition}
\newtheorem{definition}[theorem]{Definition}
\newtheorem{example}[theorem]{Example}
\theoremstyle{remark}
\newtheorem{remark}[theorem]{Remark}
\newcommand{\R}{\mathbb R}
\newcommand{\C}{\mathbb C}
\newcommand{\N}{\mathbb N}
\newcommand{\norm}[1]{\lVert#1\rVert}

\title{Local energy finiteness near a two-sphere bubble tree}
\author{Notes by Hao Yin, USTC}
\date{6 October 2026}

\newcounter{proofstepcounter}[theorem]
\newcommand{\proofstep}[2]{%
 \par\medskip\refstepcounter{proofstepcounter}\label{#1}%
 \noindent\textit{Step \theproofstepcounter. #2}\par\nobreak}

\begin{document}
\pagenumbering{roman}
\hypersetup{pageanchor=false}
\maketitle
\begin{abstract}
These notes record an AI-generated proof of the one-bubble case of
the Simon--Lin energy discreteness conjecture. Let the target be a
closed real-analytic Riemannian manifold. Consider harmonic spheres
that converge smoothly off the attaching points to a nonconstant
body and, after rescaling, a single nonconstant bubble.
We prove that the energies eventually
equal the sum of the two limiting energies. We reduce gluing to a
finite-dimensional equation. A Laplace representation of its dependence
on the neck length gives a finite partition of the zero set into
pieces of constant energy on one fixed parameter neighborhood for
all sufficiently large lengths.
\end{abstract}
\hypersetup{pageanchor=true}
\tableofcontents
\clearpage
\pagenumbering{arabic}
\chapter{Introduction}
\label{ch:introduction}

\section{Background}

For a smooth map $u:(M,g_M)\to(N,g_N)$, the Dirichlet energy is
\[
 E(u)=\frac12\int_M |du|_{g_M,g_N}^2\,dV_{g_M}.
\]
Its critical points are harmonic maps. We write $h_{\rm rd}$ for
the standard round metric on $S^2$. These notes treat the one-bubble
case of the following conjecture.
\begin{conjecture}
	Let $(N,g_N)$ be a closed real-analytic Riemannian manifold.
	The energy spectrum of harmonic spheres
	\[
	 \{E(u):u:S^2\to N\text{ is harmonic}\}
	\]
	is a closed and discrete subset of $[0,\infty)$. Equivalently, for every
	$\Lambda<\infty$, only finitely many harmonic-sphere energy values lie
	in $[0,\Lambda]$.
\end{conjecture}
We call this the \emph{Simon--Lin energy discreteness conjecture},
following Rupflin's attribution to Leon Simon and Fang-Hua
Lin~\cite[Introduction, p.~2]{Rupflin2025}. See
Lin~\cite[Conjecture~5.7]{Lin1999} and
Feehan~\cite[Conjecture~1.5]{Feehan2018} for formulations of the
conjecture.

Suppose a bounded interval contained infinitely many distinct
energies. We could then choose harmonic spheres $u_i$ with pairwise
distinct energies converging to some $c>0$. The energy gap of Sacks
and Uhlenbeck~\cite[Theorem~3.3, p.~12]{SacksUhlenbeck1981} excludes
$c=0$. Strong $W^{1,2}$ convergence to a harmonic sphere $u_\infty$
would also be impossible, even after conformal reparametrization.
Indeed, energy is conformally invariant, and Feehan's relative
energy gap theorem~\cite[Theorem~1]{Feehan2018} gives
$E(u_i)=E(u_\infty)$ once the reparametrized maps are sufficiently
close to $u_\infty$ in $W^{1,2}$.

For maps close in $C^{2,\alpha}$, the same energy equality
follows from the \L{}ojasiewicz--Simon inequality
\cite[Theorem~3, p.~537]{Simon1983},
\[
 |E(u)-E(u_\infty)|^{1-\theta}\le C\|\tau(u)\|_{L^2(S^2)}
\]
for some $0<\theta<1/2$ when $u$ is sufficiently close to
$u_\infty$ in $C^{2,\alpha}$, $0<\alpha<1$.
Here $\tau(u)=\operatorname{tr}_{h_{\rm rd}}\nabla du$ is the tension
field. For harmonic $u$ it vanishes, giving equality of the energies.

Bubble-tree compactness gives a subsequence with finitely many
harmonic components. Jost's energy identity
\cite[Lemma~4.3.1, p.~127]{Jost1991} identifies $c$ with the sum
of their energies. Parker's bubble-tree theorem also gives the
no-neck property~\cite[Theorem~2.2, pp.~605--606]{Parker1996}.
If only one component were nonconstant, we could reparametrize
the spheres using its chart. In an isometric embedding of $N$, the
energy bound gives a weakly convergent subsequence in $W^{1,2}$.
Smooth convergence away from finitely many points identifies its
limit with that component. The energy identity gives convergence
of the $L^2$ norms of the differentials, hence strong convergence
of the differentials. Compactness in $L^2$ gives strong convergence
of the maps as well. This leaves a tree with two nonconstant
components as the first case to consider.

Rupflin studied such degenerations and obtained rigidity and
obstructions to gluing under geometric hypotheses. In particular,
she excluded accumulation at twice the least nonzero sphere energy
for analytic three-dimensional targets when the minimal-energy
spheres are unbranched and nondegenerate and their intersections
and self-intersections are transverse~\cite[Theorem~1.1]{Rupflin2025}.
Her results also cover certain configurations with branching or
nonintegrable Jacobi fields~\cite[Theorems~1.3--1.7]{Rupflin2025}.

On a fixed surface of positive genus, even a constant body with a
single bubble presents a gluing problem. For closed analytic targets,
Rupflin excluded this degeneration for harmonic maps when the bubble
is unbranched at the attaching point and proved discreteness below
an explicit energy threshold
\cite[Theorem~1.1 and Corollary~1.3, pp.~810--811]{RupflinSimple2025}.
Her argument builds on work with Malchiodi and Sharp on the
$H$-surface functional~\cite{MalchiodiRupflinSharp2024}.

We return to the sphere with a nonconstant body and one nonconstant
bubble. Do the energies eventually \emph{equal} their limiting sum?

\section{Main result and outline of proof}

Let $(N,g)$ be a closed real-analytic Riemannian manifold. Fix a
smooth embedding $\iota:N\hookrightarrow\R^\nu$ to measure convergence.
Fix two nonconstant harmonic spheres and their attaching points,
\begin{equation*}\tag{N0}\label{eq:reference-configuration}
 \Omega=((\omega_-,0),(\omega_+,\infty)),\qquad
 \omega_\pm:S^2\to N,\qquad
 \omega_-(0)=\omega_+(\infty)=o.
\end{equation*}
We use $z$ on the body sphere and $w$ on the bubble sphere.

A \emph{normalized one-bubble sequence relative to $\Omega$} is a
bounded-energy sequence of harmonic maps $u_i:S^2\to N$, together with
positive scales $\ell_i\to0$, such that
\begin{equation*}\tag{N1}\label{c4:eq:component-convergence}
 \begin{aligned}
 \iota\circ u_i&\longrightarrow\iota\circ\omega_-
       &&\text{in }C^\infty_{\mathrm{loc}}(S^2\setminus\{0\}),\\
 \iota\circ u_i(\ell_i\,\cdot)&\longrightarrow\iota\circ\omega_+
       &&\text{in }C^\infty_{\mathrm{loc}}(\C),
 \end{aligned}
\end{equation*}
and whose neck satisfies
\begin{equation*}\tag{N2}\label{c4:eq:geometric-no-neck}
 \lim_{a,b\downarrow0}\limsup_{i\to\infty}
 \left(E(u_i;\{\ell_i/b<|z|<a\})
   +\operatorname{diam}_N u_i(\{\ell_i/b<|z|<a\})\right)=0.
\end{equation*}
Here
$E(u;B)=\tfrac12\int_B|du|_{h_{\rm rd},g}^2
\,d\operatorname{vol}_{h_{\rm rd}}$, and for fixed $a,b>0$ the annulus
in (N2) is nonempty for all sufficiently large $i$.

The theorem below takes (N1)--(N2) as hypotheses. To relate them
to bubble-tree convergence, suppose that the body and one bubble are
the only nonconstant components. Choose the body coordinate with
attaching point $0$ and the bubble coordinate with attaching point
$\infty$. For centers $z_i\to0$ and scales $\ell_i$ in the body
chart, replace $u_i(z)$ by $u_i(z+z_i)$. In the rescaled chart the
original argument is then $z_i+\ell_i w$. After passage to a
subsequence, component convergence, the energy identity and the
no-neck theorem give (N1)--(N2) in these coordinates
\cite[Theorem~2.2, pp.~605--606, and Proposition~3.3(b), p.~612]{Parker1996}.

\begin{theorem}\label{thm:main}
Every normalized one-bubble sequence relative to $\Omega$ has
eventually constant energy. More precisely, for some $i_0$,
\[
 E(u_i)=E(\omega_-)+E(\omega_+)\qquad(i\ge i_0).
\]
\end{theorem}

The theorem requires neither nondegeneracy of the harmonic spheres
nor transversality at the attaching points. It leaves open whether a
given pair can be glued.

By (N1) and the energy condition in (N2), $E(u_i)$ converges to the
displayed sum. A convergent sequence taking values in a finite set
is eventually equal to its limit. It therefore suffices to prove
that the energies of a tail of our sequence lie in a finite set.

Since harmonic maps are critical points of the energy functional,
the energy is constant along any differentiable path of harmonic
maps. This suggests studying the local structure of the space of
harmonic spheres near the limiting configuration $\Omega$.

To this end, we reduce the gluing problem to an equation
\[
 \mathcal O(L,p)=0
\]
in the neck length $L$ and a finite-dimensional parameter $p$.
We show that its zero set admits a decomposition into finitely
many analytic cells, each carrying a single energy value.
Crucially, this decomposition holds for \emph{all} sufficiently
large $L$ on a \emph{fixed} neighborhood of $p=0$.
Analyticity at each finite length and convergence as $L\to\infty$
alone would allow a function like $e^{-L}\sin L$, which has isolated
zeros at arbitrarily large lengths.

\subsection{Matching across two circles}
\label{c1:subsec:dn-gluing}

Fix a small $r>0$ and write $\ell=r^2e^{-L}$. In the coordinates
$z$ and $w=z/\ell$ the two fixed cores are
\[
 K_-=\{|z|\ge r\}\cup\{\infty\},\qquad K_+=\{|w|\le r^{-1}\}.
\]
The intervening annulus $\ell/r\le |z|\le r$ becomes the cylinder
$C_L=[0,L]\times S^1$ under $z=re^{-t+i\theta}$. By conformal
invariance we can take the metric to be $dt^2+d\theta^2$ on the
cylinder and in the adjoining collars.

Fix an integer $s\ge4$. In a target chart centered at $o$, prescribe two
boundary loops $x=(a,b)$ close in $H^s$ to
\[
 x_*=(a_*,b_*)=
 \bigl(\omega_-(re^{i\theta}),\omega_+(r^{-1}e^{i\theta})\bigr).
\]

Given the boundary loops $a$ and $b$, we seek harmonic maps on the
three pieces separately. On $K_-$ and $K_+$, we seek maps close to
the restrictions of $\omega_-$ and $\omega_+$, with boundary values
$a$ and $b$, respectively. On $C_L$, we seek a map with boundary
values $a$ at $t=0$ and $b$ at $t=L$, whose image lies in a small
ball about $o$.

To solve these three Dirichlet problems, we choose $r$ so that the
Dirichlet Jacobi operators on both cores are invertible and the
reference boundary data $x_*$ are sufficiently small in $H^s$ for
the cylinder problem. For each sphere
only finitely many radii $r\in(0,1)$ admit a nonzero Dirichlet
Jacobi field on its core (Lemma~\ref{c4:lem:cut-radius}).
Smoothness at the attaching points gives $x_*\to0$ in $H^s$ as
$r\downarrow0$. We can therefore choose $r$ outside both exceptional
sets with $x_*$ in the open ball of Theorem~\ref{c3:thm:solver}.
The two core problems then have unique nearby solutions depending
analytically on their boundary values (Theorem~\ref{c4:thm:core}).

On a neighborhood of $x_*$ in this ball, Theorem~\ref{c3:thm:solver}
gives, for every $L\ge2$, a cylinder
solution $V_L(x)$. It is unique
among harmonic maps with these boundary values and image in a
fixed small ball about $o$. Write $\nu_-(a)$ and $\nu_+(b)$ for
the outward normal derivatives of the core solutions. The three
maps agree at the seams. By Lemma~\ref{c4:lem:matching} they form
a harmonic sphere exactly when their outward derivatives cancel,
\[
 F_L(x)=(\nu_-(a),\nu_+(b))+\mathcal D_L(x)=0,\qquad
 \mathcal D_L(x)=
 \bigl(-\partial_t V_L(x)|_{t=0},\partial_t V_L(x)|_{t=L}\bigr).
\]
All length dependence in the matching equation lies in the
Dirichlet-to-Neumann map $\mathcal D_L$ of the cylinder.

As $L\to\infty$, $\mathcal D_L$ converges to the pair of
Dirichlet-to-Neumann maps of two disks
(Proposition~\ref{c3:lem:neck-character}). At $x_*$ the disks fill
the missing caps of the reference spheres, so $F_\infty(x_*)=0$.
Each diagonal block of $A=DF_\infty(x_*)$ is a compact perturbation
of $2|D_\theta|$, twice the Dirichlet-to-Neumann operator for the flat disk
(Lemma~\ref{c4:lem:fixed-fredholm}). Thus $A$ is Fredholm of index
zero.

Put $h=\dim\ker A$. Choose a bounded linear map
$P:H^s\times H^s\to\R^h$ on boundary perturbations whose restriction
to $\ker A$ is an isomorphism, and a linear isomorphism $E$
from $\R^h$ onto a complement
of $\operatorname{ran}A$.
Chapter~\ref{ch:matching} solves the augmented system
\[
 F_L(x)+E\lambda=0,\qquad P(x-x_*)=p
\]
for $(x,\lambda)$ near $(x_*,0)$ when $L$ is large and $p\in\R^h$
is small. The obstruction is $\mathcal O(L,p)=\lambda$. When it
vanishes the first equation reduces to $F_L(x)=0$. Conversely,
each nearby solution of $F_L(x)=0$ solves the augmented system
with $\lambda=0$ and $p=P(x-x_*)$.

\subsection{Dependence on the neck length}
\label{c1:subsec:representative-algebra}

To study the zeros of $\mathcal O(L,p)$ for all sufficiently large
$L$, we need to understand how the obstruction depends on $L$.
As the example $e^{-L}\sin L$ illustrates, even exponential decay
allows infinitely many isolated zeros. We seek a class of functions
of $L$ in which we can solve the augmented system and in which
every nonzero scalar function has a leading term at infinity.

Only the cylinder map $\mathcal D_L$ depends on $L$ in the augmented
system. To understand this dependence, we first linearize the harmonic
map equation at the constant map $v\equiv o$. This gives the Dirichlet
problem
\[
 \Delta u=0\quad\text{on }C_L,\qquad
 u(0,\cdot)=a,\quad u(L,\cdot)=b.
\]
The corresponding Dirichlet-to-Neumann map can be computed explicitly
by Fourier expansion. The constant Fourier mode couples the two ends
through $L^{-1}$. For $n\ne0$,
\eqref{c1:eq:DtN-matrices} gives the coupling coefficient
\[
 -\frac{|n|}{\sinh(|n|L)}
  =-2|n|\sum_{j\ge0}e^{-(2j+1)|n|L}.
\]
Both types of dependence can be expressed by Laplace transforms,
\[
 \frac1L=\int_0^\infty e^{-L\xi}\,d\xi,\qquad
 e^{-jL}=\int_{[0,\infty)}e^{-L\xi}\,d\delta_j(\xi),
\]
where $\delta_j$ is the unit point mass at $j$.

Integration in the nonlinear problem also introduces powers of $L$.
Chapter~\ref{ch:laplace} therefore considers functions given by
\emph{representatives} $\boldsymbol\mu=(\mu_d)_{d\ge0}$ whose
evaluation is
\[
 \operatorname{Ev}_L\boldsymbol\mu
 =\sum_{d\ge0}L^d\int_{[0,\infty)}e^{-L\xi}\,d\mu_d(\xi).
\]
The measures have atoms at nonnegative integers and analytic
densities on the intervening intervals. At $j$ and on $(j,j+1)$
we require $d\le2j$ so that exponential decay controls the powers
of $L$. With the bounds imposed in Chapter~\ref{ch:laplace}, these
functions form an algebra in which convolution of representatives
gives multiplication.

Inside the cylinder, however, even harmonic extension involves
$e^{-L\sigma}$ with $\sigma=t/L$ varying continuously from $0$ to $1$.
Chapters~\ref{ch:cylinder} and~\ref{ch:neck} retain this dependence
on $\sigma$ while solving the nonlinear problem. At the two ends,
the face condition allows us to recover the bound $d\le2j$ by
integration by parts. Thus the Taylor coefficients of $\mathcal D_L$
admit representatives with geometric bounds
(Theorem~\ref{c3:thm:trace}).

Adding the core terms, which are independent of $L$, gives
representatives for the Taylor coefficients of $F_L$ at $x_*$.
Write $L=DT$. As the integer $D$ tends to infinity, the representatives
of the Taylor coefficients of $F_{DT}$ converge in norm to the constant
representatives of the corresponding coefficients of $F_\infty$
by \eqref{c2:dilation-bound}.
This allows us to apply the holomorphic implicit function theorem
directly in the space of representatives.

Thus the obstruction map belongs to the same function class after
a fixed rescaling of the neck length. For one sufficiently large
integer $D$, Theorem~\ref{c4:thm:fixed-obstruction} gives a threshold
$T_0$ and a holomorphic family of representatives
$\boldsymbol\lambda_D(p)$ on a fixed neighborhood $U$ of $0$ in
$\mathbb C^h$ such that
\[
 \mathcal O(DT,p)=(\operatorname{Ev}_T\circ\boldsymbol\lambda_D)(p)
 \qquad(p\in U,\ T\ge T_0).
\]
The restrictions on the dependence of $\mathcal O$ on $L$ give us
reason to expect some structure in its zero set even as $L\to\infty$.

\subsection{Finitely many energies}
\label{c1:subsec:zero-decomposition}

Chapter~\ref{ch:decomposition} partitions the real zero set of the
obstruction on a fixed parameter neighborhood for all large lengths
into finitely many analytic cells. The proof proceeds by induction
on the number of parameters in $p$. With no parameters, every real
evaluation that is not identically zero on any tail has a leading term
$e^{-kT}T^{-s}(c+O(T^{-1}))$ with $c\ne0$
(Theorem~\ref{c2:thm:zero-detection}), hence a fixed sign for large $T$.

With parameters, the leading coefficient may vanish at $p=0$.
For example, $p/T+e^{-T}$ has a moving zero at $p=-Te^{-T}$.
Dividing by $T^{-1}$ gives a family tending to $p$. In general
each nontrivial family admits exact division by a factor
$e^{-kT}T^{-s}$ independent of $p$. The quotient still admits a
representative and has a limiting germ $c(p)\not\equiv0$
(Proposition~\ref{c5:thm:normalization-interface}).

After dilation, Weierstrass preparation gives polynomials in one
parameter with representable coefficients in the others. Adjoin
the two interval endpoints as roots of their product. The number
of distinct complex roots is determined by polynomial expressions
in the coefficients. Applying induction to these expressions keeps
that number constant on each base cell. Each distinct root then
retains its multiplicity in every factor locally. Thus a root that
coincides with an endpoint stays there, and no other root can reach
that endpoint within the cell. The ordered real root graphs in the
open interval and the bands between them give the decomposition
(Theorem~\ref{c5:thm:zero-set}).

Within each zero cell any two points can be joined by a $C^1$
path. Along the path the boundary terms in the first variation
cancel by matching, and the Pohozaev identity removes the term
from varying $L$. Thus each cell gives one energy
(Lemma~\ref{c5:lem:energy-constancy}).

It remains to locate the given sequence in this family. On each
core (N1) gives the closeness needed for local uniqueness. On the
neck the diameter estimate in (N2) and convergence on the two
collars put the image in the ball where the cylinder solution is
unique. Lemma~\ref{c4:lem:fixed-coverage} thus recovers $u_i$ exactly
for all large $i$ from a zero $(L_i,p_i)$ satisfying
\[
 L_i=\log(r^2/\ell_i)\longrightarrow\infty,\qquad p_i\longrightarrow0.
\]
The fixed neighborhood therefore captures the entire tail of the
sequence. Its energies lie in a finite set and converge to
$E(\omega_-)+E(\omega_+)$, proving Theorem~\ref{thm:main}.

\section{AI disclosure}
\label{c1:sec:ai-disclosure}

In September 2026, the author asked ChatGPT to investigate the Simon--Lin
energy discreteness conjecture. It provided a draft and claimed to have
proved the single-neck case considered in these notes.

\textbf{All creative mathematical ideas used in the proof presented in
these notes are due to AI.} AI is also used extensively in preparing
these notes.
The author's work includes examining the arguments, organizing and
structuring the proofs, requesting clarification and further details,
and revising the exposition. These notes provide background, motivation,
and detailed proofs to help readers follow and assess the argument.

The author may not have recognized all the antecedents of the ideas
proposed by AI, so some contributions may be incompletely or
improperly attributed. We have searched for relevant literature and
record several precedents below. These references identify earlier
mathematical ideas and related constructions. They do not establish which
sources the AI used.
Corrections and further references are welcome.

\begin{enumerate}
\item \textbf{Laplace representatives and polynomial decorations.}
Costin's staircase distributions
\cite[Section~2.1.2, equations (2.9)--(2.14)]{Costin1998}
give a precedent for the degree restrictions in
\eqref{c2:decorated-space}. They are sums of derivatives of pieces
supported on successive intervals, with derivative order growing
linearly with the interval index. Their Laplace transforms therefore
carry corresponding powers of the length variable. Our representatives
keep the measures of different degrees separate, with explicit atoms
and independent analytic branches on successive intervals; the two
algebras are not being identified.

\item \textbf{Order regions and pushforward densities.}
The integration regions in Chapter~\ref{ch:cylinder} are the order
polytopes of Stanley~\cite[Sections~1 and~5]{Stanley1986}. In their
canonical triangulation the simplices are indexed by compatible
total orders. The pushforward of simplex volume under a nonconstant
real-valued affine map is, up to
normalization, a univariate B-spline. De Boor
\cite[Section~5]{deBoor1993} discusses this construction and traces
the univariate case to Curry and Schoenberg. In
Proposition~\ref{app:prop:region-density}, the integer-affine phase
gives integer knots, and the density estimate includes polynomial
amplitudes on a common complex neighborhood of each unit interval.

\item \textbf{Quasianalyticity on quadratic domains.}
The bounded-holomorphic uniqueness principle used in
Chapter~\ref{ch:laplace} is stated by Speissegger
\cite[Fact~1.5]{Speissegger2018}, with a reference to Ilyashenko
and Yakovenko, Lemma~24.37. A bounded holomorphic function on a
standard quadratic domain that decays faster than every exponential
along the positive real axis must vanish. This is the principle
proved in Theorem~\ref{c2:thm:quadratic-uniqueness} and applied
to evaluations with vanishing asymptotic data.

\item \textbf{Choice of cutting radius.}
A classical precedent for Lemma~\ref{c4:lem:cut-radius} is
Smale's Morse index theorem for varying domains~\cite{Smale1965}.
Simons~\cite[Section~3.4, Theorem~3.4.1]{Simons1968} applies this
theory to Jacobi fields and proves finiteness of conjugate boundaries,
where the Dirichlet Jacobi kernel is nonzero. Our argument for the
nested spherical cores uses finite dimensionality of a space on
which the second variation vanishes, together with unique continuation
to prove independence of fields belonging to distinct radii.

\item \textbf{Root counting and analytic decomposition.}
The functions $\Delta_j$ in
Lemma~\ref{c5:lem:projection-for-induction} are the standard
subdiscriminants with reversed indexing: for a monic polynomial
of degree $N$, $\Delta_j=\operatorname{sDisc}_{N-j}$. Their
vanishing detects the number of distinct roots
\cite[Proposition~4.29]{BasuPollackRoy2006}. The preparation and
induction in Chapter~\ref{ch:decomposition} have precedents in
the local theory of real-analytic sets
\cite[Theorem~2.6 and Proposition~2.10]{BierstoneMilman1988}.
The latter proposition also obtains analytic repeated-root branches
by applying the implicit-function theorem to a derivative of the
polynomial.
\end{enumerate}

\chapter{A function class for dependence on the neck length}\label{ch:laplace}

The gluing argument needs exact formulas for finite $L$ and
control of their leading terms as $L\to\infty$. We obtain both
from the Laplace transform of a measure on the action half-line,
\begin{equation}\label{c2:laplace-definition}
 \mathcal L\mu(L)=\int_{[0,\infty)}e^{-L\xi}\,d\mu(\xi).
\end{equation}
The measure is a \emph{representative} and the resulting function
is its \emph{evaluation}. To allow positive powers of $L$ we will
use sequences of measures. The main results are the dilation
estimate \eqref{c2:dilation-bound}, used in matching and preparation,
and the existence and exact division of a leading term
(Theorems~\ref{c2:thm:zero-detection} and
\ref{c2:thm:monomial-normalization}).

\section{Motivation}\label{c2:motivation-section}

\subsection{Representing functions of the reciprocal length}
\label{c2:reciprocal-section}

Recall that the constant Fourier mode of the linear Dirichlet-to-Neumann
map on the cylinder introduces the factor $1/L$. Since we will perform
analytic operations on such functions, we would like our class to
contain $g(1/L)$ for every function $g$ holomorphic near zero. What
measures are needed to represent these functions as Laplace transforms?

Write $g(z)=\sum_{m\ge0}a_mz^m$ and let $\delta_x$ denote the unit
point mass at $x$. The identities
$\mathcal L\delta_0=1$ and
\begin{equation}
 \int_0^\infty e^{-L\xi}\frac{\xi^{m-1}}{(m-1)!}\,d\xi
 =L^{-m}\qquad(m\ge1,\ L>0)
\end{equation}
give the candidate measure
\begin{equation}\label{c2:borel-density}
 \mu_g=a_0\delta_0+b_g(\xi)\,d\xi,\qquad
 b_g(\xi)=\sum_{m\ge1}a_m\frac{\xi^{m-1}}{(m-1)!}.
\end{equation}
The density $b_g$ is the Borel transform of the nonconstant terms
in the convention of \cite[Sections~4--5]{Sauzin2014}.

Choose a closed disk $|z|\le r$ inside the domain of $g$ and put
$M_r=\max_{|z|=r}|g(z)|$. Cauchy's estimate gives
\[
 |a_m|\le M_r r^{-m},\qquad
 |b_g(\xi)|\le M_r r^{-1}e^{|\xi|/r}.
\]
Hence $b_g$ is entire, the Laplace integral converges absolutely for
real $L>1/r$, and termwise integration gives
$\mathcal L\mu_g(L)=g(1/L)$.
Thus the mass at zero is needed when $g(0)\ne0$, and the class of
densities must allow exponential growth along the action half-line.

\subsection{Representing integer exponentials by atoms}
\label{c2:integer-actions}

As we saw in Section~\ref{c1:subsec:representative-algebra}, the nonzero
Fourier modes of the linear Dirichlet-to-Neumann map introduce factors
$e^{-jL}$ with $j$ a positive integer. These factors decay faster than
every power of $1/L$ and hence cannot be expressed as convergent power
series in $1/L$ near zero. Each is the Laplace transform of a point mass,
\begin{equation}\label{c2:integer-atom}
 \mathcal L\delta_j(L)=e^{-jL}\qquad(j\in\N_0).
\end{equation}
Recording the mass at each nonnegative integer separately will let
us sum the series in the next example.

\subsection{Geometric denominators require infinitely many atoms}
\label{c2:infinite-atoms}
The positive-frequency Green kernels in
\eqref{c1:eq:Green-kernel}, when expanded as in
\eqref{c3n:eqn:step1-kernel-expansion}, contain the factors
\begin{equation}\label{c2:geometric-function}
 g_q(L)=\frac1{1-e^{-2qL}}
       =\sum_{n\ge0}e^{-2qnL}\qquad(q\in\N,\ L>0).
\end{equation}
The preceding atom representation gives
\begin{equation}\label{c2:geometric-measure}
 Q_q=\sum_{n\ge0}\delta_{2qn},\qquad
 \mathcal LQ_q(L)=g_q(L).
\end{equation}
Although $Q_q$ has infinite mass, its exponentially weighted mass
is finite for every $R>0$,
\[
 \int_{[0,\infty)}e^{-R\xi}\,dQ_q(\xi)
      =\sum_{n\ge0}e^{-2qnR}=\frac1{1-e^{-2qR}}<\infty.
\]
This is the weight used for atoms in the chamber norm below.

\subsection{Finite action integrals require independent analytic branches}
\label{c2:analytic-densities}

The pushforward result in Proposition~\ref{app:prop:region-density},
applied in Lemma~\ref{c3n:lem:step2-normalized-measure}, produces
integrals of the form
\begin{equation}\label{c2:finite-action-normal-form}
 \int_a^b e^{-Lt}H(t)\,dt,
 \qquad a,b\in\N_0,\quad a<b,
\end{equation}
where $H$ has a separate analytic extension from each open unit
interval to a neighborhood of its closure.

We call $(j,j+1)$, $j\in\N_0$,
\emph{chamber $j$}. When atoms and
density branches are combined below, the atom $A_j\delta_j$ at the
left endpoint is the atom of chamber $j$. Its \emph{density branch}
is a bounded holomorphic function $f_j$ on a complex neighborhood of
$[0,1]$ specifying the density $f_j(\xi-j)$ for $j<\xi<j+1$.
Different chambers carry independent branches, with no matching
condition at integer endpoints. For the integral above,
$f_j(x)=H(j+x)$, and its contribution is
\begin{equation}\label{c2:single-chamber-transform}
 F_{j,f_j}(L)=e^{-jL}\int_0^1e^{-Lx}f_j(x)\,dx.
\end{equation}

For completeness under norm limits, we also allow infinitely many
nonzero density branches. To control their total size, we require
all branches to be holomorphic on a common complex neighborhood and
impose the weighted summability condition
\[
 \sum_{j\ge0}e^{-Rj}
       \sup_{\operatorname{dist}(z,[0,1])<\tau}|f_j(z)|
   <\infty\qquad(\tau,R>0).
\]

\subsection{Polynomial factors require decorations controlled by action}

Positive powers of $L$ arise both in solving the nonlinear cylinder
problem and in normalizing the leading term of a family of functions.
In the cylinder problem, rescaling the integration variable in the
Green operator introduces factors of $L$
(see \eqref{c3n:eqn:step1-kernel-expansion}). For an example of
normalization, dividing $p/L+e^{-L}$ by $L^{-1}$ gives $p+Le^{-L}$
(see Example~\ref{c5:eq:normalization-example}).

To accommodate these powers, we replace a single measure by a sequence
of measures $\boldsymbol\mu=(\mu_d)_{d\ge0}$ and define its evaluation
by
\[
 \operatorname{Ev}_L\boldsymbol\mu
 =\sum_{d\ge0}L^d\mathcal L\mu_d(L).
\]
We call $d$ the \emph{decoration degree}. For example, placing
$\delta_1$ in degree $d$ gives $L^d e^{-L}$.

Positive powers introduce two difficulties. First, we need the
evaluation series to converge for all sufficiently large $L$.
One might hope that summability of the masses with geometric weights
in $d$ would suffice. To see why it does not, fix $\rho>0$ and consider
\[
 \mu_d=(2\rho)^{-d}\delta_0,\qquad d\ge0.
\]
The weighted sum of the masses is finite,
\[
 \sum_{d\ge0}\rho^d(2\rho)^{-d}=2,
\]
but the evaluation series
\[
 \sum_{d\ge0}L^d\mathcal L\mu_d(L)
 =\sum_{d\ge0}\left(\frac{L}{2\rho}\right)^d
\]
diverges whenever $L\ge2\rho$.

To prevent this, we require higher decoration degrees to be
supported at larger actions. Choose an integer $a\ge1$ and impose
$d\le aj$ for data of degree $d$ at chamber or atom index $j$.
In particular the single atom at $1$ above is allowed when $d\le a$.
Then, for $L\ge1$,
\[
 L^d e^{-jL}\le(L^ae^{-L})^j,
 \qquad L^ae^{-L}\longrightarrow0.
\]
The exponential decay now compensates for the positive powers
of $L$. For both atoms and chambers, we impose this through
\[
 \operatorname{supp}\mu_d
 \subset[\lceil d/a\rceil,\infty).
\]
We call this the \emph{charge condition}.

Second, distinct representatives can have the same evaluation.
For instance,
\[
 L\int_1^2e^{-L\xi}\,d\xi=e^{-L}-e^{-2L}.
\]
The left side uses a degree-one density and the right side uses
two degree-zero atoms. Integration by parts explains the change
of degree. For $0\le u<v$, $L>0$ and $f$ holomorphic near $[u,v]$,
\[
 L\int_u^v e^{-L\xi}f(\xi)\,d\xi
 =e^{-Lu}f(u)-e^{-Lv}f(v)
       +\int_u^v e^{-L\xi}f'(\xi)\,d\xi.
\]
Each application removes one power of $L$ and produces two endpoint
terms and a differentiated density. We use this identity in
\eqref{c2:eq:branch-reduction-step} and again in exact division
by the leading monomial.

\section{The representative algebra and evaluation}
\label{c2:precise-definitions-section}

The aim is to construct several Banach algebras of representatives whose
evaluation is bounded, holomorphic in length, and multiplicative.
A \emph{Banach algebra} is a complete normed vector space with an
associative multiplication satisfying $\|uv\|\le\|u\|\|v\|$.

\subsection{Weighted measures and Laplace evaluation}\label{c2:ambient-section}

For $R>0$, let $\mathcal M_R$ consist of locally finite complex Radon
measures on $[0,\infty)$ satisfying
\begin{equation}\label{c2:weighted-measure-norm}
 \|\mu\|_R=\int_{[0,\infty)}e^{-R\xi}\,d|\mu|(\xi)<\infty.
\end{equation}
In particular, $\mathcal M_R$ contains Lebesgue measure and the
measure in \eqref{c2:geometric-measure}.

\begin{proposition}[Weighted Laplace evaluation]
\label{c2:ambient-banach-evaluation}
For every $\mu\in\mathcal M_R$, its Laplace transform satisfies
\begin{equation}\label{c2:measure-evaluation}
 |\mathcal L\mu(z)|\le\|\mu\|_R
                         \qquad(\operatorname{Re}z\ge R),
\end{equation}
is holomorphic for $\operatorname{Re}z>R$, and satisfies, for every
$\epsilon>0$ and integer $j\ge0$,
\begin{equation}\label{c2:laplace-derivatives}
 \frac{d^j}{dz^j}\mathcal L\mu(z)
 =\int(-\xi)^j e^{-z\xi}\,d\mu(\xi),\qquad
 \left|\frac{d^j}{dz^j}\mathcal L\mu(z)\right|
 \le j!\epsilon^{-j}\|\mu\|_R
 \quad(\operatorname{Re}z\ge R+\epsilon).
\end{equation}
\end{proposition}
\begin{proof}
For the evaluation bound, take absolute values under the integral in
\eqref{c2:laplace-definition}. On
$\operatorname{Re}z\ge R+\epsilon$, use
\[
 \xi^j e^{-\epsilon\xi}\le j!\epsilon^{-j}\qquad(\xi\ge0).
\]
This is an integrable dominating bound with respect to
$e^{-R\xi}d|\mu|$. Dominated convergence justifies differentiation
under the integral and gives \eqref{c2:laplace-derivatives}.
\end{proof}

\begin{lemma}[Uniqueness of weighted Laplace transforms]
\label{c2:laplace-uniqueness}
Let $\mu\in\mathcal M_R$. If $\mathcal L\mu(L)=0$ for every real
$L\ge L_*$, where $L_*\ge R$ is finite, then $\mu=0$.
Consequently, if $\mu_i\in\mathcal M_{R_i}$ for $i=1,2$ and their
Laplace transforms agree for all sufficiently large real $L$, then
$\mu_1=\mu_2$.
\end{lemma}
\begin{proof}
Choose $S\ge\max\{R,L_*\}$ and set
$d\nu(\xi)=e^{-S\xi}\,d\mu(\xi)$. This is a finite complex measure.
Push it forward to $[0,1]$ under $\xi\mapsto e^{-\xi}$, assigning no
mass to $0$, and call the resulting measure $\eta$. For every integer
$n\ge0$,
\[
 \int_{[0,1]}x^n\,d\eta(x)=\mathcal L\mu(S+n)=0.
\]
Thus $\eta$ annihilates all polynomials. The Weierstrass approximation
theorem and uniqueness of finite Borel measures on $[0,1]$ give
$\eta=0$. Since $\xi\mapsto e^{-\xi}$ is a Borel bijection from
$[0,\infty)$ to $(0,1]$, first $\nu=0$ and then $\mu=0$. For the final
assertion, take the difference in
$\mathcal M_{\max\{R_1,R_2\}}$ and apply the first part.
\end{proof}

For $\mu,\nu\in\mathcal M_R$, recall that their \emph{convolution} is defined by
\begin{equation}\label{c2:measure-convolution}
 \int\varphi(\zeta)\,d(\mu*\nu)(\zeta)
 =\int\!\int\varphi(\xi+\eta)\,d\mu(\xi)\,d\nu(\eta)
\end{equation}
for continuous compactly supported $\varphi$ on $[0,\infty)$.
Local finiteness makes the integral well defined.

\begin{proposition}[Convolution and multiplicative evaluation]
\label{c2:ambient-convolution-algebra}
Convolution is associative and commutative on $\mathcal M_R$, has
identity $\delta_0$, and satisfies
\begin{equation}\label{c2:measure-convolution-bound}
 \|\mu*\nu\|_R
 \le\int\!\int e^{-R(\xi+\eta)}\,d|\mu|(\xi)\,d|\nu|(\eta)
 =\|\mu\|_R\|\nu\|_R.
\end{equation}
Laplace evaluation is multiplicative:
\begin{equation}\label{c2:laplace-product}
 \mathcal L(\mu*\nu)(z)=\mathcal L\mu(z)\mathcal L\nu(z)
                            \quad(\operatorname{Re}z\ge R).
\end{equation}
\end{proposition}
\begin{proof}
On each bounded interval $[0,K]$, only $\xi,\eta\in[0,K]$
contribute to convolution. The total variation inequality for the
pushforward of these finite product measures therefore gives
\[
 |\mu*\nu|\le |\mu|*|\nu|.
\]
Tonelli's theorem now yields
\[
 \begin{aligned}
 \|\mu*\nu\|_R
 &=\int_0^\infty e^{-R\zeta}\,d|\mu*\nu|(\zeta)\\
 &\le\int_0^\infty\!\int_0^\infty
        e^{-R(\xi+\eta)}\,d|\mu|(\xi)\,d|\nu|(\eta)\\
 &=\|\mu\|_R\|\nu\|_R<\infty.
 \end{aligned}
\]
This proves \eqref{c2:measure-convolution-bound} and places
$\mu*\nu$ in $\mathcal M_R$.

For $\operatorname{Re}z\ge R$,
\[
 \int_0^\infty\!\int_0^\infty
 |e^{-z(\xi+\eta)}|\,d|\mu|(\xi)\,d|\nu|(\eta)
 \le\|\mu\|_R\|\nu\|_R,
\]
so Fubini's theorem gives \eqref{c2:laplace-product}.

The corresponding three-variable integral for a compactly supported
test function proves associativity. Interchanging $\xi$ and $\eta$
proves commutativity, and convolution with $\delta_0$ leaves every
measure unchanged.
\end{proof}

\Needspace{16\baselineskip}
\begin{example}[Reciprocal-power measures]
\label{c2:reciprocal-power-measures}
Let
\[
 \lambda_0=\delta_0,\qquad
 \lambda_1=\boldsymbol1_{(0,\infty)}\,d\xi,\qquad
 \lambda_m=\lambda_1^{*m}\quad(m\ge1).
\]
Associativity of convolution gives
\begin{equation}\label{c2:lambda-convolution}
 \lambda_m*\lambda_n=\lambda_{m+n}\qquad(m,n\in\mathbb N_0).
\end{equation}
Since $\mathcal L\lambda_1(L)=L^{-1}$, multiplicative evaluation gives
\[
 \mathcal L\lambda_m(L)=L^{-m}.
\]
For later use, the convolution powers have the explicit densities
\begin{equation}\label{c2:lambda-density}
 d\lambda_m(\xi)=\boldsymbol1_{(0,\infty)}(\xi)
       \frac{\xi^{m-1}}{(m-1)!}\,d\xi\qquad(m\ge1).
\end{equation}
Indeed, if \eqref{c2:lambda-density} holds for $m$, then the density of
$\lambda_m*\lambda_1$ at $\xi>0$ is
\[
 \int_0^\xi\frac{t^{m-1}}{(m-1)!}\,dt
 =\frac{\xi^m}{m!}.
\]
\end{example}

\subsection{Chamberwise analytic measures}

Fix $\tau,R>0$ and put $c_\tau=2(1+\tau)$. Define
\begin{equation}\label{c2:chamber-neighborhood}
 U_\tau=\{z\in\C:\operatorname{dist}(z,[0,1])<\tau\}.
\end{equation}
This is the sum of $[0,1]$ and the open disk of radius $\tau$, hence is
convex. Write $H^\infty(U_\tau)$ for the bounded holomorphic functions,
with norm $\|f\|_\infty=\sup_{z\in U_\tau}|f(z)|$.
Define the space of \emph{chamberwise analytic measures} by
\begin{equation}\label{c2:chamber-space}
 \begin{split}
 \mathfrak C_{\tau,R}
 =\biggl\{\mu={}&\sum_{j=0}^\infty A_j\delta_j+f(\xi)\,d\xi:
     f(j+x)=f_j(x),\ 0<x<1,\quad f_j\in H^\infty(U_\tau),\\
 &\|\mu\|_{\tau,R}:=
     \sum_{j=0}^\infty e^{-Rj}
                   (|A_j|+c_\tau\|f_j\|_\infty)<\infty\biggr\}.
 \end{split}
\end{equation}
The pair $(A_j,f_j)$ records the left-endpoint atom and the density
of chamber $j$ in the convention of Section~\ref{c2:analytic-densities}.

The data in \eqref{c2:chamber-space} are uniquely determined by the
measure. Indeed, $A_j=\mu(\{j\})$. If a branch density gives the zero
measure on its chamber, it vanishes almost everywhere there, hence
everywhere there by continuity and on $U_\tau$ by the holomorphic
identity theorem. Thus the norm in \eqref{c2:chamber-space} is
well-defined.

The parameters have distinct roles. The width $\tau$ gives a common
complex neighborhood on which every branch is holomorphic and bounded.
The factor $e^{-Rj}$ permits exponential growth as the integer action
$j$ increases. For $0<\tau'\le\tau$ and $R'\ge R$ the inclusion
\[
 \mathfrak C_{\tau,R}\hookrightarrow\mathfrak C_{\tau',R'}
\]
is contractive. Restriction decreases the supremum norms, and both
$c_{\tau'}\le c_\tau$ and $e^{-R'j}\le e^{-Rj}$ hold.

\begin{proposition}[Completeness and comparison with the ambient norm]
\label{c2:chamber-completeness}
The space $\mathfrak C_{\tau,R}$ is a Banach space. Its natural inclusion
into $\mathcal M_R$ has norm at most $1$:
\begin{equation}\label{c2:chamber-variation-bound}
 \|\mu\|_R\le\|\mu\|_{\tau,R}.
\end{equation}
\end{proposition}
\begin{proof}
The norm is a weighted $\ell^1$ sum of the Banach spaces
$\C\oplus H^\infty(U_\tau)$, so it is complete. Integrating the
absolute value on each chamber gives
\[
 \|\mu\|_R\le\sum_j e^{-Rj}
 \left(|A_j|+\|f_j\|_\infty\int_0^1e^{-Rx}\,dx\right)
 \le\|\mu\|_{\tau,R}.
\]
\end{proof}

\subsection{Convolution formula for chamberwise analytic measures}
\label{c2:chamber-product-section}
Since multiplication of Laplace transforms corresponds to convolution
of measures, we need to show that $\mathfrak C_{\tau,R}$ is closed
under convolution.

The convolution of the densities from chambers $i$ and $j$ may
contribute to two different chambers. Indeed,
\[
 (i,i+1)+(j,j+1)=(i+j,i+j+2).
\]
We must therefore estimate the density branches in both chambers
$i+j$ and $i+j+1$ on the same complex neighborhood $U_\tau$.

The basic integer-crossing phenomenon already appears for
$\eta=\boldsymbol1_{(0,1)}\,d\xi$. Directly from
\eqref{c2:measure-convolution},
\begin{equation}\label{c2:triangle-convolution}
 \eta*\eta=h(\xi)\,d\xi,\qquad
 h(\xi)=
 \begin{cases}
 \xi,&0<\xi<1,\\
 2-\xi,&1<\xi<2,\\
 0,&\xi>2.
 \end{cases}
\end{equation}
Since $\mathcal L\eta(L)=(1-e^{-L})/L$, both branches in
\eqref{c2:triangle-convolution} are needed to represent
$((1-e^{-L})/L)^2$.

\medskip
\noindent\textbf{General convolution formula.}
Let $\mu$ have data $A_j,f_j$ and let $\nu$ have data $B_j,g_j$.
Then, as a locally finite measure,
\[
 \mu*\nu=\sum_{n=0}^\infty C_n\delta_n+h(\xi)\,d\xi,
 \qquad h(n+z)=h_n(z)\quad(0<z<1),
\]
where
\begin{equation}\label{c2:chamber-atom-product}
 C_n=\sum_{i+j=n}A_iB_j.
\end{equation}
For real $0<z<1$, the density branch is
\begin{equation}\label{c2:chamber-density-product}
 \begin{split}
 h_n(z)={}&\sum_{i+j=n}\bigl(A_i g_j(z)+f_i(z)B_j\bigr)\\
 &+\sum_{i+j=n}\int_0^z f_i(w)g_j(z-w)\,dw\\
 &+\sum_{i+j=n-1}\int_z^1 f_i(w)g_j(1+z-w)\,dw .
 \end{split}
\end{equation}
All indices here are nonnegative, so the last sum is empty if $n=0$.

Indeed, atoms translate the other measure. For a pair of densities,
write the two actions as $i+w$ and $j+v$ with $0<w,v<1$.
On $w+v<1$ use $z=w+v$ and integrate over $0<w<z$. On $w+v>1$
use $z=w+v-1$ and integrate over $z<w<1$. Both changes have unit
Jacobian, giving the last two lines of \eqref{c2:chamber-density-product}.
The separating line is null, so only pairs of atoms contribute to
\eqref{c2:chamber-atom-product}.

It remains to extend $h_n$ from $(0,1)$ to $U_\tau$.
For complex $z$, interpret the two integrals in
\eqref{c2:chamber-density-product} along straight segments, or
equivalently write them as
\[
 z\int_0^1 f_i(tz)g_j((1-t)z)\,dt,
 \qquad
 (1-z)\int_0^1
 f_i((1-t)z+t)g_j(1-t+tz)\,dt.
\]
Every argument of $f_i$ and $g_j$ above is a convex combination of $z$ and
an endpoint of $[0,1]$, and hence lies in the convex set $U_\tau$.
The parameter integrals are holomorphic in $z$. Moreover,
$|z|,|1-z|<1+\tau$ on $U_\tau$, so
\begin{equation}\label{c2:chamber-density-branch-bound}
 \begin{split}
 \|h_n\|_\infty\le{}&
 \sum_{i+j=n}\bigl(|A_i|\|g_j\|_\infty
                    +\|f_i\|_\infty|B_j|\bigr)\\
 &+(1+\tau)\sum_{i+j=n}\|f_i\|_\infty\|g_j\|_\infty
 +(1+\tau)\sum_{i+j=n-1}\|f_i\|_\infty\|g_j\|_\infty .
 \end{split}
\end{equation}
Thus each $h_n$ belongs to $H^\infty(U_\tau)$. The weighted sum of
these branch bounds is the remaining point in the Banach-algebra
estimate.

\begin{theorem}[The chamber algebra]
\label{c2:chamber-algebra}
Convolution is a bounded bilinear map
$\mathfrak C_{\tau,R}\times\mathfrak C_{\tau,R}
 \to\mathfrak C_{\tau,R}$ and satisfies
\begin{equation}\label{c2:chamber-algebra-bound}
 \|\mu*\nu\|_{\tau,R}
                 \le\|\mu\|_{\tau,R}\|\nu\|_{\tau,R}.
\end{equation}
It makes this space a commutative unital Banach algebra. We call
$\mathfrak C_{\tau,R}$ with this convolution product the
\emph{chamber algebra}. For every $z$ with $\operatorname{Re}z\ge R$,
Laplace evaluation is a bounded multiplicative linear functional of
norm $1$.
\end{theorem}
\begin{proof}
Set
\[
 A=\sum_j e^{-Rj}|A_j|,\quad
 F=\sum_j e^{-Rj}\|f_j\|_\infty,
 \quad B=\sum_j e^{-Rj}|B_j|,\quad
 G=\sum_j e^{-Rj}\|g_j\|_\infty.
\]
Sum \eqref{c2:chamber-atom-product} and
\eqref{c2:chamber-density-branch-bound} with weights $e^{-Rn}$.
The last convolution term has $n=i+j+1$, giving an extra $e^{-R}$.
Since $(1+\tau)(1+e^{-R})\le c_\tau$,
\[
 \|\mu*\nu\|_{\tau,R}
 \le AB+c_\tau\bigl(AG+FB+(1+\tau)(1+e^{-R})FG\bigr)
 \le (A+c_\tau F)(B+c_\tau G).
\]
This proves \eqref{c2:chamber-algebra-bound}. Associativity,
commutativity, and the identity $\delta_0$ follow from
\eqref{c2:measure-convolution}; completeness is
Proposition~\ref{c2:chamber-completeness}.
For $\operatorname{Re}z\ge R$, the definition of the ambient norm and
\eqref{c2:chamber-variation-bound} give
$|\mathcal L\mu(z)|\le\|\mu\|_R\le\|\mu\|_{\tau,R}$.
Multiplicativity follows from \eqref{c2:laplace-product}.
Since $\|\delta_0\|_{\tau,R}=1$ and $\mathcal L\delta_0=1$,
the operator norm of evaluation is exactly $1$.
\end{proof}

\subsection{The decorated chamber algebra and length evaluation}
\label{c2:decorated-algebra-section}

To include positive powers of the length, attach a nonnegative
integer $d$ to a chamberwise analytic measure $\mu_d$; degree $d$
represents the factor $L^d$. Fix $a\in\N$ and $\tau,R,\rho>0$, and
let $\lceil x\rceil$ denote the least integer greater than or equal to
$x$. Define
\begin{equation}\label{c2:decorated-space}
 \begin{split}
 \mathfrak D^a_{\tau,R,\rho}
 =\{\boldsymbol\mu=(\mu_d)_{d\ge0}:{}&
        \mu_d\in\mathfrak C_{\tau,R},\quad
        \operatorname{supp}\mu_d\subset[\lceil d/a\rceil,\infty),\\
 &\|\boldsymbol\mu\|_{\mathfrak D}
       :=\sum_{d=0}^\infty\rho^d\|\mu_d\|_{\tau,R}<\infty\}.
 \end{split}
\end{equation}
The support requirement in \eqref{c2:decorated-space} is the
\emph{charge condition with constant $a$}.  For elements of
$\mathfrak C_{\tau,R}$ it means that every atom and density branch of
$\mu_d$ below chamber
$\lceil d/a\rceil$ vanishes. Thus degree zero has no restriction.
The single-atom representative of $L^qe^{-kL}$, obtained by placing
$\delta_k$ in degree $q$, satisfies the charge condition exactly when
$q\le ak$.

The shorter symbol $\mathfrak D^a$ will always refer to fixed
$\tau,R,\rho$.  Multiplication adds degrees and convolves measures:
\begin{equation}\label{c2:decorated-product}
 (\boldsymbol\mu\boldsymbol\nu)_d
                     =\sum_{r+s=d}\mu_r*\nu_s.
\end{equation}

\begin{theorem}[The scalar decorated Banach algebra]
\label{c2:decorated-banach-algebra}
The space \eqref{c2:decorated-space} is a commutative unital Banach
algebra under \eqref{c2:decorated-product}, with
\begin{equation}\label{c2:decorated-algebra-bound}
 \|\boldsymbol\mu\boldsymbol\nu\|_{\mathfrak D}
       \le\|\boldsymbol\mu\|_{\mathfrak D}
                            \|\boldsymbol\nu\|_{\mathfrak D}.
\end{equation}
Its identity is $\delta_0$ in degree zero and zero in every other
degree.
\end{theorem}
\begin{proof}
For each $d$, the subspace of $\mathfrak C_{\tau,R}$ supported in
$[\lceil d/a\rceil,\infty)$ is closed and hence complete by
Proposition~\ref{c2:chamber-completeness}.  Degreewise limits of
a Cauchy sequence, followed by passage to the full weighted
$\ell^1$ sum, prove completeness of \eqref{c2:decorated-space}.

The chamber-algebra estimate gives
\[
 \sum_{r,s\ge0}\rho^{r+s}\|\mu_r*\nu_s\|_{\tau,R}
 \le\left(\sum_r\rho^r\|\mu_r\|_{\tau,R}\right)
     \left(\sum_s\rho^s\|\nu_s\|_{\tau,R}\right).
\]
Thus the sum converges absolutely in the ambient weighted
$\ell^1$ space and satisfies \eqref{c2:decorated-algebra-bound}.
Absolute convergence justifies the rearrangements for associativity
and commutativity.

To check the charge condition, observe that convolution adds the
lower bounds on the two supports,
\[
 \operatorname{supp}(\mu_r*\nu_s)
 \subset[\lceil r/a\rceil+\lceil s/a\rceil,\infty).
\]
The arithmetic inequality
\begin{equation}\label{c2:ceiling-product}
 \lceil r/a\rceil+\lceil s/a\rceil
                              \ge\lceil(r+s)/a\rceil
\end{equation}
shows that every summand in degree $r+s$ has the required support.
Thus the product belongs to the decorated algebra. The identity
has its only atom at $0$ in degree $0$, where the lower support
bound is zero and both norm weights are one.
\end{proof}

We next define evaluation on an open set where its infinite sum
converges.  If $\operatorname{supp}\mu\subset[K,\infty)$ and
$\operatorname{Re}z\ge R$, then
\begin{equation}\label{c2:supported-chamber-bound}
 \begin{split}
 |\mathcal L\mu(z)|
 &\le\int_{[K,\infty)}e^{-\operatorname{Re}z\,\xi}\,d|\mu|(\xi)\\
 &\le e^{-(\operatorname{Re}z-R)K}\|\mu\|_R
 \le e^{-(\operatorname{Re}z-R)K}\|\mu\|_{\tau,R}.
 \end{split}
\end{equation}
By the charge condition, we may take $K=d/a$ for $\mu_d$.
Multiplying the resulting estimate by $|z|^d$, we obtain
\begin{equation}\label{c2:degree-evaluation-bound}
 |z|^d|\mathcal L\mu_d(z)|
 \le\theta(z)^d\rho^d\|\mu_d\|_{\tau,R},
 \qquad
 \theta(z)=\frac{|z|}{\rho}
             e^{-(\operatorname{Re}z-R)/a}.
\end{equation}
Define the open complex evaluation set
\begin{equation}\label{c2:complex-length-domain}
 \Omega_{a,R,\rho}
 =\{z\in\C:\operatorname{Re}z>R,\ \theta(z)<1\}.
\end{equation}
Writing $z=x+iy$, this set has the equivalent geometric description
\[
 \Omega_{a,R,\rho}
 =\{x+iy:x>R,\ x^2+y^2<\rho^2e^{2(x-R)/a}\}.
\]
\smallskip\noindent\emph{Remark.}
The open set $\Omega_{a,R,\rho}$ need not be connected.
The series converges on each component. When we identify
representatives by their evaluations for all large real lengths,
only the component containing a real tail enters this identification.
\smallskip

For $\boldsymbol\mu\in\mathfrak D^a_{\tau,R,\rho}$, define its
\emph{length evaluation} by
\begin{equation}\label{c2:decorated-evaluation}
 \operatorname{Ev}_z\boldsymbol\mu
                 =\sum_{d=0}^\infty z^d\mathcal L\mu_d(z),
 \qquad z\in\Omega_{a,R,\rho}.
\end{equation}
The series is absolutely convergent by
\eqref{c2:degree-evaluation-bound}. 

\begin{proposition}[Decorated evaluation is not injective]
\label{c2:evaluation-not-injective}
For every $a\ge1$ and $\tau,R,\rho>0$, the map
$\boldsymbol\mu\mapsto(z\mapsto\operatorname{Ev}_z\boldsymbol\mu)$
from $\mathfrak D^a_{\tau,R,\rho}$ to functions on $\Omega_{a,R,\rho}$
has a nonzero kernel.
\end{proposition}
\begin{proof}
Compare
\begin{equation}\label{c2:nonunique-representatives}
 \begin{array}{ll}
 \boldsymbol\mu:&\mu_0=\delta_1,\quad\mu_d=0\ (d\ne0),\\
 \boldsymbol\nu:&\nu_1=\boldsymbol1_{(1,\infty)}\,d\xi,
                                      \quad\nu_d=0\ (d\ne1).
 \end{array}
\end{equation}
Both satisfy the charge condition. Their evaluations agree because
$z\int_1^\infty e^{-z\xi}\,d\xi=e^{-z}$ for $\operatorname{Re}z>0$.
The representatives are distinct because their degree-zero
components differ. Their respective norms are
\[
 e^{-R},\qquad \frac{\rho c_\tau e^{-R}}{1-e^{-R}}.
\]
Even when these numbers agree, $\boldsymbol\mu-\boldsymbol\nu$
is a nonzero representative with zero evaluation.
\end{proof}

Throughout this chapter $\|\boldsymbol\mu\|_{\mathfrak D}$ is the
norm of the stored representative. A choice of representative is part
of the data whenever we estimate this norm.

Two elementary operations illustrate how evaluation turns operations
on representatives into operations on functions. Fix
$\mathcal B=\mathfrak D^a_{\tau,R,\rho}$.

\begin{example}[Translation of action and multiplication by $e^{-z}$]
\label{c2:ex:exponential-multiplication}
For $\boldsymbol\mu=(\mu_q)_{q\ge0}$, define
\[
 (\mathsf S\boldsymbol\mu)_q=\delta_1*\mu_q.
\]
This shifts every action to the right by one and preserves the charge
condition. The Laplace product identity \eqref{c2:laplace-product}
applied in each degree gives, for $z\in\Omega_{a,R,\rho}$,
\[
 \operatorname{Ev}_z\mathsf S\boldsymbol\mu
       =e^{-z}\operatorname{Ev}_z\boldsymbol\mu.
\]
The weight of each atom and density branch changes from $e^{-Rj}$
to $e^{-R(j+1)}$, so
\[
 \|\mathsf S\boldsymbol\mu\|_{\mathcal B}
       =e^{-R}\|\boldsymbol\mu\|_{\mathcal B}.
\]
\end{example}

\begin{example}[Convolution with Lebesgue measure and multiplication by $z^{-1}$]
\label{c2:ex:reciprocal-multiplication}
\label{c2:thm:monomial-operations}
Recall $\lambda_m$ from Example~\ref{c2:reciprocal-power-measures}:
$\lambda_0=\delta_0$ and
$d\lambda_m(\xi)=\xi^{m-1}d\xi/(m-1)!$ for $m\ge1$.
In particular, $\lambda_1$ is Lebesgue measure on $[0,\infty)$.
Define
\[
 (\mathsf J\boldsymbol\mu)_q=\lambda_1*\mu_q.
\]
Since $\operatorname{supp}\lambda_1\subset[0,\infty)$, the support
rule for convolution gives
\[
 \operatorname{supp}(\lambda_1*\mu_q)
 \subset[0,\infty)+[\lceil q/a\rceil,\infty)
 =[\lceil q/a\rceil,\infty).
\]
Thus the charge condition persists. Since
$\mathcal L\lambda_1(z)=z^{-1}$, the same degreewise calculation gives
\[
 \operatorname{Ev}_z\mathsf J\boldsymbol\mu
       =z^{-1}\operatorname{Ev}_z\boldsymbol\mu
       \qquad(z\in\Omega_{a,R,\rho}).
\]
The chamber convolution estimate gives
\[
 \|\mathsf J\boldsymbol\mu\|_{\mathcal B}
       \le\ell\|\boldsymbol\mu\|_{\mathcal B},
 \qquad \ell=\|\lambda_1\|_{\tau,R}
             =\frac{c_\tau}{1-e^{-R}}.
\]
Iterating the two examples, $\mathsf S^k\mathsf J^m$ represents
multiplication by $e^{-kz}z^{-m}$ and has norm at most
$e^{-Rk}\ell^m$ for integers $k,m\ge0$. 
\end{example}

For functions $F_d$ on an open set $V$, we call $\sum_dF_d$
\emph{normally convergent} when
$\sum_d\sup_{z\in K}\|F_d(z)\|<\infty$ for every compact
$K\subset V$.

\begin{theorem}[Length evaluation]
\label{c2:decorated-evaluation-theorem}
For every $\boldsymbol\mu\in\mathfrak D^a_{\tau,R,\rho}$, the series
\eqref{c2:decorated-evaluation} is normally convergent and holomorphic on
$\Omega_{a,R,\rho}$. It defines a unital algebra homomorphism
\[
 \operatorname{Ev}:\mathfrak D^a_{\tau,R,\rho}
       \longrightarrow H^\infty(\Omega_{a,R,\rho})
\]
of norm $1$, where the target has the supremum norm. For every $z$ in
this set, the functional $\operatorname{Ev}_z$ also has norm $1$, and
\begin{equation}\label{c2:decorated-evaluation-product}
 \operatorname{Ev}_z(\boldsymbol\mu\boldsymbol\nu)
 =\operatorname{Ev}_z\boldsymbol\mu\,
                            \operatorname{Ev}_z\boldsymbol\nu.
\end{equation}
\end{theorem}
\begin{proof}
For compact $K\subset\Omega_{a,R,\rho}$, let
$t_K=\max_{z\in K}\theta(z)<1$.  Equation
\eqref{c2:degree-evaluation-bound} gives
\[
 \sum_d\sup_{z\in K}|z^d\mathcal L\mu_d(z)|
 \le\sum_d t_K^d\rho^d\|\mu_d\|_{\tau,R}
 \le\|\boldsymbol\mu\|_{\mathfrak D}.
\]
Each summand is holomorphic by \eqref{c2:laplace-derivatives}.
The Weierstrass theorem for normally convergent series therefore shows
that the sum is holomorphic. The pointwise version of the displayed
bound gives
\[
 \|\operatorname{Ev}\boldsymbol\mu\|_{H^\infty(\Omega_{a,R,\rho})}
 \le\|\boldsymbol\mu\|_{\mathfrak D}.
\]
The identity element shows that this operator norm, and the norm of
every point-evaluation functional $\operatorname{Ev}_z$, is exactly one.

For multiplicativity, \eqref{c2:laplace-product} and
\eqref{c2:degree-evaluation-bound} give the absolutely convergent
double sum
\[
 \begin{split}
 &\sum_{r,s\ge0}|z|^{r+s}
       |\mathcal L(\mu_r*\nu_s)(z)|\\
 &\qquad\le
 \left(\sum_r\theta(z)^r\rho^r\|\mu_r\|_{\tau,R}\right)
 \left(\sum_s\theta(z)^s\rho^s\|\nu_s\|_{\tau,R}\right)
 \le\|\boldsymbol\mu\|_{\mathfrak D}
       \|\boldsymbol\nu\|_{\mathfrak D}.
 \end{split}
\]
The displayed absolute-convergence estimate justifies regrouping the
double series by $d=r+s$. Applying \eqref{c2:laplace-product} term by
term gives
\eqref{c2:decorated-evaluation-product} directly.
\end{proof}

\begin{example}[Evaluating an infinite decoration]
\label{c2:infinite-decoration-evaluation}
Fix $a\ge1$ and $\gamma>0$ with
$\rho\gamma e^{-R}<1$, and set
\[
 \boldsymbol\mu^\gamma=(\mu_d)_{d\ge0},
 \qquad \mu_d=\gamma^d\delta_d.
\]
Since $d\ge\lceil d/a\rceil$, this sequence satisfies the charge
condition, and
\[
 \|\boldsymbol\mu^\gamma\|_{\mathfrak D}
 =\sum_{d\ge0}\rho^d\gamma^d\|\delta_d\|_{\tau,R}
 =\sum_{d\ge0}(\rho\gamma e^{-R})^d
 =\frac1{1-\rho\gamma e^{-R}}.
\]
Thus $\boldsymbol\mu^\gamma\in\mathfrak D^a$.  Since
$\mathcal L\delta_d(z)=e^{-dz}$, its evaluation is
\[
 \operatorname{Ev}_z\boldsymbol\mu^\gamma
 =\sum_{d\ge0}\gamma^dz^de^{-dz}
 =\frac1{1-\gamma ze^{-z}},
 \qquad z\in\Omega_{a,R,\rho}.
\]
Indeed, on this set,
\[
 |\gamma ze^{-z}|
 \le \rho\gamma e^{-R}\theta(z)<1,
\]
where we used $a\ge1$ and $\operatorname{Re}z>R$.
\end{example}

\begin{corollary}[A common threshold for real lengths]
\label{c2:explicit-threshold}
There is a threshold $L_0(a,\rho,R)>R$ such that, for every real
$L\ge L_0(a,\rho,R)$,
\[
 \theta(L)\le\frac12,
 \qquad [L_0(a,\rho,R),\infty)\subset\Omega_{a,R,\rho},
\]
and
\begin{equation}\label{c2:charged-evaluation-bound}
 \sum_{d=0}^\infty L^d|\mathcal L\mu_d(L)|
 \le\sum_{d=0}^\infty 2^{-d}\rho^d\|\mu_d\|_{\tau,R}
 \le\|\boldsymbol\mu\|_{\mathfrak D}.
\end{equation}
The threshold is independent of $\tau$ and of the representative.
\end{corollary}
\begin{proof}
We use the following convenient, nonoptimal choice:
\begin{equation}\label{c2:length-threshold}
 L_0(a,\rho,R)
 =2R+2a\bigl(1+\log^+(2a/\rho)\bigr),
 \qquad\log^+x=\max(0,\log x).
\end{equation}
For real $L>0$, the elementary inequality $\log x\le x-1$, applied
at $x=L/(2a)$, gives
\[
 \begin{aligned}
 \log\theta(L)
 &=\log(L/\rho)-\frac{L-R}{a}\\
 &=\log\!\left(\frac L{2a}\right)
      +\log\!\left(\frac{2a}{\rho}\right)-\frac{L-R}{a}\\
 &\le\frac{L}{2a}-1+\log(2a/\rho)-\frac{L-R}{a}\\
 &=-\frac{L}{2a}+\frac Ra+\log(2a/\rho)-1.
 \end{aligned}
\]
If $L\ge L_0(a,\rho,R)$, substituting
\eqref{c2:length-threshold} into the last line yields
\[
 \log\theta(L)
 \le\log(2a/\rho)-\log^+(2a/\rho)-2\le-2.
\]
Thus $\theta(L)\le e^{-2}<1/2$ and $L>R$ for every real
$L\ge L_0(a,\rho,R)$, so
$[L_0(a,\rho,R),\infty)\subset\Omega_{a,R,\rho}$.
Summing \eqref{c2:degree-evaluation-bound}
gives \eqref{c2:charged-evaluation-bound}.
\end{proof}

\subsection{Common parameters and evaluation sets}
\label{c2:common-parameters-section}

When representatives have been constructed with different parameters,
we need one algebra in which to combine them. The following parameter
changes give norm-decreasing inclusions, together with a smaller
common open set for length evaluation.

\begin{proposition}[Monotone parameter change and a common stage]
\label{c2:common-parameter-stage}
Suppose
$\boldsymbol\mu\in\mathfrak D^{a_0}_{\tau_0,R_0,\rho_0}$ and
\[
 a\ge a_0,\qquad 0<\tau\le\tau_0,\qquad
 R\ge R_0,\qquad 0<\rho\le\rho_0.
\]
Restrict every density branch from $U_{\tau_0}$ to $U_\tau$ and retain
all atoms and decorations.  This defines a linear inclusion
\begin{equation}\label{c2:monotone-parameter-inclusion}
 \iota:\mathfrak D^{a_0}_{\tau_0,R_0,\rho_0}
       \longrightarrow\mathfrak D^a_{\tau,R,\rho},
 \qquad \|\iota\|\le1,
\end{equation}
and the associated evaluation sets and thresholds satisfy
\begin{equation}\label{c2:common-parameter-domains}
 \Omega_{a,R,\rho}\subseteq\Omega_{a_0,R_0,\rho_0},
 \qquad L_0(a,\rho,R)\ge L_0(a_0,\rho_0,R_0).
\end{equation}
On the smaller evaluation set,
\[
 \operatorname{Ev}_z(\iota\boldsymbol\mu)
       =\operatorname{Ev}_z\boldsymbol\mu
       \qquad(z\in\Omega_{a,R,\rho}).
\]

Consequently, for a finite list of representatives with possibly
different parameters, the choices
\[
 a=\max_i a_i,\qquad \tau=\min_i\tau_i,\qquad
 R=\max_iR_i,\qquad \rho=\min_i\rho_i
\]
place the entire list in one fixed decorated Banach algebra without
increasing any representative norm. All evaluations agree with their
original definitions on the common evaluation set
\[
 \Omega_{a,R,\rho}\subseteq\bigcap_i\Omega_{a_i,R_i,\rho_i},
\]
which contains the interval $[L_0(a,\rho,R),\infty)$.
\end{proposition}
\begin{proof}
The charge bound in the target algebra is weaker because
$\lceil d/a\rceil\le\lceil d/a_0\rceil$.  Also
$U_\tau\subset U_{\tau_0}$,
$c_\tau\le c_{\tau_0}$, $e^{-Rj}\le e^{-R_0j}$, and
$\rho^d\le\rho_0^d$.  Comparing every nonnegative summand in the two
norms proves \eqref{c2:monotone-parameter-inclusion}.

Write $\theta_{a,R,\rho}$ for the factor in
\eqref{c2:degree-evaluation-bound}. For $\operatorname{Re}z>R$,
\[
 \theta_{a_0,R_0,\rho_0}(z)
 =\frac{|z|}{\rho_0}e^{-(\operatorname{Re}z-R_0)/a_0}
 \le\frac{|z|}{\rho}e^{-(\operatorname{Re}z-R)/a}
 =\theta_{a,R,\rho}(z).
\]
Thus $\theta_{a,R,\rho}(z)<1$ implies $\theta_{a_0,R_0,\rho_0}(z)<1$.
The explicit formula \eqref{c2:length-threshold} is nondecreasing
in $a$ and $R$, and nonincreasing in $\rho$, proving the threshold
comparison. Restricting a holomorphic branch does not change its
values on the real action interval, so the Laplace integrals and
decorated evaluations agree on the common evaluation set. Applying these
comparisons to each member proves the finite-list assertion.
\end{proof}

\section{Banach-valued representatives and coefficient operations}
\label{c2:banach-valued-section}

We now allow Banach-space coefficients. For fixed vectors
$x,y$ in a complex Banach space $E$, the function
\[
 F_E(L)=e^{-L}x+L^{-1}y
\]
should have the representative $x\delta_1+y\lambda_1$.
The chamber norm will weight $\|x\|_E$ and $\|y\|_E$ separately.
Later $E$ will be a Sobolev space or a space of multilinear operators.

\subsection{Background on Banach-valued integration and holomorphy}

All vector-valued integrals below are Bochner integrals. Thus an
$E$-valued function on a measure space is integrable when it is
strongly measurable and its norm is integrable. The integral is linear
and satisfies
\begin{equation}\label{c2:bochner-norm-bound}
 \left\|\int f\,dm\right\|_E\le\int\|f\|_E\,dm.
\end{equation}
Continuous functions on compact intervals, rectangles, and
parametrized contours are Bochner integrable. The same holds on a
countable union of such sets when the integrals of the norms are
summable. In particular, an absolutely summable sequence in $E$ is
Bochner integrable for counting measure. On products of
$\sigma$-finite measure spaces, we use Fubini's theorem for strongly
measurable functions with integrable norm. For these facts and the
linear case of the next lemma, see Lang~\cite[Chapter~VI, Theorem~4.1,
Corollary~5.9 and Theorems~8.4 and~8.7]{Lang1993}.

\begin{lemma}[Bounded maps and Bochner integrals]
\label{c2:maps-and-integration}
Let $S:E\to F$ be bounded linear, where $E,F$ are Banach spaces.
For a Bochner integrable $f$,
\[
 S\left(\int f\right)=\int Sf,
 \qquad \int\|Sf\|_F\le\|S\|\int\|f\|_E.
\]
More generally, let
$B:E_1\times\cdots\times E_m\to F$ be bounded multilinear, with
\[
 \|B\|=\sup_{\|x_i\|_{E_i}\le1}\|B(x_1,\ldots,x_m)\|_F.
\]
If the $f_i$ are Bochner integrable on their respective $\sigma$-finite
measure spaces, then the function
\[
 (t_1,\ldots,t_m)\longmapsto B(f_1(t_1),\ldots,f_m(t_m))
\]
is Bochner integrable on the product space, and
\begin{equation}\label{c2:multilinear-integral}
 \begin{split}
 \int\cdots\int B(f_1(t_1),\ldots,f_m(t_m))\,dt_1\cdots dt_m
   &=B\left(\int f_1,\ldots,\int f_m\right),\\
 \int\cdots\int\|B(f_1(t_1),\ldots,f_m(t_m))\|_F\,dt_1\cdots dt_m
   &\le\|B\|\prod_i\int\|f_i(t_i)\|_{E_i}\,dt_i .
 \end{split}
\end{equation}
The notation $dt_i$ denotes the specified measure in each variable.
\end{lemma}
\begin{proof}
The linear identity is Lang's Theorem~4.1. Continuity of $B$
gives strong measurability of the integrand as in
Lang~\cite[Chapter~VI, \S1, M10]{Lang1993}. Applying Tonelli's theorem
to the majorant $\|B\|\prod_i\|f_i(t_i)\|_{E_i}$ yields the bound in
\eqref{c2:multilinear-integral}. By Fubini's theorem we may then
apply the linear identity successively in each variable.
\end{proof}

Let $E$ be a complex Banach space. A function from an open subset of
$\C$ to $E$ is \emph{holomorphic in norm} when its difference
quotients converge in $E$. This is equivalent to having, near every
$z_0$, a norm-convergent Taylor expansion
\begin{equation}\label{c2:vector-taylor-expansion}
 f(z)=\sum_{n\ge0}a_n(z-z_0)^n,
 \qquad
 a_n=\frac{1}{2\pi\mathrm i}
       \int_{|\zeta-z_0|=r}
       \frac{f(\zeta)}{(\zeta-z_0)^{n+1}}\,d\zeta,
\end{equation}
for every circle whose closed disk lies in the domain and for
$|z-z_0|<r$. In particular,
\[
 \|a_n\|_E\le r^{-n}
       \sup_{|\zeta-z_0|=r}\|f(\zeta)\|_E.
\]
The Taylor series can be differentiated term by term in norm.
By the Banach-valued Weierstrass theorem, a locally uniform limit of
norm-holomorphic functions is norm holomorphic.

For maps between
complex Banach spaces, holomorphy means complex Fr\'echet
differentiability at every point. Equivalently, near each point the
map has an expansion in continuous homogeneous polynomials that
converges uniformly in norm on some ball about that point.
See Mujica~\cite[Theorems~7--9 and Proposition~13, pp.~116--118]{MujicaSurvey}.

Define $H^\infty(U_\tau;E)$ to be the norm-holomorphic functions
$f:U_\tau\to E$ with
$\|f\|_\infty=\sup_{z\in U_\tau}\|f(z)\|_E<\infty$.
The Banach-valued Weierstrass theorem shows that this is a closed
subspace of the Banach space of bounded continuous $E$-valued
functions. Hence $H^\infty(U_\tau;E)$ is complete in the supremum norm.
All vector-valued holomorphy below uses these norm topologies.

\subsection{Banach-valued chamber space}

Define
\begin{equation}\label{c2:vector-chamber-space}
 \begin{split}
 \mathfrak C_{\tau,R}(E)=\biggl\{
  \mu={}&\sum_{j\ge0}A_j\delta_j+f(\xi)\,d\xi:
      A_j\in E,\quad f(j+x)=f_j(x)\ (0<x<1),\quad
                        f_j\in H^\infty(U_\tau;E),\\
 &\|\mu\|_{\tau,R;E}:=
     \sum_{j\ge0}e^{-Rj}
               (\|A_j\|_E+c_\tau\|f_j\|_\infty)<\infty\biggr\}.
 \end{split}
\end{equation}

For a compactly supported bounded Borel scalar function $\varphi$,
its integral against this vector measure means
\begin{equation}\label{c2:vector-measure-integral}
 \int\varphi\,d\mu
   =\sum_j\varphi(j)A_j
       +\sum_j\int_j^{j+1}\varphi(\xi)f_j(\xi-j)\,d\xi.
\end{equation}
Only finitely many chambers occur. The density integrals are Bochner
integrals: multiplication of a continuous branch by a bounded
measurable scalar function can be approximated in integral norm
by simple scalar functions and step approximations of the branch.
This defines a locally finite vector measure. Countable additivity
on a compact interval follows from integral-norm convergence for
disjoint unions, controlled by the integral of $\|f\|_E$ and the
finitely many atoms.

\begin{proposition}[Banach-valued chamber evaluation]
\label{c2:vector-chamber-evaluation}
The space $\mathfrak C_{\tau,R}(E)$ is Banach. For
$\operatorname{Re}z\ge R$ and $\mu\in\mathfrak C_{\tau,R}(E)$,
the series
\begin{equation}\label{c2:vector-laplace}
 \mathcal L\mu(z)
  =\sum_{j\ge0}e^{-zj}A_j
       +\sum_{j\ge0}\int_j^{j+1}e^{-z\xi}f_j(\xi-j)\,d\xi
\end{equation}
converges absolutely. If $\operatorname{supp}\mu\subset[K,\infty)$,
then
\begin{equation}\label{c2:vector-supported-bound}
 \|\mathcal L\mu(z)\|_E
 \le e^{-(\operatorname{Re}z-R)K}\|\mu\|_{\tau,R;E}.
\end{equation}
The transform is holomorphic in norm for $\operatorname{Re}z>R$.
For $\epsilon>0$ and integers $q\ge0$ its $q$th derivative on
$\operatorname{Re}z\ge R+\epsilon$ has norm at most
$q!\epsilon^{-q}\|\mu\|_{\tau,R;E}$.
\end{proposition}
\begin{proof}
Completeness follows from the same weighted $\ell^1$ description as
in Proposition~\ref{c2:chamber-completeness}, with summands
$E\oplus H^\infty(U_\tau;E)$. The data are unique. In particular
if a branch gives zero integral on every subinterval, taking averages
on shrinking subintervals gives zero at each interior point by norm
continuity. The identity theorem then gives zero on $U_\tau$.

For $\operatorname{Re}z\ge R$, the sum of the norms of the atoms
and the integral norms in \eqref{c2:vector-laplace} is bounded by
$\|\mu\|_{\tau,R;E}$, as in \eqref{c2:chamber-variation-bound}.
On the support $\xi\ge K$ one can also extract the factor
$e^{-(\operatorname{Re}z-R)K}$ from the exponential bound, proving
\eqref{c2:vector-supported-bound}.

Each summand in \eqref{c2:vector-laplace} is entire, since on each
chamber we may integrate the exponential series term by term.
The preceding estimates give uniform convergence on
$\operatorname{Re}z\ge R$. By the Weierstrass theorem, the transform
is therefore holomorphic in norm on $\operatorname{Re}z>R$.
For $\operatorname{Re}z\ge R+\epsilon$ and $0<r<\epsilon$, the
Cauchy estimate after \eqref{c2:vector-taylor-expansion} yields
\[
 \|(\mathcal L\mu)^{(q)}(z)\|_E
 \le q!r^{-q}\|\mu\|_{\tau,R;E}.
\]
Letting $r\uparrow\epsilon$ proves the asserted bound.
\end{proof}

\subsection{Banach-valued decorated space}

Define $\mathfrak D^a_{\tau,R,\rho}(E)$ by
\begin{equation}\label{c2:vector-decorated-space}
 \begin{split}
 \boldsymbol\mu=(\mu_d)_{d\ge0},\qquad
 &\mu_d\in\mathfrak C_{\tau,R}(E),\quad
   \operatorname{supp}\mu_d\subset[\lceil d/a\rceil,\infty),\\
 &\|\boldsymbol\mu\|_{\mathfrak D(E)}
       =\sum_{d\ge0}\rho^d\|\mu_d\|_{\tau,R;E}<\infty.
 \end{split}
\end{equation}
\begin{theorem}[Banach-valued decorated evaluation]
\label{c2:vector-decorated-evaluation-theorem}
For every complex Banach space $E$, the space
$\mathfrak D^a_{\tau,R,\rho}(E)$ is Banach. Its evaluation series
\eqref{c2:decorated-evaluation}, with the vector transform
\eqref{c2:vector-laplace}, converges normally on $\Omega_{a,R,\rho}$
and is holomorphic in norm. For every $z\in\Omega_{a,R,\rho}$,
\begin{equation}\label{c2:vector-decoration-evaluation}
 \sum_d |z|^d\|\mathcal L\mu_d(z)\|_E
 \le\sum_d\theta(z)^d\rho^d\|\mu_d\|_{\tau,R;E}
 \le\|\boldsymbol\mu\|_{\mathfrak D(E)}.
\end{equation}
Evaluation has norm $1$ when $E\ne\{0\}$.
The real threshold $L_0(a,\rho,R)$ in Corollary~\ref{c2:explicit-threshold}
is independent of $E$.
\end{theorem}
\begin{proof}
Omitting the charge condition in \eqref{c2:vector-decorated-space}
gives the $\ell^1$-sum of copies of $\mathfrak C_{\tau,R}(E)$ with
weights $\rho^d$. This sum is complete since $\mathfrak C_{\tau,R}(E)$
is Banach by Proposition~\ref{c2:vector-chamber-evaluation}.
Write $A_{d,j}$ and $f_{d,j}$ for the atom and density branch of
$\mu_d$ in chamber $j$. The charge condition is equivalent to
\[
 A_{d,j}=0,\qquad f_{d,j}=0
 \qquad\text{whenever } j<\lceil d/a\rceil.
\]
Since the coordinate projections are continuous, these conditions
define a closed subspace. Thus $\mathfrak D^a_{\tau,R,\rho}(E)$ is Banach.

Apply \eqref{c2:vector-supported-bound} to each $\mu_d$ with
lower support bound $\lceil d/a\rceil$. Multiplication by $|z|^d$
and summation
give \eqref{c2:vector-decoration-evaluation} by the definition
of $\theta$. On a compact subset $K$ of $\Omega_{a,R,\rho}$, replace $\theta(z)$ by
$t_K<1$ as in the proof of Theorem~\ref{c2:decorated-evaluation-theorem}.
This proves normal convergence in $E$ norm according to the definition
preceding Theorem~\ref{c2:decorated-evaluation-theorem}. Each summand
is holomorphic in norm by Proposition~\ref{c2:vector-chamber-evaluation}.
The Banach-valued Weierstrass theorem therefore implies that the sum
is holomorphic in norm. Evaluation is a bounded linear
map to $E$ of norm at most $1$; for $E\ne\{0\}$ the norm is $1$
by taking a unit vector times the degree-zero atom $\delta_0$.
The estimate $\theta(L)\le1/2$ in Corollary~\ref{c2:explicit-threshold}
depends only on $a,\rho,R$.
\end{proof}

\begin{proposition}[Functoriality under bounded linear maps]
\label{c2:vector-linear-functoriality}
If $S:E\to F$ is bounded linear, coefficientwise application to every
atom and branch defines a bounded map
$S_*:\mathfrak D^a(E)\to\mathfrak D^a(F)$ satisfying
\begin{equation}\label{c2:linear-push-through}
 \|S_*\boldsymbol\mu\|_{\mathfrak D(F)}
       \le\|S\|\|\boldsymbol\mu\|_{\mathfrak D(E)},
 \qquad
 \operatorname{Ev}_z(S_*\boldsymbol\mu)
                  =S(\operatorname{Ev}_z\boldsymbol\mu).
\end{equation}
\end{proposition}
\begin{proof}
Taking norms after applying $S$ to each atom and branch gives the
displayed operator bound.
The identity follows from Lemma~\ref{c2:maps-and-integration} and
the norm-convergent sums in \eqref{c2:vector-decoration-evaluation}.
\end{proof}

\medskip
\noindent\textbf{Real structures and conjugation.}
A real structure on a complex Banach space $E$ is an isometric
conjugate-linear involution $x\mapsto x^*$. The scalar field has its
usual real structure. This induces the basic real structure used on
representatives.

Let $E$ have a real structure. For
$\boldsymbol\mu\in\mathfrak D^a_{\tau,R,\rho}(E)$, conjugate every atom
and replace every density branch by
\begin{equation}\label{c2:representative-conjugation}
 A_{d,j}^*=(A_{d,j})^*,\qquad
 f_{d,j}^*(w)=f_{d,j}(\bar w)^*.
\end{equation}
The resulting map $\boldsymbol\mu\mapsto\boldsymbol\mu^*$ is an
isometric conjugate-linear involution and
\begin{equation}\label{c2:conjugation-evaluation}
 \operatorname{Ev}_z(\boldsymbol\mu^*)
   =\bigl(\operatorname{Ev}_{\bar z}\boldsymbol\mu\bigr)^*
             \qquad(z\in\Omega_{a,R,\rho}).
\end{equation}
In the scalar algebra it preserves convolution and the decorated
product. It also commutes with the common-stage inclusions of
Proposition~\ref{c2:common-parameter-stage}.
If $S:E\to F$ intertwines real structures, then the coefficientwise
map of Proposition~\ref{c2:vector-linear-functoriality} satisfies
\begin{equation}\label{c2:linear-map-conjugation}
 S_*(\boldsymbol\mu^*)=(S_*\boldsymbol\mu)^*.
\end{equation}

Indeed, the domain $U_\tau$ is invariant under conjugation. Formula
\eqref{c2:representative-conjugation} therefore preserves norm
holomorphy, support, and every summand of the representative norm.
Applying the formula twice restores each argument and coefficient.
Conjugating the absolutely convergent
Bochner integrals and decoration sums proves
\eqref{c2:conjugation-evaluation}. For a real chamber coordinate
$0<x<1$ the chamber
convolution formulas have real paths and real scalar weights, so
the conjugation identity holds there, hence throughout $U_\tau$ by
holomorphy. Restriction to a smaller $U_\tau$ also commutes with
conjugation. Equation
\eqref{c2:linear-map-conjugation} holds on every atom and branch.

\subsection{Bilinear operations on representatives}

To extend convolution to vector-valued measures, we replace scalar
multiplication of coefficients by a bounded bilinear map
$B:E\times F\to G$.

\begin{proposition}[Bilinear coefficient calculus]
\label{c2:bilinear-coefficient-calculus}
Let $B:E\times F\to G$ be bounded bilinear.  Convolution of action
variables followed by $B$ defines bounded bilinear maps
\[
 \mathfrak C_{\tau,R}(E)\times\mathfrak C_{\tau,R}(F)
       \longrightarrow\mathfrak C_{\tau,R}(G)
\]
and
\[
 \mathfrak D^a(E)\times\mathfrak D^a(F)
       \longrightarrow\mathfrak D^a(G).
\]
Write $*_B$ for both operations. Each has norm at most $\|B\|$.
For chamber measures, $\mathcal L(\mu*_B\nu)(z)=
B(\mathcal L\mu(z),\mathcal L\nu(z))$ for $\operatorname{Re}z\ge R$.
For decorated measures,
\[
 \operatorname{Ev}_z(\boldsymbol\mu*_B\boldsymbol\nu)
   =B(\operatorname{Ev}_z\boldsymbol\mu,\operatorname{Ev}_z\boldsymbol\nu)
       \qquad (z\in\Omega_{a,R,\rho}).
\]
If $E,F,G$ carry real structures and
$B(x^*,y^*)=B(x,y)^*$, then
\begin{equation}\label{c2:bilinear-conjugation}
 (\boldsymbol\mu*_B\boldsymbol\nu)^*
       =(\boldsymbol\mu^*)*_B(\boldsymbol\nu^*).
\end{equation}
\end{proposition}
\begin{proof}
Use \eqref{c2:chamber-atom-product} and
\eqref{c2:chamber-density-product}, replacing every product of
coefficients by $B$ in the indicated order. For example, the first
density convolution integral is
$\int_0^z B(f_i(w),g_j(z-w))\,dw$.
The contour parametrizations used in
Section~\ref{c2:chamber-product-section} give Bochner integrals in
$G$, and the bounded bilinear map preserves norm holomorphy of the
integrands. This defines a measure denoted $\mu*_B\nu$.

We first establish the chamber norm estimate. By the inequality
\[
 \|B(x,y)\|_G\le\|B\|\|x\|_E\|y\|_F,
\]
the estimates for the atoms in \eqref{c2:chamber-atom-product} and the
density branches in \eqref{c2:chamber-density-branch-bound} acquire an
additional factor $\|B\|$. Summing with the chamber weights as in the
proof of Theorem~\ref{c2:chamber-algebra} gives
\begin{equation}\label{c2:bilinear-chamber-bound}
 \|\mu*_B\nu\|_{\tau,R;G}
             \le\|B\|\|\mu\|_{\tau,R;E}\|\nu\|_{\tau,R;F}.
\end{equation}

We next verify compatibility with the Laplace transform. On the real
action intervals, the convolution formulas combine the coefficients at
actions $\xi$ and $\eta$ by $B$ and assign the result to action
$\xi+\eta$. Since
\[
 e^{-z(\xi+\eta)}B(x,y)=B(e^{-z\xi}x,e^{-z\eta}y),
\]
Lemma~\ref{c2:maps-and-integration} applied to the sums and integrals
in \eqref{c2:vector-laplace} gives
\begin{equation}\label{c2:bilinear-laplace}
 \mathcal L(\mu*_B\nu)(z)
                  =B(\mathcal L\mu(z),\mathcal L\nu(z))
                                      \quad(\operatorname{Re}z\ge R).
\end{equation}
Absolute integrability follows from the estimates in
Proposition~\ref{c2:vector-chamber-evaluation}.

We now extend the operation to decorated representatives. Define
\[
 (\boldsymbol\mu*_B\boldsymbol\nu)_d
     =\sum_{r+s=d}\mu_r*_B\nu_s.
\]
Since convolution adds actions, \eqref{c2:ceiling-product} ensures
that each summand satisfies the charge condition in degree $d$.
Summing \eqref{c2:bilinear-chamber-bound} with weights $\rho^{r+s}$ gives
\begin{equation}\label{c2:bilinear-decorated-bound}
 \|\boldsymbol\mu*_B\boldsymbol\nu\|_{\mathfrak D(G)}
 \le\|B\|\|\boldsymbol\mu\|_{\mathfrak D(E)}
                       \|\boldsymbol\nu\|_{\mathfrak D(F)}.
\end{equation}

It remains to verify compatibility with evaluation and conjugation.
For representatives of finite degree, the evaluation identity follows
from \eqref{c2:bilinear-laplace} and bilinearity. The general case
follows by truncation, using \eqref{c2:bilinear-decorated-bound} and
continuity of evaluation and $B$. Finally, under the stated
real-structure hypothesis, conjugating the atom and density formulas
gives \eqref{c2:bilinear-conjugation}.
\end{proof}

For a general Banach space $E$, scalar multiplication
$\C\times E\to E$ gives an
action of the scalar algebra $\mathfrak D^a$ on $\mathfrak D^a(E)$.
This is a \emph{Banach module}: the action is bilinear, associative,
unital, and its norm is at most the product of the two norms.
For associativity, test in a compact action interval and write both
products as the integral over three action variables with the test
function evaluated at their sum. The integral is the same by Fubini
and associativity of scalar multiplication. Decoration degrees add
in either grouping. This proves the module identity at the level
of representatives, where equality of evaluations alone would not
suffice.

For an associative coefficient product, the two integrands
likewise agree pointwise.
If $E$ is a unital Banach algebra with
$\|xy\|_E\le\|x\|_E\|y\|_E$ and $\|1_E\|_E=1$, use its
multiplication as $B$. Then $\mathfrak D^a(E)$ is a unital Banach
algebra and evaluation preserves products. If $E$ is commutative,
so is $\mathfrak D^a(E)$.

\subsection{Operator coefficients before substitution}

For complex Banach spaces $X_1,\ldots,X_m,Y$, let
$\mathcal L_m(X_1,\ldots,X_m;Y)$ denote bounded $m$-linear maps to
$Y$, with the operator norm
\begin{equation}\label{c2:multilinear-operator-norm}
 \|A\|_{\mathcal L_m}
    =\sup_{\|x_i\|_{X_i}\le1}\|A(x_1,\ldots,x_m)\|_Y.
\end{equation}
Use $\mathcal L_m(X;Y)$ when all input spaces are $X$, and
$\mathcal L_0(X;Y)=Y$.

If the spaces carry real structures, so does the operator space, by
\begin{equation}\label{c2:operator-conjugation}
 A^*[x_1,\ldots,x_m]
   =\bigl(A[x_1^*,\ldots,x_m^*]\bigr)^*.
\end{equation}

\begin{theorem}[Substitution with operator-valued coefficients]
\label{c2:operator-substitution}
Use one fixed set of parameters $a,\tau,R,\rho$. For
\[
 \boldsymbol B\in
       \mathfrak D^a(\mathcal L_m(X_1,\ldots,X_m;Y)),
 \qquad \boldsymbol u_i\in\mathfrak D^a(X_i),
\]
convolution of actions followed by multilinear application defines
$\boldsymbol B[\boldsymbol u_1,\ldots,\boldsymbol u_m]
 \in\mathfrak D^a(Y)$. It satisfies
\begin{equation}\label{c2:operator-substitution-bound}
 \|\boldsymbol B[\boldsymbol u_1,\ldots,\boldsymbol u_m]\|_{\mathfrak D(Y)}
 \le\|\boldsymbol B\|_{\mathfrak D(\mathcal L_m)}
                        \prod_{i=1}^m\|\boldsymbol u_i\|_{\mathfrak D(X_i)}.
\end{equation}
For every $z\in\Omega_{a,R,\rho}$,
\begin{equation}\label{c2:operator-evaluation-identity}
 \operatorname{Ev}_z
      \bigl(\boldsymbol B[\boldsymbol u_1,\ldots,\boldsymbol u_m]\bigr)
  =(\operatorname{Ev}_z\boldsymbol B)
       [\operatorname{Ev}_z\boldsymbol u_1,\ldots,
                              \operatorname{Ev}_z\boldsymbol u_m].
\end{equation}
With the induced real structures,
\[
 \bigl(\boldsymbol B[\boldsymbol u_1,\ldots,\boldsymbol u_m]\bigr)^*
   =\boldsymbol B^*[\boldsymbol u_1^*,\ldots,\boldsymbol u_m^*].
\]
\end{theorem}
\begin{proof}
For $m=0$ there is nothing to apply. For $m\ge1$ use the
bilinear partial evaluation
\[
 (A,x_1)\longmapsto A(x_1,\cdot,\ldots,\cdot)
       \in\mathcal L_{m-1}(X_2,\ldots,X_m;Y).
\]
It has norm at most one and intertwines the real structures.
Apply Proposition~\ref{c2:bilinear-coefficient-calculus} successively
to this map and its analogues for the remaining slots. Each step
adds actions and decoration degrees, multiplies the norm bound by
at most the next input norm, and commutes with evaluation and
conjugation. This proves all three assertions.
\end{proof}

\medskip\noindent
Theorem~\ref{c2:operator-substitution} assumes that we have an
operator-valued representative. In the linear case, how can we
construct one from $Y$-valued representatives that depend linearly
on the input $x\in X$?

Suppose for simplicity that the representative for $x$ consists
only of atoms $A_kx$ at action $k$ in degree zero. Compare
\[
 \sup_{\|x\|\le1}\sum_{k\ge0}e^{-Rk}\|A_kx\|_Y
 \qquad\text{and}\qquad
 \sum_{k\ge0}e^{-Rk}\sup_{\|x\|\le1}\|A_kx\|_Y.
\]
The first quantity measures the size of the representatives on
the unit ball of $X$. The second sums the weighted operator norms
of the coefficients, as required by \eqref{c2:vector-decorated-space}.
For $X=\ell^1(\N_0)$, $Y=\C$ and $A_kx=e^{Rk}x_k$, the first
quantity is one, while every summand in the second is one.
Increasing $R$ to $R'>R$ in the second sum supplies the summable
factor $e^{-(R'-R)k}$. The following lemma uses only bounds on
individual coefficients for inputs in a dense subspace.

\begin{lemma}[Operator-valued representatives]
\label{c2:lem:operator-representatives}
Let $X,Y$ be complex Banach spaces and $X_0\subset X$ a dense
linear subspace. Fix $a\in\N$ and $\tau,R,\rho>0$. Let
$S:X_0\to\mathfrak D^a_{\tau,R,\rho}(Y)$ be linear.
Write $a^{S(x)}_{d,k}$ and $b^{S(x)}_{d,k}$ for the atom coefficient
at $k$ and the density branch on $(k,k+1)$ in degree $d$ of $S(x)$.
Suppose that for some $M\ge0$ and all $x\in X_0$, $d,k\in\N_0$,
\begin{equation}\label{c2:eq:operator-coefficient-bound}
 \max\{\|a^{S(x)}_{d,k}\|_Y,c_\tau\|b^{S(x)}_{d,k}\|_\infty\}
 \le M\rho^{-d}e^{Rk}\|x\|_X.
\end{equation}
For every $R'>R$ there is a representative
$\boldsymbol\Theta\in\mathfrak D^a_{\tau,R',\rho}(\mathcal L(X,Y))$
whose coefficients applied to $x$ give those of $S(x)$ for every
$x\in X_0$. It satisfies
\[
 \|\boldsymbol\Theta\|\le 2M\sum_{k\ge0}(ak+1)e^{-(R'-R)k},
 \qquad
 (\operatorname{Ev}_\zeta\boldsymbol\Theta)x
     =\operatorname{Ev}_\zeta S(x)
 \quad(\zeta\in\Omega_{a,R',\rho},\ x\in X_0).
\]
\end{lemma}

\begin{proof}
For $x\in X_0$ set
\[
 A_{d,k}x=a^{S(x)}_{d,k},\qquad
 B_{d,k}(\cdot)x=b^{S(x)}_{d,k}.
\]
By \eqref{c2:eq:operator-coefficient-bound} these linear maps extend
by density to bounded maps from $X$ into $Y$ and
$H^\infty(U_\tau;Y)$, respectively. Both vanish for $d>ak$ by
the charge condition.

We verify that $z\mapsto B_{d,k}(z)$ is holomorphic in operator
norm. Fix a closed disk $\overline D(z_0,t)\subset U_\tau$.
By \eqref{c2:vector-taylor-expansion}, the $j$th Taylor coefficient
of $B_{d,k}(\cdot)x$ at $z_0$ is linear in $x$ and has norm at most
\[
 c_\tau^{-1}M\rho^{-d}e^{Rk}t^{-j}\|x\|_X .
\]
Writing $C_jx$ for this coefficient, we obtain a series
$\sum_{j\ge0} C_j(z-z_0)^j$ which converges in operator norm for
$|z-z_0|<t$. Its sum agrees with $B_{d,k}(z)$ on every $x\in X$.

Use $A_{d,k}$ and $B_{d,k}$ as the atoms and density branches of
$\boldsymbol\Theta$. In chamber $k$ only the degrees $0\le d\le ak$
can occur. Taking the supremum over the unit ball in
\eqref{c2:eq:operator-coefficient-bound} and summing gives
\[
 \|\boldsymbol\Theta\|
 \le \sum_{k\ge0}\sum_{d=0}^{ak}
      \rho^d e^{-R'k}\,2M\rho^{-d}e^{Rk}
 =2M\sum_{k\ge0}(ak+1)e^{-(R'-R)k}<\infty .
\]

For $x\in X_0$, applying $T\mapsto Tx$ to the coefficients of
$\boldsymbol\Theta$ recovers $S(x)$ at weight $R'$. By
\eqref{c2:common-parameter-domains} both evaluations are defined on
$\Omega_{a,R',\rho}$. Proposition~\ref{c2:vector-linear-functoriality}
therefore gives the evaluation identity.
\end{proof}

In particular, if $X_0=X$ and $S$ is bounded, each term in the
norm of $S(x)$ gives \eqref{c2:eq:operator-coefficient-bound} with
$M=\|S\|$. Since the coefficients of $\boldsymbol\Theta$ depend
linearly on $S$ and determine $S(x)$ for every $x$, we obtain
a bounded linear injection
\[
 \mathcal L\bigl(X,\mathfrak D^a_{\tau,R,\rho}(Y)\bigr)
 \hookrightarrow
 \mathfrak D^a_{\tau,R',\rho}\bigl(\mathcal L(X,Y)\bigr)
 \qquad(R'>R).
\]

\section{Vanishing order in the Banach algebras}
\label{c2:sec:intrinsic-asymptotics}
Fix $a\in\N$ and $\tau,R,\rho>0$. The Banach algebra of scalar
representatives is
$\mathcal B=\mathfrak D^a_{\tau,R,\rho}(\C)$. Write
$\operatorname{Ev}\boldsymbol\mu$ for the function
$L\mapsto\operatorname{Ev}_L\boldsymbol\mu$ on
$(L_0(a,\rho,R),\infty)$, and put
\begin{equation}\label{c2:eq:evaluation-quotient}
 \mathcal I=\bigcap_{L>L_0(a,\rho,R)}\ker\operatorname{Ev}_L,
 \qquad
 \mathcal A=\operatorname{Ev}(\mathcal B)\simeq\mathcal B/\mathcal I,
 \qquad
 \|F\|_{\mathcal A}
   =\inf_{\operatorname{Ev}\boldsymbol\mu=F}
                    \|\boldsymbol\mu\|_{\mathcal B}.
\end{equation}
Each evaluation is a bounded algebra homomorphism, so $\mathcal I$
is a closed ideal. Consequently $\mathcal A$, with pointwise
multiplication and the quotient norm, is a Banach algebra of
evaluations, and
\[
 \sup_{L>L_0(a,\rho,R)}|F(L)|\le\|F\|_{\mathcal A}.
\]
If two evaluations agree for all sufficiently large real $L$, they
agree on $(L_0(a,\rho,R),\infty)$ by the identity theorem on the
connected component of $\Omega_{a,R,\rho}$ containing it.

We study order of vanishing as $L\to+\infty$ in these two algebras.
The character $\chi$ first detects the constant limit. Finite
standard forms and zero detection then assign a finite order
$(k,s)$ to each nonzero evaluation, with leading scale
$e^{-kL}L^{-s}$. These orders define a multiplicative filtration by
closed ideals in $\mathcal B$ and $\mathcal A$. Finally, bounded
linear operations on representatives divide out a prescribed
monomial and control the norm in an output algebra. This last
property permits the same construction for holomorphic families
in the next section.

\subsection{The constant coefficient and dilation}

The simplest coordinate is the atom at action zero in decoration degree
zero. The following proposition shows that it is recovered as the
large-length limit of the evaluation and hence depends only on the
evaluated function.
For a complex Banach space $E$, define the bounded coordinate map
\[
 \chi_E:\mathfrak D^a_{\tau,R,\rho}(E)\longrightarrow E,
 \qquad \chi_E(\boldsymbol\mu)=A_{0,0}.
\]
The coordinate occurs in the representative norm with weight one, so
$\|\chi_E\|\le1$. If $E\ne\{0\}$, choose $v\in E$ with
$\|v\|_E=1$. Then $\|v\delta_0\|_{\mathfrak D(E)}=1$ and
$\chi_E(v\delta_0)=v$, so in fact $\|\chi_E\|=1$.

\begin{proposition}[The constant coefficient and the length limit]
\label{c2:character-limit-proposition}
Let $E$ be a complex Banach space and let
$\boldsymbol\mu\in\mathfrak D^a_{\tau,R,\rho}(E)$. For real
$L\ge\max\{L_0(a,\rho,R),\rho,1\}$, put
$\alpha(L)=(L/\rho)^a e^{-(L-R)}$. Then
\begin{equation}\label{c2:character-limit}
 \|\operatorname{Ev}_L\boldsymbol\mu-\chi_E(\boldsymbol\mu)\|_E
 \le\left(\alpha(L)+\frac1{c_\tau L}\right)
                             \|\boldsymbol\mu\|_{\mathfrak D(E)}.
\end{equation}
In particular, $\operatorname{Ev}_L\boldsymbol\mu\to
\chi_E(\boldsymbol\mu)=A_{0,0}$ uniformly on every bounded subset
of the representative space. This coefficient therefore depends only
on the evaluated function.

In the scalar case, write
\begin{equation}\label{c2:character}
 \chi(\boldsymbol\mu)=\chi_{\C}(\boldsymbol\mu)=A_{0,0}.
\end{equation}
It is a multiplicative linear functional of norm $1$ on
$\mathfrak D^a_{\tau,R,\rho}$.
\end{proposition}
\begin{proof}
Write $A_{d,j}$ and $f_{d,j}$ for the atom and density branch in
decoration degree $d$ and action chamber $j$. Set
\[
 W^A_{d,j}=\rho^d e^{-Rj}\|A_{d,j}\|_E,
 \qquad
 W^f_{d,j}=\rho^d e^{-Rj}c_\tau\|f_{d,j}\|_\infty.
\]
Thus
\begin{equation}\label{c2:character-coordinate-norm}
 \|\boldsymbol\mu\|_{\mathfrak D(E)}
   =\sum_{d,j\ge0}\bigl(W^A_{d,j}+W^f_{d,j}\bigr).
\end{equation}

The charge condition $d\le aj$ and $L\ge\rho$ give
$(L/\rho)^d e^{-(L-R)j}\le\alpha(L)^j$. Thus the entire contribution
of $(d,j)$ is bounded by
\begin{equation}\label{c2:character-coordinate-ratio}
 \left\|L^de^{-jL}
 \left(A_{d,j}+\int_0^1 e^{-Lx}f_{d,j}(x)\,dx\right)\right\|_E
 \le\alpha(L)^j\left(W^A_{d,j}+\frac{W^f_{d,j}}{c_\tau L}\right).
\end{equation}
Since $\alpha(L)=\theta(L)^a$, Corollary~\ref{c2:explicit-threshold}
gives $\alpha(L)^j\le\alpha(L)<1$ for $j\ge1$. For $j=0$ only $d=0$ is
allowed, and subtracting $\chi_E\boldsymbol\mu$ leaves just the
density term. Summing gives \eqref{c2:character-limit}. The factor
there tends to zero independently of the representative, so the
limit is intrinsic. In the scalar case it is multiplicative as a
limit of multiplicative evaluations and has norm one since
$|A_{0,0}|\le\|\boldsymbol\mu\|$ with equality on $\delta_0$.
\end{proof}

In the scalar case, $\chi$ vanishes on $\mathcal I$ and therefore
defines a character on $\mathcal A$, still denoted by $\chi$:
\[
 \chi(F)=\lim_{L\to+\infty}F(L),\qquad
 |\chi(F)|\le\|F\|_{\mathcal A}.
\]
The constant function $1$ has quotient norm $1$, so this character
also has norm $1$.

The estimate \eqref{c2:character-limit} concerns values in $E$.
To apply the implicit function theorem in Chapter~\ref{ch:matching},
we need convergence in the norm of the space of representatives.
Evaluating at larger lengths leaves the norm of a fixed
representative unchanged. For example,
$e^{-L}=\operatorname{Ev}_L\delta_1$, whereas
$\|\delta_1\|=e^{-R}$. Instead, substituting $L=DT$ represents
$e^{-DT}$ by $\delta_D$, whose norm is $e^{-RD}$.

Fix $a\in\N$, $\tau,R,\rho>0$ and a complex Banach space $E$.
Write $\mathfrak B(E)=\mathfrak D^a_{\tau,R,\rho}(E)$,
$\chi_E\boldsymbol\mu=A_{0,0}\in E$, and
$\iota_Ev=v\delta_0$ in decoration zero. For an integer $D\ge1$, let
$S_D(\xi)=D\xi$. The \emph{integer dilation} of a representative is
defined degree by degree by
\begin{equation}\label{c2:integer-dilation}
 (T_D\boldsymbol\mu)_q=D^q(S_D)_*\mu_q.
\end{equation}
Here $(S_D)_*$ is pushforward by $S_D$. Whenever the result is in
$\mathfrak B(E)$, changing variables $\eta=D\xi$ and using
$T^qD^q=(DT)^q$ gives
\begin{equation}\label{c2:dilation-evaluation}
 \operatorname{Ev}_T T_D\boldsymbol\mu
      =\operatorname{Ev}_{DT}\boldsymbol\mu
               \qquad(T\ge L_0(a,\rho,R)),
\end{equation}
by absolute convergence of the two decoration sums.

The factor $D^q$ in \eqref{c2:integer-dilation} is necessary because
the substitution $L=DT$ replaces $L^q$ by $D^qT^q$. However, this
factor may destroy summability.

\begin{example}[Loss of summability under dilation]
\label{c2:ex:dilation-summability}
Take $E=\C$, $a=2$, $R=\log 2$, $\rho=1$, and put
\[
 \mu_{2j}=\delta_j,\qquad \mu_{2j+1}=0
 \qquad(j\ge0).
\]
The charge condition holds with equality for every nonzero component,
and
\[
 \|\boldsymbol\mu\|_{\mathfrak B(\C)}
      =\sum_{j\ge0}2^{-j}<\infty.
\]
Under dilation, $(T_D\boldsymbol\mu)_{2j}=D^{2j}\delta_{Dj}$, so the
series defining its norm becomes
\[
 \sum_{j\ge0}D^{2j}2^{-Dj}
      =\sum_{j\ge0}\left(\frac{D^2}{2^D}\right)^j.
\]
This series diverges for $D=2$ but converges for all sufficiently
large $D$.
\end{example}

The following theorem shows that, in general, $T_D$ maps
$\mathfrak B(E)$ into itself for every sufficiently large integer $D$.

\begin{theorem}[Convergence of integer dilations]
\label{c2:lem:vector-dilation}
\label{c2:integer-dilation-proposition}
There is a sequence $\epsilon_D=\epsilon_D(a,R)>0$, independent of
$E,\tau,\rho$, with $\epsilon_D\to0$ as $D\to\infty$, such that, for
every sufficiently large integer $D$, $T_D$ is a bounded linear
self-map of $\mathfrak B(E)$ and
\begin{equation}\label{c2:dilation-bound}
 \|T_D\boldsymbol\mu-\iota_E\chi_E\boldsymbol\mu\|_{\mathfrak B(E)}
      \le\epsilon_D\|\boldsymbol\mu\|_{\mathfrak B(E)}.
\end{equation}
Whenever $E$ carries a real structure,
\begin{equation}\label{c2:dilation-conjugation}
 T_D(\boldsymbol\mu^*)=(T_D\boldsymbol\mu)^*,\qquad
 \chi_E(\boldsymbol\mu^*)=\chi_E(\boldsymbol\mu)^*.
\end{equation}
\end{theorem}

\begin{proof}
The conjugation identities follow because $S_D$ and $D^q$ are real.
An atom $A_{q,j}$ moves to $Dj$ with coefficient $D^qA_{q,j}$.
A density splits into $D$ branches, one on each new chamber
$Dj+\ell$, $0\le\ell<D$, with local expression
\[
 D^{q-1} f_{q,j}\bigl((\ell+z)/D\bigr).
\]
The factor $D^{-1}$ here is the density Jacobian. For $z\in U_\tau$
the argument has distance less than $\tau/D$ from
$(\ell+[0,1])/D\subset[0,1]$. Thus all new branches are holomorphic
on the same $U_\tau$. Since $q\le aj\le aDj\le a(Dj+\ell)$, the
charge condition holds for the atom and for every new branch.

Put $b_D=D^a e^{-R(D-1)}$ and
$g_D=D^{-1}\sum_{\ell=0}^{D-1}e^{-R\ell}$. Both tend to zero.
Relative to the original weights in
\eqref{c2:character-coordinate-norm}, the new atom has norm factor
\[
 D^q e^{-R(D-1)j}\le b_D^j,
\]
and for the new branches together the corresponding bound is
\[
 D^{q-1}e^{-R(D-1)j}\sum_{\ell=0}^{D-1}e^{-R\ell}
 \le b_D^jg_D,\qquad g_D\le\frac{1}{D(1-e^{-R})}.
\]
These estimates first give summability for all $D$ with $b_D\le1$.
For such $D$, the positive-chamber atoms have factor at most $b_D$
and all branches, including those from chamber zero, have factor at
most $g_D$. The only atom with $j=0$ is
$\iota_E\chi_E\boldsymbol\mu$, which is unchanged. Subtract it
and sum the remaining bounds to obtain \eqref{c2:dilation-bound}
with $\epsilon_D=\max\{b_D,g_D\}$, independent of the coefficient
space.
\end{proof}

For every integer $D$ covered by the theorem,
\eqref{c2:dilation-evaluation} shows that $T_D$ preserves $\mathcal I$.
It therefore induces the bounded map $F(L)\mapsto F(DL)$ on
$\mathcal A$. Taking the infimum over representatives in
\eqref{c2:dilation-bound} gives
\[
 \|F(D\,\cdot)-\chi(F)\mathbf1\|_{\mathcal A}
       \le\epsilon_D\|F\|_{\mathcal A}.
\]

The limit $\chi(F)$ vanishes for both $e^{-L}$ and $L^{-1}$,
although they decay at different rates. To find the first nonzero
scale of $F$ we put its contributions below a finite action cutoff
into a standard form.

\subsection{Finite standard forms}

Return to the scalar representative algebra $\mathcal B$. For
$\boldsymbol\mu\in\mathcal B$, put
\[
 M=\|\boldsymbol\mu\|_{\mathcal B},
 \qquad F(L)=\operatorname{Ev}_L\boldsymbol\mu.
\]
Write $A_{q,j}$ and $f_{q,j}(z)$ for the atom and density branch in
decoration degree $q$ and action chamber $j$.
The charge condition gives $q\le aj$ whenever either $A_{q,j}$ or
$f_{q,j}$ is nonzero.

The equality behind the nonuniqueness example
\eqref{c2:nonunique-representatives} is already visible on one chamber:
\begin{equation}\label{c2:eq:branch-reduction-step}
 \begin{split}
 L\int_j^{j+1}e^{-L\xi}f(\xi-j)\,d\xi
  ={}&e^{-jL}f(0)-e^{-(j+1)L}f(1)\\
    &+\int_j^{j+1}e^{-L\xi}f'(\xi-j)\,d\xi.
 \end{split}
\end{equation}
For $q\ge1$, multiplying \eqref{c2:eq:branch-reduction-step} by
$L^{q-1}$ shows that a density branch $f$ in decoration degree $q$
may be replaced, without changing its evaluation, by the two endpoint
atoms $f(0)\delta_j$ and $-f(1)\delta_{j+1}$ together with the density
branch $f'$, all in decoration degree $q-1$. Iterating this reduction
on the remaining density branch gives
\begin{equation}\label{c2:eq:finite-integration-by-parts}
 \begin{split}
 L^q\int_j^{j+1}e^{-L\xi}f(\xi-j)\,d\xi
  ={}&\sum_{r=0}^{q-1}L^{q-1-r}
       \bigl(e^{-jL}f^{(r)}(0)
               -e^{-(j+1)L}f^{(r)}(1)\bigr)\\
    &+\int_j^{j+1}e^{-L\xi}f^{(q)}(\xi-j)\,d\xi.
 \end{split}
\end{equation}
The remaining integral corresponds to the density branch $f^{(q)}$
in decoration degree zero.
At the representative level, the two endpoint values in the $r$th
summand are atoms at $j$ and $j+1$ in decoration degree $q-1-r$.
This reduction motivates the following standard data.

For an integer $K\ge1$, define $\boldsymbol\mu^{\ge K}$ by retaining,
in every decoration degree $q$, the chamber data
$(A_{q,j},f_{q,j})$ for $j\ge K$ and setting all data with $j<K$ equal
to zero. Put
$\boldsymbol\mu^{<K}=\boldsymbol\mu-\boldsymbol\mu^{\ge K}$. Thus
\begin{equation}\label{c2:eq:original-truncation}
 G_K(L)=\operatorname{Ev}_L\boldsymbol\mu^{<K},\qquad
 F(L)=G_K(L)+\operatorname{Ev}_L\boldsymbol\mu^{\ge K}.
\end{equation}
An original atom at $K$ belongs only to the second term.

Set $f_{q,-1}=0$. For each $j\ge0$, define
\begin{align}
 h_j(z)&=\sum_{q=0}^{aj}f_{q,j}^{(q)}(z),
                       \label{c2:eq:combined-density}\\
 B_j(X)&=\sum_{q=0}^{aj}A_{q,j}X^q
       +\sum_{q=1}^{aj}\sum_{r=0}^{q-1}
           \bigl(f_{q,j}^{(r)}(0)-f_{q,j-1}^{(r)}(1)\bigr)
                                                    X^{q-1-r}.
                       \label{c2:eq:combined-polynomial}
\end{align}
Here derivatives are in the local density variable $z$, and $X$ is a
polynomial variable. For $B(X)=\sum_{r\ge0}b_rX^r$, write
$[X^n]B=b_n$, with absent coefficients taken to be zero.
The finite standard form below action $K$ is
\begin{equation}
 \mathcal S_K(L)
   =\sum_{j=0}^{K-1}e^{-jL}
       \left(B_j(L)+\int_0^1e^{-Lx}h_j(x)\,dx\right).
                       \label{c2:eq:standard-head}
\end{equation}

Fix $0<\tau'<\tau$. Let $\boldsymbol S_K$ be the representative whose
atom at $j<K$ in decoration degree $d$ is $[X^d]B_j$, whose
degree-zero density in that chamber is $h_j$, and whose other data
vanish. The integrations by parts on chamber $K-1$ leave a right
endpoint contribution at $K$. Since chamber $K$ lies outside the
cutoff, we record this contribution separately as
\begin{equation}\label{c2:eq:standardization-endpoint-polynomial}
 Q_K(X)=-\sum_{q=1}^{a(K-1)}\sum_{r=0}^{q-1}
                 f_{q,K-1}^{(r)}(1)X^{q-1-r}.
\end{equation}
The sum is empty when $K=1$. Let $\boldsymbol Q_K$ have the atom
$[X^d]Q_K\,\delta_K$ in decoration degree $d$ and no other data. Put
\begin{equation}\label{c2:eq:finite-standardization}
 \boldsymbol R_K
   =\boldsymbol\mu^{\ge K}|_{U_{\tau'}}+\boldsymbol Q_K,
 \qquad
 \mathsf{Std}_{K,\tau'}\boldsymbol\mu
   =\boldsymbol S_K+\boldsymbol R_K.
\end{equation}
Here every density branch is restricted to $U_{\tau'}$.

\begin{lemma}[Bounded finite standardization]
\label{c2:lem:finite-standardization}
For every $K\ge1$ and $0<\tau'<\tau$, the map
\[
 \mathsf{Std}_{K,\tau'}:
 \mathfrak D^a_{\tau,R,\rho}(\C)
 \longrightarrow
 \mathfrak D^a_{\tau',R,\rho}(\C)
\]
is bounded and complex-linear, preserves evaluation, and commutes
with conjugation. More precisely,
\begin{equation}\label{c2:eq:finite-standardization-bound}
 \|\boldsymbol S_K\|+\|\boldsymbol R_K\|
 \le C^{\rm std}_K(a,\tau,\tau',R,\rho)M,
 \qquad
 \operatorname{supp}(\boldsymbol R_K)_d\subset[K,\infty)
 \quad(d\ge0),
\end{equation}
and
\begin{equation}\label{c2:eq:finite-standardization-evaluation}
 \operatorname{Ev}_L\mathsf{Std}_{K,\tau'}\boldsymbol\mu=F(L),
 \qquad
 \operatorname{Ev}_L\boldsymbol S_K=\mathcal S_K(L)
\end{equation}
for every real $L>L_0(a,\rho,R)$. For fixed $j$, the maps
$\boldsymbol\mu\mapsto B_j$ and
$\boldsymbol\mu\mapsto h_j|_{U_{\tau'}}$ are bounded and
complex-linear and commute with conjugation.

For the remainder estimate, let
\begin{equation}\label{c2:eq:real-length-threshold}
 \Lambda=\max\{L_0(a,\rho,R),\rho,1\}.
\end{equation}
There is a constant $C_K$, depending only on
$a,\tau,R,\rho,K$, such that
\begin{equation}\label{c2:eq:standard-head-estimate}
 |F(L)-\mathcal S_K(L)|
       \le C_KM e^{-(K-1/2)L}\qquad(L>\Lambda).
\end{equation}
\end{lemma}
\begin{proof}
The atom and branch bounds are
\begin{equation}\label{c2:eq:coordinate-bounds}
 |A_{q,j}|
       \le\rho^{-q}e^{Rj}M,
 \qquad
 \|f_{q,j}\|_{H^\infty(U_\tau)}
       \le c_\tau^{-1}\rho^{-q}e^{Rj}M.
\end{equation}
For $0<\tau'<\tau$, Cauchy's estimate gives
\begin{equation}\label{c2:eq:action-derivative-bound}
 \|f_{q,j}^{(r)}\|_{H^\infty(U_{\tau'})}
 \le\frac{r!}{(\tau-\tau')^r}
                         \|f_{q,j}\|_{H^\infty(U_\tau)}.
\end{equation}
For $0\le j<K$ and $0\le r\le q\le aj$,
\eqref{c2:eq:coordinate-bounds} and \eqref{c2:eq:action-derivative-bound}
give
\[
 \max_{t\in\{0,1\}}|f_{q,j}^{(r)}(t)|
 \le\|f_{q,j}^{(r)}\|_{H^\infty(U_{\tau'})}\le CM.
\]
Since only finitely many terms occur in \eqref{c2:eq:combined-density},
\eqref{c2:eq:combined-polynomial} and
\eqref{c2:eq:standardization-endpoint-polynomial} for $j<K$, we obtain
\[
 \|\boldsymbol S_K\|+\|\boldsymbol Q_K\|\le C'M.
\]
Taking $K>j$ also gives the asserted bounds for $B_j$ and
$h_j|_{U_{\tau'}}$ at each fixed $j$.

For $j\ge K$, we retain the atoms $A_{q,j}$ and restrict each density
branch $f_{q,j}$ from $U_\tau$ to $U_{\tau'}$. By
Proposition~\ref{c2:common-parameter-stage},
\[
 \left\|\boldsymbol\mu^{\ge K}|_{U_{\tau'}}\right\|_{\mathfrak D^a_{\tau',R,\rho}}
 \le\|\boldsymbol\mu^{\ge K}\|_{\mathfrak D^a_{\tau,R,\rho}}
 \le M.
\]
The last inequality follows by omitting the nonnegative terms with
$j<K$ from the norm of $\boldsymbol\mu$. Together with
\eqref{c2:eq:finite-standardization}, these estimates prove
\eqref{c2:eq:finite-standardization-bound}. The charge condition holds
because $\deg B_j\le aj$, the density $h_j$ has degree zero, and
$\deg Q_K\le a(K-1)-1<aK$ when $Q_K\ne0$.

Summing \eqref{c2:eq:finite-integration-by-parts} over the chambers
$j<K$ and using the definitions
\eqref{c2:eq:combined-density}--\eqref{c2:eq:finite-standardization}
proves \eqref{c2:eq:finite-standardization-evaluation}.
All the maps are complex-linear and commute with conjugation since
differentiation, restriction and evaluation at real endpoints do so.

To prove \eqref{c2:eq:standard-head-estimate}, choose $\tau'=\tau/2$.
As in Proposition~\ref{c2:character-limit-proposition}, write
$\alpha(L)=(L/\rho)^a e^{-(L-R)}$. For $L>\Lambda$, we have
$0<\alpha(L)<1$. Since $\boldsymbol R_K$ is supported in $[K,\infty)$,
every contributing chamber satisfies $\alpha(L)^j\le\alpha(L)^K$.
Summing \eqref{c2:character-coordinate-ratio} and applying
\eqref{c2:eq:finite-standardization-bound} gives
\begin{equation}\label{c2:eq:restricted-evaluation-bound}
 \begin{aligned}
 |F(L)-\mathcal S_K(L)|
 &=|\operatorname{Ev}_L\boldsymbol R_K|\\
 &\le\alpha(L)^K\|\boldsymbol R_K\|\\
 &\le C^{\rm std}_K M\alpha(L)^K.
 \end{aligned}
\end{equation}
Finally,
\[
 \alpha(L)^K
 =e^{RK}\rho^{-aK}e^{-(K-1/2)L}
                         \bigl(L^{aK}e^{-L/2}\bigr).
\]
The last factor is bounded for $L>\Lambda$, which proves
\eqref{c2:eq:standard-head-estimate}.
\end{proof}

\subsection{Existence of a finite vanishing order}

Two facts turn the finite formulas into a test for vanishing.
A first nonzero chamber determines the leading term by integration
by parts. If all chambers vanish, the remainders in
\eqref{c2:eq:standard-head-estimate} decay faster than every
exponential. To see why the latter implies vanishing, we use
bounded holomorphic continuation. Real decay alone would allow
the function $e^{-e^L}$.

\Needspace{10\baselineskip}
For $b>0$, a \emph{standard quadratic domain} is
\begin{equation}\label{c2:eq:quadratic-domain}
 \Omega_b=\{w+b\sqrt{1+w}:\operatorname{Re}w>0\},
\end{equation}
where the square root is the branch with positive real part.
Equivalently, in Cartesian coordinates,
\[
 \Omega_b=\left\{x+iy\in\C:\ x>b,\quad
       |y|<\frac{2x+b^2}{b^2}\sqrt{x^2-b^2}\right\}.
\]
In particular, the two boundary curves satisfy
$y\sim\pm 2x^2/b^2$ as $x\to+\infty$.

\begin{theorem}[Bounded-holomorphic uniqueness]
\label{c2:thm:quadratic-uniqueness}
Let $f$ be bounded and holomorphic on a standard quadratic domain
$\Omega_b$. If, along the positive real axis,
\begin{equation}\label{c2:eq:quadratic-flatness}
 f(x)=o(e^{-nx})\qquad(x\longrightarrow+\infty)
\end{equation}
for every integer $n\ge1$, then $f=0$ on $\Omega_b$.
\end{theorem}

This is Fact~1.5 of Speissegger~\cite[p.~220]{Speissegger2018}.
We include the short maximum principle argument.
\begin{proof}
Put
\[
 g(w)=f(w+b\sqrt{1+w}),\qquad \operatorname{Re}w>0.
\]
Then $|g|\le M:=\sup_{\Omega_b}|f|$. For real $x>0$, put
$y=x+b\sqrt{1+x}$. Since $y>x$, \eqref{c2:eq:quadratic-flatness} gives
\[
 e^{nx}|g(x)|\le e^{ny}|f(y)|\longrightarrow0
 \qquad(x\to+\infty)
\]
for every $n\ge1$.

Fix $n\ge1$ and define
\[
 h_n(w)=e^{nw}g(1+w).
\]
The translation by $1$ ensures that $h_n$ is holomorphic on a
neighborhood of the closed right half-plane. By construction,
\[
 |h_n(it)|=|g(1+it)|\le M,\qquad
 |h_n(x)|\longrightarrow0\quad(x\to+\infty).
\]

\proofstep{c2:step:quadratic-boundedness}{Boundedness for each fixed $n$.}
Since $h_n$ is bounded on both boundary rays of the first quadrant
and satisfies $|h_n(w)|\le Me^{n|w|}$ there, the
Phragm\'en--Lindel\"of principle gives boundedness throughout this
quadrant.

Indeed, for $\epsilon>0$, consider
\[
 h_n(w)\exp\bigl(-\epsilon e^{-3\pi i/8}w^{3/2}\bigr),
\]
using the principal branch. For $0\le\arg w\le\pi/2$,
\[
 \operatorname{Re}\bigl(e^{-3\pi i/8}w^{3/2}\bigr)
 \ge\cos(3\pi/8)|w|^{3/2}.
\]
Thus the multiplier has modulus at most one, and the product tends
uniformly to zero on circular arcs as their radii tend to infinity.
Applying the maximum principle on quarter disks and then letting
$\epsilon\downarrow0$ proves the assertion.

The same argument in the fourth quadrant, with $e^{3\pi i/8}$ in
place of $e^{-3\pi i/8}$, gives
\[
 |h_n(w)|\le C_n\qquad(\operatorname{Re}w\ge0).
\]

\proofstep{c2:step:quadratic-uniform-bound}{A bound independent of $n$.}
We may now apply the maximum principle for bounded holomorphic
functions on the right half-plane to obtain
\[
 \sup_{\operatorname{Re}w>0}|h_n(w)|
 \le\sup_{t\in\R}|h_n(it)|\le M.
\]
Indeed, for $\epsilon>0$, apply the maximum principle on half-disks
of radius $R$ to
\[
 \frac{h_n(w)}{1+\epsilon w}.
\]
On the diameter its modulus is at most $M$, while on the semicircle
it is at most
\[
 \frac{C_n}{\sqrt{1+\epsilon^2R^2}}\longrightarrow0
 \qquad(R\to\infty).
\]
Letting $R\to\infty$ and then $\epsilon\downarrow0$ gives the desired
uniform bound.

Consequently, for every real $x>0$,
\[
 |g(1+x)|\le Me^{-nx}\qquad(n\ge1).
\]
Letting $n\to\infty$ and applying the identity theorem gives
$g\equiv0$, hence $f\equiv0$ on $\Omega_b$.
\end{proof}

\begin{lemma}[A uniform quadratic domain for individual evaluations]
\label{c2:lem:quadratic-extension}
For every $b>0$ there exists $T>0$, depending only on
$a,R,\rho,b$, such that $T+\Omega_b$ lies in the component of
$\Omega_{a,R,\rho}$ containing a real tail. On $\Omega_b$ the function
$z\mapsto F(T+z):=\operatorname{Ev}_{T+z}\boldsymbol\mu$ is
holomorphic and bounded by $\|\boldsymbol\mu\|_{\mathcal B}$.
The same $T$ works for every representative in $\mathcal B$.
\end{lemma}
\begin{proof}
Write $z=w+b\sqrt{1+w}$ and $u=\operatorname{Re}\sqrt{1+w}$.
If $\sqrt{1+w}=u+iv$, then $u^2-v^2=1+\operatorname{Re}w>1$.
Consequently $u>1$, $|\sqrt{1+w}|\le\sqrt2u$, and
$|w|\le 1+2u^2$. Thus $\operatorname{Re}z\ge bu$ and $|z|\le C_bu^2$.
In \eqref{c2:complex-length-domain} this gives
\[
 \sup_{z\in\Omega_b}\theta(T+z)
 \le \rho^{-1}e^{-(T-R)/a}\sup_{u\ge1}(T+C_bu^2)e^{-bu/a}
 \longrightarrow0 .
\]
For large $T>R$ the translated domain therefore lies in
$\Omega_{a,R,\rho}$. It is connected as the image of the right
half-plane and contains a real tail, obtained by taking $w>0$ real.
The claim follows from Theorem~\ref{c2:decorated-evaluation-theorem}.
\end{proof}

The charge condition restricts the possible leading scales to
\begin{equation}\label{c2:eq:formal-index-set}
 S_a=\{(j,s):j\in\N_0,\ s\in\mathbb Z,\ s\ge-aj\},
 \qquad (j,s)\longleftrightarrow e^{-jL}L^{-s},
\end{equation}
with lexicographic order. For $F\in\mathcal A\setminus\{0\}$, we call
$(k,s)$ its \emph{vanishing order}, written $v(F)=(k,s)$, if
\[
 F(L)=e^{-kL}L^{-s}\bigl(c+O(L^{-1})\bigr)
       \qquad(L\to+\infty)
\]
for some $c\ne0$. Set $v(0)=\infty$, larger than every pair in $S_a$.
The theorem below proves that every nonzero $F$ has a unique
vanishing order. For example,
\[
 v(L^{-1})=(0,1),\qquad v(e^{-L})=(1,0),\qquad
 v(Le^{-L})=(1,-1).
\]

The order and its leading coefficient can be computed from any
representative. When the standard-form data do not all vanish, set
\[
 k=\min\{j\ge0:B_j\ne0\text{ or }h_j\ne0\}.
\]
If $B_k\ne0$, let $m=\deg B_k$ and set
\[
 s=-m,
 \qquad c=[X^m]B_k(X).
\]
If $B_k=0$, let $r$ be the order of vanishing of $h_k$ at zero and set
\[
 s=r+1,
 \qquad c=h_k^{(r)}(0).
\]
In either case $(k,s)\in S_a$ and $c\ne0$.

\begin{theorem}[Zero detection and finite vanishing order]
\label{c2:thm:zero-detection}
All $B_j,h_j$ vanish if and only if $F=0$ in $\mathcal A$.
Otherwise $v(F)=(k,s)$, with $k,s,c$ computed above, and
\begin{equation}\label{c2:eq:leading-term-estimate}
 |e^{kL}L^sF(L)-c|\le \frac{CM}{L}\qquad(L>\Lambda),
\end{equation}
where $C$ depends only on $a,\tau,R,\rho,k,s$.
Consequently
\begin{equation}\label{c2:eq:first-term}
 F(L)=e^{-kL}L^{-s}\bigl(c+O(L^{-1})\bigr).
\end{equation}
Two representatives with the same evaluation on a real tail have
the same $B_j$ and $h_j$ for every $j$, with branches compared on
their common domain. In particular, the leading triple $(k,s,c)$
depends only on $F$. If $F$ has leading triple $(k,s,c)$, then
$L\mapsto\overline{F(L)}$, for real
$L>\Lambda$, has leading triple $(k,s,\overline c)$.
\end{theorem}
\begin{proof}
If every $B_j,h_j$ vanishes, \eqref{c2:eq:standard-head-estimate}
with $K=n+1$ gives $F(L)=o(e^{-nL})$ for every $n$. Apply
Lemma~\ref{c2:lem:quadratic-extension} with $b=1$ and
Theorem~\ref{c2:thm:quadratic-uniqueness} to $F(T+\cdot)$.
It vanishes on $\Omega_1$, which contains $(1,\infty)$ since
$w\mapsto w+\sqrt{1+w}$ maps the positive ray onto that interval.
Thus $F$ vanishes on a real tail, so $F=0$ in $\mathcal A$.

Otherwise take $K=k+1$ in \eqref{c2:eq:standard-head-estimate}.
After multiplication by $e^{kL}L^s$ the error is
$O(M L^s e^{-L/2})=O(M/L)$. It remains to compute
\[
 L^s\left(B_k(L)+\int_0^1e^{-Lx}h_k(x)\,dx\right).
\]
Lemma~\ref{c2:lem:finite-standardization} and Cauchy's estimates
bound the coefficients of $B_k$ and the finitely many derivatives
of $h_k$ used below by $CM$.

If $s\le0$, put $m=-s=\deg B_k$ and write
$B_k(X)=cX^m+\sum_{j=0}^{m-1}b_jX^j$. Since $j-m\le-1$ for $j<m$
and $L>\Lambda\ge1$, we have
\[
 L^s B_k(L)=c+\sum_{j=0}^{m-1}b_jL^{j-m}=c+O(M/L).
\]
The integral satisfies
\[
 \left|L^s\int_0^1 e^{-Lx}h_k(x)\,dx\right|
 \le L^{-m}\|h_k\|_{\infty,[0,1]}\int_0^1 e^{-Lx}\,dx
 \le CM L^{-m-1}\le CM/L.
\]

If $s>0$, then $B_k=0$ and, by the definition of $s$ and $c$,
\[
 h_k^{(r)}(0)=0\quad(0\le r<s-1),\qquad h_k^{(s-1)}(0)=c.
\]
Set $I_r=\int_0^1 e^{-Lx}h_k^{(r)}(x)\,dx$. Integration by parts gives
\[
 L I_r=h_k^{(r)}(0)-e^{-L}h_k^{(r)}(1)+I_{r+1}
 \qquad(0\le r<s).
\]
When we iterate this identity $s$ times, the only nonzero boundary
term at $x=0$ is $h_k^{(s-1)}(0)=c$. Thus
\begin{equation}\label{c2:eq:branch-leading-estimate}
 L^s\int_0^1e^{-Lx}h_k(x)\,dx
 =c-e^{-L}\sum_{r=0}^{s-1}L^{s-1-r}h_k^{(r)}(1)
        +\int_0^1e^{-Lx}h_k^{(s)}(x)\,dx .
\end{equation}
The boundary terms at $x=1$ contribute $O(M L^{s-1}e^{-L})=O(M/L)$,
and the last integral is bounded by
$\|h_k^{(s)}\|_{\infty,[0,1]}/L\le CM/L$.
This proves \eqref{c2:eq:leading-term-estimate} in both cases.

Since $c\ne0$, the evaluation is nonzero for all sufficiently large
$L$. The ratio of two distinct scales in \eqref{c2:eq:formal-index-set}
tends to zero or infinity according to their lexicographic order,
so two leading pairs for the same function must agree. The limit
after normalization then determines $c$.

Given two representatives of the same evaluation, first place them
in one algebra by Proposition~\ref{c2:common-parameter-stage}.
Their difference has zero evaluation on a tail. The vanishing
criterion just proved and linearity of the standardization maps
show that \emph{all} their standard data agree on the common domain.
Conjugation commutes with standardization and conjugates $c$.
\end{proof}

The implication from infinite-order decay to vanishing is the
quasianalyticity of the evaluated class. It concerns evaluated
functions and does not imply uniqueness of their representatives.

\subsection{The closed filtration by vanishing order}
\label{c2:sec:vanishing-filtration}

Vanishing order respects the operations in the evaluation algebra:
\begin{equation}\label{c2:eq:vanishing-order-algebra}
 v(FG)=v(F)+v(G),\qquad
 v(F+G)\ge\min\{v(F),v(G)\}.
\end{equation}
Here $\infty+v=\infty$. Multiplying the leading terms multiplies
their nonzero coefficients and adds their orders. In a sum the
smaller order persists unless the orders agree and the two leading
coefficients cancel. In that case the order strictly increases.

For $(k,s)\in S_a$, put
\[
 \mathcal A_{k,s}=\{F\in\mathcal A:v(F)\ge(k,s)\}.
\]
For $F\in\mathcal A_{k,s}$, define the coefficient at the scale
$e^{-kL}L^{-s}$ by
\[
 \lambda_{k,s}(F)=\lim_{L\to+\infty}e^{kL}L^sF(L).
\]
By Theorem~\ref{c2:thm:zero-detection}, this limit is the leading
coefficient of $F$ if $v(F)=(k,s)$ and is zero if $v(F)>(k,s)$.

\begin{proposition}[The closed filtration by vanishing order]
\label{c2:prop:vanishing-filtration}
The spaces $\mathcal A_{k,s}$ are closed ideals in $\mathcal A$.
The functional $\lambda_{k,s}$ is bounded and linear on
$\mathcal A_{k,s}$. In terms of the standard data of $F\in\mathcal A_{k,s}$,
\begin{equation}\label{c2:eq:leading-coordinate-functional}
 \lambda_{k,s}(F)=
 \begin{cases}
  [X^{-s}]B_k(X),&s\le0,\\
  h_k^{(s-1)}(0),&s>0.
 \end{cases}
\end{equation}
For $F\in\mathcal A$ we have
\begin{equation}\label{c2:eq:filtration-decay}
 F\in\mathcal A_{k,s}
 \quad\Longleftrightarrow\quad
 F(L)=O(e^{-kL}L^{-s})\quad(L\to+\infty).
\end{equation}
If $(\ell,t)\ge(k,s)$, then $\mathcal A_{\ell,t}\subseteq\mathcal A_{k,s}$.
Moreover,
\begin{equation}\label{c2:eq:filtration-product}
 \mathcal A_{k,s}\mathcal A_{\ell,t}
       \subseteq\mathcal A_{k+\ell,s+t},
 \qquad
 \bigcap_{(k,s)\in S_a}\mathcal A_{k,s}=\{0\}.
\end{equation}
The inverse images of these ideals under evaluation are closed
ideals in $\mathcal B$.
\end{proposition}
\begin{proof}
The nesting follows from the definition. Since every order is at
least $(0,0)$, \eqref{c2:eq:vanishing-order-algebra} gives the ideal
property and the product inclusion. Every nonzero $F$ has finite
order by Theorem~\ref{c2:thm:zero-detection}, so the intersection
is trivial. If $v(F)<(k,s)$, the same theorem gives
$|e^{kL}L^sF(L)|\to\infty$. Otherwise the normalized function has
a finite limit. This proves \eqref{c2:eq:filtration-decay}.

To prove closedness, we express the order condition in terms of
the standard data. By Theorem~\ref{c2:thm:zero-detection}, $B_j$ and
$h_j$ are independent of the choice of representative of $F$.
For fixed $j$ and $0<\tau'<\tau$, Lemma~\ref{c2:lem:finite-standardization}
bounds these linear maps in the representative norm. Taking the
infimum over all representatives of $F$ in
\eqref{c2:eq:evaluation-quotient} gives
\[
 \max_{0\le d\le aj}|[X^d]B_j(X)|+\|h_j\|_{H^\infty(U_{\tau'})}
 \le C_{j,\tau'}\|F\|_{\mathcal A}.
\]

At the first nonzero chamber, a polynomial of degree $m$ gives
second index $-m$. If the polynomial vanishes, a density vanishing
to order $r$ at zero gives second index $r+1$. Thus
$F\in\mathcal A_{k,s}$ exactly when $B_j=h_j=0$ for every $j<k$ and
\[
 \begin{cases}
  \deg B_k\le -s,&s\le0,\\
  B_k=0,\quad h_k^{(r)}(0)=0\quad(0\le r<s-1),&s>0.
 \end{cases}
\]
The degree bound includes the zero polynomial. These are closed
linear conditions by the preceding estimate and Cauchy's estimates.
At order $(k,s)$, Theorem~\ref{c2:thm:zero-detection} gives the coefficient in
\eqref{c2:eq:leading-coordinate-functional}. At higher orders that
coefficient vanishes. The formula therefore holds on all of
$\mathcal A_{k,s}$ and gives a bounded linear functional there.
Finally, $\operatorname{Ev}:\mathcal B\to\mathcal A$ is a continuous
algebra homomorphism, so the inverse images are closed ideals.
\end{proof}

Division by $e^{-kL}L^{-s}$ in the next subsection involves shifting
chambers and modifying their atoms and density branches. These
operations act on representatives, so we pull the filtration back
to $\mathcal B$. Put
\[
 \mathcal E_{k,s}=\operatorname{Ev}^{-1}(\mathcal A_{k,s})
 =\{\boldsymbol\mu\in\mathcal B:v(\operatorname{Ev}\boldsymbol\mu)\ge(k,s)\}.
\]
When the ambient algebra needs specifying, write
$\mathcal E_{k,s}(\mathcal B)$. Since $\operatorname{Ev}$ is the quotient
map with kernel $\mathcal I$, Proposition~\ref{c2:prop:vanishing-filtration}
gives a decreasing filtration by closed ideals with
\[
 \mathcal E_{k,s}\mathcal E_{\ell,t}\subseteq\mathcal E_{k+\ell,s+t},
 \qquad
 \bigcap_{(k,s)\in S_a}\mathcal E_{k,s}=\mathcal I,
 \qquad
 \mathcal E_{k,s}/\mathcal I\simeq\mathcal A_{k,s}.
\]
We use the same notation for the bounded linear functional on
$\mathcal E_{k,s}$ given by
\begin{equation}\label{c2:eq:filtration-coefficient-limit}
 \lambda_{k,s}(\boldsymbol\mu)
 :=\lambda_{k,s}(\operatorname{Ev}\boldsymbol\mu)
 =\lim_{L\to+\infty}e^{kL}L^s\operatorname{Ev}_L\boldsymbol\mu.
\end{equation}
In particular, Proposition~\ref{c2:character-limit-proposition} gives
\begin{equation}\label{c2:eq:filtration-character}
 \mathcal E_{0,0}=\mathcal B,\qquad
 \mathcal E_{0,1}=\ker\chi,\qquad
 \lambda_{0,0}=\chi.
\end{equation}
For a family $\boldsymbol\mu(p)$ in the fixed ideal $\mathcal E_{k,s}$,
the order of $\operatorname{Ev}\boldsymbol\mu(p)$ exceeds $(k,s)$
precisely where $\lambda_{k,s}(\boldsymbol\mu(p))=0$.

\Needspace{9\baselineskip}
\subsection{Bounded division by a monomial}
\label{c2:sec:normalization}

For $F\in\mathcal A_{k,s}$, we have shown that the quotient
\[
 \frac{F(L)}{e^{-kL}L^{-s}}=e^{kL}L^sF(L)
\]
has a finite limit as $L\to\infty$. Does this quotient itself admit
a representative?

More precisely, given a representative $\boldsymbol\mu\in\mathcal E_{k,s}$
of $F$, we wish to construct a representative of the quotient that
depends linearly and continuously on $\boldsymbol\mu$. This will allow
us to perform the same division on a holomorphic family of representatives.

To see the difficulty, take $k=0$, $s=1$ and $F(L)=L^{-1}$.
A representative of $F$ is
\[
 \boldsymbol\mu=(\lambda_1,0,\ldots),\qquad
 \lambda_1=\boldsymbol1_{(0,\infty)}(\xi)\,d\xi.
\]
Since $\lambda_1$ has no atom at zero, $\chi\boldsymbol\mu=0$ and
hence $\boldsymbol\mu\in\mathcal E_{0,1}$ by \eqref{c2:eq:filtration-character}.
To multiply the evaluation by $L$, we might simply raise the
decoration degree by one. But $(0,\lambda_1,0,\ldots)$ violates
the charge condition for every $a$. In degree one the support must
lie in $[1,\infty)$, whereas $\lambda_1$ has positive mass on $(0,1)$.

We therefore split the integral at $\xi=1$ and integrate by parts
on $(0,1)$ to obtain
\[
 \begin{aligned}
 LF(L)&=L\int_0^1 e^{-L\xi}\,d\xi+L\int_1^\infty e^{-L\xi}\,d\xi\\
      &=1-e^{-L}+L\int_1^\infty e^{-L\xi}\,d\xi.
 \end{aligned}
\]
This gives the representative
\[
 H_0=\delta_0-\delta_1,\qquad
 H_1=\boldsymbol1_{(1,\infty)}(\xi)\,d\xi,\qquad H_j=0\quad(j\ge2).
\]
Only the tail has moved up to degree one, so the charge condition
holds. The construction need not yield the simplest representative.
Indeed, $LF(L)=1$ is already represented by $(\delta_0,0,\ldots)$.

In general, we use the finite standard form of
$\boldsymbol\mu$ introduced in \eqref{c2:eq:finite-standardization}.
After multiplying by $e^{kL}$, we handle the factor $L^s$ for $s>0$
in the same way. We integrate by parts on $(0,1)$ and raise the
decoration degrees of the tail by $s$.
The construction requires some adjustment of the algebra parameters.
We put
\begin{equation}\label{c2:eq:normalized-stage}
 \tau'=\tau/2,\qquad a'=(k+1)a+\max(s,0),\qquad
 \mathcal B'=\mathfrak D^{a'}_{\tau',R,\rho}(\C).
\end{equation}

\begin{theorem}[Bounded exact monomial normalization]
\label{c2:thm:monomial-normalization}
There is a bounded linear map
$\mathsf N^{\rm rep}_{k,s}:\mathcal E_{k,s}\to\mathcal B'$
such that, for $\boldsymbol H=\mathsf N^{\rm rep}_{k,s}\boldsymbol\mu$,
\begin{equation}\label{c2:eq:exact-normalization}
 \operatorname{Ev}_L\boldsymbol H
     =e^{kL}L^s\operatorname{Ev}_L\boldsymbol\mu,
 \qquad \chi\boldsymbol H=\lambda_{k,s}(\boldsymbol\mu)
\end{equation}
for every real $L>L_0(a',\rho,R)$. Moreover
\begin{equation}\label{c2:eq:normalization-norm}
 \|\boldsymbol H\|_{\mathcal B'}\le C_{\rm norm}\|\boldsymbol\mu\|_{\mathcal B},
 \qquad C_{\rm norm}=C_{\rm norm}(a,\tau,R,\rho,k,s)<\infty.
\end{equation}
The subspace $\mathcal E_{k,s}$ is invariant under conjugation, and
the map may be chosen so that
\begin{equation}\label{c2:normalization-conjugation}
 \mathsf N^{\rm rep}_{k,s}(\boldsymbol\mu^*)
       =\bigl(\mathsf N^{\rm rep}_{k,s}\boldsymbol\mu\bigr)^*.
\end{equation}
\end{theorem}

\begin{proof}
Let $F=\operatorname{Ev}\boldsymbol\mu$, where
$\boldsymbol\mu\in\mathcal E_{k,s}$, and put
$M=\|\boldsymbol\mu\|_{\mathcal B}$. We carry out the division in
two steps, corresponding to the two factors in
\[
 \frac{F(L)}{e^{-kL}L^{-s}}=L^s\bigl(e^{kL}F(L)\bigr).
\]

\proofstep{c2:step:normalization-exponential}{Multiplication by $e^{kL}$.}
Apply Lemma~\ref{c2:lem:finite-standardization} with $K=k+1$
and width $3\tau/4$. The lower chambers vanish by hypothesis.
Relabel every chamber $j\ge k+1$ of $\boldsymbol R_{k+1}$ as
$i=j-k$ and call the result $\boldsymbol R$. This moves the atoms,
including the endpoint correction $\boldsymbol Q_{k+1}$, and leaves
the local density variable unchanged. The action weight becomes
$e^{-Ri}=e^{kR}e^{-Rj}$, so the shift multiplies the tail norm
by $e^{kR}$. Since $i\ge1$, each shifted decoration satisfies
$q\le a(i+k)\le(k+1)ai$. Thus $\boldsymbol R$ belongs to the
algebra with charge constant $(k+1)a$ and width $3\tau/4$.

Each Laplace integral in the shifted tail acquires the factor
$e^{kL}$. For $L>L_0(a',\rho,R)$ we therefore have
\[
 e^{kL}F(L)=B_k(L)+\int_0^1e^{-Lx}h_k(x)\,dx+
                  \operatorname{Ev}_L\boldsymbol R .
\]
Write $[h]$ for the degree-zero density $h(x)\,dx$ on $(0,1)$.
By \eqref{c2:eq:finite-standardization-bound}, with the tail norm
and the branch norm taken at width $3\tau/4$, we have
\[
 \sum_{j=0}^{ak}|[X^j]B_k|
       +\|h_k\|_\infty+\|\boldsymbol R\|
 \le CM .
\]
Here the finitely many weights at $k$ can be divided out, and the
factor $e^{kR}$ is absorbed in $C$.

\proofstep{c2:step:normalization-power}{Multiplication by $L^s$.}
It remains to multiply the expression for $e^{kL}F(L)$ from
Step~\ref{c2:step:normalization-exponential} by $L^s$ and construct
a representative of the resulting function in $\mathcal B'$.
We distinguish two cases according to the sign of $s$. In both
cases we restrict branches to the final width $\tau/2$ after any
differentiation.

If $s=-m\le0$, write $B_k(X)=\sum_{j=0}^m b_jX^j$. Using the
convolution operator $\mathsf J$ of
Example~\ref{c2:thm:monomial-operations}, take
\[
 \boldsymbol H=\sum_{j=0}^m b_j\mathsf J^{m-j}\delta_0
                +\mathsf J^m\bigl([h_k]+\boldsymbol R\bigr).
\]
Each $\mathsf J$ multiplies evaluation by $L^{-1}$, has norm at
most $\ell=c_\tau/(1-e^{-R})$ and preserves the charge bound.
The displayed expression thus has norm at most
\[
 \sum_{j=0}^m |b_j|\ell^{m-j}
      +\ell^m(c_\tau\|h_k\|_\infty+\|\boldsymbol R\|)\le C' M .
\]
Its evaluation is the shifted expression times $L^{-m}$.
This includes $m=0$, with $\mathsf J^0$ the identity.

If $s>0$, then $B_k=0$ and the derivatives of $h_k$ of orders
$0,\ldots,s-2$ vanish at zero. In the tail raise each decoration
by $s$, writing $\mathsf D^s\boldsymbol R$ for the result.
Integrating by parts as in \eqref{c2:eq:branch-leading-estimate}
leaves the coefficient $h_k^{(s-1)}(0)$ at the left endpoint,
whether or not it vanishes. We can therefore take
\[
 \boldsymbol H=h_k^{(s-1)}(0)\delta_0+[h_k^{(s)}]
   -\sum_{r=0}^{s-1}h_k^{(r)}(1)\,\mathsf D^{s-1-r}\delta_1
   +\mathsf D^s\boldsymbol R .
\]
Here $\mathsf D^j\delta_1$ denotes an atom at $1$ in degree $j$.
For each $i\ge1$ the new tail degree satisfies
$q+s\le(k+1)ai+s\le a'i$, and the norm increases by at most a factor
$\rho^s$.

It remains to verify the charge condition for the terms arising
from integration by parts. At the right endpoint, each atom at $1$
has decoration degree $s-1-r\le s-1\le a'$, so the charge condition
holds.

At the left endpoint, the charge condition permits only degree zero.
The boundary terms of positive degree would be
\[
 L^{s-1-r}h_k^{(r)}(0),\qquad 0\le r<s-1.
\]
These vanish because $\boldsymbol\mu\in\mathcal E_{k,s}$. Hence the
only possible atom at $0$ is $h_k^{(s-1)}(0)\delta_0$, which has
degree zero. The remaining density $[h_k^{(s)}]$ also has degree zero.

The coefficient bound is explicit. With $M_r=r!(4/\tau)^r
\|h_k\|_{H^\infty(U_{3\tau/4})}$, Cauchy's formula gives
\[
 \|\boldsymbol H\|_{\mathcal B'}
 \le M_{s-1}+c_{\tau/2}M_s+
 e^{-R}\sum_{r=0}^{s-1}\rho^{s-1-r}M_r+\rho^s\|\boldsymbol R\|
 \le C'M.
\]
The tail evaluates to $L^s\operatorname{Ev}_L\boldsymbol R$.
The other three terms give the integrated branch.

In either case we obtain a bounded complex-linear map into
$\mathcal B'$ with the claimed evaluation. Its constant coefficient
is $\lambda_{k,s}(\boldsymbol\mu)$ by
\eqref{c2:eq:filtration-coefficient-limit}. Every operation respects
conjugation, as do the vanishing conditions defining the ideal.
\end{proof}

Let $\mathcal A'=\operatorname{Ev}(\mathcal B')$ carry its quotient
norm. If $\boldsymbol\mu\in\mathcal I$, the evaluation identity
gives $\operatorname{Ev}\mathsf N^{\rm rep}_{k,s}\boldsymbol\mu=0$.
The normalization therefore induces the bounded linear map
\[
 \mathcal E_{k,s}/\mathcal I\longrightarrow\mathcal A',
 \qquad F(L)\longmapsto e^{kL}L^sF(L),
\]
where functions are restricted to the common length interval
$L>L_0(a',\rho,R)$. Taking the infimum over representatives in
\eqref{c2:eq:normalization-norm} gives
\[
 \|e^{k\,\cdot}(\,\cdot\,)^sF\|_{\mathcal A'}
       \le C_{\rm norm}\|F\|_{\mathcal A}.
\]
If $v(F)=(k,s)$ with leading coefficient $c$, the normalized
evaluation has order $(0,0)$ and tends to $c\ne0$ as $L\to\infty$.

\section{Holomorphic families of evaluations}
\label{c2:sec:holomorphic-families}

By Theorem~\ref{c2:vector-decorated-evaluation-theorem}, the evaluation
of a fixed representative is holomorphic in the length variable $z$.
We now allow the representative itself to depend holomorphically on
an additional parameter $p$.

Fix $a\in\N$ and $\tau,R,\rho>0$. Let $E$ and $W$ be complex Banach
spaces and let $U\subset W$ be open. A \emph{holomorphic family of
representatives} on $U$ is a norm-holomorphic map
$\boldsymbol H:U\to\mathfrak D^a_{\tau,R,\rho}(E)$.
For each fixed $z\in\Omega_{a,R,\rho}$, the evaluation map
$\operatorname{Ev}_z:\mathfrak D^a_{\tau,R,\rho}(E)\to E$ is bounded
and linear. Hence the composition
\[
 \operatorname{Ev}_z\circ\boldsymbol H:U\longrightarrow E,\qquad
 p\longmapsto\operatorname{Ev}_z(\boldsymbol H(p))
\]
is holomorphic. For $p\in U$ and $v\in W$, the chain rule gives
\[
 D(\operatorname{Ev}_z\circ\boldsymbol H)(p)[v]
 =\operatorname{Ev}_z\bigl(D\boldsymbol H(p)[v]\bigr).
\]

We first consider scalar representatives and write
$\mathcal B=\mathfrak D^a_{\tau,R,\rho}(\C)$. Let $P\subset\C^d$
be a connected polydisc centered at zero and let
$\boldsymbol\mu:P\to\mathcal B$ be a holomorphic family of
representatives. Choose a smaller
closed polydisc $\overline{P'}\subset P$ and put
\begin{equation}\label{c2:eq:family-bound}
 M=\sup_{p\in\overline{P'}}\|\boldsymbol\mu(p)\|_{\mathcal B}<\infty,
 \qquad F(L,p)=(\operatorname{Ev}_L\circ\boldsymbol\mu)(p).
\end{equation}
The finite bound follows from continuity and compactness. All the
standard-form operations below are those of
Section~\ref{c2:sec:intrinsic-asymptotics}. Apply
\eqref{c2:eq:combined-polynomial} and
\eqref{c2:eq:combined-density} to each fiber and denote the results by
$B_j(X,p)$ and $h_j(z,p)$. Use the threshold $\Lambda$ from
\eqref{c2:eq:real-length-threshold}. On the finite-dimensional space of
polynomials of degree at most $aj$, use the sum of the absolute values
of the coefficients.

\subsection{Holomorphic standard forms}

By Theorem~\ref{c2:thm:zero-detection}, for each fixed $p\in P$ the
standard data $B_j(\,\cdot\,,p)$ and $h_j(\,\cdot\,,p)$ depend only
on $F(\,\cdot\,,p)$. They all vanish if and only if
$F(\,\cdot\,,p)=0$ in $\mathcal A$.

\begin{proposition}[Standard forms in a holomorphic family]
\label{c2:prop:family-standard-forms}
\leavevmode
\begin{enumerate}[label=\textup{(\roman*)}]
\item \textup{Holomorphy and bounds.}
For every fixed $j$ and $0<\tau'<\tau$, the maps
$p\mapsto B_j(\,\cdot\,,p)$ and
$p\mapsto h_j(\,\cdot\,,p)|_{U_{\tau'}}$ are holomorphic and satisfy
\[
 \sup_{p\in\overline{P'}}
 \bigl(\|B_j(\,\cdot\,,p)\|+\|h_j(\,\cdot\,,p)\|_{H^\infty(U_{\tau'})}\bigr)
 \le C_{j,\tau'}M.
\]
\item \textup{Conjugation.}
If $\boldsymbol\mu(\bar p)=\boldsymbol\mu(p)^*$, then
\begin{equation}\label{c2:family-standard-form-conjugation}
 B_j(X,\bar p)=\overline{B_j(\bar X,p)},\qquad
 h_j(z,\bar p)=\overline{h_j(\bar z,p)}.
\end{equation}
\end{enumerate}
\end{proposition}
\begin{proof}
By Lemma~\ref{c2:lem:finite-standardization}, the maps
$\boldsymbol\mu\mapsto B_j$ and
$\boldsymbol\mu\mapsto h_j|_{U_{\tau'}}$ are bounded and
complex-linear and commute with conjugation. Composing them with
$p\mapsto\boldsymbol\mu(p)$ gives both assertions, with the bound
in \textup{(i)} following from \eqref{c2:eq:family-bound}.
\end{proof}

\subsection{The uniform leading term of a family}

Assume that $F$ is not identically zero on
$(L_0(a,\rho,R),\infty)\times P$. By Theorem~\ref{c2:thm:zero-detection},
there is a least $k$ for which $B_k$ or $h_k$ is not identically
zero as a function of $p\in P$. If $B_k$ is not
identically zero, let $m$ be the largest power for which
\[
 c(p)=[X^m]B_k(X,p)
\]
is not identically zero, and set $s=-m$. If $B_k$ is identically zero,
let $r$ be the least integer for which
\[
 c(p)=\partial_z^rh_k(0,p)
\]
is not identically zero, and set $s=r+1$. Such an $r$ exists because,
for some $p_0\in P$, $h_k(\,\cdot\,,p_0)$ is a nonzero holomorphic
function on $U_\tau$ and hence has a nonzero Taylor coefficient at $z=0$.

\begin{corollary}[Uniform leading term]
\label{c2:cor:first-term}
For every closed polydisc $\overline{P'}\subset P$, we have
\begin{equation}\label{c2:eq:family-first-term}
 \sup_{p\in\overline{P'}}
 |e^{kL}L^sF(L,p)-c(p)|\le \frac{CM}{L}
                         \qquad(L>\Lambda),
\end{equation}
where $M$ is given by \eqref{c2:eq:family-bound}, $\Lambda$ by
\eqref{c2:eq:real-length-threshold}, and $C$ depends only on
$a,\tau,R,\rho,k,s$.
\end{corollary}
\begin{proof}
For each $p\in P'$ with $c(p)\ne0$, the leading triple of
$F(\,\cdot\,,p)$ is $(k,s,c(p))$. Thus \eqref{c2:eq:leading-term-estimate}
gives the bound $CM/L$ with the same $C$ for all such $p$.
Since $c$ is holomorphic by Proposition~\ref{c2:prop:family-standard-forms}
and is not identically zero by construction, these points are dense
in $\overline{P'}$. The bound extends to $\overline{P'}$ by continuity.
\end{proof}

The leading pair is selected for the whole family and need not be the
leading pair of every fiber. For $p+e^{-L}$ it is $(0,0)$ with
$c(p)=p$, whereas the fiber $p=0$ starts at $(1,0)$. For
$p^2+L^{-1}$ the family pair is again $(0,0)$, while its
zero-parameter fiber starts at $(0,1)$. The function $c$ may therefore
vanish at individual parameters. The estimate
\eqref{c2:eq:family-first-term} is absolute and divides by no
coefficient.

\subsection{Holomorphic normalization}
\label{c2:sec:holomorphic-normalization}

For every $p\in P$, \eqref{c2:eq:family-first-term} gives
$e^{kL}L^sF(L,p)\to c(p)$ as $L\to\infty$. Hence
\eqref{c2:eq:filtration-decay} and \eqref{c2:eq:filtration-coefficient-limit}
give
\begin{equation}\label{c2:eq:family-leading-functional}
 \boldsymbol\mu(p)\in\mathcal E_{k,s},\qquad
 \lambda_{k,s}(\boldsymbol\mu(p))=c(p).
\end{equation}
We can therefore apply the same bounded normalization to all fibers, setting
$\boldsymbol H(p)=\mathsf N^{\rm rep}_{k,s}\boldsymbol\mu(p)$ in
the algebra $\mathcal B'$ of \eqref{c2:eq:normalized-stage}. Thus
for $L>L_0(a',\rho,R)$,
\[
 (\operatorname{Ev}_L\circ\boldsymbol H)(p)=e^{kL}L^sF(L,p),\qquad
 \chi\boldsymbol H(p)=c(p).
\]

\begin{corollary}[Holomorphic normalization and uniform dilation]
\label{c2:cor:family-normalization}
The family $\boldsymbol H:P\to\mathcal B'$ is norm-holomorphic.
For every sufficiently large integer $D$,
\[
 \sup_{p\in\overline{P'}}
 \|T_D\boldsymbol H(p)-\iota_\C c(p)\|_{\mathcal B'}
 \le\epsilon_D C_{\rm norm}M,
 \qquad \epsilon_D\longrightarrow0.
\]
\end{corollary}
\begin{proof}
By \eqref{c2:eq:family-leading-functional}, all difference quotients
of $\boldsymbol\mu$ lie in $\mathcal E_{k,s}$. Since this ideal is
closed, $\boldsymbol\mu$ is holomorphic with values in it.
Theorem~\ref{c2:thm:monomial-normalization} then gives the holomorphy
of $\boldsymbol H$ and the bound
$\|\boldsymbol H(p)\|_{\mathcal B'}\le C_{\rm norm}M$ on $\overline{P'}$.
The estimate follows from \eqref{c2:dilation-bound}.
\end{proof}

\begin{example}[An explicit normalization computation]
\label{c2:ex:positive-normalization}
For $p\in\C$, let $\boldsymbol\mu(p)=(\mu_q(p))_{q\ge0}$ be given by
\[
 \begin{aligned}
 \mu_0(p)&=\bigl[p(\xi-1)+(\xi-1)^2\bigr]
                \boldsymbol1_{(1,2)}(\xi)\,d\xi,\\
 \mu_q(p)&=0\qquad(q\ge1).
 \end{aligned}
\]
Its evaluation is
\[
 F(L,p)=(\operatorname{Ev}_L\circ\boldsymbol\mu)(p)
       =e^{-L}\int_0^1e^{-Lx}(p x+x^2)\,dx.
\]
The chamber-one density $h_p(x)=p x+x^2$ has $h_p(0)=0$ and
$h_p'(0)=p$, so the family-leading data are
\[
 (k,s)=(1,2),\qquad c(p)=p.
\]
After shifting chamber one to chamber zero, two integrations by parts
give the exact formula
\begin{equation}\label{c2:eq:positive-normalization-example}
 e^L L^2F(L,p)
   =p-(p+1)Le^{-L}-(p+2)e^{-L}
                           +2\frac{1-e^{-L}}L.
\end{equation}

The normalized representative
$\boldsymbol H(p)=\mathsf N^{\rm rep}_{1,2}\boldsymbol\mu(p)
=(H_q(p))_{q\ge0}$ is therefore given explicitly by
\[
 \begin{aligned}
 H_0(p)&=p\delta_0-(p+2)\delta_1
                    +2\boldsymbol1_{(0,1)}(\xi)\,d\xi,\\
 H_1(p)&=-(p+1)\delta_1,\\
 H_q(p)&=0\qquad(q\ge2).
 \end{aligned}
\]
Every part satisfies the charge condition with $a'\ge1$.
In the two applications of \eqref{c2:eq:branch-reduction-step}
the first right endpoint $h_p(1)=p+1$ gives the atom in degree
one, and $h_p'(1)=p+2$ gives the atom in degree zero, both with
negative signs. In particular
\[
 (\operatorname{Ev}_L\circ\boldsymbol H)(p)
     =e^LL^2(\operatorname{Ev}_L\circ\boldsymbol\mu)(p),\qquad
 \chi\boldsymbol H(p)=p=c(p).
\]
All coordinates depend polynomially on $p$, so the same normalization
applies also at $p=0$, where the degree-zero atom at zero disappears.
Indeed,
\[
 F(L,0)=e^{-L}L^{-3}\bigl(2+O(L^{-1})\bigr).
\]
Thus the leading pair of the individual fiber at $p=0$ is $(1,3)$,
whereas the family-leading pair is $(1,2)$. The normalization uses
the same factor $e^LL^2$ throughout the parameter domain, even where
the leading coefficient $c(p)=p$ vanishes.
\end{example}

\subsection{Joint length--parameter dependence}

\begin{proposition}[Joint evaluation of holomorphic representative families]
\label{c2:joint-family-evaluation}
Let $E$ be a complex Banach space, let $P\subset\C^d$ be open, and let
$\boldsymbol H:P\to\mathfrak D^a_{\tau,R,\rho}(E)$ be norm-holomorphic.
Then
\begin{equation}\label{c2:joint-family-evaluation-map}
 (z,p)\longmapsto(\operatorname{Ev}_z\circ\boldsymbol H)(p)
\end{equation}
is jointly norm-holomorphic on $\Omega_{a,R,\rho}\times P$.
Parameter derivatives commute with evaluation.

If $E$ has a real structure, $P$ is invariant under conjugation, and
$\boldsymbol H(\bar p)=\boldsymbol H(p)^*$, then
\begin{equation}\label{c2:joint-family-conjugation}
 (\operatorname{Ev}_{\bar z}\circ\boldsymbol H)(\bar p)
   =\bigl((\operatorname{Ev}_z\circ\boldsymbol H)(p)\bigr)^*.
\end{equation}
Consequently, the restriction of \eqref{c2:joint-family-evaluation-map}
to real length and real parameters is real analytic and takes values in
the fixed real subspace of $E$.
\end{proposition}
\begin{proof}
For fixed $p$, holomorphy in $z$ follows from
Theorem~\ref{c2:vector-decorated-evaluation-theorem}. For fixed $z$,
holomorphy in $p$ follows by composing the holomorphic map
$\boldsymbol H$ with the bounded linear map $\operatorname{Ev}_z$.
Joint holomorphy now follows from Hartogs' theorem for Banach-valued maps.

Since $\operatorname{Ev}_z$ is bounded and linear, it commutes with
parameter derivatives.
The real assertions follow from \eqref{c2:conjugation-evaluation}.
\end{proof}

\chapter{Function spaces on long cylinders}
\label{ch:cylinder}\label{ch:spaces}

On the cylinder $C_L=[0,L]\times S^1$, we write the harmonic map
equation with boundary data $A$ in the integral form
\[
 u_L=H_L A+G_L F(u_L).
\]
Here $H_L$ denotes harmonic extension, $G_L$ the Green operator with
zero boundary values, and $F$ the nonlinearity in \eqref{c1:eq:harmonic-map}.

The aim of this chapter is to construct the Banach spaces $\mathscr U_s$
of candidate solutions and $\mathscr F_s$ of source terms
(Definition~\ref{c3r:def:compatible-spaces}). In Chapter~\ref{ch:neck}
we use these spaces to solve the equation for small boundary data
simultaneously for all $L\ge2$. For each family in $\mathscr U_s$ we
also construct a single representative in $\mathfrak B(Y_s)$ whose
evaluation at every sufficiently large $L$ gives the outward normal trace
\[
 T_L^1u_L=\bigl(-\partial_tu_L(0,\cdot),\partial_tu_L(L,\cdot)\bigr).
\]

Put $x=t/L$. We first consider a single Fourier coefficient of
$u_L(Lx,\theta)$ as a function of $(L,x)$. We represent it by a sum
of integrals of the form \eqref{c3r:eq:spatial-symbol}, each specified
by data $\lambda$ and a polynomial amplitude $H$ independent of $L$.
We then assemble the Fourier modes as in \eqref{c3r:eq:finite-evaluation},
keeping the integral data for both $u_L$ and $\partial_tu_L$.

As in Chapter~\ref{ch:laplace}, we work directly with the representatives.
We construct the data for harmonic extension and show how multilinear
maps and the Green operator act on the data. At $x=0$ and $x=1$ the
data for $\partial_tu_L$ yield the desired representative of the
outward normal trace (Theorem~\ref{c3r:thm:normal-trace}).

\section{Cylinder norms and uniform linear estimates}
\label{c3:sec:sobolev}

Throughout, $m_n=1+|n|$ and
$\Delta_L=\partial_t^2+\partial_\theta^2$.
Fix a positive integer $m$. The function spaces in this section
are scalar- or $\mathbb C^m$-valued, with the Euclidean coefficient
norm. All estimates are uniform in $L\ge2$.

\subsection{Function spaces and norms}
\label{c1:sec:sobolev-cylinder}

For \(r\ge0\), write
\[
 \|a\|_{H^r(S^1)}^2=\sum_{n\in\mathbb Z}m_n^{2r}|a_n|^2.
\]
Let \(\mathcal V_L^r\) consist of Fourier series
\(u(t,\theta)=\sum_nu_n(t)e^{in\theta}\) with continuous
coefficients \(u_n:[0,L]\to\mathbb C^m\) and finite norm
\begin{equation}
 \label{c1:eq:V}
 \|u\|_{\mathcal V_L^r}
 :=\left(\sum_{n\in\mathbb Z}m_n^{2r}
             \|u_n\|_{L^\infty(0,L)}^2\right)^{1/2}.
\end{equation}
Then
\begin{equation}
 \label{c1:eq:V-to-Sobolev}
 \sup_{0\le t\le L}\|u(t)\|_{H^r}
 \le \|u\|_{\mathcal V_L^r}.
\end{equation}
There is no reverse bound with a constant independent of the number
of frequencies. Choose $N$ distinct modes and continuous functions
$\phi_n$ on $[0,L]$ with pairwise disjoint supports and supremum
norm one. Set $u_n(t)=m_n^{-r}\phi_n(t)$ in a single component on
these modes and set all other coefficients to zero. At most one
mode contributes at any given time, so
\[
 \sup_{0\le t\le L}\|u(t)\|_{H^r}=1,\qquad
 \|u\|_{\mathcal V_L^r}=\sqrt N .
\]

\begin{lemma}[Sobolev multiplication with frequencywise suprema]
\label{c1:lem:V-product}
If \(r>1/2\), pointwise multiplication is bounded on
\(\mathcal V_L^r\):
\begin{equation}
 \label{c1:eq:V-product}
 \|B(u,v)\|_{\mathcal V_L^r}
 \le C_r\|B\|\|u\|_{\mathcal V_L^r}
                    \|v\|_{\mathcal V_L^r},
\end{equation}
where \(B\) is any fixed bilinear map between finite-dimensional
coefficient spaces.  The constant \(C_r\) is independent of \(L\).
\end{lemma}

\begin{proof}
Write $\|\alpha\|_{\ell^2_r}=\|(m_n^r\alpha_n)_n\|_{\ell^2}$.
For $r>1/2$, Cauchy--Schwarz gives
$\|\alpha\|_{\ell^1}\le\|m^{-r}\|_{\ell^2}\|\alpha\|_{\ell^2_r}$.
Using $m_{j+k}^r\le 2^r(m_j^r+m_k^r)$ and Young's inequality gives
\begin{equation}\label{c3r:eq:sequence-product}
 \|\alpha*\beta\|_{\ell^2_r}
 \le 2^r\bigl(\|\alpha\|_{\ell^2_r}\|\beta\|_{\ell^1}
       +\|\alpha\|_{\ell^1}\|\beta\|_{\ell^2_r}\bigr)
 \le C_r\|\alpha\|_{\ell^2_r}\|\beta\|_{\ell^2_r}.
\end{equation}
Take $\alpha_n=\|u_n\|_\infty$ and $\beta_n=\|v_n\|_\infty$.
The Fourier products converge absolutely and
$\|(B(u,v))_n\|_\infty\le\|B\|(\alpha*\beta)_n$.
\end{proof}

The mean of a harmonic extension interpolates linearly between
the two boundary means, so its derivative is their difference
divided by $L$. The slowest nonconstant modes decay from the two
ends at rates $e^{-t}$ and $e^{-(L-t)}$. We therefore measure
derivatives against the weight below and products of two first
derivatives against its square. Set
\begin{equation}
 \label{c1:eq:weight}
 w_L(t)=L^{-1}+e^{-t}+e^{-(L-t)}.
\end{equation}
It satisfies, for \(L\ge2\) and \(0\le t\le L\),
\begin{equation}
 \label{c1:eq:weight-bounds}
 L^{-1}\le w_L(t)<2,
 \qquad
 w_L(t)^2\le3\bigl(L^{-2}+e^{-2t}+e^{-2(L-t)}\bigr).
\end{equation}

\begin{definition}[Boundary and cylinder spaces]
\label{c3r:def:cylinder-spaces}
Fix an integer \(s\ge2\). Set
\[
 X_s=H^s(S^1,\C^m)^2,
 \qquad Y_s=H^{s-1}(S^1,\C^m)^2,
\]
with the sum norms. Let \(\mathcal X_{L,s}\) and
\(\mathcal Y_{L,s-2}\) consist of Fourier series with coefficients
\(u_n\in C^2([0,L],\C^m)\) and \(f_n\in C^0([0,L],\C^m)\),
respectively, for which the following norms are finite:
\begin{align}
 \|u\|_{\mathcal X_{L,s}}
 &:={}
 \|u\|_{\mathcal V_L^s}
 +\|w_L^{-1}u_t\|_{\mathcal V_L^{s-1}}
 +\|w_L^{-1}u_\theta\|_{\mathcal V_L^{s-1}}\notag\\
 &\quad
 +\|w_L^{-1}u_{tt}\|_{\mathcal V_L^{s-2}}
 +\|w_L^{-1}u_{t\theta}\|_{\mathcal V_L^{s-2}}
 +\|w_L^{-1}u_{\theta\theta}\|_{\mathcal V_L^{s-2}},
 \label{c1:eq:X}\\
 \|f\|_{\mathcal Y_{L,s-2}}
 &:=\|w_L^{-2}f\|_{\mathcal V_L^{s-2}}.
 \label{c1:eq:Y}
\end{align}
When \(L\) and \(s\) are fixed, we write
\[
 \|u\|_{\mathcal X}:=\|u\|_{\mathcal X_{L,s}},
 \qquad
 \|f\|_{\mathcal Y}:=\|f\|_{\mathcal Y_{L,s-2}}.
\]
Let \(\mathcal X_{L,s,0}\subset\mathcal X_{L,s}\) be the closed
subspace with zero boundary values, equipped with the restriction of
the same norm.
\end{definition}

The space $\mathcal V_L^r$ is a weighted $\ell^2$ sum of copies of
$C([0,L])$ with vector values. In each of the six terms of
\eqref{c1:eq:X} a Cauchy sequence therefore has a limit. For fixed
$L$ the weight and its reciprocal are bounded, so in each mode the
functions and their first two $t$-derivatives converge uniformly.
The fundamental theorem of calculus identifies the last two limits
with the derivatives of the first. Multiplication by $\mathrm i n$
also commutes with these modewise limits. This proves completeness
of $\mathcal X_{L,s}$. Multiplication by $w_L^{-2}$ identifies the
source space isometrically with $\mathcal V_L^{s-2}$.

For $u\in\mathcal X_{L,s}$, finite Fourier truncations and all their
derivatives $\partial_t^j\partial_\theta^k$ with $j+k\le2$ converge
in $C([0,L];H^{s-j-k})$. Indeed \eqref{c1:eq:V-to-Sobolev} bounds
the tail by the corresponding square-sum tail, times at most two
when the weight is removed. Thus
\begin{equation}\label{c3r:eq:cylinder-regularity}
 \mathcal X_{L,s}\hookrightarrow
 \bigcap_{j=0}^2 C^j([0,L];H^{s-j}(S^1)).
\end{equation}
By the one-dimensional Sobolev embedding, the maps are $C^1$ up to
both ends for $s\ge2$ and $C^2$ there for $s\ge3$, with bounds uniform
in $L$. In particular the zero-trace condition is closed.

For the function and its first longitudinal derivative,
\eqref{c1:eq:V-to-Sobolev} and
\eqref{c1:eq:weight-bounds} give
\[
 \sup_t\|u(t)\|_{H^s}+\sup_t\|u_t(t)\|_{H^{s-1}}
             \le 3\|u\|_{\mathcal X_{L,s}}.
\]

For \(u\in\mathcal X_{L,s}\), define the outward normal trace by
\[
 T_L^1u=(-u_t(0,\cdot),u_t(L,\cdot)).
\]
The map \(T_L^1:\mathcal X_{L,s}\to Y_s\) is bounded and linear.
Indeed, \eqref{c1:eq:V-to-Sobolev} and
\eqref{c1:eq:weight-bounds} give
\begin{equation}
 \label{c1:eq:trace-bounds}
 \begin{aligned}
 \|T_L^1u\|_{Y_s}
 &\le\bigl(w_L(0)+w_L(L)\bigr)
       \|w_L^{-1}u_t\|_{\mathcal V_L^{s-1}}\\
 &\le4\|u\|_{\mathcal X_{L,s}}.
 \end{aligned}
\end{equation}

\subsection{The two uniform linear operators}
\label{c1:sec:linear}

For \(f\in\mathcal Y_{L,s-2}\), let \(G_Lf\) denote the solution
of the zero-boundary problem
\[
 \Delta_Lu=f,\qquad u(0,\cdot)=u(L,\cdot)=0.
\]
Its Fourier components can be written using the kernels
\begin{equation}
 \label{c1:eq:Green-kernel}
 \begin{aligned}
 K_{q,L}(t,r)&=
 \frac{\sinh(q\min(t,r))\sinh(q(L-\max(t,r)))}{q\sinh(qL)},
 \quad q\ge1,\\
 K_{0,L}(t,r)&=\frac{\min(t,r)(L-\max(t,r))}{L}.
 \end{aligned}
\end{equation}
For \(n\in\mathbb Z\) and a continuous function \(h\) on
\([0,L]\), define the Fourier-mode Green operator by
\begin{equation}
 \label{c1:eq:G-modes}
 (G_{L,n}h)(t):=-\int_0^LK_{|n|,L}(t,r)h(r)\,dr.
\end{equation}
It acts componentwise on vector-valued or multilinear-map-valued
functions. For \(f=\sum_nf_n(t)e^{in\theta}\), we have
\[
 (G_Lf)_n=G_{L,n}f_n.
\]
The kernels vanish at \(t=0,L\), and their \(t\)-derivatives have
jump \(-1\) at \(t=r\). Thus \(u=G_{L,n}h\) satisfies
\[
 u''-n^2u=h,\qquad u(0)=u(L)=0.
\]
The homogeneous equation has only the zero solution with these
endpoint values, so the solution is unique in each mode.

\begin{theorem}[Uniform Green estimate]
\label{c1:thm:green}
For every integer \(s\ge2\) there is \(C_{G,s}\), independent of
\(L\ge2\), such that, for every \(f\in\mathcal Y_{L,s-2}\),
\begin{equation}
 \label{c1:eq:Green-operator}
 \|G_Lf\|_{\mathcal X_{L,s}}
       \le C_{G,s}\|f\|_{\mathcal Y_{L,s-2}}.
\end{equation}
\end{theorem}
\begin{proof}
Since $G_L$ preserves Fourier modes and each term in \eqref{c1:eq:X}
and \eqref{c1:eq:Y} is an $\ell^2$-norm over the frequencies, we
estimate one mode at a time. Fix $n\in\mathbb Z$ and put
\[
 q=|n|,\qquad u_n=G_{L,n}f_n,\qquad A_n=\|w_L^{-2}f_n\|_\infty.
\]
It suffices to bound each of the six terms in \eqref{c1:eq:X} for
$u_n(t)e^{in\theta}$ by $C m_n^{s-2}A_n$, with $C$ independent of
$n$ and $L$.

Suppose first that $q\ge1$. Each angular derivative contributes a
factor $q$ in absolute value. Since $q\le m_n\le2q$ and $w_L<2$,
it suffices to prove
\[
 q^2|u_n(t)|+q|u_n'(t)|+|u_n''(t)|\le C A_n w_L(t).
\]
By \eqref{c1:eq:Green-kernel},
\[
 K_{q,L}(t,r)=\frac{e^{-q|t-r|}}{2q}
 \frac{(1-e^{-2q\min(t,r)})(1-e^{-2q(L-\max(t,r))})}{1-e^{-2qL}}.
\]
A direct computation gives, for $t\ne r$,
\[
 |K_{q,L}(t,r)|\le Cq^{-1}e^{-q|t-r|},\qquad
 |\partial_tK_{q,L}(t,r)|\le Ce^{-q|t-r|}.
\]

Since $|f_n(r)|\le A_n w_L(r)^2$, we need the estimate
\begin{equation}
 \label{c1:eq:weight-integral}
 \int_0^Le^{-q|t-r|}w_L(r)^2\,dr
       \le \frac{12}{q}w_L(t).
\end{equation}
By \eqref{c1:eq:weight-bounds}, we can bound $w_L(r)^2$ by
$3(L^{-2}+e^{-2r}+e^{-2(L-r)})$. The integral of $L^{-2}$ against
$e^{-q|t-r|}$ is at most $2L^{-2}/q$. For $e^{-2r}$ use
\[
 e^{-q|t-r|}e^{-2r}\le e^{-t}e^{-(q-1)|t-r|}e^{-r}.
\]
The integral on the right is at most $e^{-t}$ for $q=1$ and
$2e^{-t}/(q-1)\le4e^{-t}/q$ for $q\ge2$. The same estimate for the
term $e^{-2(L-r)}$ follows by replacing $t$ and $r$ with $L-t$ and
$L-r$, respectively.

Applying the kernel bounds and \eqref{c1:eq:weight-integral} in
\eqref{c1:eq:G-modes} gives
\[
 q^2|u_n(t)|+q|u_n'(t)|\le C A_n w_L(t).
\]
The bound for $u_n''$ follows from $u_n''=q^2u_n+f_n$ and
$w_L^2\le2w_L$.

For $n=0$ all angular derivatives vanish, so we need to prove
\[
 \|u_0\|_\infty+\|w_L^{-1}u_0'\|_\infty
       +\|w_L^{-1}u_0''\|_\infty\le C A_0.
\]
Since $K_{0,L}(t,r)\le\min(r,L-r)$,
\[
 |u_0(t)|\le A_0\int_0^L\min(r,L-r)w_L(r)^2\,dr
 \le 3A_0\left(\frac14+2\int_0^\infty r e^{-2r}\,dr\right).
\]
For the first derivative, $|\partial_tK_{0,L}|$ equals $r/L$ for $r<t$ and
$(L-r)/L$ for $r>t$. Thus
\[
 \int_0^L|\partial_tK_{0,L}(t,r)|e^{-2r}\,dr
 \le\int_0^t(r/L)e^{-2r}\,dr+\int_t^Le^{-2r}\,dr
 \le C(L^{-1}+e^{-2t}).
\]
Reflection gives the corresponding bound at the other end, and
the integral against $L^{-2}$ is at most $L^{-1}$. Hence
$|u_0'(t)|\le C A_0 w_L(t)$. Finally,
$|u_0''(t)|=|f_0(t)|\le A_0 w_L(t)^2\le 2A_0 w_L(t)$.

Summing each of the six estimates in $\ell^2$ over $n$
proves \eqref{c1:eq:Green-operator}.
\end{proof}

For \((a,b)\in X_s\), let \(H_L(a,b)\) denote the harmonic
extension, namely the solution of
\[
 \Delta_Lu=0,\qquad u(0,\cdot)=a,\quad u(L,\cdot)=b.
\]
Its Fourier components are
\begin{equation}
 \label{c1:eq:extension-modes}
 \begin{aligned}
 (H_L(a,b))_n(t)
 &=\frac{\sinh(|n|(L-t))}{\sinh(|n|L)}a_n
   +\frac{\sinh(|n|t)}{\sinh(|n|L)}b_n,\quad n\ne0,\\
 (H_L(a,b))_0(t)&=(1-t/L)a_0+(t/L)b_0.
 \end{aligned}
\end{equation}

\begin{theorem}[Uniform harmonic extension estimate]
\label{c1:thm:extension}
For every integer \(s\ge2\), there is \(C_{H,s}\), independent of
\(L\ge2\), such that, for every \((a,b)\in X_s\),
\begin{equation}
 \label{c1:eq:H-operator}
 \|H_L(a,b)\|_{\mathcal X_{L,s}}
       \le C_{H,s}\bigl(\|a\|_{H^s}+\|b\|_{H^s}\bigr).
\end{equation}
\end{theorem}
\begin{proof}
As in the proof of Theorem~\ref{c1:thm:green}, we estimate one Fourier
mode at a time. Write \(u=H_L(a,b)\). For \(q=|n|\ge1\), a direct
computation from \eqref{c1:eq:extension-modes} gives
\[
 |\partial_t^j u_n(t)|\le Cq^j\bigl(e^{-qt}|a_n|
                  +e^{-q(L-t)}|b_n|\bigr),\qquad j=0,1,2.
\]
Here \(C\) is independent of \(q\) and \(L\) since
\(1-e^{-2qL}\ge1-e^{-4}\).

For the value of \(u_n\) we bound both exponentials by \(1\).
For \(\partial_t^j\partial_\theta^k u\) with \(1\le j+k\le2\), we
bound them by \(w_L(t)\) to cancel the weight in \eqref{c1:eq:X}.
The \(k\) angular derivatives contribute a factor \(q^k\) in absolute
value. Since \(m_n^{s-j-k}q^{j+k}\le m_n^s\), each of the six terms
in \eqref{c1:eq:X} for this mode is bounded by \(Cm_n^s(|a_n|+|b_n|)\).

For the zero mode,
\[
 u_0(t)=(1-t/L)a_0+(t/L)b_0,\qquad
 u_0'(t)=\frac{b_0-a_0}{L},\qquad u_0''(t)=0.
\]
The same bound follows from \(w_L(t)\ge L^{-1}\).
Summing in \(\ell^2\) over \(n\) proves \eqref{c1:eq:H-operator}.
\end{proof}

The trace estimate \eqref{c1:eq:trace-bounds} and
\eqref{c1:eq:H-operator} show that
\(T_L^1H_L:X_s\to Y_s\) is uniformly bounded.
We conclude this subsection by deriving the formula for the linear
Dirichlet-to-Neumann map used in Section~\ref{c1:subsec:representative-algebra}.
Taking the outward normal derivatives in \eqref{c1:eq:extension-modes},
we obtain
\begin{equation}
 \label{c1:eq:DtN-matrices}
 (T_L^1H_L(a,b))_n=
 \begin{cases}
 q\begin{pmatrix}\coth(qL)&-1/\sinh(qL)\\
                  -1/\sinh(qL)&\coth(qL)\end{pmatrix}
                  \binom{a_n}{b_n},&q=|n|\ge1,\\[3mm]
 L^{-1}\begin{pmatrix}1&-1\\-1&1\end{pmatrix}
                  \binom{a_0}{b_0},&n=0.
 \end{cases}
\end{equation}
The zero mode couples the two ends at order \(L^{-1}\), whereas for
each nonzero Fourier mode \(n\), the off-diagonal entries are
\(O(|n|e^{-|n|L})\).

\section{Spatial integral representatives}
\label{c3r:sec:spatial}

For $x=t/L$, write $u(L,x,\theta)=u_L(Lx,\theta)$ and
$\mathcal D_x=L^{-1}\partial_x$, so that
$\mathcal D_xu(L,x,\theta)=(\partial_tu_L)(Lx,\theta)$.
We first describe a single term of a Fourier coefficient.

\subsection{Order regions, faces, and amplitudes}
\label{c3r:sec:order-regions}

We use the following notation from Appendix~\ref{app:ch:order-regions}.
An \emph{order region} in $d$ coordinates is
\[
 \Omega=\{y\in[0,1]^d:y_i\le y_j\text{ whenever }i\preceq j\},
\]
where $\preceq$ is a partial order. It has dimension $d$.
A nonempty face $F$ is obtained by imposing equality in some of
the defining inequalities, possibly none. Coordinates that agree
on $F$ form a block, either fixed at $0$ or $1$, or free.
Keeping one variable per free block identifies $F$ with an order
region $O_F$ via an affine map $\iota_F$
(Proposition~\ref{app:prop:face-coordinates}). Thus
\[
 \dim F=\dim O_F,\qquad v_F^-=\iota_F(\mathbf0),\qquad
 v_F^+=\iota_F(\mathbf1).
\]
We integrate on $F$ in these free coordinates and write
$\operatorname{vol}(F)=\operatorname{vol}(O_F)$. A point has volume one.

For a polynomial $H$ with values in a complex Banach space $E$, set
\[
 U_h=\{\zeta\in\C:\operatorname{dist}(\zeta,[0,1])<h\},\qquad
 \|H\|_h=\sup_{\zeta\in U_h^d}\|H(\zeta)\|_E .
\]
We take the supremum over the full product neighborhood, with
$0<\delta<1/8$ the fixed width for spatial representatives.
Write $\operatorname{ord}_F H$ for the least transverse degree in
the expansion of $H$ about the affine span of $F$, with
$\operatorname{ord}_F0=\infty$
(Proposition~\ref{app:prop:vanishing-coordinates}).

\begin{example}[An order region and its face coordinates]
\label{c3r:ex:order-region}
In $\Omega=\{(x,z_1,z_2)\in[0,1]^3:x\le z_1,\ x\le z_2\}$,
the edge $F=\{(a,a,1):0\le a\le1\}$ has one free block.
Its measure is $da$, its distinguished vertices are $(0,0,1)$
and $(1,1,1)$, and $(x-z_1)^2(1-z_2)$ has order three along it.
The coordinates $z_1,z_2$ are incomparable, so $z_1=z_2$ alone
cuts through the interior.
\end{example}

\subsection{The integral data and their complexity}

\begin{definition}[Spatial integral data]
\label{c3r:def:integral-data}
The data $\lambda=(r,p,\Omega,\Phi;q_1,\ldots,q_b)$ consist of
an integer power $p$, an order region $\Omega\subset[0,1]^{1+r}$
in the output coordinate $x$ and integration variables $z=(z_1,\ldots,z_r)$,
an affine phase $\Phi$ with integer coefficients (including its
constant term) and $\Phi\ge0$ on $\Omega$, and a list of positive
integers $q_h$. All data are independent of $L$. Put
\[
 D_\Omega(x)=\{z:(x,z)\in\Omega\},\qquad
 g_\lambda(L)=\prod_{h=1}^b(1-e^{-2q_hL})^{-1}.
\]
We allow $r=0$, repeated denominators and the empty list ($g_\lambda=1$).
\end{definition}

\begin{example}[Constant and coordinate phases]
\label{c3r:ex:coordinate-phases}
The phases $k$, $kx$ and $k(1-x)$ are allowed for every
$k\in\N_0$. For instance, $x$ takes values $0,1$ at the binary
vertices and all intermediate values in the interior.
\end{example}

\begin{example}[Phases determined by the order region]
\label{c3r:ex:order-phases}
In Example~\ref{c3r:ex:order-region}, $z_1+z_2-2x$ is nonnegative
as the sum of the two differences $z_i-x$, but $z_1-z_2$ changes sign.
\end{example}

\begin{definition}[Spatial integral representatives]
\label{c3r:def:spatial-representatives}
Given spatial integral data $\lambda$ and an $E$-valued
polynomial amplitude $H$, we call the pair
$(\lambda,H)$ a \emph{spatial integral representative}, or simply
a \emph{spatial representative}. Its \emph{evaluation} is the function
\begin{equation}\label{c3r:eq:spatial-symbol}
 (\mathcal I_\lambda H)(L,x)
 =L^p g_\lambda(L)
      \int_{D_\Omega(x)}e^{-L\Phi(x,z)}H(x,z)\,dz .
\end{equation}
The \emph{complexity} of this representative is
\[
 c(\lambda):=1+r+b+|p|.
\]
\end{definition}
The integral uses $r$-dimensional Lebesgue measure. It is zero on
a lower-dimensional fiber and equals the integrand for $r=0$.
For example, $D_\Omega(x)=[x,1]^2$ in
Example~\ref{c3r:ex:order-region}, so the integral vanishes at $x=1$.

For fixed $L$, the function $x\mapsto(\mathcal I_\lambda H)(L,x)$
is continuous, as required for the application of the Green operator
in Lemma~\ref{c3r:lem:green-faces}. To see this, write the integral
in \eqref{c3r:eq:spatial-symbol} over $[0,1]^r$ by inserting the
characteristic function $\boldsymbol1_{D_\Omega(x)}(z)$. Fix
$x_0\in[0,1]$. If $z_i\ne x_0$ for every $i$, then for $x$ sufficiently
close to $x_0$ all comparisons between $x$ and the $z_i$ remain
unchanged. Thus the characteristic functions converge pointwise as
$x\to x_0$ except possibly on the hyperplanes $z_i=x_0$.
Since $\Phi\ge0$ on $\Omega$, the integrand is bounded in norm by
$\|H\|_\delta$. Continuity follows by dominated convergence.

For each endpoint $\eta\in\{0,1\}$, consider the function
$L\mapsto(\mathcal I_\lambda H)(L,\eta)$. Under the face condition
introduced below, we construct in Section~\ref{c3n:sec:measures}
a representative of this function in the sense of Chapter~\ref{ch:laplace}.
Proposition~\ref{c3r:prop:conversion} bounds its norm in terms of
$c(\lambda)$ and $\|H\|_\delta$, independently of the phase
coefficients, the $q_h$ and the degree of $H$.

\subsection{The face condition}

Fix an endpoint $x=\eta$ with a full-dimensional fiber. Write
$\nu=\min_{z\in D_\Omega(\eta)}\Phi(\eta,z)$. This is an integer
by Proposition~\ref{app:prop:vertices}. Pushing the integral
forward by $\Phi(\eta,\cdot)$ gives a measure supported in
$[\nu,\infty)$. For $p\ge0$ we could put it directly in degree
$p$ if $p\le2\nu$, by the charge condition
\eqref{c2:decorated-space}. When $p>2\nu$, we need a direction
along which integration by parts lowers $p$ by one. A constant
phase admits no such direction. The face condition below rules
out this case for a nonzero amplitude and supplies the two phase
values used to construct a direction in
Lemma~\ref{c3n:lem:step2-normalization}.

Each integration by parts produces a term involving a derivative of
$H$ and a boundary term for each \emph{facet} (a face of codimension
one). This explains the appearance of both
$\operatorname{ord}_F H$ and $\operatorname{codim}_\Omega F$ in
the condition.

\begin{definition}[Endpoint indicator]
\label{c3r:def:endpoint-indicator}
For a nonempty face $F$ of an order region $\Omega$ in the
coordinates $(x,z)$, its \emph{endpoint indicator} is
\[
 \epsilon_F=
 \begin{cases}
  1,&F\subset\{x=0\}\ \text{or}\ F\subset\{x=1\},\\
  0,&\text{otherwise}.
 \end{cases}
\]
Thus $\epsilon_F=1$ precisely when the block containing $x$ is
fixed.
\end{definition}

\begin{example}[An edge and its endpoint]
\label{c3r:ex:endpoint-indicator}
For the edge $F=\{(a,a,1):0\le a\le1\}$ in
Example~\ref{c3r:ex:order-region}, the coordinate $x=a$ varies, so
$\epsilon_F=0$, even though $x=z_1$ everywhere on $F$.
For the vertex $P=\{(0,0,1)\}$, we have $\epsilon_P=1$.
\end{example}

\begin{definition}[Face condition]
\label{c3r:def:face-condition}
Let $(\lambda,H)$ be a spatial integral representative and let
$\kappa\in\mathbb N_0$. We say that $(\lambda,H)$
\emph{satisfies the face condition with index $\kappa$} if,
for every nonempty face $F$ of $\Omega$,
\begin{equation}\label{c3r:eq:all-face}
 p+\kappa(1-\epsilon_F)
 \le \operatorname{codim}_\Omega F-\epsilon_F
       +\operatorname{ord}_F H
       +\Phi(v_F^-)+\Phi(v_F^+).
\end{equation}
\end{definition}
For fixed $\lambda$ and $\kappa$, the polynomial amplitudes $H$
satisfying \eqref{c3r:eq:all-face} form a vector space. Indeed, on
each face $F$ the inequality prescribes a lower bound on
$\operatorname{ord}_F H$. This requires all terms of lower transverse
degree in the Taylor expansion of $H$ about the affine span of $F$
to vanish.

When $x$ is fixed on $F$, the inequality is independent of $\kappa$.
When $x$ is free on $F$, increasing $\kappa$ by one lowers the
upper bound on $p$ by one.

Write $y=(x,z_1,\ldots,z_r)$. Recall that a nonempty face of $\Omega$
is obtained by imposing equality in some of the defining inequalities
\[
 0\le y_i\le1,\qquad y_i\le y_j\quad(i\preceq j).
\]
We call a face a \emph{coordinate face} if it can be obtained by
imposing only equations of the form $y_i=0$ or $y_i=1$. This includes
$\Omega$ itself, obtained by imposing no equations. For a coordinate
face $F$, let $N_F$ be the number of integration variables $z_i$ fixed
on $F$, including those forced to an endpoint by the order relations.

\begin{lemma}[Reduction to coordinate faces]
\label{c3r:lem:coordinate-faces}
A spatial integral representative $(\lambda,H)$ satisfies the face
condition with index $\kappa$ if and only if
\begin{equation}\label{c3r:eq:coordinate-test}
 p+\kappa(1-\epsilon_F)
 \le N_F+\operatorname{ord}_F H+\Phi(v_F^-)+\Phi(v_F^+)
\end{equation}
for every coordinate face $F$ of $\Omega$.
\end{lemma}
\begin{proof}
On a coordinate face $F$, the free coordinates range over the order
region of the induced partial order. This region has full dimension
in those coordinates, so the codimension of $F$ counts exactly the
fixed coordinates. Thus
\[
 \operatorname{codim}_\Omega F=N_F+\epsilon_F,
\]
and \eqref{c3r:eq:all-face} reduces to \eqref{c3r:eq:coordinate-test}
on $F$. This proves necessity.

Conversely, suppose \eqref{c3r:eq:coordinate-test} holds on every
coordinate face. Given any nonempty face $F$, form the coordinate
face $F'$ by retaining only the equations $y_i=0$ or $y_i=1$ that
hold on $F$. Then $F\subseteq F'$, so every coordinate free on $F$
remains free on $F'$. Since the fixed coordinates and their values
are the same on both faces, we have
\[
 v_{F'}^\pm=v_F^\pm,\qquad \epsilon_{F'}=\epsilon_F.
\]
Moreover, $\operatorname{codim}_\Omega F'\le\operatorname{codim}_\Omega F$,
and applying Proposition~\ref{app:prop:vanishing-rules} to the identity
map sending $F$ into $F'$ gives
$\operatorname{ord}_{F'}H\le\operatorname{ord}_F H$.
Thus in passing from $F'$ to $F$ the left side of
\eqref{c3r:eq:all-face} stays the same and the right side can only
increase. Since \eqref{c3r:eq:all-face} holds on $F'$, it holds on $F$.
\end{proof}

\begin{example}[Checking the face condition]
\label{c3r:ex:face-condition}
Take $\Omega=[0,1]^2$, $\Phi=2z$, $H=z$ and $p=1$.
For $\kappa=1$ the left side is at most two. If $z$ is free,
the phase sum is two. For $z=1$ it is four. For $z=0$ the phase
sum vanishes, but $N_F=\operatorname{ord}_F H=1$.
Replacing $H$ by $1$ would fail the test on the edge $z=0$.

Both integrals are independent of $x$, with values
\[
 L\int_0^1 e^{-2Lz}z\,dz=\frac{1-(1+2L)e^{-2L}}{4L},
 \qquad
 L\int_0^1 e^{-2Lz}\,dz=\frac{1-e^{-2L}}2 .
\]
At $t=L/2$ the weight $w_L$ is $O(L^{-1})$. Thus if the second
expression is used as a derivative coefficient, its weighted norm
$\|w_L^{-1}(1-e^{-2L})/2\|_\infty$ grows at least linearly in $L$.
The first expression has bounded weighted norm since $w_L\ge L^{-1}$.
\end{example}

\subsection{Products}

Fix $j\ge1$. Let $B:E_1\times\cdots\times E_j\to E$ be a bounded
multilinear map between complex Banach spaces.
For $i=1,\ldots,j$, let $(\lambda_i,H_i)$ be an $E_i$-valued spatial
integral representative. Write $\lambda_i=(r_i,p_i,\Omega_i,\Phi_i;\mathbf q_i)$,
where $\mathbf q_i$ is the list of denominator parameters.

To form the product with respect to $B$, we keep the same output
variable $x$ for all factors and give each factor its own integration
variables $z^{(i)}\in[0,1]^{r_i}$. Write
\[
 z=(z^{(1)},\ldots,z^{(j)}),\qquad \pi_i(x,z)=(x,z^{(i)}).
\]
Let $\mathbf q$ be the concatenation of $\mathbf q_1,\ldots,\mathbf q_j$
in this order. Define the product data
$\lambda=\lambda_1\odot\cdots\odot\lambda_j=(r,p,\Omega,\Phi;\mathbf q)$
and the corresponding amplitude $H$ by
\begin{equation}\label{c3r:eq:product-data}
 \begin{gathered}
 r=\sum_i r_i,\qquad p=\sum_i p_i,\qquad
 \Omega=\bigcap_i\pi_i^{-1}(\Omega_i),\qquad
 \Phi=\sum_i\Phi_i\circ\pi_i,\\
 H=B(H_1\circ\pi_1,\ldots,H_j\circ\pi_j).
 \end{gathered}
\end{equation}

\begin{lemma}[Products of spatial representatives]
\label{c3r:lem:product-faces}
Suppose that each $(\lambda_i,H_i)$ satisfies the face condition
with index $\kappa_i$. Then the product $(\lambda,H)$ defined above
is a spatial integral representative satisfying the face condition
with index $\kappa=\sum_{i=1}^j\kappa_i$. Moreover,
\[
 \mathcal I_\lambda H
 =B(\mathcal I_{\lambda_1}H_1,\ldots,\mathcal I_{\lambda_j}H_j),
\]
and
\[
 \|H\|_\delta\le\|B\|\prod_i\|H_i\|_\delta,\qquad
 c(\lambda)\le\sum_i c(\lambda_i)-(j-1).
\]
\end{lemma}

\begin{proof}
The orders share only $x$, so their union generates a partial
order. Indeed, a cycle through two factors would have to leave
and return to $x$ within a single factor. At each $x$ the fiber is
the product of the input fibers, giving the identity by Fubini.
The bounds follow from the product neighborhood and
$|\sum_i p_i|\le\sum_i|p_i|$.

By Lemma~\ref{c3r:lem:coordinate-faces}, it suffices to verify
\eqref{c3r:eq:coordinate-test} on each coordinate face $F$ of $\Omega$.
For each $i$, let $F_i$ be the coordinate face of $\Omega_i$ obtained
by imposing all endpoint equalities among the coordinates $(x,z^{(i)})$
that hold on $F$. In particular
$\pi_i(F)\subset F_i$. No further coordinate can be forced to an
endpoint in $F_i$, since $\pi_i(v_F^-),\pi_i(v_F^+)$ already realize
both endpoint values for each coordinate free on $F$ in this factor.
Hence $\pi_i(v_F^\pm)=v_{F_i}^\pm$,
$\epsilon_{F_i}=\epsilon_F$ and $N_F=\sum_i N_{F_i}$.
The phase sums add, and
Proposition~\ref{app:prop:vanishing-rules} gives
$\operatorname{ord}_F H\ge\sum_i\operatorname{ord}_{F_i}H_i$.
Adding \eqref{c3r:eq:coordinate-test} over the factors proves the claim.
\end{proof}

\section{Banach spaces and coefficient operations}
\label{c3r:sec:banach}

We now sum the spatial representatives over the Fourier modes.
All operations will be defined first on finite sums. A bound in
the appropriate norm then extends the operation by continuity.

\subsection{Formal representative spaces}

\begin{definition}[Spatial representative spaces]
\label{c3r:def:spatial-spaces}
Let $E$ be a complex Banach space and
$\kappa=(\kappa_n)_{n\in\mathbb Z}$ a sequence of nonnegative
integers. Write $\mathscr S_\kappa^{\mathrm{fin}}(E)$ for the
space of arrays $\mathbf a=(H_{n,\lambda})$ with finite support
in $(n,\lambda)$, where each pair $(\lambda,H_{n,\lambda})$
is a spatial integral representative with $E$-valued amplitude,
as in Definition~\ref{c3r:def:spatial-representatives}, and satisfies
the face condition \eqref{c3r:eq:all-face} with index $\kappa_n$.
The set of possible data $\lambda$ is countable.

For $\sigma\ge0$ and $K\ge2$, define
\begin{equation}\label{c3r:eq:symbol-norm}
 \begin{split}
 a_{n,c}(\mathbf a)
   &=\sum_{\lambda:\,c(\lambda)=c}\|H_{n,\lambda}\|_\delta,
   \qquad a_c(\mathbf a)=(a_{n,c}(\mathbf a))_{n\in\mathbb Z},\\
 \|\mathbf a\|_{\kappa,\sigma,K}
   &=\sum_{c\ge1}K^c\|a_c(\mathbf a)\|_{\ell^2_\sigma}
     =\sum_{c\ge1}K^c
       \left(\sum_{n\in\mathbb Z}m_n^{2\sigma}
                                a_{n,c}(\mathbf a)^2\right)^{1/2}.
 \end{split}
\end{equation}
The completion of $\mathscr S_\kappa^{\mathrm{fin}}(E)$ in this
norm is denoted by $\mathscr S_{\kappa,\sigma,K}(E)$.
The fixed width $\delta$ is suppressed in the notation.
For $k=0,1,2$, the notation $\kappa=k$ means
$\kappa_n=k$ for every Fourier mode $n\in\mathbb Z$.
When the coefficient space is omitted, it is $\mathbb C^m$.
\end{definition}

For finite arrays we set
\begin{equation}\label{c3r:eq:finite-evaluation}
 (\mathcal I\mathbf a)(L,x,\theta)
   =\sum_{n,\lambda} e^{\mathrm i n\theta}
                  (\mathcal I_\lambda H_{n,\lambda})(L,x).
\end{equation}
The evaluation map $\mathcal I$ is unbounded with respect to the
cylinder norm, even on the zero Fourier mode. Fix an integer $s\ge2$
and $K\ge2$, and put $v_L(t,\theta)=(\mathcal I\mathbf a)(L,t/L,\theta)$.
There is no constant $C$ such that
\[
 \sup_{L\ge2}\|v_L\|_{\mathcal X_{L,s}}
 \le C\|\mathbf a\|_{0,s,K}
\]
for every $\mathbf a\in\mathscr S_0^{\mathrm{fin}}(\C)$.

Indeed, for $M\in\N$ take a single term in mode zero with
$r=p=b=0$, $\Omega=[0,1]$, $\Phi(x)=Mx$ and $H=1$.
Then $v_L(t,\theta)=e^{-Mt}$. The complexity $c(\lambda)=1$ is
independent of the phase coefficient $M$. Each $t$-derivative
introduces a factor $-M$. Hence
\[
 \|\mathbf a\|_{0,s,K}=K,\qquad
 \|v_L\|_{\mathcal X_{L,s}}
 \ge \frac{|\partial_t^2v_L(0,\theta)|}{w_L(0)}
 \ge \frac{M^2}{2}.
\]
We therefore include the cylinder norm explicitly in the definition
of the solution space below.

\subsection{Compatible solution and source spaces}

\begin{definition}[Compatible solution and source spaces]
\label{c3r:def:compatible-spaces}
Fix an integer $s\ge2$ and $K\ge2$. Let $\mathcal P_s,\mathcal Q_s$
be the spaces of families with finite norms
\[
 \|v\|_{\mathcal P_s}=\sup_{L\ge2}\|v_L\|_{\mathcal X_{L,s}},
 \qquad
 \|f\|_{\mathcal Q_s}=\sup_{L\ge2}\|f_L\|_{\mathcal Y_{L,s-2}}.
\]
Set $d=(d_n)_n$ with $d_n=\boldsymbol1_{\{n\ne0\}}$.
Use the following products with their sum norms.
\[
 \begin{array}{c|c|c}
  &\text{data}&\text{ambient space}\\ \hline
  \text{solution}&(v,\mathbf a,\mathbf b)&
      \mathcal P_s\times\mathscr S_{d,s,K}\times\mathscr S_{1,s-1,K}\\
  \text{source}&(f,\mathbf c)&
      \mathcal Q_s\times\mathscr S_{2,s-1,K}
 \end{array}
\]
The finite compatible spaces $\mathscr U_s^{\mathrm{fin}}$ and
$\mathscr F_s^{\mathrm{fin}}$ consist of the respective rows with
finitely supported polynomial arrays satisfying, for every $L\ge2$,
\begin{equation}\label{c3r:eq:compatibility}
 \begin{aligned}
 v_L(Lx,\theta)&=(\mathcal I\mathbf a)(L,x,\theta),&
 (\partial_t v_L)(Lx,\theta)&=(\mathcal I\mathbf b)(L,x,\theta),\\
 f_L(Lx,\theta)&=(\mathcal I\mathbf c)(L,x,\theta).
 \end{aligned}
\end{equation}
Define $\mathscr U_s$ and $\mathscr F_s$ as their closures in
the indicated products. Thus the graph norm on solutions is
$\|v\|_{\mathcal P_s}+\|\mathbf a\|_{d,s,K}+\|\mathbf b\|_{1,s-1,K}$,
and the source norm is
$\|f\|_{\mathcal Q_s}+\|\mathbf c\|_{2,s-1,K}$.
We define the evaluation maps
$\operatorname{ev}_{\mathscr U}\colon\mathscr U_s\to\mathcal P_s$ and
$\operatorname{ev}_{\mathscr F}\colon\mathscr F_s\to\mathcal Q_s$ by
\begin{equation}\label{c3r:eq:completed-evaluation}
 \operatorname{ev}_{\mathscr U}(v,\mathbf a,\mathbf b):=v,\qquad
 \operatorname{ev}_{\mathscr F}(f,\mathbf c):=f.
\end{equation}
Write $\mathscr U_{s,0}$ for the subspace on which $v_L$ has
zero boundary values for every $L$.
\end{definition}

Since $\mathscr U_s$ and $\mathscr F_s$ are closed subspaces of
Banach spaces, they are Banach spaces. The subspace $\mathscr U_{s,0}$
is closed by \eqref{c3r:eq:cylinder-regularity}. The evaluation maps
\eqref{c3r:eq:completed-evaluation} have norm at most one by definition
of the sum norms.

\subsection{Coefficient operations}

\begin{definition}[Multilinear coefficient operation]
\label{c3r:def:coefficient-operation}
Let $B:E_1\times\cdots\times E_j\to E$ be bounded and multilinear,
and let $\mathbf a_i=(H^{(i)}_{n,\lambda})$ be finite arrays.
Using the product data in \eqref{c3r:eq:product-data}, we define
a finite array $B[\mathbf a_1,\ldots,\mathbf a_j]$ by
\[
 \bigl(B[\mathbf a_1,\ldots,\mathbf a_j]\bigr)_{n,\lambda}
 :=\sum_{\substack{\sum_i n_i=n\\
             \lambda_1\odot\cdots\odot\lambda_j=\lambda}}
 B\bigl(H^{(1)}_{n_1,\lambda_1}\circ\pi_1,\ldots,
        H^{(j)}_{n_j,\lambda_j}\circ\pi_j\bigr).
\]
By Lemma~\ref{c3r:lem:product-faces}, its evaluation satisfies
\[
 \mathcal I\bigl(B[\mathbf a_1,\ldots,\mathbf a_j]\bigr)
 =B(\mathcal I\mathbf a_1,\ldots,\mathcal I\mathbf a_j).
\]
\end{definition}

\begin{definition}[Angular derivative array]
\label{c3r:def:angular-derivative}
Set $(\mathbf a_\theta)_{n,\lambda}=\mathrm i n H_{n,\lambda}$
on finite arrays. Then
$\mathcal I\mathbf a_\theta=\partial_\theta(\mathcal I\mathbf a)$.
\end{definition}

\begin{proposition}[Multilinear operations and angular differentiation]
\label{c3r:prop:coefficient-operations}
Let $\sigma>1/2$, $K\ge2$, and let
$B:E_1\times\cdots\times E_j\to E$ be bounded and multilinear.
Suppose the index sequences satisfy
\[
 \kappa_n\le\sum_{i=1}^j\kappa^{(i)}_{n_i}
 \qquad\text{whenever }n_1+\cdots+n_j=n.
\]
The coefficient operation extends to the completed spaces and obeys
\[
 \|B[\mathbf a_1,\ldots,\mathbf a_j]\|_{\kappa,\sigma,K}
 \le C_\sigma^{j-1}\|B\|
       \prod_{i=1}^j\|\mathbf a_i\|_{\kappa^{(i)},\sigma,K}.
\]
For $s\ge2$, angular differentiation extends to a bounded linear map
\[
 \mathscr S_{d,s,K}(E)\longrightarrow\mathscr S_{1,s-1,K}(E),
 \qquad \|\mathbf a_\theta\|_{1,s-1,K}
                          \le\|\mathbf a\|_{d,s,K}.
\]
\end{proposition}

\begin{proof}
By density, it suffices to prove both estimates for finite arrays.
Lemma~\ref{c3r:lem:product-faces}
and the hypothesis on the indices give the required face condition
term by term and hence for the sum. For $j=1$ the norm estimate
is immediate.

Suppose $j\ge2$. Write $\mathbf a_i=\sum_{c_i\ge1}\mathbf a_i^{(c_i)}$,
where $\mathbf a_i^{(c_i)}$ retains only the entries of complexity
$c_i$. Fix $c_1,\ldots,c_j$ and set
\[
 \mathbf h_{c_1,\ldots,c_j}
 :=B[\mathbf a_1^{(c_1)},\ldots,\mathbf a_j^{(c_j)}].
\]
By Lemma~\ref{c3r:lem:product-faces}, every entry of this array has
complexity at most $M=\sum_i c_i-(j-1)$. For each output complexity
$1\le c\le M$, we have the entrywise bound
\[
 a_c(\mathbf h_{c_1,\ldots,c_j})
 \le\|B\|\,a_{c_1}(\mathbf a_1)*\cdots*a_{c_j}(\mathbf a_j).
\]
Indeed, for each frequency $n$, we apply the triangle inequality
and the amplitude bound of Lemma~\ref{c3r:lem:product-faces}.
Dropping the restriction $c(\lambda_1\odot\cdots\odot\lambda_j)=c$
then gives the convolution on the right, since we still sum over
$n_1+\cdots+n_j=n$ with $c(\lambda_i)=c_i$ for each $i$.

Take the $\ell^2_\sigma$ norm and apply
\eqref{c3r:eq:sequence-product} $j-1$ times. Since $K\ge2$ and
$j\ge2$, we have $\sum_{c=1}^M K^c\le2K^M\le\prod_i K^{c_i}$.
Thus summing over the output complexities with weights $K^c$ gives
\[
 \|\mathbf h_{c_1,\ldots,c_j}\|_{\kappa,\sigma,K}\le
 C_\sigma^{j-1}\|B\|\prod_i\left(K^{c_i}
                  \|a_{c_i}(\mathbf a_i)\|_{\ell^2_\sigma}\right).
\]
Finally, by multilinearity and the triangle inequality,
\[
 \|B[\mathbf a_1,\ldots,\mathbf a_j]\|_{\kappa,\sigma,K}
 \le \sum_{c_1,\ldots,c_j\ge1}
       \|\mathbf h_{c_1,\ldots,c_j}\|_{\kappa,\sigma,K}.
\]
Substituting the bound for each summand, we can sum independently
over the input complexities $c_i$. By \eqref{c3r:eq:symbol-norm},
the sum over $c_i$ gives the norm of $\mathbf a_i$.

Angular differentiation kills the zero mode. Every remaining
entry already has index $1$, and $|n|m_n^{s-1}\le m_n^s$ gives
the bound.
\end{proof}

\section{Harmonic extension and Green integration on representatives}
\label{c3r:sec:linear-representatives}

\begin{proposition}[Bounded linear operators on compatible spaces]
\label{c3r:prop:bounded-operations}
Fix $0<\delta<1/8$, $K\ge2$, and an integer $s\ge2$.
\begin{enumerate}[label=(\roman*),ref=\roman*]
\item\label{c3r:item:harmonic-lift}
There exists a bounded linear operator
\[
 \mathscr H:X_s\longrightarrow\mathscr U_s
\]
satisfying
\[
 \operatorname{ev}_{\mathscr U}(\mathscr H A)
       =(H_LA)_{L\ge2}\qquad(A\in X_s).
\]
\item\label{c3r:item:green-lift}
There exists a bounded linear operator
\[
 \mathscr G:\mathscr F_s\longrightarrow\mathscr U_{s,0}
\]
satisfying
\[
 \operatorname{ev}_{\mathscr U}(\mathscr G(f,\mathbf c))
       =(G_Lf_L)_{L\ge2}
       \qquad((f,\mathbf c)\in\mathscr F_s).
\]
\end{enumerate}
Here $H_L$ and $G_L$ are the operators of
Section~\ref{c1:sec:linear}.
\end{proposition}

We call these operators \emph{lifts}. In both cases the
cylinder estimate is already available. It remains to give
bounded arrays for the value and the $t$-derivative.

\subsection{Harmonic extension}
\label{c3r:sec:harmonic}

\begin{proof}[Proof of Proposition~\ref{c3r:prop:bounded-operations}\textup{(\ref{c3r:item:harmonic-lift})}]
By linearity and density, it suffices to construct the arrays one
Fourier mode at a time and obtain estimates that can be summed over
the frequencies. Write $u_L=H_LA$ for $A=(a,b)$, fix $n\in\mathbb Z$
and put $q=|n|$.

All representatives below have $r=0$, so $N_F=0$ for every face.
The only coordinate faces are $[0,1]$, with $\epsilon_F=0$, and
the two endpoints, with $\epsilon_F=1$. Dropping the nonnegative
term $\operatorname{ord}_F H$ from the right-hand side of
\eqref{c3r:eq:coordinate-test}, we see that it suffices to verify
\[
 p+\kappa\le\Phi(0)+\Phi(1),\qquad
 p\le 2\Phi(\eta)\quad(\eta=0,1).
\]

For $q\ge1$, expanding \eqref{c1:eq:extension-modes} gives
\begin{equation}\label{c3r:eq:harmonic-representatives}
 u_{L,n}(Lx)=P_q(x)a_n+P_q(1-x)b_n,\qquad
 P_q(x)=\frac{e^{-qLx}-e^{-qL(2-x)}}{1-e^{-2qL}}.
\end{equation}
Each of the four terms has $r=p=0$ and one denominator, so its
complexity is $1+r+b+|p|=1+0+1+0=2$.
Differentiating in $t$ multiplies each amplitude by
$-\partial_x\Phi=\pm q$. For both the solution and its derivative,
the face condition with index $\kappa=1$ follows from
\[
 1\le q\le\Phi(0)+\Phi(1),\qquad
 0\le 2\Phi(\eta)\quad(\eta=0,1).
\]

For $q=0$, we have
\[
 u_{L,0}(Lx)=(1-x)a_0+xb_0,\qquad
 (\partial_tu_{L,0})(Lx)=L^{-1}(b_0-a_0).
\]
Both representatives have zero phase and no denominator. Thus it
suffices to check
\[
 p+\kappa\le0,\qquad p\le0.
\]
These inequalities hold for $(p,\kappa)=(0,0)$ for the solution
and $(-1,1)$ for its derivative. Their complexities are $1$ and $2$,
respectively.

For finite Fourier data $A$, the preceding formulas define arrays
$\mathbf a_H$ and $\mathbf b_H$ representing $u_L$ and $\partial_tu_L$,
respectively. Both depend linearly on $A$.
For $q\ge1$, the four amplitudes in
\eqref{c3r:eq:harmonic-representatives} are $a_n,-a_n,b_n,-b_n$.
Hence
\[
 \begin{aligned}
 a_{n,2}(\mathbf a_H)&=2(|a_n|+|b_n|),\\
 a_{n,2}(\mathbf b_H)&=2q(|a_n|+|b_n|).
 \end{aligned}
\]
For $q=0$, the factor $L^{-1}$ in the derivative is recorded in
$p=-1$, so the amplitude is $b_0-a_0$. Thus
\[
 \begin{aligned}
 a_{0,1}(\mathbf a_H)&=\|(1-x)a_0+xb_0\|_\delta
                      \le C_\delta(|a_0|+|b_0|),\\
 a_{0,2}(\mathbf b_H)&=|b_0-a_0|\le |a_0|+|b_0|.
 \end{aligned}
\]
All other $a_{n,c}$ for these two arrays vanish.

Since $q\le m_n$, for each $c=1,2$ we have
\[
 \begin{aligned}
 m_n^s a_{n,c}(\mathbf a_H)
 &\le C_\delta m_n^s(|a_n|+|b_n|),\\
 m_n^{s-1}a_{n,c}(\mathbf b_H)
 &\le C_\delta m_n^s(|a_n|+|b_n|).
 \end{aligned}
\]
Taking the $\ell^2$ norm over $n$ and summing over $c=1,2$ with
weights $K^c$, we obtain from \eqref{c3r:eq:symbol-norm}
\[
 \|\mathbf a_H\|_{d,s,K}+\|\mathbf b_H\|_{1,s-1,K}
 \le C_\delta(K+K^2)\|A\|_{X_s}
 \le C_\delta' K^2\|A\|_{X_s}.
\]
Combining this with Theorem~\ref{c1:thm:extension}, we obtain
the compatible triple
\[
 \mathscr H A=((u_L)_{L\ge2},\mathbf a_H,\mathbf b_H),\qquad
 \|\mathscr H A\|_{\mathscr U_s}
       \le(C_{H,s}+C_\delta' K^2)\|A\|_{X_s}.
\]
Fourier truncation and continuity of evaluation give the result
for all $A\in X_s$.
\end{proof}

\subsection{Green integration}
\label{c3r:sec:green}

Setting $t=Lx$ and $r=Ly$ in \eqref{c1:eq:G-modes}, we obtain
\[
 (G_{L,n}h_L)(Lx)
 =-L\int_0^1 K_{|n|,L}(Lx,Ly)h_L(Ly)\,dy.
\]
In a spatial representative of $h_L(Ly)$, the output coordinate
is $y$. After Green integration, $y$ becomes an integration variable
and $x$ is the new output coordinate. Starting from a single spatial
representative of $h_L$, the following lemma constructs spatial
representatives for $G_{L,n}h_L$ and its first $t$-derivative,
verifies the required face conditions, and bounds the number of
terms, their complexities and their amplitude norms.

\begin{lemma}[Spatial representatives for Green integration]
\label{c3r:lem:green-faces}
Let $E$ be a complex Banach space and let $(\lambda,H)$ be a
spatial integral representative with $E$-valued polynomial amplitude
$H$. Suppose that $(\lambda,H)$ satisfies the face condition
\eqref{c3r:eq:all-face} with index $2$. For each $L\ge2$, define
$h_L\colon[0,L]\to E$ by
\[
 h_L(Ly)=(\mathcal I_\lambda H)(L,y),\qquad 0\le y\le1.
\]
Fix $n\in\mathbb Z$ and put $q=|n|$. For $a=0,1$, set
\[
 \kappa=\begin{cases}d_n,&a=0,\\1,&a=1.\end{cases}
\]
Then there exist spatial integral representatives
$(\widetilde\lambda_j,\widetilde H_j)$, $1\le j\le N$, with
$N\le8$, such that for every $L\ge2$ and $x\in[0,1]$,
\[
 (\partial_t^a G_{L,n}h_L)(Lx)
 =\sum_{j=1}^N
    (\mathcal I_{\widetilde\lambda_j}\widetilde H_j)(L,x).
\]
Each $(\widetilde\lambda_j,\widetilde H_j)$ satisfies the face
condition with index $\kappa$. The data $\widetilde\lambda_j$
depend only on $n,a,\lambda$, and the amplitudes $\widetilde H_j$
depend linearly on $H$. Moreover,
\[
 c(\widetilde\lambda_j)\le c(\lambda)+3,\qquad
 \|\widetilde H_j\|_\delta\le C_\delta m_n^{a-1}\|H\|_\delta .
\]
\end{lemma}

\begin{proof}
We first expand the Green kernel so that each term can be combined
with the given representative of $h_L$. This gives the new
representatives and the bounds on their complexities and amplitudes.
The main point is to verify the face condition when $y$ changes
from the output coordinate to an integration variable.

\medskip\noindent\emph{Step 1. Expansion of the Green kernel.}
For $a=0,1$, we have
\[
 (\partial_t^a G_{L,n}h_L)(Lx)
 =-\int_0^1\mathcal K_q^{(a)}(L;x,y)h_L(Ly)\,dy,\qquad
 \mathcal K_q^{(a)}(L;x,y):=L(\partial_t^a K_{q,L})(Lx,Ly).
\]
For $a=1$, we first split the integral in \eqref{c1:eq:G-modes}
at $r=t$ and differentiate in $t$. The two terms from the moving
endpoint cancel because $K_{q,L}$ is continuous across the diagonal.
We then set $t=Lx$ and $r=Ly$. For fixed $L,q$, dominated convergence
gives the same formula for the one-sided derivatives at $t=0,L$.

To identify the powers of $L$, phases and amplitudes contributed
by the kernel, we expand it separately on the two triangles
$y\le x$ and $x\le y$. We claim that on each triangle
\begin{equation}\label{c3n:eqn:step1-kernel-expansion}
 \mathcal K_q^{(a)}(L;x,y)
   =L^{2-\kappa}g_q(L)\sum_\gamma
                     e^{-L\psi_\gamma(x,y)}k_\gamma(x,y),
 \qquad
 g_q(L)=
 \begin{cases}(1-e^{-2qL})^{-1},&q\ge1,\\1,&q=0.\end{cases}
\end{equation}
We give the formulas on $y\le x$. On $x\le y$ we replace $(x,y)$
by $(1-x,1-y)$ and multiply by $(-1)^a$. The values on the
diagonal do not affect the integral.

For $q\ge1$, we have $\kappa=1$ for both derivative orders.
Writing the hyperbolic sines in \eqref{c1:eq:Green-kernel}
in terms of exponentials gives
\begin{equation}\label{c3r:eq:nonzero-kernel}
 \mathcal K_q^{(0)}
  =\frac{L g_q(L)}{2q}\,e^{-qL(x-y)}
            (1-e^{-2qLy})(1-e^{-2qL(1-x)}).
\end{equation}
Expanding the product gives four terms with phases and amplitudes
\[
 \psi_{ij}=q(x-y)+2qi y+2qj(1-x),\qquad
 k_{ij}=\frac{(-1)^{i+j}}{2q},\qquad i,j\in\{0,1\}.
\]
Each phase is integer-affine and nonnegative on this triangle.
For $a=1$, applying $L^{-1}\partial_x$ leaves the phases unchanged
and multiplies each amplitude by $-\partial_x\psi_{ij}=\pm q$.

For $q=0$, formula \eqref{c1:eq:Green-kernel} gives
\begin{equation}\label{c3r:eq:zero-kernel}
 \mathcal K_0^{(0)}=L^2y(1-x),\qquad
 \mathcal K_0^{(1)}=-Ly .
\end{equation}
Here $\kappa=0$ for $a=0$ and $\kappa=1$ for $a=1$, so each
expression has the factor $L^{2-\kappa}$ and phase zero.

Counting both triangles, we obtain eight terms for $q\ge1$ and
two for $q=0$. In either case the amplitudes satisfy
$\|k_\gamma\|_\delta\le C_\delta m_n^{a-1}$.

\medskip\noindent\emph{Step 2. Construction of the spatial representatives.}
We show that each term in \eqref{c3n:eqn:step1-kernel-expansion}
gives one spatial representative. Fix a triangle $T$ and a term
with phase $\psi$ and amplitude $k$. Write $T_x=\{y:(x,y)\in T\}$.
Substituting the formula \eqref{c3r:eq:spatial-symbol} for $h_L(Ly)$
into the integral in Step 1 gives the contribution
\[
 -L^{p+2-\kappa}g_\lambda(L)g_q(L)
 \int_{T_x}\int_{D_\Omega(y)}
 e^{-L(\Phi(y,z)+\psi(x,y))} k(x,y)H(y,z)\,dz\,dy.
\]
By Fubini this is $(\mathcal I_{\widetilde\lambda}\widetilde H)(L,x)$
with integration variables $(y,z)$ and data
\[
 \begin{aligned}
 \widetilde\Omega&=\{(x,y,z):(y,z)\in\Omega,\ (x,y)\in T\},\\
 \widetilde\Phi(x,y,z)&=\Phi(y,z)+\psi(x,y),\qquad
 \widetilde H(x,y,z)=-k(x,y)H(y,z),\\
 \widetilde p&=p+2-\kappa,\qquad
 g_{\widetilde\lambda}(L)=g_\lambda(L)g_q(L).
 \end{aligned}
\]
The orders defining $\Omega$ and $T$ share only $y$, so their
union generates a partial order as in Lemma~\ref{c3r:lem:product-faces}.
Thus $\widetilde\Omega$ is an order region. The data
$\widetilde\lambda$ depend only on $n,a,\lambda$, and
$\widetilde H$ depends linearly on $H$. Summing over the terms
on both triangles gives the asserted representation.

The new integration variable $y$ increases $r$ by one. For $q\ge1$
we append $q$ to the denominator list and increase $p$ by one.
For $q=0$ the list is unchanged and $p$ increases by at most two.
Since $|\widetilde p|\le |p|+2-\kappa$, in either case
$c(\widetilde\lambda)\le c(\lambda)+3$. The bound in Step 1 gives
\[
 \|\widetilde H\|_\delta\le\|k\|_\delta\|H\|_\delta
 \le C_\delta m_n^{a-1}\|H\|_\delta.
\]
It remains to verify the face condition.

\medskip\noindent\emph{Step 3. Verification of the face condition.}
By Lemma~\ref{c3r:lem:coordinate-faces}, it suffices to check
\eqref{c3r:eq:coordinate-test} on each coordinate face $F$ of
$\widetilde\Omega$. We compare this inequality with the one we
already know for the source representative on a face of $\Omega$.

Let $\epsilon_x$ be $1$ if $x$ is fixed on $F$ and $0$ otherwise,
and define $\epsilon_y$ in the same way. Let $F_0$ be the coordinate
face of $\Omega$ obtained by imposing all endpoint equalities among
$(y,z)$ that hold on $F$. The projection $\pi(x,y,z)=(y,z)$ sends
$F$ into $F_0$. Each coordinate among $(y,z)$ free on $F$ takes
both endpoint values at $\pi(v_F^-)$ and $\pi(v_F^+)$, so it is
also free on $F_0$. Hence $\pi(v_F^\pm)=v_{F_0}^\pm$.

The source representative satisfies the face condition with index
$2$. Since its output coordinate is $y$, this gives
\[
 p+2(1-\epsilon_y)
 \le N_{F_0}+\operatorname{ord}_{F_0}H
       +\Phi(v_{F_0}^-)+\Phi(v_{F_0}^+).
\]
For the new representative we need the face condition with index
$\kappa$ and output coordinate $x$, namely
\[
 \widetilde p+\kappa(1-\epsilon_x)
 \le N_F+\operatorname{ord}_F\widetilde H
       +\widetilde\Phi(v_F^-)+\widetilde\Phi(v_F^+).
\]
Since $\widetilde p=p+2-\kappa$, the new left-hand side is
$p+2-\kappa\epsilon_x$. Subtracting the original left-hand side
gives $2\epsilon_y-\kappa\epsilon_x$.
On the right, $y$ now counts as an integration variable, so
$N_F=N_{F_0}+\epsilon_y$. Moreover,
Proposition~\ref{app:prop:vanishing-rules} and the projection of the
distinguished vertices give
\[
 \operatorname{ord}_F\widetilde H
 \ge\operatorname{ord}_{F_0}H+\operatorname{ord}_F k,\qquad
 \widetilde\Phi(v_F^\pm)=\Phi(v_{F_0}^\pm)+\psi(v_F^\pm).
\]
After subtracting the contribution $\epsilon_y$ from $N_F$,
it suffices to check an inequality involving only the kernel
term $(\psi,k)$.
\begin{equation}\label{c3r:eq:green-face-comparison}
 \operatorname{ord}_F k+\psi(v_F^-)+\psi(v_F^+)
                  \ge\epsilon_y-\kappa\epsilon_x .
\end{equation}

\emph{Case 1. The coordinate $y$ is free.}
The right-hand side is $-\kappa\epsilon_x\le0$, and every term
on the left is nonnegative.

\emph{Case 2. The coordinate $y$ is fixed and $x$ is free.}
The right-hand side is $1$. On the triangle $y\le x$ we must have
$y=0$, since $y=1$ would force $x=1$. At $v_F^+$ we therefore have
$(x,y)=(1,0)$. For $q\ge1$, each phase in Step 1 satisfies
$\psi\ge q(x-y)$, so $\psi(v_F^+)\ge q\ge1$. For $q=0$, both
amplitudes in \eqref{c3r:eq:zero-kernel} contain the factor $y$,
so $\operatorname{ord}_F k\ge1$.

On the triangle $x\le y$, we have $y=1$ and $(x,y)=(0,1)$ at
$v_F^-$. By reflection, $\psi(v_F^-)\ge q$ for $q\ge1$, and
both amplitudes contain the factor $1-y$ for $q=0$.

\emph{Case 3. Both $x$ and $y$ are fixed.}
The right-hand side is $1-\kappa$, so only $\kappa=0$ requires
an argument. This occurs when $q=0$ and $a=0$. On $y\le x$ the
amplitude $y(1-x)$ vanishes at all three possible pairs
$(x,y)=(0,0),(1,0),(1,1)$. On $x\le y$ the reflected amplitude
$x(1-y)$ likewise vanishes at all three corners. Thus
$\operatorname{ord}_F k\ge1$ in both triangles, proving
\eqref{c3r:eq:green-face-comparison}.
\end{proof}

\begin{proof}[Proof of Proposition~\ref{c3r:prop:bounded-operations}\textup{(\ref{c3r:item:green-lift})}]
By density, it suffices to construct $\mathscr G$ on finite
compatible pairs and prove a bound independent of their support.
We first assemble the representatives from
Lemma~\ref{c3r:lem:green-faces} into two arrays and then sum
the estimates of the lemma in the norms of \eqref{c3r:eq:symbol-norm}.

\medskip\noindent\emph{Step 1. Construction on finite compatible pairs.}
Let $(f,\mathbf c)\in\mathscr F_s^{\mathrm{fin}}$ and write
$\mathbf c=(H_{n,\lambda})_{n,\lambda}$. By \eqref{c3r:eq:compatibility},
\[
 f_L(Ly,\theta)=\sum_{n,\lambda}e^{\mathrm i n\theta}
                   (\mathcal I_\lambda H_{n,\lambda})(L,y).
\]
The sum is finite, and each $(\lambda,H_{n,\lambda})$ satisfies
the face condition with index $2$. For $a=0,1$, apply
Lemma~\ref{c3r:lem:green-faces} to each such representative at
frequency $n$. Denote the resulting representatives by
\[
 \bigl(\widetilde\lambda_{n,\lambda,j}^{(a)},
       \widetilde H_{n,\lambda,j}^{(a)}\bigr),
 \qquad 1\le j\le N_{n,\lambda}^{(a)}\le8.
\]
We collect terms with the same Fourier frequency $n$ and the same
output data $\mu$. This defines the array $\mathbf h_a$ by
\[
 (\mathbf h_a)_{n,\mu}
 :=\sum_{\substack{\lambda,j\\
         \widetilde\lambda_{n,\lambda,j}^{(a)}=\mu}}
       \widetilde H_{n,\lambda,j}^{(a)}.
\]
For fixed $n$ and $\mu$ the face condition is linear in the amplitude.
It therefore holds for the sum with index $d_n$ when $a=0$ and
with index $1$ when $a=1$. The output data
are independent of the input amplitudes, and the new amplitudes
depend linearly on them. Hence $\mathbf h_a$ is linear in $\mathbf c$.

Since $G_L$ acts separately on each Fourier mode, summing the
evaluation identities of Lemma~\ref{c3r:lem:green-faces} gives
\[
 (\mathcal I\mathbf h_a)(L,x,\theta)
 =(\partial_t^a G_Lf_L)(Lx,\theta),\qquad a=0,1.
\]
Set $\mathbf a_G=\mathbf h_0$, $\mathbf b_G=\mathbf h_1$ and define
\[
 \mathscr G(f,\mathbf c)
 :=\bigl((G_Lf_L)_{L\ge2},\mathbf a_G,\mathbf b_G\bigr).
\]
The two identities give compatibility. By Theorem~\ref{c1:thm:green},
$(G_Lf_L)_{L\ge2}\in\mathcal P_s$, and each $G_Lf_L$ vanishes at
both ends of the cylinder. Thus $\mathscr G$ is linear and takes
values in $\mathscr U_{s,0}$.

\medskip\noindent\emph{Step 2. Estimate at fixed input complexity.}
To keep track of the change in complexity, write
$\mathbf c=\sum_{k\ge1}\mathbf c^{(k)}$, where $\mathbf c^{(k)}$
retains only the entries of complexity $k$. Fix $k$ and let
$\mathbf h_a^{(k)}$ be the array obtained in Step 1 from
$\mathbf c^{(k)}$.

Each entry at frequency $n$ contributes at most eight terms at
the same frequency, all of complexity at most $k+3$. For each
output complexity $\ell\le k+3$, the triangle inequality in the
sum defining $\mathbf h_a^{(k)}$ and the amplitude bound in
Lemma~\ref{c3r:lem:green-faces} give
\[
 a_{n,\ell}(\mathbf h_a^{(k)})
 \le \sum_{\lambda:\,c(\lambda)=k}
      \sum_{j=1}^{N_{n,\lambda}^{(a)}}
              \|\widetilde H_{n,\lambda,j}^{(a)}\|_\delta
 \le 8C_\delta m_n^{a-1}a_{n,k}(\mathbf c).
\]
In the first inequality we have dropped the restriction
$c(\widetilde\lambda_{n,\lambda,j}^{(a)})=\ell$.
For $\ell>k+3$ the left-hand side vanishes.

Multiplying by the output weight $m_n^{s-a}$ gives the same source
weight for both derivative orders, since $m_n^{s-a}m_n^{a-1}=m_n^{s-1}$.
Thus
\[
 m_n^{s-a}a_{n,\ell}(\mathbf h_a^{(k)})
 \le 8C_\delta m_n^{s-1}a_{n,k}(\mathbf c).
\]

\medskip\noindent\emph{Step 3. Summation over the complexities.}
For fixed $k$, take the $\ell^2$ norm over $n$ and then sum over
the output complexities $\ell$ with weights $K^\ell$. Since
$K\ge2$, we have $\sum_{\ell=1}^{k+3}K^\ell\le2K^{k+3}$, so
\[
 \sum_{\ell=1}^{k+3}K^\ell
       \|a_\ell(\mathbf h_a^{(k)})\|_{\ell^2_{s-a}}
 \le 16C_\delta K^{k+3}\|a_k(\mathbf c)\|_{\ell^2_{s-1}}.
\]
By linearity, $\mathbf h_a=\sum_{k\ge1}\mathbf h_a^{(k)}$.
We apply the triangle inequality and sum the bounds over the input
complexities $k$ for each derivative order $a=0,1$. Adding the two
estimates and absorbing the numerical constants into $C_\delta$ gives
\begin{equation}\label{c3r:eq:green-array-bound}
 \|\mathbf a_G\|_{d,s,K}+\|\mathbf b_G\|_{1,s-1,K}
 \le C_\delta\sum_{k\ge1}K^{k+3}
                \|a_k(\mathbf c)\|_{\ell^2_{s-1}}
 = C_\delta K^3\|\mathbf c\|_{2,s-1,K}.
\end{equation}

\medskip\noindent\emph{Step 4. Boundedness and extension.}
It remains to estimate the function component. By
Theorem~\ref{c1:thm:green},
\[
 \|(G_Lf_L)_{L\ge2}\|_{\mathcal P_s}
 \le C_{G,s}\|f\|_{\mathcal Q_s}.
\]
Combining this with \eqref{c3r:eq:green-array-bound} gives
\[
 \|\mathscr G(f,\mathbf c)\|_{\mathscr U_s}
 \le C_{G,s}\|f\|_{\mathcal Q_s}
      +C_\delta K^3\|\mathbf c\|_{2,s-1,K}
 \le (C_{G,s}+C_\delta K^3)\|(f,\mathbf c)\|_{\mathscr F_s}.
\]
Since $\mathscr U_{s,0}$ is closed, $\mathscr G$ extends uniquely
to a bounded linear map from $\mathscr F_s$ to $\mathscr U_{s,0}$.
Both sides of the evaluation identity are continuous in $(f,\mathbf c)$
by the boundedness of the evaluation maps \eqref{c3r:eq:completed-evaluation}
and the uniform Green estimate. The identity therefore holds on
all of $\mathscr F_s$.
\end{proof}

\section{From endpoint integrals to decorated measures}
\label{c3n:sec:measures}

For each $L\ge2$, the estimate \eqref{c1:eq:trace-bounds} gives a
bounded normal trace map $U=(v,\mathbf a,\mathbf b)\mapsto T_L^1v_L$
from $\mathscr U_s$ to $Y_s$. Our goal in this section and
Section~\ref{c3r:sec:trace} is to represent this family of operators
by a single decorated measure.

Recall that $\mathscr U_s$ depends on the Sobolev exponent $s$,
the width $\delta$ used to estimate the amplitudes, and the weight
$K^c$ assigned to complexity $c$ in \eqref{c3r:eq:symbol-norm}.
We suppress $\delta$ and $K$ in the notation. For the decorated
measures we use the parameters $a,\tau,R,\rho$ of
\eqref{c2:vector-decorated-space}.

\begin{theorem}[Operator-valued normal trace]
\label{c3r:thm:normal-trace}
Given an integer $s\ge2$ and $0<\delta<1/8$, there exist parameters
$a\in\N$, $\tau,R,\rho>0$ and constants $K_0\ge2$, $C>0$,
depending only on $s$ and $\delta$, such that for every $K\ge K_0$
there is a representative
\[
 \boldsymbol\Theta\in\mathfrak D^a_{\tau,R,\rho}
       (\mathcal L(\mathscr U_s;Y_s)),\qquad
 \|\boldsymbol\Theta\|\le C/K.
\]
For every $U=(v,\mathbf a,\mathbf b)\in\mathscr U_s$ and every
$L\ge\max\{2,L_0(a,\rho,R)\}$, this representative satisfies
\[
 (\operatorname{Ev}_L\boldsymbol\Theta)U
 =T_L^1v_L=(-\partial_t v_L(0,\cdot),\partial_t v_L(L,\cdot)).
\]
\end{theorem}

We shall prove the theorem with
\[
 a=2,\qquad \tau=\delta/8,\qquad R=\rho=1.
\]
To allow for an auxiliary choice of the action weight $R$, write
\[
 \mathfrak B_R(E)=\mathfrak D^2_{\tau,R,1}(E),\qquad
 \mathfrak B(E)=\mathfrak B_1(E),\qquad
 L_*=\max\{2,L_0(2,1,1)\}.
\]

Let $U=(v,\mathbf a,\mathbf b)\in\mathscr U_s^{\mathrm{fin}}$.
By \eqref{c3r:eq:compatibility}, the array $\mathbf b$ represents
$\partial_t v_L$. To compute $T_L^1v_L$, we restrict each term
of this array to $x=0$ and $x=1$. In this section we convert
each resulting integral into a decorated measure and bound its norm
in terms of the complexity of the original term. In
Section~\ref{c3r:sec:trace} we use these bounds to sum the
coefficients in operator norm and prove
Theorem~\ref{c3r:thm:normal-trace}.

Recall that the order region $\Omega$ is defined by a partial order
$\preceq$ on the coordinates $x,z_1,\ldots,z_r$. Each relation
$u\preceq v$ imposes the inequality $u\le v$.

We evaluate \eqref{c3r:eq:spatial-symbol} at $x=\eta\in\{0,1\}$.
For $\eta=0$, the integral vanishes unless $x$ is a minimal element
of the partial order. Indeed, any predecessor $z_i\prec x$ is forced
to zero, so the fiber $D_\Omega(0)$ has zero $r$-dimensional measure.
Similarly, for $\eta=1$, the integral vanishes unless $x$ is a
maximal element.

In the remaining cases, all inequalities involving $x$ hold
automatically. Thus $D=D_\Omega(\eta)$ is the $r$-dimensional order
region defined by the induced partial order on $z_1,\ldots,z_r$.
Suppressing the restriction to $x=\eta$ in $\Phi,H$, we obtain
\begin{equation}\label{c3r:eq:endpoint-integral}
 F_H(L)=g(L)L^p\int_D e^{-L\Phi(z)}H(z)\,dz,\qquad
 g(L)=\prod_{h=1}^b(1-e^{-2q_hL})^{-1}.
\end{equation}

For a face $F$ of $D$, the face $\{\eta\}\times F$ has one extra
codimension and endpoint indicator one. The two cancel in
\eqref{c3r:eq:all-face}. Restriction preserves the distinguished
vertices and cannot lower the vanishing order, so
\begin{equation}\label{c3r:eq:endpoint-face}
 p\le\operatorname{codim}_D F+\operatorname{ord}_F H
               +\Phi(v_F^-)+\Phi(v_F^+)
 \qquad(F\text{ a nonempty face of }D).
\end{equation}

We call \eqref{c3r:eq:endpoint-integral} \emph{admissible} whenever
$D$ is an $r$-dimensional order region and the data satisfy
\eqref{c3r:eq:endpoint-face} with the same requirements on
$p,\Phi,H,q_h$ as in Section~\ref{c3r:sec:spatial}. We take any
integer $c\ge1$ with $r+b+|p|\le c$ as a complexity bound.

We estimate each integral in the stronger norm of $\mathfrak B_{1/2}(E)$
to allow for the summation in $\mathfrak B_1$ in
Section~\ref{c3r:sec:trace}. Both spaces admit evaluation for $L\ge L_*$ by
\eqref{c2:common-parameter-domains} and
Theorem~\ref{c2:vector-decorated-evaluation-theorem}.

\begin{proposition}[Linear conversion of endpoint integrals]
\label{c3r:prop:conversion}
There is $D_\delta\ge1$, depending only on $\delta$, such that
every admissible integral \eqref{c3r:eq:endpoint-integral} has a
representative $\mathcal R(H)$ satisfying
\[
 (\operatorname{Ev}_L\circ\mathcal R)(H)=F_H(L)\quad(L\ge L_*),\qquad
 \|\mathcal R(H)\|_{\mathfrak B_{1/2}(E)}
       \le D_\delta^c\operatorname{vol}(D)\|H\|_\delta .
\]
For fixed integral data the construction is linear in $H$ and
commutes with conjugation when $E$ has a real structure.
\end{proposition}

\subsection{Normalization of the length power}
\label{c3r:sec:normalization}

First suppose that $g(L)=1$. For $p\ge0$, we would like to represent
\eqref{c3r:eq:endpoint-integral} by placing the pushforward measure
$\Phi_*(H(z)\,dz|_D)$ in degree $p$. The charge condition in
\eqref{c2:vector-decorated-space} with $a=2$ permits this whenever
\[
 p\le 2\min_D\Phi.
\]
However, admissibility alone does not imply this inequality.

\begin{example}[Removing an excess power]
For $D=[0,1]$, $\Phi(z)=z$, $H=1$ and $p=1$, the face condition
holds but $\min\Phi=0$. Putting the pushforward directly in
degree one would violate the charge condition. Instead,
\[
 L\int_0^1 e^{-Lz}\,dz=1-e^{-L}
\]
is represented in degree zero by $\delta_0-\delta_1$. The two
atoms come from the two boundary terms of integration by parts.
\end{example}

The following lemma shows that repeated integration by parts
expresses every admissible integral with $g(L)=1$ as a finite sum
of admissible integrals satisfying the desired inequality.
To sum over complexities later, we need an exponential bound in $c$
for the sum of the amplitude norms weighted by the volumes of their
integration regions.

\begin{lemma}[Normalization of the length power]
\label{c3n:lem:step2-normalization}
Put $\delta_1=\delta/4$. For admissible data with $b=0$ there
is a finite decomposition
\begin{equation}\label{c3n:eqn:step2-normalized-identity}
 L^p\int_D e^{-L\Phi}H
   =\sum_\sigma L^{p_\sigma}
                \int_{D_\sigma}e^{-L\Phi_\sigma}H_\sigma
 \qquad(L\ge2)
\end{equation}
into admissible terms satisfying
\begin{equation}\label{c3n:eqn:step2-normalized-powers}
 \dim D_\sigma+|p_\sigma|\le r+|p|,\qquad
 p_\sigma\le2\min_{D_\sigma}\Phi_\sigma .
\end{equation}
For fixed $D,\Phi,p$, the index set and the data
$D_\sigma,\Phi_\sigma,p_\sigma$ can be chosen independently of $H$.
We allow zero amplitudes so that each $H_\sigma$ depends linearly
on $H$. These amplitudes satisfy
\begin{equation}\label{c3n:eqn:step2-normalized-cost}
 \sum_\sigma\operatorname{vol}(D_\sigma)\|H_\sigma\|_{\delta_1}
    \le \exp(C_\delta c)\operatorname{vol}(D)\|H\|_\delta .
\end{equation}
\end{lemma}

\begin{proof}
For the given admissible integral, put
\[
 \nu=\min_D\Phi,\qquad e=\max\{p-2\nu,0\}.
\]
We call $e$ the \emph{excess}. If $e=0$, there is nothing to prove,
since the original integral itself gives the required decomposition.

Suppose $e>0$. By Proposition~\ref{app:prop:vertices}, $\nu$ is
a nonnegative integer attained at a binary vertex. Hence $e$ is
an integer satisfying $1\le e\le c$.

We reduce positive excess by repeated integration by parts. Each
integration lowers the power of $L$ by one and produces a derivative
term and a sum of boundary terms. We must show that each of these
terms is again admissible, so that we can repeat the procedure.
We must also control the sum of their amplitude norms weighted by
the volumes of their domains.

\medskip\noindent\emph{Step 1. Remove one power of $L$ by integration by parts.}
We seek a constant vector $W\in\R^r$ satisfying
\[
 W\cdot\nabla\Phi=1,\qquad \|W\|_\infty\le\frac1e.
\]
The first condition gives $D_W(e^{-L\Phi})=-Le^{-L\Phi}$, where
$D_W=W\cdot\nabla$. We shall use the second condition in Step~3.

Apply the face condition \eqref{c3r:eq:endpoint-face} to $D$ itself.
Its codimension is zero and its distinguished vertices are
$\mathbf0$ and $\mathbf1$, so
\[
 p\le\operatorname{ord}_D H+\Phi(\mathbf0)+\Phi(\mathbf1).
\]
Since $D$ is full-dimensional, $\operatorname{ord}_D H=0$ whenever
$H\ne0$. Thus if $p>\Phi(\mathbf0)+\Phi(\mathbf1)$, every admissible
amplitude is zero and we take the empty sum. In the remaining case,
subtracting $2\nu$ from the bound on $p$ gives
\[
 0<e=p-2\nu\le\Phi(\mathbf0)+\Phi(\mathbf1)-2\nu=:\beta.
\]
In particular $\Phi$ is nonconstant and $r\ge1$.

Choose the lexicographically first binary vertex $v$ at which
$\Phi$ attains its minimum. This vertex can differ from both
$\mathbf0$ and $\mathbf1$. Set
\begin{equation}\label{c3n:eqn:normalization-direction}
 W=\frac{\mathbf1-2v}{\beta}.
\end{equation}
To verify the first condition, write $\mathbf1-2v$ as the sum of
the displacements from $v$ to $\mathbf0$ and $\mathbf1$. Since
$\Phi$ is affine and $\Phi(v)=\nu$, we have
\[
 \begin{aligned}
 \beta W\cdot\nabla\Phi
 &=(\mathbf0-v)\cdot\nabla\Phi+(\mathbf1-v)\cdot\nabla\Phi\\
 &=\Phi(\mathbf0)-\nu+\Phi(\mathbf1)-\nu=\beta.
 \end{aligned}
\]
Thus $W\cdot\nabla\Phi=1$. For the second condition, each coordinate
of $v$ is either $0$ or $1$, so every entry of $\mathbf1-2v$ is
$\pm1$. Hence
\[
 \|W\|_\infty=\frac1\beta\le\frac1e.
\]

For each facet $G$ of $D$, use the free coordinates
$\iota_G:O_G\to G$ of Proposition~\ref{app:prop:face-coordinates}
and set
\[
 \Phi_G=\Phi\circ\iota_G,\qquad H_G=H\circ\iota_G.
\]
The region $O_G$ has dimension $r-1$. Following the notation of
Section~\ref{app:sec:normals}, write $\vartheta_G=J_G W\cdot n_G$.
Integrating the identity
\[
 D_W(e^{-L\Phi}H)=e^{-L\Phi}D_WH-Le^{-L\Phi}H
\]
over $D$ and using \eqref{app:eq:divergence} gives
\begin{equation}\label{c3n:eqn:normalization-ibp}
 \begin{split}
 L^p\int_D e^{-L\Phi}H
 ={}&L^{p-1}\int_D e^{-L\Phi}D_WH\\
    &-L^{p-1}\sum_{G\ {\rm facet}}\vartheta_G
                    \int_{O_G}e^{-L\Phi_G}H_G .
 \end{split}
\end{equation}
Here we apply the divergence theorem to each scalar component
in the finite-dimensional span of the coefficients of $H$.

The derivative term and the boundary terms on the right have
respective data
\[
 (p-1,D,\Phi,D_WH),\qquad
 (p-1,O_G,\Phi_G,-\vartheta_G H_G)
      \quad(G\text{ a facet of }D).
\]

\medskip\noindent\emph{Step 2. Verify admissibility and decrease of the excess.}
The phases in \eqref{c3n:eqn:normalization-ibp} remain nonnegative
and integer-affine, and the amplitudes are polynomials. To verify
admissibility, it remains to check the face condition
\eqref{c3r:eq:endpoint-face} for both types of terms.

\smallskip\noindent\emph{The derivative term.}
Fix a nonempty face $K$ of $D$. The domain and phase are unchanged.
By Proposition~\ref{app:prop:vanishing-rules}, differentiation
lowers the vanishing order by at most one. Subtracting one from
the face inequality on $K$ gives
\[
 \begin{aligned}
 p-1
 &\le\operatorname{codim}_D K+(\operatorname{ord}_K H-1)
                         +\Phi(v_K^-)+\Phi(v_K^+)\\
 &\le\operatorname{codim}_D K+\operatorname{ord}_K(D_WH)
                         +\Phi(v_K^-)+\Phi(v_K^+).
 \end{aligned}
\]
This is the required inequality for the derivative term.

\smallskip\noindent\emph{A boundary term.}
Fix a facet $G$ and a nonempty face $K'$ of $O_G$. By
Proposition~\ref{app:prop:face-coordinates}, $K=\iota_G(K')$
is a face of $D$ contained in $G$. Thus the original face condition
applies to $K$. Since $G$ has codimension one in $D$,
the same proposition gives
\[
 \operatorname{codim}_{O_G}K'=\operatorname{codim}_D K-1,\qquad
 \Phi_G(v_{K'}^\pm)=\Phi\bigl(\iota_G(v_{K'}^\pm)\bigr)
                    =\Phi(v_K^\pm).
\]
By Proposition~\ref{app:prop:vanishing-rules}, restriction by
$\iota_G$ cannot lower the vanishing order. As shown in
Table~\ref{app:tab:facet-flux} of Section~\ref{app:sec:normals},
$\vartheta_G$ is constant on $G$, so multiplication by
$-\vartheta_G$ cannot lower the vanishing order either. Hence
\[
 \operatorname{ord}_{K'}(-\vartheta_G H_G)
 \ge\operatorname{ord}_{K'}H_G\ge\operatorname{ord}_K H.
\]
Subtracting one from the face inequality on $K$ now gives
\[
 \begin{aligned}
 p-1
 &\le\operatorname{codim}_D K-1+\operatorname{ord}_K H
                            +\Phi(v_K^-)+\Phi(v_K^+)\\
 &\le\operatorname{codim}_{O_G}K'
       +\operatorname{ord}_{K'}(-\vartheta_G H_G)
       +\Phi_G(v_{K'}^-)+\Phi_G(v_{K'}^+).
 \end{aligned}
\]
This proves the face condition on every face of $O_G$, including
$O_G$ itself.

For either type of term, let $r'$ be its dimension and $\nu'$ its
minimum phase. The derivative term has the same domain and phase,
and a boundary term restricts the phase to a facet. Thus
$r'\le r$ and $\nu'\ge\nu$. Since $p>2\nu\ge0$, we have
\[
 r'+|p-1|\le r+|p|\le c,\qquad
 e'=\max\{p-1-2\nu',0\}\le e-1.
\]
Every term on the right of \eqref{c3n:eqn:normalization-ibp} is
therefore admissible with the same complexity bound and strictly
smaller excess.

\medskip\noindent
Starting with a term of excess $e$, we apply the above reduction
to every term of positive excess. After at most $e$ rounds, all
remaining terms have zero excess. Since each reduction produces
finitely many terms and does not increase the complexity, we obtain
the finite decomposition~\eqref{c3n:eqn:step2-normalized-identity}
satisfying~\eqref{c3n:eqn:step2-normalized-powers}.

At each stage, the domain, phase and power of $L$ determine whether
to stop, to discard the term or to apply \eqref{c3n:eqn:normalization-ibp},
and in the last case they also determine $W$. We retain terms whose
amplitudes happen to vanish for a particular choice of $H$. Thus the
index set and the data $D_\sigma,\Phi_\sigma,p_\sigma$ are independent
of $H$. Since differentiation and restriction are linear, each
$H_\sigma$ depends linearly on $H$.

We now turn to the estimate \eqref{c3n:eqn:step2-normalized-cost}.

\medskip\noindent\emph{Step 3. Estimate the weighted amplitude norms after one reduction.}
Since the complexity never increases under the reduction, we use
the original complexity bound $c$ for every term.
Each differentiation requires a loss of width in Cauchy's estimate.
Since at most $c$ successive reductions are needed, we divide the
available width $\delta-\delta_1$ into $c$ equal parts and set
\[
 h_j=\delta_1+\frac{j}{c}(\delta-\delta_1)
       \quad(0\le j\le c).
\]
We assign to each term of excess $e$ the width $h_e$. For the
initial term this is permissible since $h_e\le h_c=\delta$.
Terms of zero excess have width $h_0=\delta_1$. If $e>0$, each
term produced by \eqref{c3n:eqn:normalization-ibp} has excess
$e'\le e-1$ and hence width $h_{e'}\le h_{e-1}$. It therefore
suffices to estimate all the resulting amplitudes at width $h_{e-1}$.

For the derivative term, Cauchy's estimate \eqref{app:eq:cauchy}
and \eqref{c3n:eqn:normalization-direction} give
\[
 \|D_WH\|_{h_{e-1}}
 \le\frac{\|W\|_\infty}{h_e-h_{e-1}}\|H\|_{h_e}
 \le\frac{c}{e(\delta-\delta_1)}\|H\|_{h_e}.
\]
For the boundary terms, recall that $\operatorname{vol}(O_G)=
\operatorname{vol}(G)$ by the definition of volume in
Section~\ref{c3r:sec:order-regions}. Applying
Lemma~\ref{app:lem:absolute-flux} with $g=\beta\ge e$ gives
\[
 \sum_G|\vartheta_G|\operatorname{vol}(O_G)
 \le\frac{4r}{\beta}\operatorname{vol}(D)
 \le\frac{4r}{e}\operatorname{vol}(D).
\]
Moreover, the restriction estimate in \eqref{app:eq:cauchy} gives
$\|H_G\|_{h_{e-1}}\le\|H\|_{h_{e-1}}\le\|H\|_{h_e}$.
Put
\[
 C_\delta=4+\frac1{\delta-\delta_1},\qquad B=C_\delta c.
\]
Combining the estimates and using $r\le c$, we find
\[
 \begin{aligned}
 &\operatorname{vol}(D)\|D_WH\|_{h_{e-1}}
   +\sum_G\operatorname{vol}(O_G)\|-\vartheta_G H_G\|_{h_{e-1}}\\
 &\qquad\le
 \left(\frac{c}{e(\delta-\delta_1)}+\frac{4r}{e}\right)
                    \operatorname{vol}(D)\|H\|_{h_e}\\
 &\qquad\le\frac{B}{e}\operatorname{vol}(D)\|H\|_{h_e}.
 \end{aligned}
\]
The factor $B/e$ bounds the contribution of the derivative term
and all the boundary terms together, regardless of the number of facets.

\medskip\noindent\emph{Step 4. Estimate the total weighted amplitude norm by induction.}
If we used only the bound $B$ at each reduction, we would obtain
the factor $B^e$. Since $B=C_\delta c$ and the initial excess $e$
can be of order $c$, this factor can grow faster than exponentially
in $c$. Keeping the divisor $e$ in the bound $B/e$ from Step~3
suggests the following sharper form of \eqref{c3n:eqn:step2-normalized-cost}.
We claim that for a term of excess $e$ the final amplitudes satisfy
\[
 \sum_\sigma\operatorname{vol}(D_\sigma)\|H_\sigma\|_{\delta_1}
 \le \frac{B^e}{e!}\operatorname{vol}(D)\|H\|_{h_e}.
\]
For $e=0$ the term is unchanged and the estimate is an equality
since $h_0=\delta_1$.

Suppose $e>0$ and assume the claim for every smaller excess.
Each term on the right of \eqref{c3n:eqn:normalization-ibp} has
excess $e'\le e-1$ by Step~2. Since $B\ge c$, the sequence
$B^j/j!$ is nondecreasing for $0\le j\le c$. Thus
\[
 \frac{B^{e'}}{e'!}\le\frac{B^{e-1}}{(e-1)!},\qquad
 h_{e'}\le h_{e-1}.
\]
For a term with domain $D'$ and amplitude $H'$, the induction
hypothesis therefore bounds its contribution to the final sum by
\[
 \frac{B^{e'}}{e'!}\operatorname{vol}(D')\|H'\|_{h_{e'}}
 \le \frac{B^{e-1}}{(e-1)!}\operatorname{vol}(D')\|H'\|_{h_{e-1}}.
\]
Summing over the derivative term and all the boundary terms in
\eqref{c3n:eqn:normalization-ibp} and applying Step~3 gives
\[
 \begin{aligned}
 \sum_\sigma\operatorname{vol}(D_\sigma)\|H_\sigma\|_{\delta_1}
 &\le\frac{B^{e-1}}{(e-1)!}\frac{B}{e}
                         \operatorname{vol}(D)\|H\|_{h_e}\\
 &=\frac{B^e}{e!}\operatorname{vol}(D)\|H\|_{h_e}.
 \end{aligned}
\]
This proves the claim. Since $h_e\le\delta$ and
\[
 \frac{B^e}{e!}\le\sum_{j=0}^\infty\frac{B^j}{j!}
                 =\exp(C_\delta c),
\]
we obtain \eqref{c3n:eqn:step2-normalized-cost}.
\end{proof}

\subsection{Representatives for normalized integrals}
\label{c3r:sec:normalized-integrals}

\begin{lemma}[Representatives for normalized integrals]
\label{c3n:lem:step2-normalized-measure}
Suppose $p\le2\nu$ with $\nu=\min_D\Phi$ and let
$\mu=\Phi_*(H(z)\,dz|_D)$. A representative $S_H$ of
$L^p\int_D e^{-L\Phi}H$ is given by
\begin{equation}\label{c3n:eqn:step2-normalized-representative}
 (S_H)_d=
 \begin{cases}
  \lambda_{(-p)_+}*\mu,& d=p_+,\\
  0,&d\ne p_+,
 \end{cases}
\end{equation}
where $p_+=\max(p,0)$ and $\lambda_j$ is as in
Example~\ref{c2:reciprocal-power-measures}, with $\lambda_0=\delta_0$.
For some $C_2\ge1$ depending only on $\delta$,
\[
 \|S_H\|_{\mathfrak B_{1/2}(E)}
       \le C_2^c\operatorname{vol}(D)\|H\|_{\delta_1}.
\]
\end{lemma}

\begin{proof}
By the definition of the pushforward,
\[
 \mathcal L\mu(L)=\int e^{-L\xi}\,d\mu(\xi)
                =\int_D e^{-L\Phi(z)}H(z)\,dz.
\]
We first estimate $\mu$ and then incorporate the factor $L^p$.

\medskip\noindent\emph{Step 1. Estimate the pushforward measure.}
Put $V=\operatorname{vol}(D)\|H\|_{\delta_1}$. If $\Phi$ is
constant, then $\mu=(\int_D H)\delta_\nu$, so
$\|\mu\|_{\tau,1/2;E}\le V$.

If $\Phi$ is nonconstant, Proposition~\ref{app:prop:region-density}
applied with width $\delta_1$ shows that $\mu$ has no atoms and
that each density branch $f_k$ satisfies
\[
 \|f_k\|_{H^\infty(U_\tau;E)}\le r(2+\delta_1)^{r-1}V,
 \qquad \tau=\delta_1/2.
\]
Summing over the unit intervals with weights $e^{-k/2}$ gives
\[
 \|\mu\|_{\tau,1/2;E}\le
 \frac{c_\tau}{1-e^{-1/2}}\,r(2+\delta_1)^{r-1}V
 \le C^c V .
\]
Here we used $r\le c$ and $r\le 2^r$. The bound is independent of
the number of unit intervals in the range of $\Phi$.

\medskip\noindent\emph{Step 2. Incorporate $L^p$ and verify the charge condition.}
If $p\ge0$, placing $\mu$ in degree $p$ supplies the factor $L^p$
in the evaluation \eqref{c2:decorated-evaluation}. This is where we
use the bound $p\le2\nu$ from Lemma~\ref{c3n:lem:step2-normalization}.
Indeed, $\nu$ is an integer by Proposition~\ref{app:prop:vertices}, so
\[
 \operatorname{supp}\mu\subset[\nu,\infty)
     \subset[\lceil p/2\rceil,\infty),
\]
as required by \eqref{c2:vector-decorated-space}.

If $p<0$, write $j=-p$. Since $\mathcal L\lambda_j(L)=L^{-j}$,
we obtain the factor $L^p$ by placing $\lambda_j*\mu$ in degree
zero. Both measures are supported on $[0,\infty)$, so their
convolution satisfies the charge condition in degree zero.

Since $\lambda_0=\delta_0$ is the identity for convolution,
\eqref{c3n:eqn:step2-normalized-representative} covers both cases.
In particular, $(S_H)_0=\mu$ when $p=0$.

\medskip\noindent\emph{Step 3. Estimate and evaluate the representative.}
Set $j=(-p)_+$. Since $\rho=1$ and only degree $p_+$ can contribute,
Example~\ref{c2:ex:reciprocal-multiplication} and
Proposition~\ref{c2:bilinear-coefficient-calculus} with scalar
multiplication $\C\times E\to E$ give
\[
 \|S_H\|_{\mathfrak B_{1/2}(E)}
 =\|\lambda_j*\mu\|_{\tau,1/2;E}
 \le \left(\frac{c_\tau}{1-e^{-1/2}}\right)^j
       \|\mu\|_{\tau,1/2;E}.
\]
Combining this inequality with the estimate in Step~1 and using
$j\le |p|\le c$, we obtain
\[
 \|S_H\|_{\mathfrak B_{1/2}(E)}\le C_2^c V.
\]
Finally, multiplicativity of the Laplace transform gives
\[
 \operatorname{Ev}_L S_H
       =L^{p_+}\mathcal L(\lambda_j*\mu)(L)
       =L^{p_+-j}\mathcal L\mu(L)
       =L^p\int_D e^{-L\Phi}H\qquad(L\ge L_*).
\]
\end{proof}

\subsection{Restoring the geometric denominators}
\label{c3r:sec:denominators}

\begin{proof}[Proof of Proposition~\ref{c3r:prop:conversion}]
Normalize by Lemma~\ref{c3n:lem:step2-normalization} and let
$S_\sigma$ be the representative from
Lemma~\ref{c3n:lem:step2-normalized-measure} for each resulting term.
Regard $Q_q=\sum_{j\ge0}\delta_{2qj}$ from
\eqref{c2:geometric-measure} as a scalar representative of degree
zero. Set
\[
 \mathcal R(H)=(Q_{q_1}\cdots Q_{q_b}) *_B
                 \left(\sum_\sigma S_\sigma\right),
\]
where $*_B$ is the product of Proposition~\ref{c2:bilinear-coefficient-calculus}
induced by scalar multiplication $B:\C\times E\to E$.
Each factor evaluates to $(1-e^{-2qL})^{-1}$ and has norm
$(1-e^{-q})^{-1}\le(1-e^{-1})^{-1}$ at $R=1/2$. This restores
$g(L)$ and, by \eqref{c3n:eqn:step2-normalized-cost}, gives
\[
 \|\mathcal R(H)\|_{\mathfrak B_{1/2}(E)}
 \le (1-e^{-1})^{-b} C_2^c\exp(C_\delta c)
                         \operatorname{vol}(D)\|H\|_\delta .
\]
Since $b\le c$, the claimed bound follows. All operations are
linear in $H$ with real scalar data, so $H^*(z)=H(\bar z)^*$
gives $\mathcal R(H^*)=\mathcal R(H)^*$ as in
\eqref{c2:representative-conjugation}.
\end{proof}

\Needspace{9\baselineskip}
\section{Proof of the operator-valued normal trace theorem}
\label{c3r:sec:trace}

Section~\ref{c3n:sec:measures} gives a representative for each
endpoint integral. We now construct a single representative for
the operator $U=(v,\mathbf a,\mathbf b)\mapsto T_L^1v_L$.
By Lemma~\ref{c2:lem:operator-representatives} with $R=1/2$ and
$R'=1$, it suffices to represent the trace for each finite compatible
triple $U$ and prove \eqref{c2:eq:operator-coefficient-bound} with
$M$ bounded by a constant times $1/K$.

For a term $(\lambda,H)$ of the derivative array and
$\eta\in\{0,1\}$, let $\mathcal R_{\lambda,\eta}(H)$ be the
representative from Proposition~\ref{c3r:prop:conversion} after
restriction to $x=\eta$. We take it to be zero if the fiber has
dimension less than the number of integration variables.

\begin{lemma}[Coefficients of a single endpoint integral]
\label{c3r:lem:weight-change}
For $S=\mathcal R_{\lambda,\eta}(H)$, the atom and density
coefficients in degree $d$ and chamber $k$ satisfy
\begin{equation}\label{c3r:eq:conversion-profile}
 \max\{\|a^S_{d,k}\|,c_\tau\|b^S_{d,k}\|_\infty\}
 \le e^{k/2}D_\delta^{c(\lambda)}\|H\|_\delta
         \boldsymbol1_{\{d\le2k\}} .
\end{equation}
Here $D_\delta$ is the constant in Proposition~\ref{c3r:prop:conversion}.
\end{lemma}
\begin{proof}
The fiber has volume at most one and restriction does not increase
the amplitude norm. Thus Proposition~\ref{c3r:prop:conversion} gives
\[
 \|S\|_{\mathfrak B_{1/2}(\C^m)}
       \le D_\delta^{c(\lambda)}\|H\|_\delta .
\]
In this norm each of the two quantities on the left of
\eqref{c3r:eq:conversion-profile} occurs with weight $e^{-k/2}$.
Both vanish for $d>2k$ by the charge condition.
\end{proof}

\begin{proof}[Proof of Theorem~\ref{c3r:thm:normal-trace}]
Fix an integer $s\ge2$ and $0<\delta<1/8$. Set
$K_0(\delta)=\max\{2,D_\delta\}$ and take $K\ge K_0(\delta)$.

\medskip\noindent\emph{Step 1. Represent the trace of a finite compatible triple.}
Let $U=(v,\mathbf a,\mathbf b)\in\mathscr U_s^{\mathrm{fin}}$.
By \eqref{c3r:eq:compatibility}, $\mathbf a$ represents $v_L$ and
$\mathbf b$ represents $\partial_t v_L$. The normal trace is
determined by the two endpoint values of $\partial_t v_L$, so we
use just the array $\mathbf b$. Write $\mathbf b=(H_{n,\lambda})$
and set
\[
 S(U)=\sum_{n,\lambda}e^{\mathrm i n\theta}
 \begin{pmatrix}
 -\mathcal R_{\lambda,0}(H_{n,\lambda})\\
  \mathcal R_{\lambda,1}(H_{n,\lambda})
 \end{pmatrix}.
\]
The Fourier factors act on each coefficient. Since the sum is
finite and the endpoint conversions are linear, this defines a
linear map $S:\mathscr U_s^{\mathrm{fin}}\to\mathfrak B_{1/2}(Y_s)$.
By Proposition~\ref{c3r:prop:conversion},
\[
 \operatorname{Ev}_L S(U)
 =(-\partial_t v_L(0,\cdot),\partial_t v_L(L,\cdot))
 =T_L^1v_L\qquad(L\ge L_*).
\]

\medskip\noindent\emph{Step 2. Estimate each coefficient of $S(U)$.}
Fix an endpoint $\eta$ and a chamber $k$. By
\eqref{c3r:eq:conversion-profile} it suffices to consider degrees
$d\le2k$. We estimate a single term first and then sum in the
order prescribed by \eqref{c3r:eq:symbol-norm}.

Write $S_{n,\lambda}=\mathcal R_{\lambda,\eta}(H_{n,\lambda})$.
For the atom take $G_{n,\lambda}=a^{S_{n,\lambda}}_{d,k}$.
For the density branch fix $z\in U_\tau$ and take
$G_{n,\lambda}=c_\tau b^{S_{n,\lambda}}_{d,k}(z)$.
In either case Lemma~\ref{c3r:lem:weight-change} gives
\[
 \|G_{n,\lambda}\|
 \le e^{k/2}D_\delta^{c(\lambda)}\|H_{n,\lambda}\|_\delta .
\]

For fixed $n$ and $c$, set
$G_{n,c}=\sum_{\lambda:\,c(\lambda)=c}G_{n,\lambda}$.
Summing the preceding bound and using \eqref{c3r:eq:symbol-norm}
for the derivative array $\mathbf b$, we obtain
\[
 \|G_{n,c}\|
 \le e^{k/2}D_\delta^c
       \sum_{\lambda:\,c(\lambda)=c}\|H_{n,\lambda}\|_\delta
 =e^{k/2}D_\delta^c a_{n,c}(\mathbf b).
\]
Next we estimate the $H^{s-1}$ norm of the contribution of
complexity $c$ at the chosen endpoint. Taking the $\ell^2_{s-1}$
norm in $n$ gives
\[
 \|(G_{n,c})_n\|_{\ell^2_{s-1}}
 \le e^{k/2}D_\delta^c\|a_c(\mathbf b)\|_{\ell^2_{s-1}}.
\]
Finally, sum over $c$. Since $K\ge D_\delta$ and $c\ge1$, we have
$(D_\delta/K)^c\le D_\delta/K$. Thus
\[
 \begin{aligned}
 \left\|\sum_{c\ge1}(G_{n,c})_n\right\|_{\ell^2_{s-1}}
 &\le e^{k/2}\sum_{c\ge1}D_\delta^c
                   \|a_c(\mathbf b)\|_{\ell^2_{s-1}}\\
 &\le e^{k/2}\frac{D_\delta}{K}\sum_{c\ge1}K^c
                   \|a_c(\mathbf b)\|_{\ell^2_{s-1}}\\
 &=e^{k/2}\frac{D_\delta}{K}\|\mathbf b\|_{1,s-1,K}.
 \end{aligned}
\]
For the density branch the bound is uniform in $z$, so we may
now take the supremum over $U_\tau$. Adding the two endpoint
bounds in the sum norm of $Y_s$ and using the graph norm in
Definition~\ref{c3r:def:compatible-spaces} gives
\begin{equation}\label{c3r:eq:trace-coordinate-bounds}
 \begin{aligned}
 \max\{\|a^{S(U)}_{d,k}\|_{Y_s},c_\tau\|b^{S(U)}_{d,k}\|_\infty\}
 &\le 2e^{k/2}\frac{D_\delta}{K}\|\mathbf b\|_{1,s-1,K}\\
 &\le 2e^{k/2}\frac{D_\delta}{K}\|U\|_{\mathscr U_s}.
 \end{aligned}
\end{equation}

\medskip\noindent\emph{Step 3. Assemble the operator-valued representative.}
Apply Lemma~\ref{c2:lem:operator-representatives} with
\[
 X_0=\mathscr U_s^{\mathrm{fin}},\quad X=\mathscr U_s,\quad Y=Y_s,
 \qquad a=2,\quad \tau=\delta/8,\quad \rho=1,\quad R=\tfrac12,\quad R'=1 .
\]
The space $X_0$ is dense in $X$ by
Definition~\ref{c3r:def:compatible-spaces}, and
\eqref{c3r:eq:trace-coordinate-bounds} gives
\eqref{c2:eq:operator-coefficient-bound} with $M=2D_\delta/K$.
The resulting $\boldsymbol\Theta\in
\mathfrak B_1(\mathcal L(\mathscr U_s,Y_s))$ has coefficients
$A_{d,k}U=a^{S(U)}_{d,k}$ and $B_{d,k}(z)U=b^{S(U)}_{d,k}(z)$
on finite triples. Explicitly,
\begin{equation}\label{c3r:eq:trace-representative}
 \boldsymbol\Theta=(\Theta_d)_{d\ge0},\qquad
 \Theta_d=\sum_{k\ge0}\left(
       A_{d,k}\delta_k+
       \boldsymbol1_{(k,k+1)}(\xi)B_{d,k}(\xi-k)\,d\xi\right).
\end{equation}
The norm estimate in the lemma gives
\[
 \|\boldsymbol\Theta\|
 \le \frac{4D_\delta}{K}\sum_{k\ge0}(2k+1)e^{-k/2}
 =\frac{C}{K}.
\]
For $U\in\mathscr U_s^{\mathrm{fin}}$ and $L\ge L_*$, the evaluation
identity in the lemma and Step~1 give
\[
 (\operatorname{Ev}_L\boldsymbol\Theta)U
   =\operatorname{Ev}_L S(U)=T_L^1v_L.
\]
The first and last expressions are continuous in $U$ by
Theorem~\ref{c2:vector-decorated-evaluation-theorem} and
\eqref{c1:eq:trace-bounds}, respectively. They therefore agree on
all of $\mathscr U_s$.
\end{proof}

For the applications in the subsequent chapters, we henceforth fix
$\delta=1/16$ and $K\ge K_0(\delta)$.

\chapter{The nonlinear Dirichlet-to-Neumann map on the neck}
\label{ch:neck}\label{c3:sec:native}

We study harmonic maps from $C_L=[0,L]\times S^1$, $L\ge2$,
into a coordinate neighborhood of $o\in N$, and put $m=\dim N$.
We solve the Dirichlet problem simultaneously on individual cylinders
and in the compatible spaces of Chapter~\ref{ch:cylinder}. The same
power series and contraction estimate work in both settings. Applying
the operator-valued normal trace to the compatible solution will give
representatives of the Taylor coefficients of the nonlinear D--N map.

\section{The nonlinear Dirichlet problem}
\label{c3:sec:dirichlet}

\subsection{The nonlinear estimate}
\label{c1:sec:nonlinear-estimate}

Fix real-analytic Riemannian normal coordinates centered at
\(o\in N\), with coordinate vector \(0\).
The Christoffel map \(\Gamma\) has a convergent power series with
real coefficients. Extending this series to complex arguments gives,
on a sufficiently small ball, a holomorphic map
\[
 \Gamma:B_{\delta_\Gamma}(0)\subset\C^m
 \longrightarrow\mathcal L_2(\C^m;\C^m),
 \qquad \Gamma(0)=0.
\]
Its values are complex-bilinear maps, and the real coefficients imply
\[
 \Gamma(\bar z)(\bar\xi,\bar\eta)
 =\overline{\Gamma(z)(\xi,\eta)}.
\]
We consider the equation
\begin{equation}
 \label{c1:eq:harmonic-map}
 \Delta_Lv=F(v):=-\Gamma(v)(v_t,v_t)
                         -\Gamma(v)(v_\theta,v_\theta)
\end{equation}
for complex-valued maps $v:C_L\to B_{\delta_\Gamma}(0)$.
For real $v$ this is the harmonic map equation.

Fix an integer $s\ge2$. We work with the two pairs of spaces and
operators
\[
 \begin{array}{c|cc|cc}
  &\text{solution}&\text{source}&\text{extension}&\text{Green operator}\\ \hline
  \text{fixed }L &\mathcal X_{L,s}&\mathcal Y_{L,s-2}&H_L&G_L\\
  \text{compatible families}&\mathscr U_s&\mathscr F_s&\mathscr H&\mathscr G .
 \end{array}
\]
For small boundary data $A=(a,b)\in X_s$ we shall prove two
existence results. For each $L\ge2$ we seek a solution
$v_L\in\mathcal X_{L,s}$ with estimates uniform in $L$. We also
seek a single compatible triple $U=(v,\mathbf a,\mathbf b)\in\mathscr U_s$
with $v=(v_L)_{L\ge2}$.

Both existence proofs require the same estimates on the nonlinear
term as a map from the solution space to the source space. We state
them in one lemma, writing $N$ for the nonlinearity in the row
under consideration. In the first row $N(v)=F(v)$ as in
\eqref{c1:eq:harmonic-map}. In the second row we use the parameters
fixed at the end of Section~\ref{c3r:sec:trace} and set
\[
 N(U)=\mathscr N(U)=\bigl((F(v_L))_{L\ge2},\mathbf c(U)\bigr).
\]
To define $\mathbf c(U)$, expand $\Gamma$ at zero in
\eqref{c1:eq:harmonic-map} and replace $v$, $v_t$ and $v_\theta$
by $\mathbf a$, $\mathbf b$ and $\mathbf a_\theta$, respectively,
using the multilinear operations of
Definition~\ref{c3r:def:coefficient-operation}. We prove convergence
of this series below.

\begin{lemma}[The nonlinear estimate]\label{c1:lem:nonlinearity}
There are constants $r_0,C_F>0$ independent of $L$ such that in
each row $N$ is holomorphic on a neighborhood of the closed ball of
radius $r_0$ about zero in the solution space, with values in the
source space. For $0<r\le r_0$ we have
\[
 \|N(u)\|\le C_F\|u\|^3,\qquad
 \|N(u)-N(v)\|\le C_Fr^2\|u-v\|
 \quad(\|u\|,\|v\|\le r).
\]
\end{lemma}
\begin{proof}
In both cases we use the Taylor expansion
\[
 \Gamma(z)(\xi,\eta)=\sum_{j\ge1}\mathcal G_j[z^j,\xi,\eta],
 \qquad \mathcal G_j=\frac{D^j\Gamma(0)}{j!}.
\]
Here $z^j$ denotes $j$ copies of $z$ in the first $j$ slots of
the $(j+2)$-linear map $\mathcal G_j$. The sum starts at $j=1$
since $\Gamma(0)=0$.
On a ball of radius $R<\delta_\Gamma$, Cauchy's estimate bounds
the degree-$j$ diagonal coefficient by
$R^{-j}\sup_{|z|\le R}\|\Gamma(z)\|$. Polarizing the first $j$
arguments multiplies this bound by at most $j^j/j!\le e^j$
(see the coefficient extraction in the proof of
Theorem~\ref{c3:thm:trace}). Thus
$\|\mathcal G_j\|\le(e/R)^j\sup_{|z|\le R}\|\Gamma(z)\|$.

\medskip\noindent\emph{Case 1. A fixed cylinder.}
The term of degree $j+2$ in $F(v)$ is $F_j(v,\ldots,v)$, where
\[
 F_j(v_1,\ldots,v_{j+2})=-\sum_{\alpha=t,\theta}
 \mathcal G_j[v_1,\ldots,v_j,\partial_\alpha v_{j+1},
                              \partial_\alpha v_{j+2}].
\]
To estimate the source norm \eqref{c1:eq:Y}, distribute the weight
$w_L^{-2}$ equally between the two differentiated factors. For
each $\alpha$ put
\[
 u_i=v_i\quad(1\le i\le j),\qquad
 u_i=w_L^{-1}\partial_\alpha v_i\quad(i=j+1,j+2).
\]
By \eqref{c1:eq:X}, $\|u_i\|_{\mathcal V_L^{s-1}}
\le\|v_i\|_{\mathcal X_{L,s}}$. Write $\beta_i(n)$ for the
supremum in $t$ of the norm of the $n$th Fourier coefficient of
$u_i$. The corresponding supremum for
$\mathcal G_j[u_1,\ldots,u_{j+2}]$ is bounded by
$\|\mathcal G_j\|(\beta_1*\cdots*\beta_{j+2})_n$.
Since $s-1>1/2$, we can apply \eqref{c3r:eq:sequence-product}
successively in $\ell^2_{s-1}$. Adding the two derivative directions
and using $\|\cdot\|_{\mathcal V_L^{s-2}}\le
\|\cdot\|_{\mathcal V_L^{s-1}}$ gives
\[
 \|F_j(v_1,\ldots,v_{j+2})\|_{\mathcal Y_{L,s-2}}
 \le 2\|\mathcal G_j\|C_{s-1}^{j+1}
                \prod_{i=1}^{j+2}\|v_i\|_{\mathcal X_{L,s}} .
\]

\medskip\noindent\emph{Case 2. Compatible families.}
For finite compatible triples $U_i=(v_i,\mathbf a_i,\mathbf b_i)$,
write $v_i=(v_{i,L})_{L\ge2}$. Define
$\mathscr N_j(U_1,\ldots,U_{j+2})$ to be the pair with function
component $(F_j(v_{1,L},\ldots,v_{j+2,L}))_{L\ge2}$ and array
\[
 \begin{aligned}
 \mathbf c_j={}&-\mathcal G_j[\mathbf a_1,\ldots,\mathbf a_j,
                             \mathbf b_{j+1},\mathbf b_{j+2}]\\
               &-\mathcal G_j[\mathbf a_1,\ldots,\mathbf a_j,
                 (\mathbf a_{j+1})_\theta,(\mathbf a_{j+2})_\theta].
 \end{aligned}
\]
By \eqref{c3r:eq:compatibility} and
Definition~\ref{c3r:def:angular-derivative}, $\mathbf b_i$ and
$(\mathbf a_i)_\theta$ represent $\partial_t v_{i,L}$ and
$\partial_\theta v_{i,L}$, respectively. The product formula in
Definition~\ref{c3r:def:coefficient-operation} therefore gives the
required compatibility.

Taking the supremum over $L$ in Case~1 bounds the function
component in $\mathcal Q_s$. To estimate $\mathbf c_j$, observe
that both $\mathbf b_i$ and $(\mathbf a_i)_\theta$ belong to
$\mathscr S_{1,s-1,K}$ with norms at most $\|U_i\|_{\mathscr U_s}$
by Proposition~\ref{c3r:prop:coefficient-operations} and the graph
norm. For $1\le i\le j$ we have
$\|\mathbf a_i\|_{d,s-1,K}\le\|\mathbf a_i\|_{d,s,K}$.
For either product the index inequality in
Proposition~\ref{c3r:prop:coefficient-operations} reduces to
$2\le d_{n_1}+\cdots+d_{n_j}+1+1$, which holds since $d_n\ge0$.
Applying the proposition with $\sigma=s-1$ gives
\[
 \|\mathbf c_j\|_{2,s-1,K}
 \le 2\|\mathcal G_j\|C_{s-1}^{j+1}
                 \prod_{i=1}^{j+2}\|U_i\|_{\mathscr U_s}.
\]
Together these estimates extend $\mathscr N_j$ by density to a
bounded multilinear map from $\mathscr U_s^{j+2}$ to $\mathscr F_s$.
Indeed, approximating each input by finite triples and changing one
input at a time shows that the outputs are Cauchy with limit
independent of the approximations. By continuity of the function
projections and the estimate in Case~1, the function component
retains the stated formula.

\medskip\noindent\emph{Summation in both cases.}
Write $N_j=F_j$ in Case~1 and $N_j=\mathscr N_j$ in Case~2.
The bound on $\mathcal G_j$ and the preceding estimates give
$\|N_j\|\le C^{j+2}$ for a common constant $C$ independent of $L$.
Choose $r_0>0$ so small that $Cr_0<1$ and all function values
for inputs in either closed $r_0$-ball lie in $B_R(0)$, using
\eqref{c1:eq:V-to-Sobolev} and Sobolev embedding on $S^1$.
Then the series
\[
 N(u)=\sum_{j\ge1}N_j(u,\ldots,u)
\]
converges normally on a neighborhood of each closed $r_0$-ball and
defines a holomorphic map there. Every term has degree at least three.
For $\|u\|,\|v\|\le r\le r_0$, changing one argument at a time
in the term of degree $j+2$ bounds its difference by
$(j+2)C^{j+2}r^{j+1}\|u-v\|$. Summing gives both estimates with
\[
 C_F=\sum_{j\ge1}(j+2)C^{j+2}r_0^{j-1}<\infty .
\]
\end{proof}

\subsection{Existence, uniqueness, and the D--N map}
\label{c3:sec:setup}
\label{c3:sec:solver}

In the coordinates fixed above, the Dirichlet problem is
\begin{equation}\label{c3:eq:cylinder-equation}
 \Delta_Lv+\Gamma(v)(v_t,v_t)+\Gamma(v)(v_\theta,v_\theta)=0,
 \qquad v(0,\cdot)=a,\qquad v(L,\cdot)=b.
\end{equation}

The contraction argument below gives uniqueness in a ball of
$\mathcal X_{L,s}$. In Chapter~\ref{ch:matching} we must identify
the solution so obtained with the neck of a given sequence.
The hypotheses (N1)--(N2) give a bound on the image of the neck
without an a priori bound in this norm. We therefore also need
uniqueness under an image constraint.

The following small-image uniqueness result is due to
J\"ager--Kaul~\cite[Theorem~A]{JaegerKaul1979} for classical harmonic
maps. We use the weak formulation of
Fardoun--Regbaoui~\cite[Theorem~1.1]{FardounRegbaoui2013} with $p=2$.

\begin{lemma}[Small-image uniqueness]\label{c3:lem:small-image}
There exists $\rho_N>0$ such that the coordinate ball
\[
 U_{\rho_N}=\{x\in\R^m:|x|<\rho_N\}\subset N
\]
has closure in the fixed chart and satisfies the following property.
Let $(\Sigma,h)$ be a compact connected Riemannian surface with
smooth nonempty boundary. If $u,v\in W^{1,2}(\Sigma,N)$ are weakly
harmonic, have the same boundary trace and take values almost
everywhere in $U_{\rho_N}$, then $u=v$ almost everywhere.
The radius $\rho_N$ is independent of $(\Sigma,h)$.
\end{lemma}

\Needspace{9\baselineskip}
\begin{theorem}[Uniform existence and uniqueness]
\label{c3:thm:sobolev-solver}
\label{c3:thm:solver}
Fix an integer $s\ge2$. There are constants $\varepsilon_s,r_s,C_s>0$,
independent of $L\ge2$, such that the following assertions hold.
\begin{enumerate}[label=\textup{(\roman*)},ref=\roman*]
\item\label{c3:item:cylinder-solution}
\textup{Solutions on individual cylinders.}
For every $L\ge2$ there is a holomorphic map
\begin{equation}
 \label{c3:eq:analytic-solver}
 V_L:B_{\varepsilon_s}(X_s)\longrightarrow\mathcal X_{L,s}
\end{equation}
such that for every $A=(a,b)\in B_{\varepsilon_s}(X_s)$,
$V_L(A)$ is the unique solution of \eqref{c3:eq:cylinder-equation}
in the closed ball of radius $r_s$ about zero in $\mathcal X_{L,s}$.
Moreover,
\[
 \|V_L(A)\|_{\mathcal X_{L,s}}\le C_s\|A\|_{X_s}<r_s,\qquad
 \|G_L DF(V_L(A))\|_{\mathcal L(\mathcal X_{L,s};\mathcal X_{L,s})}
 \le\tfrac12 .
\]
\item\label{c3:item:compatible-solution}
\textup{Solutions in the compatible space.}
There is a holomorphic map
$\widehat V:B_{\varepsilon_s}(X_s)\to\mathscr U_s$ such that
for every $A\in B_{\varepsilon_s}(X_s)$,
\[
 \operatorname{ev}_{\mathscr U}\widehat V(A)=(V_L(A))_{L\ge2},
 \qquad \|\widehat V(A)\|_{\mathscr U_s}\le C_s\|A\|_{X_s}<r_s .
\]
\item\label{c3:item:geometric-uniqueness}
\textup{Geometric uniqueness.}
For real boundary data $A\in B_{\varepsilon_s}(X_s)$, $V_L(A)$ is
real and has image in the ball $U_{\rho_N}$ of
Lemma~\ref{c3:lem:small-image}. It is the unique weakly harmonic
map in $W^{1,2}(C_L,N)$ with boundary trace $A$ and values almost
everywhere in $U_{\rho_N}$.
\end{enumerate}
\end{theorem}
\begin{proof}
For (i) and (ii) we solve the two fixed point equations
\[
 v=H_LA+G_LF(v) \quad\text{in }\mathcal X_{L,s},\qquad
 U=\mathscr H A+\mathscr G\mathscr N(U) \quad\text{in }\mathscr U_s.
\]
We use the same contraction argument for both equations and then
identify the function component of the second solution.

\medskip\noindent\emph{The common contraction argument.}
In either row of the table in Section~\ref{c1:sec:nonlinear-estimate},
write $H,G$ for the extension and Green operators and $N$ for the
nonlinearity of Lemma~\ref{c1:lem:nonlinearity}. We can take common
bounds $C_H,C_G\ge1$ for the operator norms of $H,G$ by
Theorems~\ref{c1:thm:extension} and~\ref{c1:thm:green} and
Proposition~\ref{c3r:prop:bounded-operations}. Put $C_s=2C_H$ and choose
\[
 0<r_s<r_0,\qquad C_GC_Fr_s^2\le\tfrac12,\qquad
 0<\varepsilon_s\le r_s/C_s .
\]
For $\|A\|_{X_s}<\varepsilon_s$, Lemma~\ref{c1:lem:nonlinearity}
gives the Lipschitz bound $C_GC_Fr_s^2\le1/2$ for
$T_A(u)=HA+GN(u)$ on the closed $r_s$-ball. Since $N(0)=0$,
\[
 \|T_A(u)\|\le C_H\|A\|_{X_s}+\tfrac12\|u\|<r_s .
\]
Thus $T_A$ has a unique fixed point in this ball. Substituting the
fixed point into the same inequality gives
$\|u\|\le 2C_H\|A\|_{X_s}=C_s\|A\|_{X_s}<r_s$.

To see holomorphic dependence on $A$, start with $u_0(A)=0$ and set
$u_{k+1}(A)=T_A(u_k(A))$. Each iterate is holomorphic by
Lemma~\ref{c1:lem:nonlinearity}, and
\[
 \|u_{k+1}(A)-u_k(A)\|\le 2^{-k}C_H\varepsilon_s .
\]
The convergence is uniform on $B_{\varepsilon_s}(X_s)$, so the
limit is holomorphic. Denote the two fixed points by $V_L(A)$ and
$\widehat V(A)$, respectively.

\Needspace{7\baselineskip}
\medskip\noindent\emph{(i) Solutions on individual cylinders.}
The harmonic extension has trace $A$ and the Green operator solves
the inhomogeneous equation with zero trace. Hence the first fixed
point equation implies \eqref{c3:eq:cylinder-equation}. Conversely,
for any solution $v$ in the ball, $v-H_LA-G_LF(v)$ solves the
homogeneous equation with zero trace in every Fourier mode and
therefore vanishes. This proves uniqueness in the ball. Since
$V_L(A)$ lies in its interior, the Lipschitz bound for $T_A$ gives
\[
 \|G_L DF(V_L(A))\|=\|DT_A(V_L(A))\|\le\tfrac12 .
\]

\medskip\noindent\emph{(ii) Solutions in the compatible space.}
Write $\operatorname{ev}_{\mathscr U}\widehat V(A)=(v_L)_{L\ge2}$.
By Proposition~\ref{c3r:prop:bounded-operations} and the definition
of $\mathscr N$, projecting the second fixed point equation onto
the function component at length $L$ gives
\[
 v_L=H_LA+G_LF(v_L).
\]
The graph norm gives
$\|v_L\|_{\mathcal X_{L,s}}\le\|\widehat V(A)\|_{\mathscr U_s}<r_s$.
Uniqueness in (i) therefore gives $v_L=V_L(A)$ for every $L\ge2$.

\medskip\noindent\emph{(iii) Geometric uniqueness.}
For real $A$ the iteration on each cylinder preserves real maps,
so $V_L(A)$ is real. By \eqref{c1:eq:V-to-Sobolev} and Sobolev
embedding on $S^1$, the bound in (i) controls the supremum norm
uniformly in $L$. Reducing $\varepsilon_s$ if necessary, we obtain
$V_L(A)(C_L)\subset U_{\rho_N}$ for all $L\ge2$.
By \eqref{c3r:eq:cylinder-regularity}, $V_L(A)$ belongs to $W^{1,2}$
on each finite cylinder and satisfies the equation in
$C([0,L];H^{s-2})$, hence weakly even when $s=2$.
Lemma~\ref{c3:lem:small-image} now gives (iii).
\end{proof}

\begin{definition}[The nonlinear Dirichlet-to-Neumann map]
For $(a,b)\in B_{\varepsilon_s}(X_s)$, define
\begin{equation}\label{c3:eq:cylinder-normal-trace}
 \mathcal D_L(a,b)
 =\bigl(-\partial_tV_L(a,b)|_{t=0},
          \partial_tV_L(a,b)|_{t=L}\bigr)
 \in H^{s-1}(S^1,\C^m)^2.
\end{equation}
\end{definition}

By Theorem~\ref{c3:thm:sobolev-solver}\textup{(\ref{c3:item:cylinder-solution})} and
the trace estimate \eqref{c1:eq:trace-bounds}, the map
\[
 \mathcal D_L:B_{\varepsilon_s}(X_s)\longrightarrow Y_s
\]
is holomorphic, with domain and codomain independent of \(L\).  On real
boundary data it is real analytic.

\section{Representative-valued construction of the nonlinear D--N map}
\label{c3:sec:notes-proof}

Fix $s\ge2$ and put $\varepsilon=\varepsilon_s$. We obtain the
Taylor coefficients of the D--N map by applying the linear normal
trace to the Taylor coefficients of $\widehat V$.
For boundary data $A=(a,b)\in B_\varepsilon(X_s)$, the
holomorphic D--N map has the expansion
\begin{equation}\label{c3n:eqn:DN-taylor}
 \mathcal D_L(A)=\sum_{M\ge1}D_{L,M}[A,\ldots,A],
 \qquad
 D_{L,M}=\frac1{M!}D^M\mathcal D_L(0)
       \in\mathcal L_M(X_s;Y_s).
\end{equation}
The coefficients are symmetric, and $\mathcal L_M$ carries the
norm \eqref{c2:multilinear-operator-norm}.

\begin{theorem}[Representatives for the Taylor coefficients of the nonlinear trace]
\label{c3:thm:trace}
Use $\mathfrak B(E)=\mathfrak D^2_{\tau,R,\rho}(E)$ with
$\tau=\delta/8$, $\delta=1/16$, $R=\rho=1$ and
$L_*=\max\{2,L_0(2,1,1)\}$ as in
Sections~\ref{c3n:sec:measures}--\ref{c3r:sec:trace}.
There is a constant $C_{\rm tr}\ge1$, independent of $M$ and $L$,
such that for every $M\ge1$ there is a symmetric
$T_M\in\mathfrak B(\mathcal L_M(X_s;Y_s))$ satisfying
\[
 \operatorname{Ev}_L T_M=D_{L,M}\quad(L\ge L_*),\qquad
 \|T_M\|\le C_{\rm tr}^M.
\]
\end{theorem}

\begin{proof}
Fix $M\ge1$. We seek a single representative $T_M$ for all $L\ge L_*$.

\proofstep{c3:step:trace-identify}{Identify the Taylor coefficients of the D--N map.}
By Theorem~\ref{c3:thm:solver}\textup{(\ref{c3:item:compatible-solution})},
the compatible solver
$\widehat V:B_{\varepsilon_s}(X_s)\to\mathscr U_s$ is holomorphic.
Write
\[
 S_M=\frac{1}{M!}D^M\widehat V(0)
     \in\mathcal L_M(X_s;\mathscr U_s).
\]
By Theorem~\ref{c3r:thm:normal-trace}, the normal trace has a
representative
$\boldsymbol\Theta\in\mathfrak B\bigl(\mathcal L(\mathscr U_s;Y_s)\bigr)$
such that
\[
 \mathcal D_L(A)=(\operatorname{Ev}_L\boldsymbol\Theta)\widehat V(A)
 \qquad(L\ge L_*).
\]
Since $\operatorname{Ev}_L\boldsymbol\Theta$ is bounded linear,
differentiating at $A=0$ and dividing by $M!$ gives
\[
 D_{L,M}=(\operatorname{Ev}_L\boldsymbol\Theta)\circ S_M.
\]
Here $S_M$ is independent of $L$.

\proofstep{c3:step:trace-construct}{Construct a representative of $D_{L,M}$.}
The preceding identity suggests composing each operator coefficient
of $\boldsymbol\Theta$ with $S_M$. To this end, define
\[
 \begin{gathered}
 J_M:\mathcal L(\mathscr U_s;Y_s)\longrightarrow\mathcal L_M(X_s;Y_s),\\
 J_M(B)[A_1,\ldots,A_M]=B\bigl(S_M[A_1,\ldots,A_M]\bigr).
 \end{gathered}
\]
This map is linear in $B$ and satisfies
$\|J_M(B)\|\le\|B\|\|S_M\|$.

By Proposition~\ref{c2:vector-linear-functoriality}, applying $J_M$
to every atom and every value of each density branch induces a
bounded linear map
\[
 (J_M)_*:\mathfrak B\bigl(\mathcal L(\mathscr U_s;Y_s)\bigr)
 \longrightarrow\mathfrak B\bigl(\mathcal L_M(X_s;Y_s)\bigr).
\]
Define
\[
 T_M=(J_M)_*\boldsymbol\Theta
 \in\mathfrak B\bigl(\mathcal L_M(X_s;Y_s)\bigr).
\]
The symmetry of $S_M$ implies that of $T_M$. Moreover,
Proposition~\ref{c2:vector-linear-functoriality} gives
\[
 \operatorname{Ev}_L T_M
 =J_M(\operatorname{Ev}_L\boldsymbol\Theta)
 =(\operatorname{Ev}_L\boldsymbol\Theta)\circ S_M
 =D_{L,M}.
\]

\proofstep{c3:step:trace-bound}{Establish the geometric norm bound.}
By Theorem~\ref{c3:thm:solver}\textup{(\ref{c3:item:compatible-solution})},
$\|\widehat V(A)\|\le r_s$ for $\|A\|<\varepsilon_s$. For unit vectors
$A_1,\ldots,A_M\in X_s$, consider the holomorphic function
\[
 (z_1,\ldots,z_M)\longmapsto
 \widehat V\left(\sum_{i=1}^M z_iA_i\right)
\]
on the polydisc $|z_i|<\varepsilon_s/M$. The coefficient of
$z_1\cdots z_M$ is $M!S_M[A_1,\ldots,A_M]$. Cauchy's estimate
therefore gives
\[
 \|S_M\|\le\frac{M^M}{M!}\frac{r_s}{\varepsilon_s^M}
 \le r_s\left(\frac{e}{\varepsilon_s}\right)^M,
\]
where $M^M/M!\le e^M$ follows from the exponential series.
Finally, by Proposition~\ref{c2:vector-linear-functoriality},
\[
 \|T_M\|\le\|\boldsymbol\Theta\|\|S_M\|
 \le\|\boldsymbol\Theta\|r_s\left(\frac{e}{\varepsilon_s}\right)^M
 \le C_{\rm tr}^M
\]
for a sufficiently large constant $C_{\rm tr}\ge1$ independent of
$M$ and $L$.
\end{proof}

Recall from the proof of Theorem~\ref{c3:thm:trace} that
\[
 T_M=(J_M)_*\boldsymbol\Theta
 \in\mathfrak B\bigl(\mathcal L_M(X_s;Y_s)\bigr).
\]
Applying its operator coefficients to $A_1,\ldots,A_M\in X_s$
gives the bounded multilinear map
\[
 X_s^M\longrightarrow\mathfrak B(Y_s),\qquad
 (A_1,\ldots,A_M)\longmapsto T_M[A_1,\ldots,A_M].
\]
By Proposition~\ref{c2:vector-linear-functoriality} and
Theorem~\ref{c3:thm:trace},
\[
 \|T_M[A_1,\ldots,A_M]\|_{\mathfrak B(Y_s)}
 \le C_{\rm tr}^M\prod_{i=1}^M\|A_i\|_{X_s}.
\]

Put $\varepsilon_{\rm tr}=\min\{\varepsilon,C_{\rm tr}^{-1}\}$.
Consequently, the series
\[
 \boldsymbol{\mathcal D}(A)=\sum_{M\ge1}T_M[A,\ldots,A]
\]
converges normally on every ball $B_r(X_s)$ with
$0<r<\varepsilon_{\rm tr}$ and defines a holomorphic map
\[
 \boldsymbol{\mathcal D}:B_{\varepsilon_{\rm tr}}(X_s)
 \longrightarrow\mathfrak B(Y_s).
\]

For $L\ge L_*$, the evaluation and constant coefficient maps
\[
 \operatorname{Ev}_L,\ \chi_{Y_s}:\mathfrak B(Y_s)\longrightarrow Y_s
\]
are bounded linear. Summing the geometric bound and applying
evaluation termwise gives, for $A\in B_{\varepsilon_{\rm tr}}(X_s)$,
\begin{equation}\label{c3n:eqn:summary-nonlinear-evaluation}
 \begin{aligned}
 \|\boldsymbol{\mathcal D}(A)\|_{\mathfrak B(Y_s)}
 &\le\frac{C_{\rm tr}\|A\|_{X_s}}{1-C_{\rm tr}\|A\|_{X_s}},\\
 (\operatorname{Ev}_L\circ\boldsymbol{\mathcal D})(A)&=\mathcal D_L(A).
 \end{aligned}
\end{equation}
Similarly, applying the constant coefficient map defines a holomorphic map
\[
 \mathcal D_\infty:=\chi_{Y_s}\circ\boldsymbol{\mathcal D}:
 B_{\varepsilon_{\rm tr}}(X_s)\longrightarrow Y_s
\]
with expansion
\begin{equation}\label{c3n:eqn:limiting-nonlinear-trace}
 \mathcal D_\infty(A)
 =\sum_{M\ge1}\bigl(\chi_{\mathcal L_M(X_s;Y_s)}T_M\bigr)[A,\ldots,A].
\end{equation}

\section{The limiting D--N map}
\label{c3:sec:disks}

Our goal is to identify the limiting D--N map $\mathcal D_\infty$
constructed in Section~\ref{c3:sec:notes-proof} with the pair of D--N
maps of two independent harmonic disk fillings for small real boundary
data.

By \eqref{c3n:eqn:summary-nonlinear-evaluation},
$\boldsymbol{\mathcal D}$ maps each ball $B_r(X_s)$ with
$0<r<\varepsilon_{\rm tr}$ into a bounded subset of $\mathfrak B(Y_s)$.
Proposition~\ref{c2:character-limit-proposition} therefore gives
\begin{equation}\label{c3:eq:fixed-data-neck-limit}
 \mathcal D_L(A)\longrightarrow\mathcal D_\infty(A)
 \quad\text{in }Y_s\quad(L\to\infty)
\end{equation}
uniformly on each such ball.

We first establish existence and uniqueness of the disk fillings.
Let $D=\{z\in\C:|z|<1\}$ with the Euclidean metric. Fix a normal ball
about $o$ whose closure lies in $U_{\rho_N}$ of
Lemma~\ref{c3:lem:small-image}.

\begin{lemma}[Harmonic disk fillings]
\label{c3:lem:disk-fillings}
Fix an integer $s\ge2$ and put $q=s+1/2$. There exists
$\varepsilon_D>0$ such that every $a\in B_{\varepsilon_D}(H^s(S^1,\R^m))$
admits a unique weakly harmonic map $d(a)\in W^{1,2}(D,N)$ with trace
$a$ and values almost everywhere in $U_{\rho_N}$. Its image lies in
the fixed normal ball. In the target coordinates, the solution map
\begin{equation}\label{c3:eq:real-disk-dependence}
 d:B_{\varepsilon_D}\bigl(H^s(S^1,\R^m)\bigr)
       \longrightarrow H^q(D,\R^m),\qquad d(0)=0,
\end{equation}
and the D--N map
\[
 N_d:B_{\varepsilon_D}\bigl(H^s(S^1,\R^m)\bigr)
 \longrightarrow H^{s-1}(S^1,\R^m),\qquad
 N_d(a)=\partial_r d(a)|_{r=1},
\]
are real analytic. For $\mathcal F(v)=(\Delta v+\Gamma(v)(dv,dv),
\operatorname{Tr}v)$, the linearized Dirichlet operator
\[
 D\mathcal F(d(a)):H^q(D,\R^m)
 \longrightarrow H^{q-2}(D,\R^m)\times H^s(S^1,\R^m)
\]
is an isomorphism.
\end{lemma}

\begin{proof}
Since $q-1>1$, Sobolev multiplication and analyticity of $\Gamma$
give real analyticity of $\mathcal F$ near zero. The derivative
$D\mathcal F(0)=(\Delta,\operatorname{Tr})$ is an isomorphism with
inverse $(f,a)\mapsto Ea+G_D^0f$, where $E$ is the Poisson extension
\cite[Chapter~4, Propositions~4.5--4.6]{TaylorSobolev} and $G_D^0$
is the zero-Dirichlet inverse of $\Delta$. Boundary regularity
\cite[Chapter~5, Theorem~1.3 and Section~11]{TaylorPDEI1996} and
interpolation between adjacent integer orders give
$G_D^0:H^t(D)\to H^{t+2}(D)$ boundedly for every real $t\ge0$.

The analytic inverse function theorem gives $d(a)=\mathcal F^{-1}(0,a)$
near zero. By openness of invertibility and Sobolev embedding, we may
shrink $\varepsilon_D$ so that $D\mathcal F(d(a))$ remains invertible
and the images lie in the fixed normal ball.
Lemma~\ref{c3:lem:small-image} gives uniqueness among weakly harmonic
maps with values almost everywhere in $U_{\rho_N}$. The bounded normal
trace $H^q(D)\to H^{s-1}(S^1)$ gives real analyticity of $N_d$.
\end{proof}

To compare the disk and cylinder D--N maps, use the disk coordinates
\begin{equation}\label{c3:eq:disk-end-coordinates}
 z=e^{-t+i\theta},\qquad \zeta=e^{-(L-t)-i\theta}.
\end{equation}
The second coordinate reverses the boundary angle. Since reflection
of the disk preserves harmonicity, uniqueness in
Lemma~\ref{c3:lem:disk-fillings} gives the two fillings
\[
 d_-(a)(z)=d(a)(z),\qquad d_+(b)(\zeta)=d(b)(\overline\zeta).
\]
In particular, $d_-(a)(e^{i\theta})=a(\theta)$ and
$d_+(b)(e^{-i\theta})=b(\theta)$. Reflection leaves the radial
variable unchanged, so in the cylinder's angular coordinate both
outward traces are given by the same map $N_d$,
namely
\[
 \partial_r d_-(a)(e^{i\theta})=N_d(a)(\theta),\qquad
 \partial_r d_+(b)(e^{-i\theta})=N_d(b)(\theta).
\]
At the unit boundary these radial derivatives correspond respectively
to $-\partial_t$ at $t=0$ and $\partial_t$ at $t=L$.

\begin{proposition}[Geometric identification of the limiting trace]
\label{c3:lem:neck-character}
Choose
$0<\varepsilon_{\rm fill}
 \le\min\{\varepsilon_s,\varepsilon_D,\varepsilon_{\rm tr}\}$
small enough that the real cylinder solutions also have image in the
fixed normal ball above.  On
$\|a\|_{H^s}+\|b\|_{H^s}<\varepsilon_{\rm fill}$ with $a,b$ real,
\begin{equation}\label{c3:eq:neck-character-split}
 \mathcal D_\infty(a,b)=\bigl(N_d(a),N_d(b)\bigr).
\end{equation}
Thus the limit $\mathcal D_\infty$ in \eqref{c3:eq:fixed-data-neck-limit},
restricted to $B_{\varepsilon_{\rm fill}}(X_s)$, is the unique
holomorphic extension of the real map
$(a,b)\mapsto\bigl(N_d(a),N_d(b)\bigr)$.
\end{proposition}
\begin{proof}
Fix real boundary data $A=(a,b)$ in the prescribed ball.
Since \eqref{c3:eq:fixed-data-neck-limit} already gives convergence
of the normal traces, it suffices to identify one subsequential limit.
By Theorem~\ref{c3:thm:sobolev-solver}\textup{(\ref{c3:item:cylinder-solution})}
and \eqref{c1:eq:X},
\[
 \|\nabla V_L(A)(t)\|_{H^{s-1}}
 \le C_A\bigl(L^{-1}+e^{-t}+e^{-(L-t)}\bigr).
\]
Squaring and integrating gives a uniform energy bound. Since $s\ge2$,
\eqref{c1:eq:X} also gives a uniform $H^2$ bound on each fixed end
collar, parametrized by $t$ or $L-t$.

A diagonal subsequence converges weakly in $H^2$ and strongly in $H^1$
on every such collar at both ends. Strong $H^1$ convergence allows
passage to the limit in the harmonic map equation, giving two
finite-energy harmonic maps on half-cylinders with the prescribed
boundary values. By conformal invariance and the removable-singularity
theorem \cite[Theorem~3.6, p.~13]{SacksUhlenbeck1981}, they extend
across the disk centers in the coordinates \eqref{c3:eq:disk-end-coordinates}.
Their images lie in the closure of the fixed normal ball, hence in
$U_{\rho_N}$. Lemma~\ref{c3:lem:disk-fillings} therefore identifies
the extensions with $d_-(a)$ and $d_+(b)$.

By the trace theorem, weak $H^2$ convergence gives weak convergence
of the two outward normal derivatives in $H^{1/2}(S^1)$ to $N_d(a)$
and $N_d(b)$ in the cylinder's angular coordinate. Comparing with
the strong limit in $Y_s$ from \eqref{c3:eq:fixed-data-neck-limit}
proves \eqref{c3:eq:neck-character-split}. Since $\mathcal D_\infty$
is holomorphic, it gives the required extension. Uniqueness follows
from the identity theorem on complex lines through pairs of real points.
\end{proof}

\chapter{Global matching and the finite obstruction}
\label{ch:matching}\label{c4:sec:fixed-matching}

The boundary values $x=(a,b)$ will determine three harmonic maps.
Chapter~\ref{ch:neck} gives the solution on the cylinder. For the two
cores, the key observation is that we can choose the cutting circles
so that both Dirichlet problems are locally well posed. The matching
conditions then require the outward normal traces to cancel at each seam.

At infinite length the cylinder is replaced by two disks.
The resulting linearization has index zero. We split off its kernel
and cokernel and apply the holomorphic implicit function theorem to
the augmented equation in the space of representatives. This gives
a holomorphic family of solutions. By treating the perturbation of
the limiting equation as a parameter, we also obtain uniqueness among
all nearby solutions at each sufficiently large length. This ensures
that the zeros of the finite obstruction $\mathcal O(L,p)$ account
for every normalized sequence approaching the reference pair.

We return to the reference configuration $\Omega$ in
\eqref{eq:reference-configuration}. Recall that the two harmonic
spheres $\omega_\pm:S^2\to N$ satisfy
\[
 \omega_-(0)=\omega_+(\infty)=o.
\]
As in Section~\ref{c1:subsec:dn-gluing}, fix an integer $s\ge4$.
Put $q=s+\tfrac12$ and retain the notation $m=\dim N$.
We continue to express boundary values in the target coordinates
near $o$ used in Chapter~\ref{ch:neck}. The core maps themselves may
range throughout $N$.

Recall that for a small cutting radius $r>0$ and $L\ge2$, the two
cores, the cylinder and the scale are given by
\begin{equation}\label{c4:eq:core-domains}
 K_-=\{|z|\ge r\}\cup\{\infty\},\qquad
 K_+=\{|w|\le r^{-1}\},\qquad C_L=[0,L]\times S^1,
\end{equation}
\begin{equation}\label{c4:eq:plumbing-scale}
 \ell=r^2e^{-L}.
\end{equation}
With the boundary parametrizations $z=re^{i\theta}$ and
$w=r^{-1}e^{i\theta}$, the reference boundary data are
\[
 a_*(\theta)=\omega_-(re^{i\theta}),\qquad
 b_*(\theta)=\omega_+(r^{-1}e^{i\theta}).
\]

We now specify the smallness conditions on $r$ needed to apply the
results of Chapter~\ref{ch:neck}. Choose an image radius $d_N>0$ with
$\overline B_N(o,2d_N)\subset U_{\rho_N}$, where $U_{\rho_N}$ is the
ball of Lemma~\ref{c3:lem:small-image}.
Choose a boundary radius $0<\gamma<\varepsilon_{\rm fill}$, where
$\varepsilon_{\rm fill}$ is the radius in
Proposition~\ref{c3:lem:neck-character}.
Require the reference caps
$D_-=\{|z|\le r\}$ and $D_+=\{|w|\ge r^{-1}\}\cup\{\infty\}$ to satisfy
\begin{equation}\label{c4:eq:fixed-cap-tolerances}
 \omega_\pm(D_\pm)\subset B_N(o,d_N/16),\qquad
 \|a_*\|_{H^s}+\|b_*\|_{H^s}<\gamma/4.
\end{equation}
Since $\omega_-$ is smooth at $0$ and $\omega_+$ is smooth at
$\infty$, with $\omega_-(0)=\omega_+(\infty)=o$, both conditions
in \eqref{c4:eq:fixed-cap-tolerances} hold for sufficiently small $r$.

We identify the two cores and the cylinder with subsets of a single
sphere by the global coordinate
\begin{equation}\label{c4:eq:global-coordinate}
 Z=\begin{cases}
 z,&z\in K_-,\\
 re^{-t+i\theta},&(t,\theta)\in C_L,\\
 \ell w,&w\in K_+.
 \end{cases}
\end{equation}
On the twice-punctured sphere put $t=\log(r/|Z|)$ and $\theta=\arg Z$.
Fix a smooth positive function $\lambda$ on $\R$ with
$\lambda(t)=e^{2t}$ for $t\le-2$ and $\lambda(t)=1$ for $t\ge-1$.
Define
\begin{equation}\label{c4:eq:global-metric}
 h_L=\lambda(t)\lambda(L-t)(dt^2+d\theta^2).
\end{equation}
Since $dt^2+d\theta^2=|dZ|^2/|Z|^2$, the metric is
$e^{2L}r^{-2}|dZ|^2$ near $0$ and $r^2|d(1/Z)|^2$ near $\infty$.
It therefore extends smoothly over the sphere and is conformal to
the round metric. It agrees with the flat cylindrical metric for
$-1\le t\le L+1$.

Denote the restrictions of $h_L$ to the cores by $h_\pm$. Away from
the poles we have
\[
 t=\log(r/|z|)\le0\quad\text{on }K_-,\qquad
 L-t=\log(r|w|)\le0\quad\text{on }K_+.
\]
Thus the conformal factors reduce to $\lambda(t)$ on $K_-$ and
$\lambda(L-t)$ on $K_+$. For fixed $r$ both core metrics are
independent of $L$.

\section{Choosing the cutting circles and solving on the cores}
\label{c4:sec:core-charts}

It suffices to work on one core at a time. Suppressing the sign, write
\[
 K=K_\pm(r),\qquad h=h_\pm,\qquad
 \omega=\omega_\pm|_K,\qquad \mathcal E=\omega^*TN.
\]
We denote the boundary value by $a$ and the reference value by
$a_*=\omega|_{\partial K}$.

To solve the Dirichlet problem near $\omega$, we first linearize the
harmonic map equation with the boundary value held fixed. Write a
nearby map as $u=\exp_\omega V$ for a small section
$V\in H^q(K,\mathcal E)$. Let $\mathcal P_V$ denote parallel transport
from $u$ back to $\omega$ along the geodesics
$\sigma\mapsto\exp_\omega(\sigma V)$. The harmonic map equation is
$\mathcal T(V)=0$, where
\begin{equation}\label{c4:eq:transported-tension}
 \mathcal T(V)=\mathcal P_V\tau_h(\exp_\omega V)
       \in H^{q-2}(K,\mathcal E).
\end{equation}
Since $u|_{\partial K}=a_*$ is equivalent to $V|_{\partial K}=0$, put
\[
 X_0=\{v\in H^q(K,\mathcal E):v|_{\partial K}=0\},\qquad
 Y_0=H^{q-2}(K,\mathcal E).
\]
The linearization at $\omega$ with fixed boundary value is the
Dirichlet Jacobi operator
\begin{equation}\label{c4:eq:core-section-spaces}
 J=D\mathcal T(0)|_{X_0}:X_0\longrightarrow Y_0.
\end{equation}
In a local $h$-orthonormal frame $\xi_1,\xi_2$ of $TK$, we have
\[
 Jv=\Delta^\nabla v+
       \sum_{\alpha=1}^2R^N(v,d\omega(\xi_\alpha))d\omega(\xi_\alpha).
\]
Here $\nabla$ is the pullback connection on $\mathcal E$, and
\[
 \Delta^\nabla v
 =\sum_{\alpha=1}^2\left(
   \nabla_{\xi_\alpha}\nabla_{\xi_\alpha}v
   -\nabla_{\nabla^h_{\xi_\alpha}\xi_\alpha}v
 \right),
\]
where $\nabla^h$ is the Levi-Civita connection of $h$.

\begin{lemma}[Choice of radius]\label{c4:lem:cut-radius}
For either reference sphere, the core $K=K_\pm(r)$ admits a nonzero
Dirichlet Jacobi field for only finitely many radii $r\in(0,1)$.
For every other radius, the operator $J:X_0\to Y_0$ in
\eqref{c4:eq:core-section-spaces} is an isomorphism.
In particular, one can choose a common radius $r$ satisfying
\eqref{c4:eq:fixed-cap-tolerances} for which the Dirichlet Jacobi
operators on both cores are invertible.
\end{lemma}
\begin{proof}
Fix one reference sphere $\omega_\pm$ and write $K(r)=K_\pm(r)$.
To compare different radii, we use the fixed round metric $h_{\rm rd}$
on this sphere. On $K(r)$ the core metric is $h=e^{2f_r}h_{\rm rd}$.
Linearizing the conformal transformation law for the tension in
dimension two gives
\[
 J_h=e^{-2f_r}J_{\rm rd}.
\]
Since multiplication by $e^{-2f_r}$ is an isomorphism of $Y_0$,
this change of metric preserves both the kernel and invertibility.

On each fixed core $K(r)$, the Dirichlet realization of $J_{\rm rd}$
is self-adjoint in $L^2$. By standard elliptic boundary value theory,
$J_{\rm rd}:X_0\to Y_0$ is Fredholm of index zero. It therefore suffices
to show that its kernel is nontrivial for only finitely many radii.

Let $Q$ be the second variation of the energy at $\omega_\pm$ on
the whole round sphere. For each exceptional radius $r$, choose a
nonzero Dirichlet Jacobi field on $K(r)$ and denote its zero extension
by $V_r\in H^1(S^2,\omega_\pm^*TN)$. If $r\le r'$, then
$K(r')\subseteq K(r)$, so we can test the Jacobi equation on $K(r)$
against $V_{r'}|_{K(r)}$, which has zero trace. By symmetry,
$Q(V_r,V_{r'})=0$ for all exceptional $r,r'$. By elliptic
spectral theory on $S^2$, $Q$ has finite Morse index and nullity.
Since $Q$ vanishes on the span of the $V_r$, the dimension of this
span is bounded by the sum of the index and nullity.

The fields $V_r$ are linearly independent. Indeed, in a nontrivial
finite relation, the field on the largest core with nonzero coefficient
would vanish on an open annulus just inside its boundary, where all
other terms vanish. In isothermal coordinates and a smooth local bundle
frame, the Jacobi equation gives $|\Delta V|\le C(|\partial V|+|V|)$.
Unique continuation for systems \cite[Remark~3, p.~248]{Aronszajn1957}
would then force this field to vanish on the entire core, a contradiction.
Both exceptional sets are therefore finite. Choose $r$ satisfying
\eqref{c4:eq:fixed-cap-tolerances} outside their union.
\end{proof}

Fix such a radius $r$ from now on. Constants in the estimates on the
cores may depend on $r$.

To compute the outward normal derivatives, introduce the coordinates
\[
 y_-=-t=\log(|z|/r),\qquad y_+=t-L=-\log(r|w|).
\]
Each $y_\pm$ increases into its core, and \eqref{c4:eq:global-metric}
gives $h_\pm=dy_\pm^2+d\theta^2$ for $0\le y_\pm\le1$. Hence
\begin{equation}\label{c4:eq:core-normal-derivative}
 N_{K_\pm}(u)=du(\nu_{h_\pm})
       =-\partial_{y_\pm}u\big|_{\partial K_\pm}.
\end{equation}
We express both the boundary values and the outward normal traces in
the same normal coordinates centered at $o$ as in Chapter~\ref{ch:neck}.

\begin{theorem}[The Dirichlet problem on a fixed core]
\label{c4:thm:core}
For $a$ near $a_*$ in $H^s$ there is a unique harmonic map $u_K(a)$
near $\omega$ in $H^q$ with boundary value $a$. The maps
\[
 a\longmapsto\exp_\omega^{-1}u_K(a)\in H^q(K,\mathcal E),\qquad
 a\longmapsto\nu_K(a)=N_K(u_K(a))\in H^{s-1}(S^1,\R^m)
\]
are real analytic. The D--N map $\nu_K$ extends holomorphically
after complexification.
\end{theorem}
\begin{proof}
As for the disk in Section~\ref{c3:sec:disks}, we solve for the equation
and the trace together. With $\chi$ the fixed normal chart at $o$
and $u(V)=\exp_\omega V$, set
\[
 \mathcal F_K(V)=\bigl(\mathcal T(V),(\chi\circ u(V))|_{\partial K}\bigr)
          \in Y_0\times H^s(S^1,\R^m).
\]
By Proposition~\ref{app:prop:core-analyticity} in
Appendix~\ref{app:ch:core-analyticity}, $\mathcal F_K$ is real
analytic near $0$ in $H^q(K,\mathcal E)$. Since $d(\exp_p)_0$ is
the identity, in the boundary coordinate frame we have
\[
 D\mathcal F_K(0)v=\bigl(D\mathcal T(0)v,\operatorname{Tr}v\bigr).
\]

Let $R:H^s(S^1,\R^m)\to H^q(K,\mathcal E)$ be a bounded right
inverse of the trace. Since $D\mathcal T(0)$ agrees with $J$ on
$X_0$, Lemma~\ref{c4:lem:cut-radius} gives
\[
 \bigl(D\mathcal F_K(0)\bigr)^{-1}(f,\varphi)
 =R\varphi+J^{-1}\bigl(f-D\mathcal T(0)R\varphi\bigr).
\]

As $\mathcal F_K(0)=(0,a_*)$, the analytic inverse function theorem
gives the unique nearby solution
$\exp_\omega^{-1}u_K(a)=\mathcal F_K^{-1}(0,a)$.
By Proposition~\ref{app:prop:core-analyticity}, $\chi\circ u_K(a)$
depends real analytically on $a$ in $H^q$ near the boundary.
The bounded normal trace $H^q\to H^{s-1}$ in
\eqref{c4:eq:core-normal-derivative} then gives the asserted
analyticity and local holomorphic extension of $\nu_K$.
\end{proof}

\section{Gluing and the limiting linearization}
\label{c4:sec:matching-ift}

We now match the two core solutions to the cylinder solution.
With respect to the metric $h_L$ in \eqref{c4:eq:global-metric},
the cylinder traces in \eqref{c3:eq:cylinder-normal-trace} and the
core traces in \eqref{c4:eq:core-normal-derivative} are outward
unit normal derivatives on the respective pieces.

Write $\nu_\pm=\nu_{K_\pm}$ for the core D--N maps. Use the real
boundary spaces
\begin{equation}\label{c4:eq:matching-spaces}
 X=H^s(S^1,\R^m)^2,\qquad Y=H^{s-1}(S^1,\R^m)^2,\qquad
 x=(a,b),\quad x_*=(a_*,b_*).
\end{equation}
Choose an open neighborhood $U\subset X$ of $x_*$ on which the core
inverses are defined and
$\|x\|_X<\gamma<\varepsilon_{\rm fill}$ on $U$. For $x=(a,b)\in U$ define
\begin{equation}\label{c4:eq:fixed-matching-system}
 F_L(x)=F^{\rm core}(x)+\mathcal D_L(x),\qquad
 F^{\rm core}(a,b)=\bigl(\nu_-(a),\nu_+(b)\bigr).
\end{equation}
By Theorems~\ref{c4:thm:core} and~\ref{c3:thm:solver} these maps
are real analytic from $U$ to $Y$ for every $L\ge2$.

\begin{lemma}[The matching equation]
\label{c4:lem:matching}
For $L\ge2$ and $x=(a,b)\in U$, define $u_{L,x}:S^2\to N$ in the
global coordinate \eqref{c4:eq:global-coordinate} by
\[
 u_{L,x}(Z)=
 \begin{cases}
 u_{K_-}(a)(Z),& |Z|\ge r,\\[2pt]
 V_L(a,b)\bigl(\log(r/|Z|),\arg Z\bigr),& \ell/r\le |Z|\le r,\\[2pt]
 u_{K_+}(b)(Z/\ell),& |Z|\le\ell/r,
 \end{cases}
 \qquad \ell=r^2e^{-L}.
\]
Then $u_{L,x}$ is harmonic if and only if $F_L(x)=0$.
\end{lemma}
\begin{proof}
The boundary values agree at each cutting circle, so
$u_{L,x}\in W^{1,2}(S^2,N)$. Since each piece is harmonic,
integration by parts shows that $u_{L,x}$ is weakly harmonic if
and only if the outward normal derivatives cancel at both cutting
circles. This is precisely the equation $F_L(x)=0$. Weakly harmonic
maps from surfaces are smooth.
\end{proof}

Define $F_\infty:U\to Y$ by replacing $\mathcal D_L$ with
$\mathcal D_\infty$ in \eqref{c4:eq:fixed-matching-system}.
It is real analytic by the holomorphy of $\mathcal D_\infty$ and
the analyticity of the core maps.
Proposition~\ref{c3:lem:neck-character} gives
\begin{equation}\label{c4:eq:limiting-matching-map}
 F_\infty(x)=\bigl(\nu_-(a)+N_d(a),\ \nu_+(b)+N_d(b)\bigr).
\end{equation}
To check $F_\infty(x_*)=0$, write the reference caps as unit disks
in the coordinates
\begin{equation}\label{c4:eq:normalized-cap-coordinates}
 \xi_-=z/r\quad\text{on }D_-,\qquad
 \xi_+=1/(rw)\quad\text{on }D_+.
\end{equation}
Their boundary coordinates are $e^{i\theta}$ and $e^{-i\theta}$,
as in \eqref{c3:eq:disk-end-coordinates}.

By Theorem~\ref{c4:thm:core} the core solutions at $a_*,b_*$
are the restrictions of $\omega_-,\omega_+$ to $K_-,K_+$.
In the normalized cap coordinates, Lemma~\ref{c3:lem:small-image}
identifies $d_-(a_*)$ and $d_+(b_*)$ with the corresponding
restrictions of $\omega_-$ and $\omega_+$.

The coordinates $\xi_\pm$ extend across the cutting circles and satisfy
$y_\pm=\log|\xi_\pm|$ near each circle. By \eqref{c4:eq:core-normal-derivative}
the outward unit normals therefore satisfy
\[
 \nu_{D_\pm}=\partial_{|\xi_\pm|}=\partial_{y_\pm}=-\nu_{h_\pm}
 \qquad\text{on }|\xi_\pm|=1.
\]
Thus the outward normal traces of $\omega_\pm$ on the core and the
cap cancel, proving $F_\infty(x_*)=0$.

Differentiating at $x_*$ gives
\begin{equation}\label{c4:eq:limiting-derivative}
 \begin{aligned}
 A&=DF_\infty(x_*)=\operatorname{diag}(B_-,B_+),\\
 B_-&=D\nu_-(a_*)+DN_d(a_*),\qquad
 B_+=D\nu_+(b_*)+DN_d(b_*).
 \end{aligned}
\end{equation}

\begin{lemma}[The limiting matching operator]
\label{c4:lem:fixed-fredholm}
Each block $B_\pm:H^s\to H^{s-1}$ is a compact perturbation of
$2|D_\theta|$. Consequently, $A:X\to Y$ is Fredholm of index zero.
\end{lemma}
\begin{proof}
Each block in \eqref{c4:eq:limiting-derivative} is the sum of the
linearized D--N maps of a core and its cap.

\proofstep{c4:step:boundary-estimate}{Reduction to a boundary estimate.}
Let $T$ be any of the four maps. We compare it with the harmonic
D--N operator of the Euclidean unit disk, acting componentwise by
\[
 |D_\theta|\varphi
 =\sum_{n\in\mathbb Z}|n|\,\widehat\varphi(n)e^{in\theta}
\]
(see \cite[Example~7.1.3 and Remark~7.1.5]{LevitinMangoubiPolterovich2023}).
We claim that
\[
 \|(T-|D_\theta|)\varphi\|_{H^s}\le C\|\varphi\|_{H^s}.
\]
Since $H^s(S^1)\hookrightarrow H^{s-1}(S^1)$ is compact, this estimate
makes $T-|D_\theta|$ compact from $H^s$ to $H^{s-1}$. Adding the two
terms in each block gives the asserted compact perturbation.
For the general principal symbol calculation see
\cite[Lemma~3.2 and Proposition~3.3]{Cekic2020}.

\proofstep{c4:step:harmonic-extension}{Comparison with the harmonic extension.}
To estimate the difference of the normal derivatives, we compare
the two extensions near the boundary. Let $V$ be the variation of the
harmonic map induced by the boundary variation $\varphi$.
By Theorem~\ref{c4:thm:core} for a core and
\eqref{c3:eq:real-disk-dependence} for a cap,
\[
 \|V\|_{H^q}\le C\|\varphi\|_{H^s},\qquad q=s+\tfrac12.
\]
Use the inward coordinate $y=y_\pm$ on a core and $y=-\log|\xi_\pm|$
on a cap. The coordinate $\zeta=e^{-y+i\theta}$ identifies a
neighborhood of the boundary with an annulus in the unit disk $D$.
It is conformal, possibly reversing orientation, and takes the
outward unit normal to $\partial_\rho$ at $\rho=|\zeta|=1$.

In the fixed target coordinates the variation satisfies
\[
 \Delta V+B_1V=0,\qquad
 V|_{\rho=1}=\varphi,\qquad \partial_\rho V|_{\rho=1}=T\varphi.
\]
Here $\Delta$ is the Euclidean Laplacian and $B_1$ has order at most
one. Indeed, writing $u_0$ for the reference map on this piece and
using Cartesian coordinates on the annulus, we have
\[
 B_1V=\sum_{j=1}^2\bigl(
 D\Gamma(u_0)[V](\partial_j u_0,\partial_j u_0)
 +2\Gamma(u_0)(\partial_j u_0,\partial_j V)\bigr).
\]

Let $P_D\varphi$ be the componentwise harmonic extension of $\varphi$
to $D$. Choose a smooth cutoff $\eta$ equal to one near $\rho=1$
and zero near the inner edge of the annulus. Extend $\eta V$ by zero
to $D$ and put $W=\eta V-P_D\varphi$. Then
\[
 W|_{\rho=1}=0,\qquad
 \partial_\rho W|_{\rho=1}=(T-|D_\theta|)\varphi.
\]
To estimate this normal trace in $H^s$, we show that $W$ belongs to
$H^{q+1}(D)$. We have
\[
 \Delta W=[\Delta,\eta]V-\eta B_1V,
\]
and both terms involve at most one derivative of $V$. The estimate
for the zero-Dirichlet inverse $G_D^0$ in Section~\ref{c3:sec:disks}
therefore gives
\[
 \|W\|_{H^{q+1}(D)}
 \le C\|\Delta W\|_{H^{q-1}(D)}
 \le C\|V\|_{H^q}
 \le C\|\varphi\|_{H^s}.
\]
Taking the normal trace gives the estimate in
Step~\ref{c4:step:boundary-estimate}, since $q+1-3/2=s$.

\proofstep{c4:step:matching-index}{The Fredholm index.}
By the Fourier formula, $2|D_\theta|:H^s\to H^{s-1}$ vanishes on
constants and is an isomorphism between the mean-zero subspaces.
Its index is therefore zero. Stability under compact perturbations
gives index zero for each $B_\pm$, hence also for their direct sum $A$.
\end{proof}

\smallskip\noindent\emph{Remark.}
Restriction to the cutting circles identifies the direct sum of
the spaces of Jacobi fields along $\omega_-$ and $\omega_+$ on the
two reference spheres with $\ker A$. We will not need this
identification.
\smallskip

By Lemma~\ref{c4:lem:fixed-fredholm},
\[
 h:=\dim\ker A=\operatorname{codim}_Y\operatorname{ran}A<\infty.
\]
In fact, $h>0$. Since $\omega_-$ is nonconstant and infinitesimal
rotations span each tangent space of $S^2$, we can choose a
one-parameter group of rotations $\phi_t$ such that
$\left.\frac{d}{dt}\right|_{t=0}(\omega_-\circ\phi_t)\ne0$.
Let $a_t$ be the trace of $\omega_-\circ\phi_t$ on the cutting circle.
For small $|t|$, uniqueness in Theorem~\ref{c4:thm:core} and
Lemma~\ref{c3:lem:disk-fillings} identifies the restrictions of this
harmonic sphere to the core and cap with $u_{K_-}(a_t)$ and $d_-(a_t)$,
respectively. Their outward normal derivatives cancel, so
$F_\infty(a_t,b_*)=0$. Differentiating at $t=0$ gives
$A(\dot a_0,0)=0$. If $\dot a_0=0$, differentiability of both solution
maps would force the variation to vanish on both pieces. Thus
$(\dot a_0,0)$ is a nonzero element of $\ker A$.

Since $A$ has a nontrivial kernel, we augment the matching equation
so that the limiting linearization becomes invertible.
Choose bounded linear maps
\[
 E:\R^h\to Y,\qquad P:X\to\R^h
\]
such that $E$ maps $\R^h$ isomorphically onto a complement of
$\operatorname{ran}A$ in $Y$ and $P|_{\ker A}$ is an isomorphism.

For $p\in\R^h$, consider the augmented matching equation
\[
 F_L(x)+E\lambda=0,\qquad P(x-x_*)=p.
\]
In Section~\ref{c4:sec:quantitative-matching} we solve the corresponding
equation in the decorated algebra. The resulting representatives of
$x-x_*$ and $\lambda$ depend holomorphically on $p$ near $0\in\C^h$.
For each sufficiently large $L$, evaluation yields the unique solution
near $(x_*,0)$. The original matching equation is recovered when
$\lambda=0$.

\begin{lemma}[The augmented inverse]
\label{c4:lem:augmented-inverse}
The operator
\begin{equation}\label{c4:eq:matching-augmented-inverse}
 \mathcal A=\begin{pmatrix}A&E\\P&0\end{pmatrix}
 :X\oplus\R^h\longrightarrow Y\oplus\R^h
\end{equation}
is invertible. If $Q$ projects onto $\operatorname{ran}E$ along
$\operatorname{ran}A$, $K=(P|_{\ker A})^{-1}$, and
$G=(A|_{\ker P})^{-1}:\operatorname{ran}A\to\ker P$, then
\begin{equation}\label{c4:eq:augmented-inverse-formula}
 \mathcal A^{-1}(f,p)=
           \bigl(G(I-Q)f+Kp,\ E^{-1}Qf\bigr).
\end{equation}
\end{lemma}
\begin{proof}
If $Ax=f$, then $x-KPx\in\ker P$ and $A(x-KPx)=f$.
Thus $A|_{\ker P}$ maps onto $\operatorname{ran}A$. It is
injective since $P|_{\ker A}$ is injective. It has bounded inverse
by the bounded inverse theorem. In the equation
$\mathcal A(x,\lambda)=(f,p)$, projection by $Q$ gives
$E\lambda=Qf$. Then $x-Kp\in\ker P$ and
$A(x-Kp)=(I-Q)f$, which gives the displayed inverse.
\end{proof}

\section{Solving the augmented matching equation}
\label{c4:sec:quantitative-matching}

Our aim is to solve the family of augmented matching equations
\[
 F_L(x)+E\lambda=0,\qquad P(x-x_*)=p
\]
for all sufficiently large $L$ and all $p$ in a fixed neighborhood
of zero. We seek a single pair of representatives for $x-x_*$
and $\lambda$, depending holomorphically on $p$, whose evaluations
give the solutions at all these lengths.

We first write the family as one equation in the representative
spaces of Chapter~\ref{ch:laplace}. After rescaling the length by
$L=DT$, we obtain a small perturbation of the limiting equation
and apply the implicit function theorem in these spaces. For the
reconstruction in Section~\ref{c4:sec:geometric-coverage}, we also
prove uniqueness among all nearby solutions at each fixed length.

\subsection{The augmented matching equation in representative spaces}
\label{c4:subsec:representative-matching}

Recall from \eqref{c4:eq:fixed-matching-system} that
$F_L=F^{\rm core}+\mathcal D_L$. All the dependence on $L$ lies in
the cylinder D--N map $\mathcal D_L$. By \eqref{c3n:eqn:DN-taylor}
and Theorem~\ref{c3:thm:trace},
\[
 \mathcal D_L(x)=\sum_{m\ge1}
       (\operatorname{Ev}_L T_m)[x,\ldots,x],
 \qquad \|T_m\|\le C_{\rm tr}^m
 \quad (L\ge L_*,\ \|x\|<\varepsilon_{\rm tr}).
\]
In this section, we omit the coefficient-space subscript on $\chi_W$
whenever the space is clear.
We may choose the symmetric representatives $T_m$ in
Theorem~\ref{c3:thm:trace} so that $T_m^*=T_m$. Indeed, the nonlinear
Dirichlet-to-Neumann map $\mathcal D_L$ takes real boundary data to
real normal derivatives. Hence its Taylor coefficients satisfy
$D_{L,m}^*=D_{L,m}$ under the conjugation \eqref{c2:operator-conjugation}.
For real $L\ge L_*$, \eqref{c2:conjugation-evaluation} gives
\[
 \operatorname{Ev}_L(T_m^*)=(\operatorname{Ev}_L T_m)^*=D_{L,m}.
\]
We therefore replace each $T_m$ by $(T_m+T_m^*)/2$. This preserves
symmetry, all the above evaluations and their limit $\chi T_m$.
Since conjugation is isometric, the norm does not increase.

In Section~\ref{c3:sec:notes-proof} the boundary data were fixed.
Here the boundary data vary with $L$, so we substitute a
representative for $x$ in the series.

Complexify the spaces and operators of
Section~\ref{c4:sec:matching-ift}, so that $X_\C=X_s$ and $Y_\C=Y_s$.
With the parameters of Theorem~\ref{c3:thm:trace}, write
\[
 \mathfrak B(W)=\mathfrak D^2_{\tau,R_{\rm alg},\rho}(W),\qquad
 \mathcal X=\mathfrak B(X_\C),\quad
 \mathcal Y=\mathfrak B(Y_\C),\quad
 \mathcal L=\mathfrak B(\C^h).
\]
Here $R_{\rm alg}$ is the weight $R$ of that theorem. We use sum
norms on direct sums. Recall that $\iota_W:W\to\mathfrak B(W)$,
$v\mapsto(v\delta_0,0,\ldots)$, is an isometry and
$\operatorname{Ev}_L\circ\iota_W=\operatorname{id}_W$ for every admissible $L$.
We omit the subscript when the space is clear.

The core map is independent of $L$, so we represent its Taylor
coefficients $C_j=D^jF^{\rm core}(x_*)/j!\in\mathcal L_j(X_\C;Y_\C)$
by $\iota C_j$. For $\eta>0$ to be chosen below, set
$V=B_\eta(\iota x_*)\subset\mathcal X$. For $\boldsymbol x\in V$, write
$\boldsymbol u=\boldsymbol x-\iota x_*$ and define the maps
$\boldsymbol F^{\rm core},\boldsymbol F:V\to\mathcal Y$ by
\[
 \begin{aligned}
 \boldsymbol F^{\rm core}(\boldsymbol x)
   &=\sum_{j\ge0}(\iota C_j)[\boldsymbol u,\ldots,\boldsymbol u],\\
 \boldsymbol F(\boldsymbol x)
   &=\boldsymbol F^{\rm core}(\boldsymbol x)
       +\sum_{m\ge1}T_m[\boldsymbol x,\ldots,\boldsymbol x].
 \end{aligned}
\]
The brackets denote substitution as in Theorem~\ref{c2:operator-substitution}.

By Proposition~\ref{c2:vector-linear-functoriality}, applying $E$
and $P$ to coefficients gives bounded linear maps
$E_*:\mathcal L\to\mathcal Y$ and $P_*:\mathcal X\to\mathcal L$.
The parameter $p\in\C^h$ is independent of $L$, so we take
$\boldsymbol p=\iota p$. The augmented equation for the unknowns
$(\boldsymbol x,\boldsymbol\lambda)\in V\times\mathcal L$ is
\begin{equation}\label{c4:eq:measure-augmented-matching}
 \boldsymbol F(\boldsymbol x)+E_*\boldsymbol\lambda=0,\qquad
 P_*(\boldsymbol x-\iota x_*)=\boldsymbol p.
\end{equation}

Consider first the series defining $\boldsymbol F^{\rm core}$.
By Theorem~\ref{c4:thm:core}, $F^{\rm core}$ is holomorphic near
$x_*$ in $X_\C$. Thus for sufficiently small $\eta>0$,
\[
 \sum_{j\ge0}\|C_j\|\eta^j<\infty .
\]
Since $\|\iota C_j\|=\|C_j\|$ and $\|\boldsymbol u\|_{\mathcal X}<\eta$,
\eqref{c2:operator-substitution-bound} gives normal convergence in
$\mathcal Y$ on $V$. Hence $\boldsymbol F^{\rm core}$ is bounded
and holomorphic on $V$.

For the cylinder series, recall that the cutting radius $r$ was
chosen in \eqref{c4:eq:fixed-cap-tolerances} so that
$\|x_*\|_X<\gamma/4$, where $\gamma<\varepsilon_{\rm fill}
\le\varepsilon_{\rm tr}$. We may therefore decrease $\eta$ so that
$\|x_*\|_X+\eta<\varepsilon_{\rm tr}\le C_{\rm tr}^{-1}$.
For $\boldsymbol x\in V$, \eqref{c2:operator-substitution-bound} gives
\begin{equation}\label{c4:eq:cylinder-series-bound}
 \|T_m[\boldsymbol x,\ldots,\boldsymbol x]\|_{\mathcal Y}
 \le \|T_m\|\|\boldsymbol x\|_{\mathcal X}^m
 \le \kappa^m,\qquad
 \kappa:=C_{\rm tr}(\|x_*\|_X+\eta)<1.
\end{equation}
Thus the cylinder series also converges normally on $V$, and
$\boldsymbol F:V\to\mathcal Y$ is bounded and holomorphic.

Finally, we recover the augmented matching equation at each length
$L\ge L_*$. Recall that $U\subset X$ is the real neighborhood of
$x_*$ on which the maps $F_L$ were defined in
\eqref{c4:eq:fixed-matching-system}. Decrease $\eta$ further if
necessary so that $B_\eta(x_*)\cap X\subset U$. For
$\boldsymbol x\in V$, put $x=\operatorname{Ev}_L\boldsymbol x$.
By Theorem~\ref{c2:vector-decorated-evaluation-theorem},
\[
 \|x-x_*\|_{X_\C}
 =\|\operatorname{Ev}_L(\boldsymbol x-\iota x_*)\|_{X_\C}
 \le\|\boldsymbol x-\iota x_*\|_{\mathcal X}<\eta .
\]
Thus $x$ lies in the domain of the holomorphic extension of $F_L$,
and $x\in U$ whenever $x$ is real. Evaluating both series term by
term using \eqref{c2:operator-evaluation-identity} gives
\[
 \operatorname{Ev}_L\bigl(\boldsymbol F(\boldsymbol x)\bigr)
 =F^{\rm core}(x)+\mathcal D_L(x)=F_L(x).
\]
By \eqref{c2:linear-push-through}, evaluation of
\eqref{c4:eq:measure-augmented-matching} therefore gives
\[
 F_L(x)+E\lambda=0,\qquad P(x-x_*)=p,\qquad
 \lambda=\operatorname{Ev}_L\boldsymbol\lambda .
\]

\subsection{The limiting equation and small perturbations}
\label{c4:subsec:matching-perturbation}

We use the nonlinear matching map at infinite length as the base
point for the perturbation. By \eqref{c3n:eqn:limiting-nonlinear-trace}
the Taylor coefficients of $\mathcal D_\infty$ at zero are $\chi T_m$.
Replacing $T_m$ by the constant representative $\iota\chi T_m$ gives
\[
 \boldsymbol F_\infty:V\to\mathcal Y,\qquad
 \boldsymbol F_\infty(\boldsymbol x)
  =\boldsymbol F^{\rm core}(\boldsymbol x)
     +\sum_{m\ge1}(\iota\chi T_m)[\boldsymbol x,\ldots,\boldsymbol x].
\]
The same bounds apply since $\|\chi T_m\|\le\|T_m\|$. On constant
arguments all terms are constant representatives, so
$\boldsymbol F_\infty(\iota x)=\iota F_\infty(x)$ for
$x\in B_\eta(x_*)$. The limiting equation is
\begin{equation}\label{c4:eq:limiting-representative-matching}
 \boldsymbol F_\infty(\boldsymbol x)+E_*\boldsymbol\lambda=0,\qquad
 P_*(\boldsymbol x-\iota x_*)=\boldsymbol p.
\end{equation}
At $p=0$ it has the solution $(\iota x_*,0)$, since
$F_\infty(x_*)=0$.

To compute the linearization, recall that substitution of a constant
operator representative gives $(\iota S)[\boldsymbol v]=S_*\boldsymbol v$.
Indeed, convolution with the degree-zero atom at zero leaves the
action and decoration degree unchanged. Differentiating term by
term at $\iota x_*$ in the direction $\boldsymbol v\in\mathcal X$ gives
\[
 \begin{aligned}
 D\boldsymbol F_\infty(\iota x_*)\boldsymbol v
   &= (\iota C_1)[\boldsymbol v]
       +\sum_{m\ge1}m(\iota\chi T_m)
           [\iota x_*,\ldots,\iota x_*,\boldsymbol v]\\
   &= (DF_\infty(x_*))_*\boldsymbol v=A_*\boldsymbol v.
 \end{aligned}
\]
Here $A=DF_\infty(x_*)$ is the operator defined in
\eqref{c4:eq:limiting-derivative}.
The linearization of \eqref{c4:eq:limiting-representative-matching}
in the unknowns is consequently
\[
 \mathcal A_*=\begin{pmatrix}A_*&E_*\\ P_*&0\end{pmatrix}
 :\mathcal X\oplus\mathcal L\longrightarrow\mathcal Y\oplus\mathcal L.
\]
This is the coefficientwise extension of the augmented operator
$\mathcal A$ in \eqref{c4:eq:matching-augmented-inverse}.
Applying the inverse formula \eqref{c4:eq:augmented-inverse-formula}
coefficientwise gives a bounded inverse $(\mathcal A^{-1})_*$,
since coefficientwise application preserves sums, compositions
and identities.

We perturb the first equation in
\eqref{c4:eq:limiting-representative-matching} by adding
$R(\boldsymbol x)$. We measure the size of $R$ in the Banach space
of bounded holomorphic maps
\[
 \mathscr H=H^\infty(V;\mathcal Y),\qquad
 \|R\|_{\mathscr H}=\sup_{\boldsymbol x\in V}\|R(\boldsymbol x)\|_{\mathcal Y}.
\]
The convergence $F_L\to F_\infty$
concerns the evaluated maps. The norm
$\|\boldsymbol F-\boldsymbol F_\infty\|_{\mathscr H}$ is independent
of the length at which we evaluate. To make the perturbation small
in this norm, we rescale the length by $L=DT$.

Write $\mathcal T_D$ for the integer dilation $T_D$ of
\eqref{c2:integer-dilation} to distinguish it from the cylinder
coefficients $T_m$. Since
$\operatorname{Ev}_T\circ\mathcal T_D=\operatorname{Ev}_{DT}$
by \eqref{c2:dilation-evaluation}, we dilate just these coefficients
and put
\[
 \boldsymbol F_D(\boldsymbol x)
  =\boldsymbol F^{\rm core}(\boldsymbol x)
     +\sum_{m\ge1}(\mathcal T_DT_m)[\boldsymbol x,\ldots,\boldsymbol x],
 \qquad R_D=\boldsymbol F_D-\boldsymbol F_\infty.
\]

\begin{lemma}[Approximation after integer dilation]
\label{c4:lem:small-perturbation}
For all sufficiently large integers $D$, the map $\boldsymbol F_D$
belongs to $\mathscr H$, respects conjugation and satisfies
\begin{equation}\label{c4:eq:substitution-evaluation}
 (\operatorname{Ev}_T\circ\boldsymbol F_D)(\boldsymbol x)
    =F_{DT}(\operatorname{Ev}_T\boldsymbol x)
 \qquad (\boldsymbol x\in V,\ T\ge L_0(2,\rho,R_{\rm alg}),\ DT\ge L_*).
\end{equation}
Moreover, with $\epsilon_D$ from \eqref{c2:dilation-bound} and
$\kappa$ from \eqref{c4:eq:cylinder-series-bound},
\[
 \|R_D\|_{\mathscr H}
    \le\epsilon_D\,\frac{\kappa}{1-\kappa}
    \longrightarrow0\qquad(D\to\infty).
\]
\end{lemma}
\begin{proof}
The core contributions cancel, leaving
\[
 R_D(\boldsymbol x)=\sum_{m\ge1}(\mathcal T_DT_m-\iota\chi T_m)
      [\boldsymbol x,\ldots,\boldsymbol x].
\]
By Theorem~\ref{c2:lem:vector-dilation} the same $\epsilon_D$
works in every coefficient space
$\mathcal L_m(X_\C;Y_\C)$, so
\[
 \|\mathcal T_DT_m-\iota\chi T_m\|
       \le\epsilon_D\|T_m\|\le\epsilon_D C_{\rm tr}^m.
\]
By \eqref{c2:operator-substitution-bound} the $m$th term of
$R_D(\boldsymbol x)$ has norm at most $\epsilon_D\kappa^m$ on $V$.
Summation gives normal convergence and the asserted norm bound.
Conjugation commutes with dilation and substitution by
\eqref{c2:dilation-conjugation} and
Theorem~\ref{c2:operator-substitution}. Since the core coefficients
and $T_m$ are real, $\boldsymbol F_D$ respects conjugation.

Finally, we verify \eqref{c4:eq:substitution-evaluation} for
$\boldsymbol F_D$. Put $x=\operatorname{Ev}_T\boldsymbol x$.
For each $m\ge1$, the substitution and dilation identities
\eqref{c2:operator-evaluation-identity} and \eqref{c2:dilation-evaluation}
give
\[
 \begin{aligned}
 \operatorname{Ev}_T\bigl((\mathcal T_DT_m)
                  [\boldsymbol x,\ldots,\boldsymbol x]\bigr)
   &=\bigl(\operatorname{Ev}_T(\mathcal T_DT_m)\bigr)[x,\ldots,x]\\
   &=(\operatorname{Ev}_{DT}T_m)[x,\ldots,x].
 \end{aligned}
\]
Summing over $m\ge1$ gives $\mathcal D_{DT}(x)$. Adding
$F^{\rm core}(x)$ gives $F_{DT}(x)$, as claimed.
\end{proof}

\subsection{The implicit function theorem and the finite obstruction}
\label{c4:subsec:matching-ift}

We now solve \eqref{c4:eq:measure-augmented-matching} with
$\boldsymbol F_D=\boldsymbol F_\infty+R_D$ in place of $\boldsymbol F$.
We will use the implicit function theorem with the perturbation
$R\in\mathscr H$ and $p\in\C^h$ as parameters. Allowing $R$ to vary
will also give uniqueness for solutions specified at just one length.

\begin{theorem}[The finite obstruction for matching]
\label{c4:thm:fixed-obstruction}
There exist an integer $D\ge1$, a length $L_{\min}$ and constants
$0<\sigma<\eta$, $p_0>0$ and $\varepsilon_{\rm match}>0$ with the
following properties.
\begin{enumerate}
\item \textup{The family of representatives.}
There are bounded holomorphic maps
\[
 \boldsymbol u_D:B_{p_0}(0)\subset\C^h\longrightarrow\mathcal X,
 \qquad
 \boldsymbol\lambda_D:B_{p_0}(0)\subset\C^h\longrightarrow\mathcal L
\]
respecting conjugation and satisfying
\begin{equation}\label{c4:eq:representative-family-bound}
 \sup_{|p|<p_0}\bigl(\|\boldsymbol u_D(p)\|_{\mathcal X}
                    +\|\boldsymbol\lambda_D(p)\|_{\mathcal L}\bigr)
       \le\sigma/2.
\end{equation}
For $|p|<p_0$ they solve
\[
 \boldsymbol F_D(\iota x_*+\boldsymbol u_D(p))
       +E_*\boldsymbol\lambda_D(p)=0,\qquad
 P_*\boldsymbol u_D(p)=\iota p.
\]

\item \textup{Solutions at each length.}
For $L\ge L_{\min}$ and $|p|<p_0$, put
\begin{equation}\label{c4:eq:matching-evaluation}
 x(L,p)=x_*+(\operatorname{Ev}_{L/D}\circ\boldsymbol u_D)(p),\qquad
 \mathcal O(L,p)=(\operatorname{Ev}_{L/D}\circ\boldsymbol\lambda_D)(p).
\end{equation}
The pair $(x(L,p),\mathcal O(L,p))$ is the unique solution of
\begin{equation}\label{c4:eq:evaluated-augmented-matching}
 F_L(x)+E\lambda=0,\qquad P(x-x_*)=p
\end{equation}
in $\{(x,\lambda)\in X_\C\oplus\C^h:\|x-x_*\|_{X_\C}+|\lambda|\le\sigma\}$.

\item \textup{The finite obstruction.}
For every $L\ge L_{\min}$ and $|p|<p_0$,
\[
 F_L(x(L,p))=0\quad\Longleftrightarrow\quad\mathcal O(L,p)=0.
\]
Conversely, every solution of $F_L(x)=0$ with $L\ge L_{\min}$
and $\|x-x_*\|_{X_\C}<\varepsilon_{\rm match}$ satisfies
\[
 x=x(L,p),\qquad \mathcal O(L,p)=0,\qquad p=P(x-x_*).
\]
In particular, its parameter $p$ is unique.
\end{enumerate}
\end{theorem}
\begin{proof}
\proofstep{c4:step:matching-ift}{Apply the implicit function theorem in representative spaces.}
Write $w=(\boldsymbol x,\boldsymbol\lambda)$ and
$w_*=(\iota x_*,0)$. Define
\[
 \begin{aligned}
 \Phi:(\mathscr H\times\C^h)\times(V\times\mathcal L)
     &\longrightarrow\mathcal Y\oplus\mathcal L,\\
 \Phi(R,p;w)&=
 \begin{pmatrix}
  \boldsymbol F_\infty(\boldsymbol x)+R(\boldsymbol x)+E_*\boldsymbol\lambda\\
  P_*(\boldsymbol x-\iota x_*)-\iota p
 \end{pmatrix}.
 \end{aligned}
\]
The evaluation $(R,\boldsymbol x)\mapsto R(\boldsymbol x)$ is
jointly holomorphic. Indeed, its differential in the direction
$(H,\boldsymbol v)$ is
$H(\boldsymbol x)+DR(\boldsymbol x)\boldsymbol v$, since the
Cauchy estimate on a smaller ball gives
$\|H(\boldsymbol x+\boldsymbol v)-H(\boldsymbol x)\|
 \le C\|H\|_{\mathscr H}\|\boldsymbol v\|_{\mathcal X}$
for small $\boldsymbol v$. Hence $\Phi$ is holomorphic, and
\eqref{c4:eq:limiting-representative-matching} gives
\[
 \Phi(0,0;w_*)=0,\qquad D_w\Phi(0,0;w_*)=\mathcal A_*.
\]
Since $\mathcal A_*$ is invertible, the holomorphic implicit
function theorem gives a holomorphic solution map
\[
 S:B_\delta(0)\times B_{p_0}(0)\subset\mathscr H\times\C^h
        \longrightarrow V\times\mathcal L,\qquad
 S(0,0)=w_*,\quad \Phi(R,p;S(R,p))=0.
\]

The theorem also gives a neighborhood $W\subset V\times\mathcal L$
of $w_*$ such that, for every $(R,p)$ in the parameter domain,
$S(R,p)$ is the unique solution of $\Phi(R,p;w)=0$ in $W$.
Choose $0<\sigma<\eta$ so that $\overline B_\sigma(w_*)\subset W$.
By continuity of $S$ at $(0,0)$, we may shrink $\delta$ and $p_0$
so that
\[
 \|S(R,p)-w_*\|\le\sigma/2
 \qquad (\|R\|_{\mathscr H}<\delta,\ |p|<p_0).
\]
Thus $S(R,p)$ is the unique solution in $\overline B_\sigma(w_*)$.

\proofstep{c4:step:matching-family}{Construct the family and evaluate it.}
By Lemma~\ref{c4:lem:small-perturbation} we can fix one integer $D$
with $\|R_D\|_{\mathscr H}<\delta$. Set
\[
 (\iota x_*+\boldsymbol u_D(p),\boldsymbol\lambda_D(p))=S(R_D,p).
\]
This gives the holomorphic maps and the bound in
\eqref{c4:eq:representative-family-bound}.

For $R=R_D$ we have $\boldsymbol F_\infty+R_D=\boldsymbol F_D$.
Since $\boldsymbol F_D$ respects conjugation by
Lemma~\ref{c4:lem:small-perturbation} and $E,P,x_*$ are real,
\[
 \Phi(R_D,\bar p;w^*)=\Phi(R_D,p;w)^*.
\]
Thus $S(R_D,p)^*$ solves the equation at $\bar p$. Since conjugation
preserves $\overline B_\sigma(w_*)$, uniqueness in
Step~\ref{c4:step:matching-ift} gives
\[
 S(R_D,\bar p)=S(R_D,p)^*.
\]
Consequently,
\[
 \boldsymbol u_D(\bar p)=\boldsymbol u_D(p)^*,\qquad
 \boldsymbol\lambda_D(\bar p)=\boldsymbol\lambda_D(p)^*.
\]

Put
\[
 L_{\min}=\max\{L_*,D L_0(2,\rho,R_{\rm alg})\}.
\]
For $L\ge L_{\min}$, evaluation at $T=L/D$ gives
\eqref{c4:eq:evaluated-augmented-matching} by
\eqref{c4:eq:substitution-evaluation} and \eqref{c2:linear-push-through}.
The pair \eqref{c4:eq:matching-evaluation} is real for real $p$ by
\eqref{c2:conjugation-evaluation}. It lies within $\sigma/2$ of
$(x_*,0)$ since evaluation is contractive.

\proofstep{c4:step:matching-uniqueness}{Prove uniqueness at a fixed length.}
A solution at a single length need not come with a family of
representatives. To compare all such solutions, fix $T=L/D$
and use a different perturbation in the same implicit equation,
\[
 R_{D,T}:=\iota_{Y_\C}\circ\operatorname{Ev}_T\circ R_D:V\to\mathcal Y.
\]
This map belongs to $\mathscr H$ and
$\|R_{D,T}\|_{\mathscr H}\le\|R_D\|_{\mathscr H}<\delta$.
For $x\in B_\eta(x_*)\subset X_\C$,
\eqref{c4:eq:substitution-evaluation} gives
\[
 R_{D,T}(\iota x)=\iota\bigl(F_L(x)-F_\infty(x)\bigr).
\]
Consequently,
\[
 \Phi(R_{D,T},p;(\iota x,\iota\lambda))
   =\bigl(\iota(F_L(x)+E\lambda),\,\iota(P(x-x_*)-p)\bigr).
\]
Let $(x_0,\lambda_0)$ solve \eqref{c4:eq:evaluated-augmented-matching}
with $\|x_0-x_*\|_{X_\C}+|\lambda_0|\le\sigma$. Since $\sigma<\eta$, the
preceding identity gives $\Phi(R_{D,T},p;w_0)=0$ for the constant
representative $w_0=(\iota x_0,\iota\lambda_0)$. As $\iota$ is isometric,
\[
 \|w_0-w_*\|=\|x_0-x_*\|_{X_\C}+|\lambda_0|\le\sigma.
\]
Thus $w_0=S(R_{D,T},p)$ by uniqueness in $\overline B_\sigma(w_*)$
from Step~\ref{c4:step:matching-ift}.

By Step~\ref{c4:step:matching-family}, the pair in
\eqref{c4:eq:matching-evaluation} also solves
\eqref{c4:eq:evaluated-augmented-matching} and lies within $\sigma/2$
of $(x_*,0)$. Applying the same argument gives
\[
 \bigl(\iota x(L,p),\iota\mathcal O(L,p)\bigr)=S(R_{D,T},p)=w_0.
\]
Since $\iota$ is injective, $(x_0,\lambda_0)=(x(L,p),\mathcal O(L,p))$,
which proves uniqueness.

\proofstep{c4:step:matching-obstruction}{Recover the original matching equation.}
Since $E$ is injective, \eqref{c4:eq:evaluated-augmented-matching}
gives the equivalence in part~(3). Take
\[
 \varepsilon_{\rm match}
    =\min\{\sigma/2,\,p_0/(2\max\{1,\|P\|\})\}.
\]
If $F_L(x)=0$ and $\|x-x_*\|_{X_\C}<\varepsilon_{\rm match}$, then
$p=P(x-x_*)$ satisfies $|p|<p_0$ and $(x,0)$ solves
\eqref{c4:eq:evaluated-augmented-matching} in the uniqueness ball.
Thus $(x,0)=(x(L,p),\mathcal O(L,p))$, as claimed.
\end{proof}

\section{Reconstruction and exact coverage}
\label{c4:sec:geometric-coverage}

Recall from Lemma~\ref{c4:lem:matching} that for boundary data $x=(a,b)$
we obtain $u_{L,x}$ by joining the two core solutions $u_{K_-}(a)$
and $u_{K_+}(b)$ to the cylinder solution $V_L(a,b)$ in the global
coordinate \eqref{c4:eq:global-coordinate}. For $L\ge L_{\min}$ and
$p\in B_{p_0}(0)\subset\R^h$, take the boundary data $x(L,p)$
from \eqref{c4:eq:matching-evaluation} and set
\begin{equation}\label{c4:eq:reconstruction}
 U(L,p)=u_{L,x(L,p)}.
\end{equation}
By Lemma~\ref{c4:lem:matching} and Theorem~\ref{c4:thm:fixed-obstruction},
$U(L,p)$ is harmonic if and only if $\mathcal O(L,p)=0$.

\begin{lemma}[Exact coverage for the fixed normalized pair]
\label{c4:lem:fixed-coverage}
Let $(u_i,\ell_i)$ be a normalized one-bubble sequence relative to
$\Omega$, as defined in \hyperref[eq:reference-configuration]{Section~1.2}.
There are $p_i\to0$ such that, for all sufficiently large $i$,
\begin{equation}\label{c4:eq:sequential-coverage}
 u_i=U(L_i,p_i),\qquad \mathcal O(L_i,p_i)=0,\qquad
 L_i=\log\frac{r^2}{\ell_i}\longrightarrow\infty.
\end{equation}
The equality is in the fixed global coordinate
\eqref{c4:eq:global-coordinate}.
\end{lemma}
\begin{proof}
For the restrictions $u_{i,-}=u_i|_{K_-}$ and
$u_{i,+}(w)=u_i(\ell_iw)$, condition \eqref{c4:eq:component-convergence}
gives smooth convergence on neighborhoods of the two fixed compact
cores. Composing locally with the smooth inverse of the embedding
and the logarithm along $\omega_\pm$ gives
$\log_{\omega_\pm}u_{i,\pm}\to0$ in $C^{\lceil q\rceil}$, hence in
$H^q$. Taking traces in the target chart gives
\[
 x_i=(a_i,b_i)=\bigl(u_i(re^{i\theta}),
                u_i(\ell_i r^{-1}e^{i\theta})\bigr)\longrightarrow x_*
 \quad\text{in }X.
\]
By uniqueness in Theorem~\ref{c4:thm:core}, for all sufficiently large $i$,
\[
 u_{i,-}=u_{K_-}(a_i),\qquad u_{i,+}=u_{K_+}(b_i).
\]

To identify the neck, choose $0<\widetilde r<r$ so that the image of
$\{\ell_i/\widetilde r<|Z|<\widetilde r\}$ has diameter less than
$d_N/4$ for large $i$, using \eqref{c4:eq:geometric-no-neck}.
The remaining two annuli correspond to the fixed compact sets
$\{\widetilde r\le|z|\le r\}$ and
$\{r^{-1}\le|w|\le\widetilde r^{-1}\}$.
Component convergence and \eqref{c4:eq:fixed-cap-tolerances} put
both images in $B_N(o,d_N/8)$ for all sufficiently large $i$.
The middle annulus is then nonempty since $\ell_i\to0$. Its closure
has the same image diameter by continuity, and its boundary circles
map into $B_N(o,d_N/8)$. Thus the entire neck maps into
$B_N(o,3d_N/8)\subset U_{\rho_N}$.

Trace convergence also gives
$\|a_i\|_{H^s}+\|b_i\|_{H^s}<\gamma$.
The map $(t,\theta)\mapsto u_i(re^{-t+i\theta})$ is harmonic
by conformal invariance and takes the values $a_i,b_i$ at the ends,
since $re^{-L_i}=\ell_i/r$. Both it and the constructed solution
have image in $U_{\rho_N}$. Theorem~\ref{c3:thm:solver}\textup{(\ref{c3:item:geometric-uniqueness})}
therefore gives
\[
 u_i(re^{-t+i\theta})=V_{L_i}(a_i,b_i)(t,\theta),
 \qquad 0\le t\le L_i.
\]

Thus all three constructed pieces are the restrictions of $u_i$.
Their normal traces cancel, so $F_{L_i}(x_i)=0$.
Since $x_i\to x_*$, we have $\|x_i-x_*\|_X<\varepsilon_{\rm match}$
for all large $i$. Theorem~\ref{c4:thm:fixed-obstruction} now gives
\[
 p_i=P(x_i-x_*)\longrightarrow0,\qquad
 x_i=x(L_i,p_i),\qquad \mathcal O(L_i,p_i)=0.
\]
Since $\ell_i=r^2e^{-L_i}$, the formula in Lemma~\ref{c4:lem:matching}
gives $U(L_i,p_i)=u_{L_i,x_i}=u_i$ in the original coordinate.
\end{proof}

\chapter{Cylindrical analytic decomposition}
\label{ch:decomposition}

Given finitely many real-analytic functions near the origin in
$\R^d$, how can we describe their common zero set there? The
classical theory gives a finite decomposition into connected
real-analytic submanifolds. See
\cite[Sections~6.1 and~6.3]{KrantzParks2002} for background and
\cite[Theorem~2.6 and Proposition~2.10]{BierstoneMilman1988}
for a proof by preparation and induction.

For a nonzero germ $f$, choose a real direction on which its first
nonzero homogeneous Taylor term does not vanish. Take this direction
as the $z$-axis in coordinates $(b,z)\in\R^{d-1}\times\R$.
After complexification, Weierstrass preparation gives
\[
 f(b,z)=u(b,z)
   \left(z^m+\sum_{j=0}^{m-1}a_j(b)z^j\right),\qquad u(b,z)\ne0.
\]
Both factors are real on real arguments. Thus the real zeros are
the real roots of the polynomial in $z$. For a finite list of
nonzero germs we can choose the direction simultaneously by
avoiding the zero set of the product of their first nonzero
homogeneous terms.
Changes in root multiplicities and common roots of several polynomials
are detected by finitely many analytic functions of $b$. Induction on
the number of variables decomposes the $b$-space into pieces over
which the distinct real roots are analytic. On each root graph
and each region between consecutive graphs, every function has
constant sign.

Here $F(T,p)$ is holomorphic in $p$ and depends on the length
$T$ through the algebra of Chapter~\ref{ch:laplace}. The difficulty
is to choose one neighborhood of $p=0$ and finitely many pieces
that work for the entire interval $T>T_*$.
Preparation at a fixed $T$ could give neighborhoods shrinking
as $T\to\infty$. We will instead prepare the equation in the
representative algebra, where one norm estimate applies to the
whole length interval.

\begin{theorem}[Finite decomposition of the zero set]
\label{c5:thm:zero-set}
Let $d\ge0$, $n\ge1$, and let $P\subset\C^d$ be a polydisc
centered at zero. Fix the representative algebra
$\mathcal B=\mathfrak D^a_{\tau,R,\rho}(\C)$ of
Theorem~\ref{c2:decorated-banach-algebra}, with $a\in\N$ and
$\tau,R,\rho>0$. Suppose
\[
 \boldsymbol{F}=(\boldsymbol{F}_1,\ldots,\boldsymbol{F}_n):P\longrightarrow\mathcal B^n
\]
is holomorphic and satisfies
\begin{equation}\label{c5:eq:input-conjugation}
 \boldsymbol F(\bar p)=\boldsymbol F(p)^*,
\end{equation}
where conjugation acts componentwise. For $T\ge L_0(a,\rho,R)$, put
$F(T,p)=\bigl((\operatorname{Ev}_T\circ\boldsymbol{F}_i)(p)\bigr)_{i=1}^n$.
Then $F(T,p)\in\R^n$ for real $p\in P$.
There are a finite $T_*\ge L_0(a,\rho,R)$ and an open neighborhood
$V\subset P\cap\R^d$ of zero such that
\[
 \{(T,p)\in(T_*,\infty)\times V:F(T,p)=0\}
       =\bigsqcup_{\alpha=1}^{M}Z_\alpha,\qquad M<\infty.
\]
Each $Z_\alpha$ is a connected embedded real-analytic submanifold,
and any two of its points can be joined within it by a $C^1$
path. In particular, the zero set has finitely many connected components.
\end{theorem}

\begin{remark}
 Allow $M=0$ for an empty zero set. For $d=0$, the
parameter space is the singleton containing the empty tuple.
\end{remark}

We explain how the obstruction map of Chapter~\ref{ch:matching} fits
the hypotheses of Theorem~\ref{c5:thm:zero-set}.
For each fixed $L$, the map $p\mapsto\mathcal O(L,p)$ has $h$
parameters $p_1,\ldots,p_h$ and $h$ components, so $d=n=h$.
Section~\ref{c4:sec:matching-ift} shows that $h\ge1$.
Use the algebra of Section~\ref{c4:sec:quantitative-matching} with
$a=2$ and $R=R_{\rm alg}$, and choose a polydisc $P$ centered at zero
with closure in $B_{p_0}(0)\subset\C^h$.

For $1\le j\le h$, let $\pi_j:\C^h\to\C$ be the projection onto the
$j$th coordinate and define the scalar representative
\[
 \boldsymbol F_j(p)=(\pi_j)_*\boldsymbol\lambda_D(p),\qquad p\in P.
\]
By Proposition~\ref{c2:vector-linear-functoriality}, $(\pi_j)_*$ is
bounded and linear. Since $\pi_j$ commutes with conjugation, so does
$(\pi_j)_*$ by \eqref{c2:linear-map-conjugation}. It follows from
Theorem~\ref{c4:thm:fixed-obstruction} that
$\boldsymbol F=(\boldsymbol F_1,\ldots,\boldsymbol F_h):P\to\mathcal B^h$
is holomorphic and satisfies \eqref{c5:eq:input-conjugation}.
For $DT\ge L_{\min}$, \eqref{c2:linear-push-through} and
\eqref{c4:eq:matching-evaluation} give
\[
 \begin{aligned}
 F(T,p)&=\bigl((\operatorname{Ev}_T\circ\boldsymbol F_j)(p)\bigr)_{j=1}^h\\
       &=(\operatorname{Ev}_T\circ\boldsymbol\lambda_D)(p)=\mathcal O(DT,p).
 \end{aligned}
\]
In the proof of Theorem~\ref{thm:main} in Section~\ref{c5:sec:energy},
we will use the change of variables $L=DT$ to transfer the finite
decomposition of the zero set of $F$ to the zero set of $\mathcal O$
for large $L$ and $p$ near zero.

We prove the stronger Theorem~\ref{c5:thm:decomposition} by induction
on $d$. It gives a finite cylindrical decomposition on whose cells
each component of $F$ has constant sign.

\section{Statement of the decomposition}
\label{c5:sec:geometry}

\subsection{Analytic functions and analytic submanifolds}

\begin{definition}[Analytic functions on a subset]
\label{c5:def:analytic-on-set}
Let $E\subset\R^m$ be a subset. A function $f:E\to\R$ is
\emph{real analytic on $E$} in the sense used in this chapter if, for
each $y_0\in E$, there are an open neighborhood $O_{y_0}\subset\R^m$
of $y_0$ and a real-analytic function
$\widetilde f_{y_0}:O_{y_0}\to\R$ such that
\[
 f(y)=\widetilde f_{y_0}(y)
       \qquad (y\in E\cap O_{y_0}).
\]
A real-analytic function on an open set is one given near each point
by a convergent real power series. The extensions
$\widetilde f_{y_0}$ need not agree outside $E$, and a single
extension to a neighborhood of the whole set $E$ is not required.
\end{definition}

Consider $f(T,b)=\sqrt b$ on
$\{(T,b):T>0,\ 0\le b<1/4\}$.
Its restriction to $b>0$ is real analytic. Its restriction to $b=0$
is identically zero and therefore has the ambient analytic extension
$\widetilde f(T,b)=0$. Nevertheless, $f$ on the whole domain is not
analytic at any point with $b=0$, since $\sqrt b$ has no analytic
extension through zero. Thus a function can be analytic on each of
two subsets without being analytic on their union. In the cylindrical
decomposition below, we require analyticity separately on each cell.
The same phenomenon occurs for the root sections along the moving
collision curve in Example~\ref{c5:ex:collision}.

\begin{definition}[Embedded real-analytic submanifold]
\label{c5:def:analytic-submanifold}
Let $O\subset\R^m$ be open and $0\le k\le m$.
A subset $S\subset O$ is an embedded real-analytic submanifold of
dimension $k$ if, for each $y\in S$, there are an open neighborhood
$U\subset O$ of $y$ and an analytic coordinate change
$\phi:U\to\phi(U)\subset\R^m$, with analytic inverse, such that
\[
 \phi(S\cap U)=\phi(U)\cap(\R^k\times\{0\}).
\]
These submanifolds have no boundary in their ambient open set.
\end{definition}

\subsection{Finite real-analytic cylindrical decomposition}

Fix $d\ge0$, a finite $T_0\ge0$, and positive radii
$r_1,\ldots,r_d$. Put
\begin{equation}\label{c5:eq:cell-boxes}
 I=(T_0,\infty),\qquad J_i=(-r_i,r_i),\qquad
 B^{(i)}=J_1\times\cdots\times J_i,\qquad B^{(0)}=\{0\}.
\end{equation}
Identify $I\times B^{(0)}$ with $I$. A coordinate in $I \times B^{(d)}$ is $(T,q_1,\ldots,q_d)$.

\begin{definition}[Finite real-analytic cylindrical decomposition]
\label{c5:def:cells}
A decomposition of $I\times B^{(d)}$ is a sequence
$\mathcal C_0,\ldots,\mathcal C_d$ satisfying these conditions.
\begin{enumerate}
\item \emph{Partition at each level.} Each $\mathcal C_i$ is a
finite collection of nonempty, pairwise disjoint, connected embedded
real-analytic submanifolds without boundary, and
\[
 I\times B^{(i)}=\bigsqcup_{C\in\mathcal C_i}C.
\]
Initially $\mathcal C_0=\{I\}$. Members of these collections are
called cells. Cells at the same level may have different dimensions.

\item \emph{Passage to the next level.} For $0\le i<d$ and each
$C\in\mathcal C_i$, the cells of $\mathcal C_{i+1}$ contained in
$C\times J_{i+1}$ form a partition of that cylinder. Each of these
cells projects onto all of $C$ under $(y,t)\mapsto y$.
Thus $\mathcal C_{i+1}$ refines the product partition
$\{C\times J_{i+1}:C\in\mathcal C_i\}$.

\item \emph{Analytic form of the subdivision.} For $0\le i<d$ and each $C\in\mathcal C_i$, choose
$m_C\ge0$ analytic functions on $C$, in the sense of
Definition~\ref{c5:def:analytic-on-set}, with
\begin{equation}\label{c5:eq:ordered-sections}
 -r_{i+1}<f_{C,1}(y)<\cdots<f_{C,m_C}(y)<r_{i+1}.
\end{equation}
Set $f_{C,0}=-r_{i+1}$ and $f_{C,m_C+1}=r_{i+1}$.
The cells in $C\times J_{i+1}$ are exactly the graphs
\begin{equation}\label{c5:eq:cell-graphs}
 \Gamma_{C,k}=\{(y,t):y\in C,\ t=f_{C,k}(y)\},
                    \qquad 1\le k\le m_C,
\end{equation}
and bands
\begin{equation}\label{c5:eq:cell-bands}
 S_{C,k}=\{(y,t):y\in C,\ f_{C,k}(y)<t<f_{C,k+1}(y)\},
                    \qquad 0\le k\le m_C.
\end{equation}
Here $y=(T,q_1,\ldots,q_i)$ and $t=q_{i+1}$. If $m_C=0$,
the subdivision has the single cell $C\times J_{i+1}$.
\end{enumerate}
\end{definition}

The graph projection is an analytic identification with $C$. A band
has the analytic parametrization and inverse
\begin{equation}\label{c5:eq:band-parametrization}
\begin{split}
 \Psi:C\times(0,1)&\longrightarrow S_{C,k},\\
 \Psi(y,s)&=(y,(1-s)f_{C,k}(y)+s f_{C,k+1}(y)),\\
 \Psi^{-1}(y,t)&=\left(y,
       \frac{t-f_{C,k}(y)}{f_{C,k+1}(y)-f_{C,k}(y)}\right).
\end{split}
\end{equation}
Since the functions $f_{C,k}$ extend analytically to an open neighborhood
of each point of $C$, these formulas define analytic coordinate changes
near each point. The denominator is positive at that point, so the
inverse is analytic there even if consecutive sections approach one
another as $T\to\infty$. In particular,
\begin{equation}\label{c5:eq:cell-dimensions}
 \dim\Gamma_{C,k}=\dim C,\qquad \dim S_{C,k}=\dim C+1.
\end{equation}

\begin{lemma}[Paths in cells]\label{c5:lem:cell-paths}
Every cell is analytically diffeomorphic to $I\times(0,1)^j$ for
some $j\ge0$. In particular any two points can be joined in the
cell by a $C^1$ path.
\end{lemma}
\begin{proof}
Start with $I$. At each step a graph is identified with its base
by projection, and a band adds one factor $(0,1)$ by
\eqref{c5:eq:band-parametrization}. Transport a straight segment
in the resulting convex box to the cell.
\end{proof}

\subsection{Statement of the theorem}

\begin{definition}[Sign invariance]\label{c5:def:sign}
A decomposition is \emph{sign invariant} for a list of real functions
if on each final cell every function is everywhere positive,
everywhere negative, or identically zero.
\end{definition}

\begin{theorem}[A fixed neighborhood and finitely many sign cells]
\label{c5:thm:decomposition}
Use the hypotheses of Theorem~\ref{c5:thm:zero-set}, including
\eqref{c5:eq:input-conjugation}, and write
$F=(F_1,\ldots,F_n)$ and $U=P\cap\R^d$.
There exist a finite number $T_0\ge L_0(a,\rho,R)$, an
invertible real linear map $A:\R^d\to\R^d$, and positive
numbers $r_1,\ldots,r_d$, such that
\[
 V=A\left(\prod_{j=1}^d(-r_j,r_j)\right)\subset U.
\]
On $(T_0,\infty)\times B^{(d)}$ there is a finite real-analytic
cylindrical decomposition in the sense of Definition~\ref{c5:def:cells}
such that every $(T,q)\mapsto F_i(T,Aq)$ has constant sign on each
final cell. Both the box and the coordinate change are independent
of $T$. Write $\mathcal C'_d$ for the final cells on which
$F(T,Aq)=0$.
The simultaneous zero set on this product is exactly
\begin{equation}
 \begin{split}
 &\{(T,p)\in(T_0,\infty)\times V:
                F(T,p)=0\}\\
 &\qquad =
 \bigsqcup_{\substack{C\in\mathcal C'_d}}
       \{(T,Aq):(T,q)\in C\}.
 \end{split}
 \label{c5:eq:zero-set-cells}
\end{equation}
For $d=0$ the parameter box is a singleton, $A$ is its identity,
and the only cell is $(T_0,\infty)$.
\end{theorem}

\begin{proof}[Deduction of Theorem~\ref{c5:thm:zero-set}]
Theorem~\ref{c5:thm:decomposition}, proved in
Section~\ref{c5:sec:main-induction}, supplies the finite partition.
Select its cells on which every component is zero and apply the
invertible map $(T,q)\mapsto(T,Aq)$. Definition~\ref{c5:def:cells}
gives connected embedded real-analytic submanifolds, and
Lemma~\ref{c5:lem:cell-paths} supplies $C^1$ connecting
paths. These properties are preserved by the linear map.
Each connected component of the zero set contains at least one
of the finitely many cells, so there are only finitely many components.
\end{proof}

\subsection{Examples}

\begin{example}[One moving zero]
\label{c5:ex:moving-zero}
Let $F(T,p)=p+e^{-T}$ and fix $r>0$. Choose
$T_0=\max\{0,\log(2/r)\}$ and set $I=(T_0,\infty)$.
Then $e^{-T}<r/2$ for every $T\in I$. With $A$ the identity,
the function $f(T)=-e^{-T}$ is an analytic section in $(-r,r)$.
The first-level cells are
\begin{align*}
 C_-&=\{(T,p):T\in I,\ -r<p<-e^{-T}\},\\
 C_0&=\{(T,p):T\in I,\ p=-e^{-T}\},\\
 C_+&=\{(T,p):T\in I,\ -e^{-T}<p<r\}.
\end{align*}
The collections are
$\mathcal C_0=\{I\}$ and $\mathcal C_1=\{C_-,C_0,C_+\}$.
On $C_-,C_0,C_+$ the signs are $-1,0,1$ and the dimensions
are $2,1,2$, respectively. The zero graph moves with $T$ inside
the fixed interval $(-r,r)$.

\end{example}

\begin{example}[Two roots with a vanishing separation]
\label{c5:ex:two-roots}
Let $F(T,p)=p^2-e^{-T}$ and fix $r>0$. Choose
$T_0=\max\{0,2\log(2/r)\}$. The two sections on
$I=(T_0,\infty)$ are
\[
 f_1(T)=-e^{-T/2},\qquad f_2(T)=e^{-T/2},
 \qquad -r<f_1(T)<f_2(T)<r.
\]
Put $f_0=-r$ and $f_3=r$. The five cells are
\begin{align*}
 \Gamma_j&=\{(T,p):T\in I,\ p=f_j(T)\},
                         &&j=1,2,\\
 S_j&=\{(T,p):T\in I,\ f_j(T)<p<f_{j+1}(T)\},
                         &&0\le j\le2.
\end{align*}
Thus $\mathcal C_0=\{I\}$ and
$\mathcal C_1=\{S_0,\Gamma_1,S_1,\Gamma_2,S_2\}$.
In this order the signs are $+1,0,-1,0,+1$ and the dimensions
are $2,1,2,1,2$. The gap $2e^{-T/2}>0$ makes the sections
distinct at every finite $T$, although it tends to zero. No uniform
positive separation is required.
\end{example}

\begin{figure}[tbp]
 \centering
 \includegraphics[width=\textwidth]{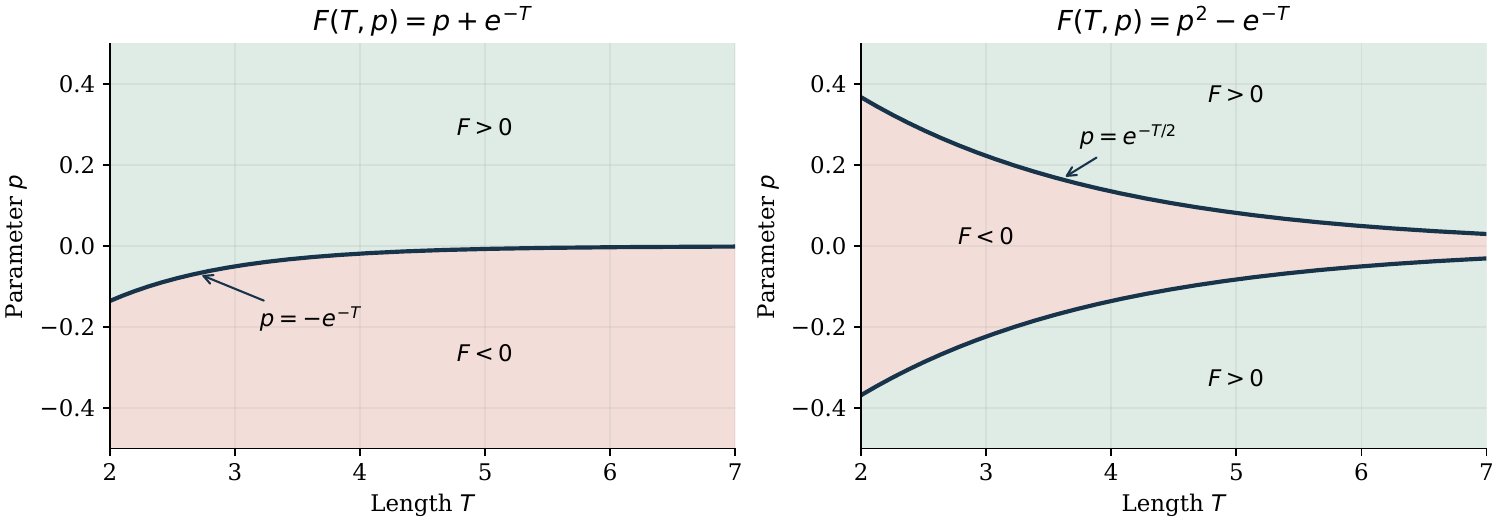}
 \caption{The graph and band cells for $p+e^{-T}$ and
 $p^2-e^{-T}$, shown on the finite plotting interval
 $2\le T\le7$ with $-1/2\le p\le1/2$. The partitions in
 Examples~\ref{c5:ex:moving-zero} and~\ref{c5:ex:two-roots} extend
 over the entire interval $I=(T_0,\infty)$.}
 \label{c5:fig:moving-cells}
\end{figure}

\begin{example}[Decomposing the base to fix the number of real roots]
\label{c5:ex:collision}
Set $I=(\log8,\infty)$ and consider
\[
 F(T,b,z)=z^2-b+e^{-T},\qquad
 (T,b,z)\in I\times(-1/4,1/4)\times(-1,1),
\]
in the coordinate order $(T,b,z)$. The two roots meet when
$b=e^{-T}$. Since $0<e^{-T}<1/8$ on $I$, this curve stays inside
the fixed $b$ interval. The first parameter level has the three cells
\begin{align*}
 C_-&=\{(T,b):T\in I,\ -1/4<b<e^{-T}\},\\
 C_0&=\{(T,b):T\in I,\ b=e^{-T}\},\\
 C_+&=\{(T,b):T\in I,\ e^{-T}<b<1/4\}.
\end{align*}
Thus $\mathcal C_0=\{I\}$ and $\mathcal C_1=\{C_-,C_0,C_+\}$.
They are the two bands and the graph of $b=e^{-T}$.

Write $\beta=\beta(T,b)=b-e^{-T}$. Over $C_-$, the equation
$F(T,b,z)=0$ has no real roots. Over $C_0$, it has one distinct
real root, $z=0$, of multiplicity two. Over $C_+$, it has two
distinct real roots, $z=\pm\sqrt\beta$. Thus the number of
distinct real roots is constant on each base cell.

The number of distinct complex roots is also constant on each
base cell: it is two on $C_-$ and $C_+$, and one on $C_0$.
The resulting ordered sections illustrate
Lemma~\ref{c5:lem:projection-for-induction}.
On $C_+$, we have $0<\beta<1/4$, so both roots lie in $(-1,1)$.

The root sections divide each cylinder into graphs and bands.
On each root graph, $F$ vanishes identically. Each band is
connected and contains no zero of $F$, so continuity implies
that $F$ has constant sign there. This gives the following nine
cells of $\mathcal C_2$:
\[
\begin{array}{c|c|c|c}
 \text{base}&\text{condition on }z&\operatorname{sgn}F
       &\text{dimension}\\ \hline
 C_-&-1<z<1&+1&3\\ \hline
 C_0&-1<z<0&+1&2\\
 C_0&z=0&0&1\\
 C_0&0<z<1&+1&2\\ \hline
 C_+&-1<z<-\sqrt\beta&+1&3\\
 C_+&z=-\sqrt\beta&0&2\\
 C_+&-\sqrt\beta<z<\sqrt\beta&-1&3\\
 C_+&z=\sqrt\beta&0&2\\
 C_+&\sqrt\beta<z<1&+1&3
\end{array}
\]
\end{example}

\section{Preparation with coefficients in a Banach algebra}
\label{c5:sec:preparation}

To induct on $d$, we choose coordinates $p=B_0b+zv_0$ and replace
each nontrivial family, after a common dilation of $T$, by a
polynomial in $z$ with the same sign on the real domain. The
coefficients must still admit representatives in $(T,b)$ so that
the induction applies to them.

\begin{definition}[Representable families]
\label{c5:def:representable-family}
Let $d\ge0$, let $P\subset\C^d$ be a polydisc centered at zero, put
$U=P\cap\R^d$, and let $T_{\rm in}>0$.
A function $F:(T_{\rm in},\infty)\times P\to\C$ is a
\emph{representable family} if there are fixed parameters
$a\in\N$, $\tau,R,\rho>0$, with
$T_{\rm in}\ge L_0(a,\rho,R)$, and a norm-holomorphic map
\[
 \boldsymbol F:P\longrightarrow
 \mathcal B=\mathfrak D^a_{\tau,R,\rho}(\C)
\]
such that
\[
 \boldsymbol F(\bar p)=\boldsymbol F(p)^*\quad(p\in P),
 \qquad
 F(T,p)=(\operatorname{Ev}_T\circ\boldsymbol F)(p)
 \quad(T>T_{\rm in},\ p\in P).
\]
The induction counts the $d$ coordinates of $p$ and keeps the
length $T$ as the base variable. For $d=0$, $P$ and $U$ are singletons.
\end{definition}

The zero family is representable. We call a family \emph{nontrivial}
if it is not identically zero on any product
$(T_*,\infty)\times V$, where $T_*\ge T_{\rm in}$ and
$V\subset U$ is a neighborhood of zero.

For each $T>T_{\rm in}$, a representable family $F(T,\cdot)$ is
holomorphic on $P$. Its restriction to $(T_{\rm in},\infty)\times U$
is real-valued and jointly real analytic by
Proposition~\ref{c2:joint-family-evaluation}.
For a finite list, Proposition~\ref{c2:common-parameter-stage}
places the representatives in one common algebra after increasing
the length threshold and restricting to a common parameter polydisc.
Polynomial expressions with real coefficients in such families are
representable on this common domain.

\begin{theorem}[Polynomial reduction with matching signs]
\label{c5:thm:simultaneous-preparation}
Let $d,N\ge1$, and let $F_1,\ldots,F_N$ be nontrivial
representable families on $(T_{\rm in},\infty)\times P$, where
$P\subset\C^d$ is a polydisc centered at zero.
There exist a real vector $v_0\ne0$, a real linear injection
$B_0:\R^{d-1}\to\R^d$ with
$\R^d=\operatorname{ran}B_0\oplus\R v_0$, a centered polydisc
$\mathcal V\subset\C^{d-1}$, radii $0<r<r_1$, an integer
$\nu\ge1$, and a finite $T_0\ge T_{\rm in}$ such that
\[
 \{B_0b+zv_0:b\in\mathcal V,\ |z|<r_1\}\subset P.
\]
There are polynomials
\[
 P_i(T,b,z)=\sigma_i z^{m_i}
       +\sum_{j=0}^{m_i-1}\beta_{ij}(T,b)z^j,
 \qquad m_i\ge0,\quad \sigma_i\in\{-1,1\},
\]
whose coefficients $\beta_{ij}$ are representable families on
$(T_0,\infty)\times\mathcal V$, with representatives
in one common algebra holomorphic on $\mathcal V$, such that
\begin{equation}\label{c5:eq:preparation-original-family}
 \operatorname{sgn}F_i(\nu T,B_0b+zv_0)
       =\operatorname{sgn}P_i(T,b,z)
\end{equation}
for every $T>T_0$, $b\in\mathcal V\cap\R^{d-1}$, and
$z\in[-r,r]$. The threshold $T_0$ is above the evaluation threshold
of this common algebra. All choices are independent of $T$.
For $m_i=0$, the polynomial is the constant $P_i=\sigma_i$.
\end{theorem}

The projection step in Section~\ref{c5:sec:induction} uses the
monic polynomials $\sigma_i P_i$. They have the same roots as $P_i$,
and multiplying their signs by $\sigma_i$ recovers the signs of $P_i$.

\subsection{Leading term and normalization}
\label{c5:sec:asymptotics}

We first reduce Theorem~\ref{c5:thm:simultaneous-preparation} to
families with nonzero holomorphic limits as $T\to\infty$.
We divide each family by a positive exponential-power factor,
preserving representability and pointwise signs.

\begin{proposition}[Reduction to a nonzero limiting family]
\label{c5:thm:normalization-interface}
Let $F:(T_{\rm in},\infty)\times P\to\C$ be a nontrivial
representable family. There are fixed integers $k\ge0$ and $s$,
a finite threshold $T_0\ge T_{\rm in}$, and a holomorphic function
$c:P\to\C$, not identically zero, such that
\[
 \widetilde F(T,p)=e^{kT}T^sF(T,p),\qquad T>T_0,\quad p\in P,
\]
defines a representable family on $(T_0,\infty)\times P$ satisfying
\[
 \sup_{p\in K}|\widetilde F(T,p)-c(p)|\longrightarrow0
 \qquad(T\to\infty)
\]
for every closed polydisc $K\Subset P$.
For $T>T_0$ and $p\in P\cap\R^d$,
\begin{equation}\label{c5:eq:sign-preserving-reduction}
 \operatorname{sgn}F(T,p)=\operatorname{sgn}\widetilde F(T,p).
\end{equation}
\end{proposition}
\begin{proof}
Choose a representative $\boldsymbol F$ of $F$ and apply
Corollaries~\ref{c2:cor:first-term} and \ref{c2:cor:family-normalization} to it.
The normalized representative
$\boldsymbol H=\mathsf N^{\rm rep}_{k,s}\boldsymbol F$ is holomorphic,
respects conjugation by \eqref{c2:normalization-conjugation}, and satisfies
\begin{equation}\label{c5:eq:exact-normalization}
 (\operatorname{Ev}_T\circ\boldsymbol H)(p)=e^{kT}T^sF(T,p),\qquad
 \chi\boldsymbol H(p)=c(p)
\end{equation}
for $T>T_0$, where we take $T_0$ at least as large as both
$T_{\rm in}$ and the evaluation threshold of the output algebra.
On a closed polydisc $K\Subset P$, the norm of $\boldsymbol F$
is bounded. Estimate~\eqref{c2:eq:family-first-term} therefore gives
$\sup_{p\in K}|\widetilde F(T,p)-c(p)|=O_K(T^{-1})$ as $T\to\infty$.
The sign identity follows from positivity of the multiplier.
\end{proof}

\begin{example}[A leading coefficient that vanishes at the reference parameter]
\label{c5:eq:normalization-example}
For $F(T,p)=pT^{-1}+e^{-T}$, the leading pair is $(0,1)$, and
\[
 \widetilde F(T,p)=TF(T,p)=p+Te^{-T}\longrightarrow p.
\]
Although the limiting coefficient $c(p)=p$ vanishes at $p=0$, the
same normalization applies throughout the parameter domain. The
zero set is the graph
\[
 p=-Te^{-T}.
\]
\end{example}

\subsection{Preparation}\label{c5:sec:preparation-argument}

In the classical proof of Weierstrass preparation by the implicit
function theorem, one first divides by a unit so that the function
on the chosen axis is $z^m$. One then factors a small perturbation
of $z^m$ into a unit close to $1$ and a monic polynomial of degree
$m$. For our induction the coefficients must themselves be
representable families in one fewer parameter. We therefore factor
$z^m\mathbf1+\Delta$ in the representative algebra before evaluating
at a length $T$.

Fix $\mathcal B=\mathfrak D^a_{\tau,R,\rho}(\C)$ with unit $\mathbf1$.
For $\varrho>0$ put
\[
 D_\varrho=\{z\in\C:|z|<\varrho\},\qquad
 \mathcal H_\varrho=H^\infty(D_\varrho;\mathcal B),\qquad
 \|g\|_\varrho=\sup_{z\in D_\varrho}\|g(z)\|_{\mathcal B}.
\]
Write $\mathcal P_{m-1}(\mathcal B)$ for the subspace of polynomials
in $z$ of degree less than $m$, with the induced norm, and put
$\mathcal P_{-1}(\mathcal B)=\{0\}$. Conjugation on $\mathcal H_\varrho$
is given by $g^*(z)=g(\bar z)^*$.

\begin{lemma}[Preparation near a monomial]\label{c5:lem:preparation}
For each integer $m\ge0$ and $\varrho>0$ there are $\epsilon>0$
and a holomorphic map
\[
 \begin{aligned}
 \mathscr S_{m,\varrho}:B_\epsilon(0)\subset\mathcal H_\varrho
    &\longrightarrow \mathcal H_\varrho\times\mathcal P_{m-1}(\mathcal B),\\
 \Delta&\longmapsto (V,B)
 \end{aligned}
\]
such that $\mathscr S_{m,\varrho}(0)=(0,0)$ and
\begin{equation}\label{c5:eq:preparation-factorization}
 z^m\mathbf1+\Delta=(\mathbf1+V)(z^m\mathbf1+B),
 \qquad \|V\|_\varrho<1/2.
\end{equation}
The pair $(V,B)$ is unique in a fixed neighborhood of $(0,0)$,
and $\mathscr S_{m,\varrho}$ commutes with conjugation.
\end{lemma}
\begin{proof}
Expanding \eqref{c5:eq:preparation-factorization}, we seek a zero of
\[
 \Phi(V,B,\Delta)=z^mV+B+VB-\Delta
\]
in $\mathcal H_\varrho$. Multiplication in this Banach algebra is
bounded bilinear, so $\Phi$ is holomorphic. At the origin its
derivative in the unknowns is
\[
 \mathcal H_\varrho\times\mathcal P_{m-1}(\mathcal B)
 \longrightarrow\mathcal H_\varrho,\qquad (V,B)\longmapsto z^mV+B.
\]

To invert this map, separate the Taylor terms of degree less than $m$.
For $g\in\mathcal H_\varrho$ set
\[
 P_mg=\sum_{j=0}^{m-1}\frac{g^{(j)}(0)}{j!}z^j,\qquad
 Q_mg=\frac{g-P_mg}{z^m}.
\]
By Cauchy's estimate,
\[
 \|P_mg\|_\varrho
 \le\sum_{j=0}^{m-1}\varrho^j
       \left\|\frac{g^{(j)}(0)}{j!}\right\|_{\mathcal B}
 \le m\|g\|_\varrho.
\]
Thus $P_m$ is a bounded projection and its range
$\mathcal P_{m-1}(\mathcal B)$ is closed.

To avoid the small denominator near zero, we first estimate $Q_mg$
on a circle and then apply the maximum principle. For $0<t<\varrho$
and $|z|=t$, we have
\[
 \|Q_mg(z)\|_{\mathcal B}
 \le\frac{\|g(z)\|_{\mathcal B}+\|P_mg(z)\|_{\mathcal B}}{t^m}
 \le(1+m)t^{-m}\|g\|_\varrho.
\]
For each norm-one functional $\ell\in\mathcal B^*$, the scalar
maximum principle gives the same bound for $|\ell(Q_mg(z))|$
throughout $|z|\le t$. Taking the supremum over such $\ell$ gives
the bound for $\|Q_mg(z)\|_{\mathcal B}$ by the Hahn--Banach theorem.
Letting $t\uparrow\varrho$ gives
\[
 \|Q_mg\|_\varrho\le(1+m)\varrho^{-m}\|g\|_\varrho.
\]
The bounded inverse is therefore $g\mapsto(Q_mg,P_mg)$, also for
$m=0$ with $P_0=0$ and $Q_0$ the identity.

The holomorphic implicit function theorem now gives the solution
map $\mathscr S_{m,\varrho}$. Shrinking the input ball ensures
$\|V\|_\varrho<1/2$, so $\mathbf1+V$ is invertible by the Neumann
series. Choose the uniqueness neighborhood invariant under
conjugation. Conjugating the equation and using uniqueness gives
$\mathscr S_{m,\varrho}(\Delta^*)=(V^*,B^*)$.
\end{proof}

\begin{proof}[Proof of Theorem~\ref{c5:thm:simultaneous-preparation}]
\proofstep{c5:step:regular-direction}{Choose a common regular direction.}
By Propositions~\ref{c5:thm:normalization-interface}
and~\ref{c2:common-parameter-stage} we have holomorphic
representatives $\boldsymbol H_i:P\to\mathcal B$ in one algebra,
respecting conjugation, with
\[
 (\operatorname{Ev}_T\circ\boldsymbol H_i)(p)
     =e^{k_iT}T^{s_i}F_i(T,p),\qquad
 c_i=\chi\circ\boldsymbol H_i\not\equiv0
\]
for all sufficiently large $T$.

Let $h_i$ be the first nonzero homogeneous Taylor term of $c_i$ at
zero and let $m_i=\deg h_i$. The $h_i$ have real coefficients by
conjugation. Their product is a nonzero polynomial, so we can choose
$v_0\in\R^d\setminus\{0\}$ with $h_i(v_0)\ne0$ for every $i$.
Choose $B_0$ as in the statement and extend the coordinates
$p=B_0b+zv_0$ complex linearly. On the chosen axis we have
\[
 c_i(zv_0)=z^{m_i}u_i(z),\qquad u_i(0)=h_i(v_0)\ne0.
\]
This is the regular direction used in classical preparation
\cite[Section~6.2]{LeblSCV34}. Fix $r_1>0$ so small that every $u_i$
is holomorphic and nonvanishing near $\overline D_{r_1}$. Choose
a centered polydisc $\mathcal V\subset\C^{d-1}$ sufficiently small that
\[
 B_0b+zv_0\in P
 \qquad\text{for all }b\in\overline{\mathcal V},\quad |z|\le r_1.
\]

\proofstep{c5:step:small-perturbation}{Make the perturbations small in $\mathcal H_{r_1}$.}
Let $\epsilon_i$ be the radius in Lemma~\ref{c5:lem:preparation}
for $m_i$ and $r_1$. For every sufficiently large integer $\nu$,
the dilation $T_\nu$ of \eqref{c2:integer-dilation} is bounded on
$\mathcal B$. We estimate the two terms in the identity
\[
 \begin{aligned}
 \boldsymbol\Delta_i(b,z)
   &:=\frac{T_\nu\boldsymbol H_i(p)}{u_i(z)}-z^{m_i}\mathbf1\\
   &=\frac{c_i(p)-c_i(zv_0)}{u_i(z)}\,\mathbf1
     +\frac{T_\nu\boldsymbol H_i(p)-c_i(p)\mathbf1}{u_i(z)}.
 \end{aligned}
\]
The first term vanishes for $b=0$. By uniform continuity we can
shrink $\mathcal V$ so that the norm of this term is less than
$\epsilon_i/2$ for every $i$ and every
$(b,z)\in\overline{\mathcal V}\times\overline D_{r_1}$.

Now fix $\mathcal V$ and set
\[
 K=\{B_0b+zv_0:b\in\overline{\mathcal V},\ |z|\le r_1\}\Subset P.
\]
By \eqref{c2:dilation-bound},
\[
 \max_i\sup_{p\in K}
  \|T_\nu\boldsymbol H_i(p)-c_i(p)\mathbf1\|_{\mathcal B}
 \le\epsilon_\nu\max_i\sup_{p\in K}\|\boldsymbol H_i(p)\|_{\mathcal B}
 \longrightarrow0.
\]
Since each $1/u_i$ is bounded on $\overline D_{r_1}$, we can fix
one integer $\nu$ making the second term smaller than $\epsilon_i/2$
for every $i$. Thus
\begin{equation}\label{c5:eq:preparation-smallness}
 \sup_{b\in\mathcal V}\|\boldsymbol\Delta_i(b,\cdot)\|_{r_1}
       <\epsilon_i\qquad(1\le i\le N).
\end{equation}

\proofstep{c5:step:prepared-coefficients}{Construct the coefficient representatives.}
Since $(b,z)\mapsto\boldsymbol\Delta_i(b,z)$ is holomorphic on a
neighborhood of $\overline{\mathcal V}\times\overline D_{r_1}$,
the map $b\mapsto\boldsymbol\Delta_i(b,\cdot)$ is holomorphic into
$\mathcal H_{r_1}$. By \eqref{c5:eq:preparation-smallness} we can set
\[
 \bigl(\boldsymbol V_i(b,\cdot),\boldsymbol B_i(b,\cdot)\bigr)
   =\mathscr S_{m_i,r_1}\bigl(\boldsymbol\Delta_i(b,\cdot)\bigr)
 \qquad(b\in\mathcal V).
\]
Both factors depend holomorphically on $b$. Write
\[
 \boldsymbol B_i(b,z)=\sum_{j<m_i}\boldsymbol\alpha_{ij}(b)z^j.
\]
Extraction of the $j$th coefficient is a bounded linear map from
$\mathcal H_{r_1}$ to $\mathcal B$ by Cauchy's estimate. Thus each
$\boldsymbol\alpha_{ij}:\mathcal V\to\mathcal B$ is holomorphic.
The coordinate change is real, $u_i(\bar z)=\overline{u_i(z)}$,
and dilation respects conjugation by \eqref{c2:dilation-conjugation}.
Lemma~\ref{c5:lem:preparation} therefore gives
\[
 \boldsymbol\alpha_{ij}(\bar b)=\boldsymbol\alpha_{ij}(b)^*,
 \qquad \boldsymbol V_i(\bar b,\bar z)=\boldsymbol V_i(b,z)^*.
\]
Multiplying \eqref{c5:eq:preparation-factorization} by $u_i(z)$ yields
\begin{equation}\label{c5:eq:simultaneous-preparation}
 T_\nu\boldsymbol H_i(p)
 =u_i(z)\bigl(\mathbf1+\boldsymbol V_i(b,z)\bigr)
         \bigl(z^{m_i}\mathbf1+\boldsymbol B_i(b,z)\bigr).
\end{equation}

\proofstep{c5:step:prepared-signs}{Evaluate the factors and compare signs.}
Fix $0<r<r_1$. Choose $T_0\ge T_{\rm in}$ above the evaluation
threshold of $\mathcal B$ and sufficiently large that the first
identity in \eqref{c5:eq:exact-normalization} holds for each
$\boldsymbol H_i$ at length $\nu T$ whenever $T>T_0$. Put
\[
 \sigma_i=\operatorname{sgn}u_i(0),\qquad
 \beta_{ij}(T,b)=\sigma_i(\operatorname{Ev}_T\circ\boldsymbol\alpha_{ij})(b).
\]
By Step~\ref{c5:step:prepared-coefficients}, each $\beta_{ij}$ is
representable in the same algebra with $d-1$ parameters. Form $P_i$
as in the statement, with leading coefficient $\sigma_i$ and lower
coefficients $\beta_{ij}$. For $m_i=0$ this gives $P_i=\sigma_i$.

On $[-r,r]$ the real function $u_i$ has constant sign $\sigma_i$.
For real $b,z$, multiplicative evaluation of
\eqref{c5:eq:simultaneous-preparation} and \eqref{c2:dilation-evaluation}
give
\[
 e^{k_i\nu T}(\nu T)^{s_i}F_i(\nu T,p)
 =|u_i(z)|\bigl(1+(\operatorname{Ev}_T\circ\boldsymbol V_i)(b,z)\bigr)
   P_i(T,b,z).
\]
Since $\boldsymbol V_i$ and evaluation both respect conjugation,
$(\operatorname{Ev}_T\circ\boldsymbol V_i)(b,z)$ is real for real
$b,z$. Moreover, contractivity gives
\[
 \left|(\operatorname{Ev}_T\circ\boldsymbol V_i)(b,z)\right|
 \le\|\boldsymbol V_i(b,\cdot)\|_{r_1}<\frac12.
\]
The factors multiplying
$F_i$ and $P_i$ are therefore positive. This proves
\eqref{c5:eq:preparation-original-family}.
\end{proof}

\section{Proof of the decomposition theorem}\label{c5:sec:induction}

\subsection{Projecting the roots}\label{c5:sec:projection-lemma}

We must detect both collisions of roots and crossings of the ends
of the interval. By adjoining the endpoints as roots we can detect
both events by counting distinct roots of one polynomial. This is
the projection step in the induction. For the corresponding method
in cylindrical algebraic decomposition see
\cite[Sections~5.1 and~11.1]{BasuPollackRoy2006}.

The two real roots of $(z^2-b)^2$ for $b>0$ merge at
$b=0$ even though the ordinary discriminant vanishes identically.
The distinct-root count detects this collision. For $z-b$, the
extra factors detect the crossings $b=\pm r$ in exactly the same way.

\begin{lemma}[Projection and ordered real roots]
\label{c5:lem:projection-for-induction}
Let $d\ge1$, let $\mathcal V\subset\C^{d-1}$ be a centered polydisc,
and fix $r>0$. For $y=(T,b)$ consider the monic polynomials
\[
 P_i(y,z)=z^{m_i}+\sum_{j=0}^{m_i-1}\beta_{ij}(y)z^j,
 \qquad m_i\ge0,\quad 1\le i\le n.
\]
Suppose the coefficients are representable families on
$(T_0,\infty)\times\mathcal V$ with representatives in one algebra
$\mathcal B$ as in Definition~\ref{c5:def:representable-family}.
Put
\[
 Q(y,z)=(z-r)(z+r)\prod_{i=1}^nP_i(y,z),\qquad N=\deg_z Q.
\]
There are representable families $\Delta_1,\ldots,\Delta_N$ on the
same domain, with representatives in $\mathcal B$, having the
following property.

Let $C\subset (T_0,\infty)\times(\mathcal V\cap\R^{d-1})$ be a
nonempty connected embedded real-analytic submanifold on which each
$\Delta_j$ has constant sign. Then the number of distinct complex
roots of $Q(y,\cdot)$ is constant on $C$. There are real-analytic
functions $f_1<\cdots<f_{m_C}$ on $C$, possibly an empty list,
such that for every $y\in C$,
\[
 \{z\in(-r,r):P_i(y,z)=0\text{ for some }i\}
     =\{f_1(y),\ldots,f_{m_C}(y)\}.
\]
With $f_0=-r$ and $f_{m_C+1}=r$, each $P_i$ has constant sign on
each graph $z=f_k(y)$ for $1\le k\le m_C$ and on each band
$f_k(y)<z<f_{k+1}(y)$ for $0\le k\le m_C$.
\end{lemma}
\begin{proof}
\proofstep{c5:step:projection-functions}{Construct the projection functions.}
For fixed $y$, write $\zeta_1,\ldots,\zeta_N$ for the roots of
$Q(y,\cdot)$ counted with multiplicity. Set
\[
 \Delta_j(y)=
 \sum_{\substack{I\subset\{1,\ldots,N\}\\ |I|=j}}
 \ \prod_{\substack{\alpha,\beta\in I\\ \alpha<\beta}}
       (\zeta_\alpha-\zeta_\beta)^2,\qquad 1\le j\le N.
\]
These are the subdiscriminants of $Q$ in reverse order
\cite[Proposition~4.29]{BasuPollackRoy2006}. Each expression is
symmetric in the roots, hence a real polynomial in the coefficients
of $Q$ and thus in the $\beta_{ij}$. Applying this polynomial to
the coefficient representatives gives a holomorphic map
$\boldsymbol\Delta_j:\mathcal V\to\mathcal B$ respecting conjugation.
By multiplicativity of evaluation,
$\Delta_j(T,b)=(\operatorname{Ev}_T\circ\boldsymbol\Delta_j)(b)$.

\proofstep{c5:step:distinct-roots}{Determine the number of distinct complex roots.}
Suppose the distinct roots at $y$ are $w_1,\ldots,w_t$ with
multiplicities $n_1,\ldots,n_t$. Then
\[
 \Delta_j(y)=0\quad(j>t),\qquad
 \Delta_t(y)=\Bigl(\prod_{\ell=1}^t n_\ell\Bigr)
              \prod_{\ell<k}(w_\ell-w_k)^2\ne0.
\]
Indeed, for $j>t$ every selection repeats a root. For $j=t$ a
nonzero summand selects one copy of each distinct root, and all
such summands agree. Thus $t$ is the largest index with
$\Delta_j(y)\ne0$, so it is constant on $C$.

Smaller indices can give zero by cancellation. For instance,
$Q(z)=z(z^2-1)(z^2+1)$ has five distinct roots $0,\pm1,\pm\mathrm i$,
yet
\[
 \Delta_2=5\sum_{\alpha=1}^5\zeta_\alpha^2
           -\left(\sum_{\alpha=1}^5\zeta_\alpha\right)^2=0.
\]

\proofstep{c5:step:analytic-roots}{Construct the ordered analytic real roots of $Q$.}
\noindent\textbf{Local constancy of multiplicities.}
Fix $y_0\in C$. Let $w_1,\ldots,w_t$ be the distinct roots of
$Q(y_0,\cdot)$, with multiplicities $n_1,\ldots,n_t$, respectively.
Choose disjoint disks $D_j$ centered at $w_j$, invariant as a collection
under conjugation, with $D_j\cap\R=\varnothing$ whenever $w_j\notin\R$.

For each polynomial $R\in\{Q,P_1,\ldots,P_n,z-r,z+r\}$, denote by
$N_j(R,y)$ the number of roots of $R(y,\cdot)$ in $D_j$, counted
with multiplicity.

Since $R(y_0,\cdot)$ has no zeros on
$\partial D_j$, continuity of the coefficients and Rouch\'e's theorem
give, for $y$ sufficiently close to $y_0$,
\[
 N_j(R,y)=N_j(R,y_0),\qquad 1\le j\le t.
\]

In particular, each $D_j$ contains $n_j$ roots of $Q(y,\cdot)$,
counted with multiplicity. By Step~\ref{c5:step:distinct-roots},
for $y\in C$ there are exactly $t$ distinct roots in total.
Hence each $D_j$ contains precisely one distinct root $w_j(y)$.
Its multiplicity in $Q$ and in each factor is unchanged.

\smallskip
\noindent\textbf{Ordering the real roots.}
If $w_j$ is real, its disk $D_j$ is invariant under conjugation.
The uniqueness of the distinct root in $D_j$ implies that $w_j(y)$
is real. The remaining disks contain no real roots.

Thus the number of distinct real roots is locally constant on $C$,
hence constant by connectedness. Denote them in increasing order by
\[
 g_1(y)<\cdots<g_s(y).
\]
Since the disks above can be chosen arbitrarily small, each $g_j$
is continuous on $C$.

\smallskip
\noindent\textbf{Analyticity.}
Fix $j$ and $y_0\in C$. Let $m$ be the multiplicity of $g_j(y_0)$
in $Q(y_0,\cdot)$. By the local constancy of multiplicities proved above,
\[
 \partial_z^{m-1}Q(y,g_j(y))=0,\qquad
 \partial_z^m Q(y,g_j(y))\ne0
\]
for all $y\in C$ sufficiently close to $y_0$.

By Proposition~\ref{c2:joint-family-evaluation}, the coefficients of
$Q$ are real analytic on an open neighborhood of $y_0$. Applying the
analytic implicit function theorem to
\[
 \partial_z^{m-1}Q(y,z)=0
\]
gives a unique local analytic solution through $(y_0,g_j(y_0))$.
By continuity and uniqueness, its restriction to $C$ agrees locally
with $g_j$. This proves analyticity in the sense of
Definition~\ref{c5:def:analytic-on-set}.

\proofstep{c5:step:root-signs}{Restrict to $(-r,r)$ and determine the signs.}
By Step~\ref{c5:step:analytic-roots}, for each $j$ and each factor
$R\in\{P_1,\ldots,P_n,z-r,z+r\}$, the multiplicity of $g_j(y)$
as a root of $R(y,\cdot)$ is locally constant on $C$. We take this
multiplicity to be zero if $R(y,g_j(y))\ne0$. Since $C$ is connected,
the multiplicity is constant on $C$.

\smallskip
\noindent\textbf{Restriction to $(-r,r)$.}
Fix $y_0\in C$ and define $j_\pm$ by
\[
 g_{j_\pm}(y_0)=\pm r.
\]
By constancy of multiplicities in the factors $z\mp r$, we have
$g_{j_\pm}(y)=\pm r$ for every $y\in C$. Set
\[
 m_C=j_+-j_--1,\qquad
 f_k=g_{j_-+k},\quad 0\le k\le m_C+1.
\]

\smallskip
\noindent\textbf{Signs on the graphs.}
Fix $i$ and $1\le k\le m_C$. By constancy of the multiplicity of
$f_k(y)$ in $P_i(y,\cdot)$, the function
\[
 y\longmapsto P_i(y,f_k(y))
\]
either vanishes identically or is nowhere zero on $C$. In the latter
case, continuity and connectedness imply that it has constant sign.

\smallskip
\noindent\textbf{Signs on the bands.}
For $0\le k\le m_C$, consider the band
\[
 S_k=\{(y,z):y\in C,\ f_k(y)<z<f_{k+1}(y)\}.
\]
By construction, no $P_i$ vanishes on $S_k$. Moreover, $S_k$ is
connected by the parametrization \eqref{c5:eq:band-parametrization}.
Hence each $P_i$ has constant sign on $S_k$.
\end{proof}

\subsection{Induction on the number of parameters}\label{c5:sec:main-induction}

\begin{proof}[Proof of Theorem~\ref{c5:thm:decomposition}]
We induct on the number $d$ of parameters, keeping the length as
the first coordinate throughout.

\medskip\noindent\emph{Zero components and the base case.}
For each trivial component $F_i$ choose $T_i\ge L_0(a,\rho,R)$ and
a neighborhood $U_i$ of zero in $U$ such that $F_i$ vanishes on
$(T_i,\infty)\times U_i$. By finiteness we can choose a common
$T_{\rm in}\ge L_0(a,\rho,R)$ and shrink $P$ so that all these
components vanish on $(T_{\rm in},\infty)\times(P\cap\R^d)$.
Discard them. If the list is now empty, take $A$ to be the identity
and use one full band at each level of any centered box in $P\cap\R^d$.

For $d=0$, Theorem~\ref{c2:thm:zero-detection} gives each remaining
component a nonzero real leading coefficient. By
\eqref{c2:eq:first-term} its sign is eventually the sign of this
coefficient. One interval $(T_*,\infty)$ therefore works for the
whole list.

\medskip\noindent\emph{Polynomial reduction.}
Suppose $d\ge1$ and the theorem holds in $d-1$ parameters.
Theorem~\ref{c5:thm:simultaneous-preparation} gives common
coordinates $p=B_0b+zv_0$, a dilation $\nu$, and polynomials $P_i$.
Put $M_i=\sigma_i P_i$. These are monic, and
\eqref{c5:eq:preparation-original-family} gives
\[
 \operatorname{sgn}F_i(\nu T,B_0b+zv_0)
     =\sigma_i\operatorname{sgn}M_i(T,b,z)
\]
for $T>T_0$, $b\in\mathcal V\cap\R^{d-1}$ and $z\in(-r,r)$.
It suffices to make the signs of the $M_i$ constant on cells,
allowing a smaller neighborhood of $b=0$ and a larger threshold.

\medskip\noindent\emph{Decomposition of the base by induction.}
Apply Lemma~\ref{c5:lem:projection-for-induction} to the $M_i$ and
the endpoints $\pm r$. Each $\Delta_j$ in the lemma has a holomorphic
representative $\boldsymbol\Delta_j:\mathcal V\to\mathcal B$
respecting conjugation.

Applying the induction hypothesis to these representatives gives
a threshold $T_1$, an invertible real linear map
$A':\R^{d-1}\to\R^{d-1}$, a box $B^{(d-1)}$ with
\[
 A'B^{(d-1)}\subset\mathcal V\cap\R^{d-1},
\]
and a finite cylindrical decomposition of
\[
 (T_1,\infty)\times B^{(d-1)}
\]
in the variables $(T,q')$, where $q'=(q_1,\ldots,q_{d-1})$.
We may assume $T_1\ge T_0$, since restricting the length interval
preserves the cylindrical decomposition by Definition~\ref{c5:def:cells}.

Denote the collection of final cells by $\mathcal C$. On every
$C\in\mathcal C$, each $\Delta_j(T,A'q')$ has constant sign.
For $d=1$, the base consists of the single interval cell supplied
by the case $d=0$.

\medskip\noindent\emph{Construction of the final cells.}
Fix $C\in\mathcal C$ and put
\[
 \widehat C=\{(T,A'q'):(T,q')\in C\}.
\]
Since $A'$ is invertible, $\widehat C$ is a connected embedded
real-analytic submanifold on which each $\Delta_j$ has constant sign.
Lemma~\ref{c5:lem:projection-for-induction} therefore gives ordered
analytic root sections $f_1,\ldots,f_{m_C}$ on $\widehat C$.

Pulling these sections back by $b=A'q'$ gives analytic functions
on $C$ satisfying the ordering condition \eqref{c5:eq:ordered-sections},
\[
 -r<f_1(T,A'q')<\cdots<f_{m_C}(T,A'q')<r.
\]
Their $m_C$ graphs and the $m_C+1$ bands between successive sections
and the endpoints $\pm r$ partition $C\times(-r,r)$ into $2m_C+1$
cells. If $m_C=0$, there is just one band, $C\times(-r,r)$.
By Lemma~\ref{c5:lem:projection-for-induction}, each $M_i(T,A'q',q_d)$
has constant sign on every such cell. Since $\mathcal C$ is finite,
this gives a finite collection of cells at level $d$.

The full parameter box and coordinate map are
\[
 B^{(d)}=B^{(d-1)}\times(-r,r),\qquad
 A(q',q_d)=B_0A'q'+q_dv_0.
\]
The direct sum $\R^d=\operatorname{ran}B_0\oplus\R v_0$ makes $A$
invertible, and the preparation domain gives $A B^{(d)}\subset U$.
Returning to the original length $S=\nu T$, we obtain a cylindrical
decomposition of $(\nu T_1,\infty)\times B^{(d)}$ by the change of
variables $(T,q)\mapsto(\nu T,q)$. The sign identity above gives constant
signs for $F_i(S,Aq)$ on each final cell. Selecting those on which
all signs are zero gives \eqref{c5:eq:zero-set-cells}.
\end{proof}

\section{Application: energy finiteness near the normalized pair}
\label{c5:sec:energy}
We now prove Theorem~\ref{thm:main}. Fix a pair of harmonic spheres
$\Omega$ satisfying \eqref{eq:reference-configuration}. As explained
in \hyperref[eq:reference-configuration]{Section~1.2}, it suffices to
show that the energies of every normalized one-bubble sequence relative
to $\Omega$ eventually belong to a finite set.

Recall from Section~\ref{c4:sec:geometric-coverage} that the map
$U(L,p)$ defined by \eqref{c4:eq:reconstruction} is harmonic if and
only if $\mathcal O(L,p)=0$. Let
\[
 \mathcal Z=\{(L,p)\in(L_{\min},\infty)\times B_{p_0}(0):
                         \mathcal O(L,p)=0\},
\]
where $p\in\R^h$, and define $\mathcal E:\mathcal Z\to\R$ by
\[
 \mathcal E(L,p)=E(U(L,p)).
\]
By Lemma~\ref{c4:lem:fixed-coverage}, every normalized one-bubble
sequence relative to $\Omega$ satisfies, for all large~$i$,
\[
 u_i=U(L_i,p_i),\qquad (L_i,p_i)\in\mathcal Z,\qquad
 L_i\to\infty,\quad p_i\to0.
\]

Theorem~\ref{c5:thm:zero-set} allows us to partition
$\mathcal Z$, for sufficiently large $L$ and $p$ in a fixed
neighborhood of zero, into finitely many sets in each of which any
two points can be joined by a $C^1$ path. It therefore suffices
to prove that $\mathcal E$ is constant along every $C^1$ path in
$\mathcal Z$.

At each point $(L,p)$ of such a path, the neck of $U(L,p)$ is
represented by the map $V_L(a,b)$ on $C_L=[0,L]\times S^1$, where
$(a,b)=x(L,p)$. The domain of the neck map thus varies with $L$.

Since $C^1$ dependence is a local property, we consider an arbitrary
length $L_\circ>2$ and rescale the solutions for nearby lengths $L$
to the cylinder $C_{L_\circ}$. More precisely, fix an integer $s\ge2$
and write $X=H^s(S^1,\R^m)^2$ for the real boundary space as in
\eqref{c4:eq:matching-spaces}. For $L\ge2$ and
$(a,b)\in B_{\varepsilon_s}(X)$, define
\[
 W_{L_\circ}(L,a,b)(\xi,\theta)
 :=V_L(a,b)(L\xi/L_\circ,\theta),\qquad 0\le\xi\le L_\circ.
\]
We shall prove that the rescaled solution depends $C^1$ on $(L,a,b)$
near $L=L_\circ$, with values in the Banach space $\mathcal X_{L_\circ,s}$.

\begin{lemma}[$C^1$ dependence on length and boundary data]
\label{c5:lem:solver-length-dependence}
For every $L_\circ>2$ and every $(a_\circ,b_\circ)\in B_{\varepsilon_s}(X)$,
there exist an open interval $I\subset(2,\infty)$ containing $L_\circ$
and an open neighborhood $U\subset B_{\varepsilon_s}(X)$ of
$(a_\circ,b_\circ)$ such that the map
\[
 W_{L_\circ}:I\times U\longrightarrow\mathcal X_{L_\circ,s},
 \qquad (L,a,b)\longmapsto W_{L_\circ}(L,a,b)
\]
is $C^1$.
\end{lemma}
\begin{proof}
Write $w=W_{L_\circ}(L,a,b)$. On the fixed cylinder $C_{L_\circ}$ put
$c_L=(L_\circ/L)^2$, $h=H_{L_\circ}(a,b)$, and
\[
 F_c(w)=-c\Gamma(w)(w_\xi,w_\xi)
                       -\Gamma(w)(w_\theta,w_\theta).
\]
The chain rule gives $c_L\partial_\xi^2 w+\partial_\theta^2 w
=F_{c_L}(w)$ on the fixed cylinder. Moving the extra second
derivative to the right and subtracting the harmonic extension $h$
gives the equivalent zero-boundary equation for $u=w-h$,
\[
 \Phi(L,a,b,u)
 :=u-G_{L_\circ}\bigl(F_{c_L}(h+u)
                     +(1-c_L)\partial_\xi^2(h+u)\bigr)=0,
 \qquad u\in\mathcal X_{L_\circ,s,0}.
\]

Let $\mathcal X_0$ be the closed real subspace of $\mathcal X_{L_\circ,s,0}$
consisting of real-valued maps. With $r_s$ as in
Theorem~\ref{c3:thm:sobolev-solver}, consider the open set
\[
 \mathcal D=\bigl\{(L,a,b,u)\in(2,\infty)\times B_{\varepsilon_s}(X)
 \times\mathcal X_0:
 \|H_{L_\circ}(a,b)+u\|_{\mathcal X_{L_\circ,s}}<r_s\bigr\}.
\]
Since $G_{L_\circ}$ maps real-valued sources into $\mathcal X_0$,
we have $\Phi:\mathcal D\to\mathcal X_0$. This map is $C^1$. Indeed, the
two terms of $F_c$ are separately $C^1$ in $w$ by the multilinear
estimates in Lemma~\ref{c1:lem:nonlinearity}, and $c_L$ is smooth
in $L$. The weight bound $w_{L_\circ}\ge L_\circ^{-1}$ gives
\[
 \|\partial_\xi^2w\|_{\mathcal Y_{L_\circ,s-2}}
 \le L_\circ\|w\|_{\mathcal X_{L_\circ,s}}.
\]

Put $u_\circ=V_{L_\circ}(a_\circ,b_\circ)-H_{L_\circ}(a_\circ,b_\circ)$.
By Theorem~\ref{c3:thm:sobolev-solver}\textup{(\ref{c3:item:cylinder-solution})},
$V_{L_\circ}(a_\circ,b_\circ)$ solves \eqref{c3:eq:cylinder-equation}
and has $\mathcal X_{L_\circ,s}$-norm strictly less than $r_s$. Thus
\[
 (L_\circ,a_\circ,b_\circ,u_\circ)\in\mathcal D,\qquad
 \Phi(L_\circ,a_\circ,b_\circ,u_\circ)=0.
\]
Write $v_\circ=V_{L_\circ}(a_\circ,b_\circ)$. Since $c_{L_\circ}=1$,
for every $\eta\in\mathcal X_0$ we have
\[
 D_u\Phi(L_\circ,a_\circ,b_\circ,u_\circ)[\eta]
 =\eta-G_{L_\circ}\bigl(DF(v_\circ)[\eta]\bigr).
\]
By Theorem~\ref{c3:thm:sobolev-solver}\textup{(\ref{c3:item:cylinder-solution})},
the linear operator $G_{L_\circ}\circ DF(v_\circ)$ on $\mathcal X_0$
has norm at most $1/2$. Thus $D_u\Phi$ is invertible on the
zero-boundary space by the Neumann series. The $C^1$
implicit-function theorem on Banach spaces gives a $C^1$ map
$u:I\times U\to\mathcal X_0$ satisfying
\[
 \Phi(L,a,b,u(L,a,b))=0,\qquad u(L_\circ,a_\circ,b_\circ)=u_\circ.
\]

Put $\widetilde w(L,a,b)=H_{L_\circ}(a,b)+u(L,a,b)$. By the definition
of $u_\circ$,
\[
 \widetilde w(L_\circ,a_\circ,b_\circ)=V_{L_\circ}(a_\circ,b_\circ).
\]
The image of this map is compact by continuity on $C_{L_\circ}$ and
lies in $U_{\rho_N}$ by
Theorem~\ref{c3:thm:sobolev-solver}\textup{(\ref{c3:item:geometric-uniqueness})}.
By \eqref{c3r:eq:cylinder-regularity} and Sobolev embedding,
$\widetilde w$ depends continuously on $(L,a,b)$ in the $C^0$ norm.
Thus, after shrinking $I$ and $U$, the image of $\widetilde w(L,a,b)$
lies in $U_{\rho_N}$ for every $(L,a,b)\in I\times U$.

Rescaling back to $C_L$, we obtain
\[
 \widetilde v(t,\theta)=\widetilde w(L,a,b)(L_\circ t/L,\theta).
\]
Since $\Phi(L,a,b,u(L,a,b))=0$, the chain rule gives
\eqref{c3:eq:cylinder-equation} for $\widetilde v$ with boundary
data $(a,b)$. Rescaling preserves the image, so
Theorem~\ref{c3:thm:sobolev-solver}\textup{(\ref{c3:item:geometric-uniqueness})}
gives $\widetilde v=V_L(a,b)$. Hence
$W_{L_\circ}(L,a,b)=\widetilde w(L,a,b)$ on $I\times U$, proving
the asserted $C^1$ dependence.
\end{proof}

\begin{lemma}[Energy constancy on the obstruction zero set]
\label{c5:lem:energy-constancy}
For every $C^1$ path $\gamma:I\to\mathcal Z$, the function
$\mathcal E\circ\gamma$ is $C^1$ and
\[
 \frac{d}{dt}\mathcal E(\gamma(t))=0.
\]
Consequently, $\mathcal E$ is constant on every cylindrical cell
contained in $\mathcal Z$.
\end{lemma}
\begin{proof}
Write $\gamma(t)=(L_t,p_t)$ and let
\[
 (a_t,b_t)=x(L_t,p_t)
\]
be the corresponding boundary data. By \eqref{c4:eq:matching-evaluation}
and Proposition~\ref{c2:joint-family-evaluation}, the pair $(a_t,b_t)$
depends $C^1$ on $t$.

By \eqref{c4:eq:reconstruction} and
Lemma~\ref{c4:lem:matching}, the three pieces of $U(L_t,p_t)$ are
\[
 u_{-,t}=u_{K_-}(a_t),\qquad u_{+,t}=u_{K_+}(b_t),\qquad
 v_t=V_{L_t}(a_t,b_t).
\]
Since $\mathcal O(L_t,p_t)=0$, Theorem~\ref{c4:thm:fixed-obstruction}
and \eqref{c4:eq:fixed-matching-system} imply that all three maps are
harmonic and
\begin{equation}\label{c5:eq:energy-matching-traces}
 N_{K_-}(u_{-,t})=\partial_\xi v_t(0,\cdot),\qquad
 N_{K_+}(u_{+,t})=-\partial_\xi v_t(L_t,\cdot).
\end{equation}
Here $\xi$ is the longitudinal coordinate, and the signs follow from
\eqref{c3:eq:cylinder-normal-trace}.

Applying Theorem~\ref{c4:thm:core} to the $C^1$ boundary data above,
we see that $u_{\pm,t}$ depend $C^1$ on $t$ in $H^q$ on the fixed cores.
Fix a path point
$t_0$ and set $L_\circ=L_{t_0}$. For $t$ near $t_0$ we have
\[
 \widehat v_t(\eta,\theta):=v_t(L_t\eta,\theta)
   = W_{L_\circ}(L_t,a_t,b_t)(L_\circ\eta,\theta).
\]
The last change of variable uses the fixed length $L_\circ$.
Lemma~\ref{c5:lem:solver-length-dependence} and
\eqref{c3r:eq:cylinder-regularity} with $s\ge4$ therefore give
$C^1$ dependence on $t$ in $C^2([0,1]\times S^1)$. This justifies
differentiation on the three fixed domains.
All norms and pairings of target vectors below use $g$.

By conformal invariance we may compute the energy using the metric
$h_{L_t}$ in \eqref{c4:eq:global-metric}. Splitting the integral
over the three pieces gives
\[
 \mathcal E(\gamma(t))=E_-(t)+E_{\mathrm n}(t)+E_+(t),
 \qquad E_\pm(t)=E_{h_\pm}(u_{\pm,t}),
\]
where $h_\pm$ are the fixed core metrics and
\[
 E_{\mathrm n}(t)=\frac12\int_0^1\!\int_{S^1}
 \bigl(L_t^{-1}|\partial_\eta\widehat v_t|^2
                  +L_t|\partial_\theta\widehat v_t|^2\bigr)
                         \,d\theta\,d\eta.
\]

Write a dot for differentiation in $t$. On each fixed core,
harmonicity eliminates the interior term in the first variation.
Since \eqref{c4:eq:global-metric} gives $ds_{h_\pm}=d\theta$ on
the two boundary circles, we obtain
\begin{equation}\label{c5:eq:core-energy-variation}
 \begin{aligned}
 E_-'(t)&=\int_{S^1}
       \langle N_{K_-}(u_{-,t}),\dot a_t\rangle\,d\theta,\\
 E_+'(t)&=\int_{S^1}
       \langle N_{K_+}(u_{+,t}),\dot b_t\rangle\,d\theta.
 \end{aligned}
\end{equation}

For the neck, write $w=\widehat v_t$ and let $V=\partial_t\widehat v_t$
with $(\eta,\theta)$ held fixed. For $\alpha=\eta,\theta$, metric
compatibility and the torsion-free property give
\[
 \frac12\partial_t|\partial_\alpha w|^2
 =\langle\nabla_t\partial_\alpha w,\partial_\alpha w\rangle
 =\langle\nabla_\alpha V,\partial_\alpha w\rangle.
\]
Differentiating the map and the explicit length factors separately,
we obtain $E_{\mathrm n}'(t)=I_1+I_2$, where
\[
 \begin{aligned}
 I_1&=\int_0^1\!\int_{S^1}
 \bigl(L_t^{-1}\langle\nabla_\eta V,\partial_\eta w\rangle
       +L_t\langle\nabla_\theta V,\partial_\theta w\rangle\bigr)
                                      \,d\theta\,d\eta,\\
 I_2&=\frac{\dot L_t}{2}\int_0^1\!\int_{S^1}
 \bigl(-L_t^{-2}|\partial_\eta w|^2+|\partial_\theta w|^2\bigr)
                                      \,d\theta\,d\eta.
 \end{aligned}
\]

Integrating by parts in both variables and using periodicity in
$\theta$, we find
\[
 \begin{aligned}
 I_1
 &=\int_{S^1}\bigl[L_t^{-1}\langle V,\partial_\eta w\rangle
                              \bigr]_{\eta=0}^{\eta=1}\,d\theta\\
 &\quad-L_t\int_0^1\!\int_{S^1}
 \bigl\langle V,L_t^{-2}\nabla_\eta\partial_\eta w
                  +\nabla_\theta\partial_\theta w\bigr\rangle
                                      \,d\theta\,d\eta.
 \end{aligned}
\]
The interior term vanishes since the change of variables $\xi=L_t\eta$
transforms the harmonic map equation for $v_t$ into
\[
 L_t^{-2}\nabla_\eta\partial_\eta w+\nabla_\theta\partial_\theta w=0.
\]
At the two ends we have
\[
 V(0,\theta)=\dot a_t(\theta),\qquad
 V(1,\theta)=\frac{d}{dt}v_t(L_t,\theta)=\dot b_t(\theta).
\]
In particular, the derivative at $\eta=1$ includes the motion of
the endpoint $\xi=L_t$. Since
$L_t^{-1}\partial_\eta w(\eta,\theta)=\partial_\xi v_t(L_t\eta,\theta)$,
we obtain
\[
 I_1=\int_{S^1}\bigl(
     \langle\partial_\xi v_t(L_t,\theta),\dot b_t\rangle
     -\langle\partial_\xi v_t(0,\theta),\dot a_t\rangle
                                  \bigr)\,d\theta.
\]

To compute $I_2$, put
\[
 H_t(\xi)=\frac12\int_{S^1}
    \bigl(|\partial_\xi v_t|^2-|\partial_\theta v_t|^2\bigr)
                           (\xi,\theta)\,d\theta.
\]
Changing variables by $\xi=L_t\eta$ gives $d\eta=L_t^{-1}d\xi$ and hence
\[
 I_2=\frac{\dot L_t}{2L_t}\int_0^{L_t}\!\int_{S^1}
 \bigl(-|\partial_\xi v_t|^2+|\partial_\theta v_t|^2\bigr)\,d\theta\,d\xi
   =-\frac{\dot L_t}{L_t}\int_0^{L_t}H_t(\xi)\,d\xi.
\]
Thus the first variation of the neck energy is
\begin{equation}\label{c5:eq:neck-energy-variation}
 \begin{split}
 E_{\mathrm n}'(t)
 &=\int_{S^1}\bigl(
     \langle\partial_\xi v_t(L_t,\theta),\dot b_t\rangle
     -\langle\partial_\xi v_t(0,\theta),\dot a_t\rangle
                                  \bigr)\,d\theta\\
 &\quad-\frac{\dot L_t}{L_t}\int_0^{L_t}H_t(\xi)\,d\xi.
 \end{split}
\end{equation}
Adding \eqref{c5:eq:core-energy-variation} and
\eqref{c5:eq:neck-energy-variation}, we see that the boundary terms
cancel at each seam by \eqref{c5:eq:energy-matching-traces}. Indeed,
\[
 \begin{aligned}
 (\mathcal E\circ\gamma)'(t)
 &=\int_{S^1}\langle N_{K_-}(u_{-,t})-\partial_\xi v_t(0,\theta),
                                    \dot a_t\rangle\,d\theta\\
 &\quad+\int_{S^1}\langle N_{K_+}(u_{+,t})+\partial_\xi v_t(L_t,\theta),
                                    \dot b_t\rangle\,d\theta\\
 &\quad-\frac{\dot L_t}{L_t}\int_0^{L_t}H_t(\xi)\,d\xi\\
 &=-\frac{\dot L_t}{L_t}\int_0^{L_t}H_t(\xi)\,d\xi.
 \end{aligned}
\]

It remains to show that $H_t$ vanishes. By
Lemma~\ref{c4:lem:matching}, the cylinder restriction
$v_t(\xi,\theta)=U(L_t,p_t)(re^{-\xi+i\theta})$ extends harmonically
to the whole disk. We recall the proof of the Pohozaev identity
in this setting~\cite[Lemma~3.5]{SacksUhlenbeck1981}.
On the extended cylinder the torsion-free identity
$\nabla_\xi\partial_\theta v_t=\nabla_\theta\partial_\xi v_t$
and integration by parts on the circle give
\[
 H_t'(\xi)=\int_{S^1}
 \langle\nabla_\xi\partial_\xi v_t+\nabla_\theta\partial_\theta v_t,
        \partial_\xi v_t\rangle\,d\theta=0 .
\]
Here the last equality uses harmonicity. Thus $H_t$ is constant
in $\xi$. Smoothness at the center bounds both cylindrical
derivatives by $C_t e^{-\xi}$ as $\xi\to\infty$, so the constant
is zero. This proves $(\mathcal E\circ\gamma)'(t)=0$.
Lemma~\ref{c5:lem:cell-paths} now gives constancy on each cell.
\end{proof}

\Needspace{30\baselineskip}
\begin{proof}[Proof of Theorem~\ref{thm:main}]
Let $(u_i,\ell_i)$ be a normalized one-bubble sequence relative to
$\Omega$. Recall from Chapter~\ref{ch:matching} that for sufficiently
large neck length $L$ and $p$ near zero in $\R^h$, we constructed
$U(L,p):S^2\to N$ by joining the two harmonic maps on the cores to
the harmonic map on the neck. The obstruction $\mathcal O(L,p)\in\R^h$
measures the failure of the outward normal derivatives to cancel
at the two cutting circles. Thus $U(L,p)$ is harmonic if and only if
$\mathcal O(L,p)=0$.

By Lemma~\ref{c4:lem:fixed-coverage}, for all sufficiently large $i$
we can write
\[
 u_i=U(L_i,p_i),\qquad \mathcal O(L_i,p_i)=0,\qquad
 L_i=\log(r^2/\ell_i)\longrightarrow\infty,\qquad p_i\longrightarrow0.
\]

Let $D$ be the positive integer from Theorem~\ref{c4:thm:fixed-obstruction}.
We apply Theorem~\ref{c5:thm:zero-set} to $(T,p)\mapsto\mathcal O(DT,p)$
as explained immediately after its statement. We may take the threshold
$T_*$ larger than $L_{\min}/D$, since restricting the base interval
preserves the graphs and bands in the proof of the theorem.
Returning to $L=DT$, we obtain $L_{\rm cell}=DT_*$ and a fixed open
neighborhood $V$ of zero in $\R^h$ such that
\[
 \mathcal Z\cap\bigl((L_{\rm cell},\infty)\times V\bigr)
      =\bigsqcup_{j=1}^M C_j,\qquad M<\infty.
\]
Since the rescaling $(T,p)\mapsto(DT,p)$ preserves $C^1$ paths,
any two points of each $C_j$ can be joined within $C_j$ by such a path.

By Lemma~\ref{c5:lem:energy-constancy}, the energy
$\mathcal E(L,p)=E(U(L,p))$ therefore has a constant value $e_j$ on
each $C_j$. Since $L_i\to\infty$ and $p_i\to0$, the points
$(L_i,p_i)\in\mathcal Z$ eventually lie in $(L_{\rm cell},\infty)\times V$.
Hence
\[
 E(u_i)=\mathcal E(L_i,p_i)\in\{e_1,\ldots,e_M\}
 \qquad\text{for all sufficiently large }i.
\]
By \eqref{c4:eq:component-convergence} and the energy condition in
\eqref{c4:eq:geometric-no-neck},
\[
 E(u_i)\longrightarrow E(\omega_-)+E(\omega_+).
\]
Since a convergent sequence taking values in a finite set eventually
equals its limit, the theorem follows.
\end{proof}
\clearpage
\appendix
\chapter{Order regions and affine pushforwards}
\label{app:ch:order-regions}
\numberwithin{theorem}{section}
\renewcommand{\theHtheorem}{\theHsection.\arabic{theorem}}

In Section~\ref{c3n:sec:measures} we encounter integrals of the form
\[
 L^p\int_D e^{-L\Phi(y)}H(y)\,dy,
\]
where $D\subset[0,1]^r$ is an order region, $\Phi$ is a nonnegative
integer-affine function, and $H$ is a polynomial amplitude.

To study these integrals, we need several geometric properties of
order regions, their faces and the measures on them. We also study
the vanishing of polynomial amplitudes along faces and the pushforward
of $H(y)\,dy|_D$ under $\Phi$.

\section{Order regions and basic examples}
\label{app:sec:regions}
\noindent\textit{Use in the paper.} This section supplies the terminology used in
Section~\ref{c3r:sec:spatial} and in the geometric arguments of
Sections~\ref{c3r:sec:linear-representatives}--\ref{c3r:sec:trace}.

\begin{definition}[Partial orders and order regions]
\label{app:def:order}
Let $P$ be a partial order $\preceq$ on $\{1,\ldots,d\}$, where
$d\in\N_0$. Thus $\preceq$ is reflexive, antisymmetric, and transitive.
Write $i\prec j$ when $i\preceq j$ and $i\ne j$.
Two distinct indices are \emph{incomparable} if neither precedes the other.
A relation $i\prec j$ is a \emph{cover} if there is no $k$ with
$i\prec k\prec j$. An index is \emph{minimal}, respectively \emph{maximal},
if it has no strict predecessor, respectively no strict successor.

The \emph{order region} associated with $P$ is
\[
 O(P)=\{y\in[0,1]^d:y_i\le y_j\ \text{whenever }i\preceq j\}.
\]
For $d=0$, this is the single point $\R^0$. Its volume is one,
and integration over it means evaluation.
\end{definition}

\begin{remark}[Coordinatewise endpoints]
\label{app:rem:order-endpoints}
Every order region $O(P)\subset[0,1]^d$ contains
\[
 \mathbf0=(0,\ldots,0),\qquad \mathbf1=(1,\ldots,1),
\]
since both points satisfy every defining inequality $y_i\le y_j$.
They are respectively the coordinatewise minimum and maximum of $O(P)$.
\end{remark}

\begin{definition}[Linear extensions]
\label{app:def:linear-extensions}
A \emph{linear extension} of $P$ is a permutation
$\pi=(i_1,\ldots,i_d)$ of $\{1,\ldots,d\}$ such that
\[
 i_a\prec i_b\quad\Longrightarrow\quad a<b.
\]
Thus every index appears exactly once, and the listing defines
a total order that respects every relation of $P$.
Write $N(P)$ for the number of linear extensions.
When $d=0$, the unique linear extension is the empty list, so
$N(P)=1$. If there are no strict order relations on $d$ elements,
every permutation is a linear extension, so $N(P)=d!$.
\end{definition}

\begin{example}[Ordering incomparable indices]
\label{app:ex:linear-extensions}
On $\{1,2,3\}$, suppose the only strict relation is $1\prec3$.
The linear extensions are
\[
 (1,2,3),\qquad (1,3,2),\qquad (2,1,3),
\]
so $N(P)=3$. Each places $1$ before $3$, while the incomparable
index $2$ can occupy any of the three positions.
\end{example}

\begin{lemma}[Existence of a linear extension and full dimension]
\label{app:lem:full-dimension}
Every finite partial order has a linear extension. Its order region is
a compact convex polytope of dimension $d$.
\end{lemma}
\begin{proof}
A nonempty finite partial order has a minimal element. Otherwise,
successively choosing strict predecessors would eventually repeat an
index, contradicting antisymmetry. Remove a minimal element and apply
induction to the remaining indices. Placing the removed element first
gives a linear extension.

The region is a bounded intersection of finitely many closed half-spaces,
so it is a compact convex polytope. For a linear extension
$i_1,\ldots,i_d$, the point $y_{i_k}=k/(d+1)$ satisfies all
nontrivial defining inequalities strictly. It has a small open
neighborhood in the region, which proves full dimension.
The assertion in dimension zero follows from the convention.
\end{proof}

\begin{example}[A cube, a simplex, and a region with incomparable coordinates]
\label{app:ex:running}
If $P$ has no nontrivial order relations, meaning no relations
between distinct indices, then $O(P)=[0,1]^d$.
If $1\prec\cdots\prec d$, then
\[
 O(P)=\{0\le y_1\le\cdots\le y_d\le1\}.
\]
In Example~\ref{c3r:ex:order-region}, write $y,z$ for $z_1,z_2$,
respectively. The region becomes
\begin{equation}\label{app:eq:running}
 O=\{(x,y,z)\in[0,1]^3:x\le y,\ x\le z\}.
\end{equation}
The coordinates $y,z$ are incomparable. In particular, their equality
is not a defining order relation.
\end{example}

\begin{figure}[htbp]
\centering
\includegraphics[width=\linewidth]{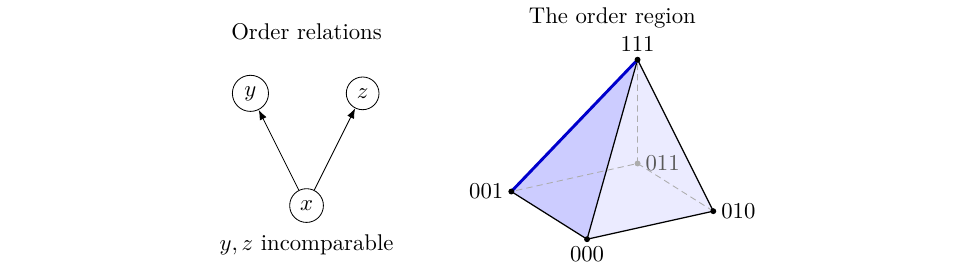}
\caption{The region \eqref{app:eq:running}, drawn schematically.
Its base is the square $x=0$. The highlighted edge is
$F=\{(t,t,1):0\le t\le1\}$.}
\label{app:fig:running}
\end{figure}

\Needspace{15\baselineskip}
\section{Faces, blocks, and free coordinates}
\label{app:sec:faces}
\noindent\textit{Use in the paper.} These coordinates are used in the product construction of
Lemma~\ref{c3r:lem:product-faces}, Green integration in
Lemma~\ref{c3r:lem:green-faces}, and normalization in
Lemma~\ref{c3n:lem:step2-normalization}.

\begin{definition}[Faces and blocks]
\label{app:def:faces}
A nonempty \emph{face} of an order region is the set obtained by making
some defining inequalities equalities. These are endpoint
equalities $y_i=0$, $y_i=1$, and order equalities $y_i=y_j$
with $i\prec j$. We include the whole region,
with no extra equalities. We always include the consequences of the
chosen equalities and the order relations.
The dimension of a face is the dimension of its affine span,
and $\operatorname{codim}_DF=\dim D-\dim F$. A \emph{vertex} is a
zero-dimensional face, and a \emph{facet} is a face of
codimension one. The \emph{relative interior} of a face is
its interior in its affine span.

On a face $F$, indices belong to the same \emph{block} if their
coordinates agree identically on $F$. A block is \emph{fixed} if its
value is identically $0$ or $1$, and is \emph{free} otherwise.
There is at most one block fixed at $0$ and at most one fixed at $1$.
The \emph{distinguished vertices} $v_F^-$ and $v_F^+$ of $F$ are
obtained by setting all free blocks to $0$ and $1$, respectively,
leaving the fixed blocks unchanged.
\end{definition}

This description agrees with the usual notion of a face of a
polytope. Indeed, setting any of the defining inequalities to
equality cuts out a face whenever the intersection is nonempty.
Conversely, take a point in the relative interior of a face $F$.
The inequalities active at that point are equalities throughout $F$.
Their common equality set in the region has the chosen point in
its relative interior, since all remaining inequalities are strict
there. The point belongs to the relative interior of a unique face,
so the equality set is precisely $F$.

\begin{example}[Implied equalities]
\label{app:ex:face-relations}
In $0\le x\le y\le z\le1$, imposing $x=z$ forces $x=y=z$.
The face is $\{(t,t,t):0\le t\le1\}$, with a single free block.
Imposing $y=0$ instead gives $x=y=0$ and leaves $z$ free.
In particular, the number of equations initially imposed need
not give the codimension of the face.

In the region \eqref{app:eq:running}, the plane $y=z$ passes
through the interior. The two coordinates are incomparable, so
their equality alone does not define a face. On the face given by
$x=y$ and $x=z$, however, all three coordinates belong to one block.
\end{example}

\begin{proposition}[Coordinates on a face]
\label{app:prop:face-coordinates}
Let $D\subset[0,1]^r$ be an order region and $F$ a nonempty
face. Order its free blocks $B_1,\ldots,B_d$ by their smallest
indices. Define $\iota_F:\R^d\to\R^r$ by
\begin{equation}\label{app:eq:embedding}
 (\iota_F(y))_i=
 \begin{cases}
  0,&\text{if there is a block fixed at }0\text{ containing }i,\\
  1,&\text{if there is a block fixed at }1\text{ containing }i,\\
  y_k,&\text{if }i\in B_k.
 \end{cases}
\end{equation}
Then $O_F=\iota_F^{-1}(F)$ is an order region in $[0,1]^d$,
and $\iota_F$ is an affine bijection from $O_F$ onto $F$.
In particular,
\[
 \dim F=d,\qquad \operatorname{codim}_DF=r-d.
\]
Faces of $O_F$ correspond under $\iota_F$ to faces of $D$
contained in $F$.
For such a pair of faces $K'\subset O_F$ and $K=\iota_F(K')$,
\[
 \operatorname{codim}_{O_F}K'
   =\operatorname{codim}_D K-\operatorname{codim}_D F,\qquad
 \iota_F(v_{K'}^\pm)=v_K^\pm.
\]
\end{proposition}
\begin{proof}
Substituting \eqref{app:eq:embedding}, we see that $O_F$ is defined
in $[0,1]^d$ by inequalities of the form $y_k\le y_l$. These generate
a partial order, since any cycle would force the corresponding
coordinates to agree identically on $F$, hence to belong to a single
block.

The map $\iota_F:O_F\to F$ is an affine bijection, whose inverse
selects one coordinate from each free block. The dimension and face
assertions follow immediately. The identity for the distinguished
vertices follows because $\iota_F$ simply repeats coordinates and
inserts constants.
\end{proof}

\begin{definition}[Face measure]
\label{app:def:face-measure}
For a function $f$ on $F$, define integration in free coordinates by
\[
 \int_F f\,d\mu_F:=\int_{O_F}f(\iota_F(y))\,dy,
 \qquad \operatorname{vol}(F):=\mu_F(F)=\operatorname{vol}(O_F).
\]
For a point, this measure has mass one.

In these coordinates the distinguished vertices of
Definition~\ref{app:def:faces} satisfy
\[
 v_F^-=\iota_F(\mathbf{0}),\qquad v_F^+=\iota_F(\mathbf{1}).
\]
Since $\mathbf{0},\mathbf{1}\in O_F$, both points belong to $F$.
Every point $p\in F$ satisfies $v_F^-\le p\le v_F^+$
coordinatewise. Hence $v_F^-$ and $v_F^+$ are respectively
the coordinatewise minimum and maximum of $F$.
\end{definition}

\begin{example}[The highlighted edge]
\label{app:ex:highlighted-edge}
For $F=\{x=y,\ z=1\}$ in \eqref{app:eq:running},
\[
 O_F=[0,1],\qquad \iota_F(t)=(t,t,1),\qquad
 v_F^-=(0,0,1),\quad v_F^+=(1,1,1).
\]
The map $\iota_F$ repeats the common value $t$ of the free block
$\{x,y\}$ in the first two coordinates and inserts $1$ for the
fixed coordinate $z$. Its restriction to $[0,1]$ parametrizes $F$.
The face has codimension two, and
$\int_F f\,d\mu_F=\int_0^1 f(t,t,1)\,dt$.
Here $d\mu_F=dt$, although the Euclidean length element on the edge
is $\sqrt2\,dt$. We compute the general conversion factor in
Section~\ref{app:sec:normals}.
\end{example}

Let $K'$ be a face of $O_F$ and put $K=\iota_F(K')$. The free
coordinates on $K$ agree with those obtained by first passing to
$F$ and then to $K'$. Indeed, a
free block of $K$ is a union of free blocks of $F$. Its smallest
index is the smallest of their initial indices. Hence the convention
in Proposition~\ref{app:prop:face-coordinates} orders the final free
variables identically in the two constructions. It follows that
\[
 \iota_K=\iota_F\circ\iota_{K'},\qquad
 \int_K f\,d\mu_K=\int_{K'} f\circ\iota_F\,d\mu_{K'}.
\]

\section{Vertices, affine phases, and volumes}
\label{app:sec:vertices}
\noindent\textit{Use in the paper.} Integer minima enter the stopping rule in
Lemma~\ref{c3n:lem:step2-normalization}.
The simplex decomposition gives the number of contributions to
the density estimate in Section~\ref{app:sec:slices}.

\begin{proposition}[Decomposition into ordered simplices]
\label{app:prop:triangulation}
For every linear extension $\pi=(i_1,\ldots,i_d)$, put
\[
 \Delta_\pi=\{0\le y_{i_1}\le\cdots\le y_{i_d}\le1\}.
\]
These simplices cover $O(P)$ and have disjoint interiors.
Their overlaps have Lebesgue measure zero. Each has volume
$1/d!$, and therefore
\begin{equation}\label{app:eq:volume}
 \operatorname{vol}(O(P))=\frac{N(P)}{d!}.
\end{equation}
\end{proposition}

\begin{example}[Volume of a three-dimensional order region]
For the order region $O$ in \eqref{app:eq:running}, the only linear
extensions of $x\prec y,\ x\prec z$ are $(x,y,z)$ and $(x,z,y)$.
Thus $\operatorname{vol}(O)=2/3!=1/3$.
The two simplices meet on $y=z$. This intersection is not a face
of the whole order region.
\end{example}

\begin{proposition}[Vertices and extrema of affine phases]
\label{app:prop:vertices}
The set of vertices of $O(P)$ is precisely $O(P)\cap\{0,1\}^d$.
Every real affine function $\Phi$ attains its minimum and maximum
on $O(P)$ at such vertices.

If $\Phi$ is integer-affine, both extrema are integers, and its
restriction to any face is again integer-affine in the free
coordinates.
\end{proposition}
\begin{proof}
The characterization of vertices follows immediately from
Proposition~\ref{app:prop:face-coordinates}. Since $O(P)$ is a
compact convex polytope, every affine function attains its extrema
at vertices. The integrality of the extrema follows from the binary
coordinates of the vertices. Finally, the substitution
\eqref{app:eq:embedding} preserves integer coefficients.
\end{proof}

\begin{example}[A phase minimum away from the distinguished vertices]
On \eqref{app:eq:running}, $\Phi(x,y,z)=1-y+z$ is nonnegative.
Its minimum is zero at $(0,1,0)$, whereas
$\Phi(0,0,0)=\Phi(1,1,1)=1$. The notation $v_F^-,v_F^+$
refers to the two coordinatewise endpoints. A phase with coefficients
of both signs can attain its minimum at a different vertex.
\end{example}

\section{Facets, normal directions, and integration by parts}
\label{app:sec:normals}
\noindent\textit{Use in the paper.} The boundary coefficients and absolute-flux estimate are
used in Lemma~\ref{c3n:lem:step2-normalization}.

\begin{proposition}[Complete list of facets]
\label{app:prop:facets}
For $d\ge1$, the facets of $O(P)$ are precisely
\[
 \begin{array}{c|c}
  \text{facet equation}&\text{condition}\\ \hline
  y_i=0&i\text{ minimal}\\
  y_i=1&i\text{ maximal}\\
  y_i=y_j&i\prec j\text{ a cover}.
 \end{array}
\]
\end{proposition}
\begin{proof}
The inequalities for minimal lower endpoints, maximal upper
endpoints, and covers imply every other defining inequality. To see this,
extend downward or upward to an extremal element, and connect
comparable indices by a chain of covers.

If $i$ is minimal, fixing $y_i=0$ leaves the order region on the
other $d-1$ indices. Its dimension is $d-1$. The upper endpoint
case is the same. For a cover $i\prec j$, identify $i,j$.
The resulting order on the $d-1$ blocks has no directed cycle.
Such a cycle would give a strict path from $i$ to $j$ through
another index, contradicting the cover property, or a cycle in
the original order. Its order region is full-dimensional, so
$y_i=y_j$ also defines a facet.

Finally, every proper face makes at least one defining
inequality in this reduced list an equality. If it has
codimension one, it must equal that facet, since strict
containment between faces decreases dimension.
\end{proof}

\begin{proposition}[Free-coordinate and Euclidean measures]
\label{app:prop:jacobian}
If the free blocks of a face $F$ have sizes $b_1,\ldots,b_d$,
then, under $\iota_F$,
\begin{equation}\label{app:eq:surface-jacobian}
 d\mathcal H^d|_F=\sqrt{b_1\cdots b_d}\,d\mu_F.
\end{equation}
Here $\mathcal H^d$ is Euclidean $d$-dimensional measure
normalized to agree with Lebesgue measure on $\R^d$.
\end{proposition}
\begin{proof}
The $k$th column of $d\iota_F$ has ones in block $B_k$
and zeros elsewhere. The columns are orthogonal and have
squared lengths $b_k$. The volume Jacobian is the square
root of their Gram determinant, namely $\sqrt{\prod_k b_k}$.
For a point the empty product is one.
\end{proof}

We now express the boundary terms in the divergence theorem in the
free coordinates of each facet. Write $D=O(P)\subset[0,1]^r$ and
let $W\in\R^r$ be constant.

For each facet $G$ of $D$, let $n_G$ denote its outward unit normal.
By \eqref{app:eq:surface-jacobian}, its Euclidean surface measure is
\[
 dS_G:=d\mathcal H^{r-1}|_G=J_G\,d\mu_G,
\]
where $d\mu_G$ is Lebesgue measure in free coordinates. Put
$\vartheta_G=J_G W\cdot n_G$. Table~\ref{app:tab:facet-flux}
gives these quantities for each type of facet, with $e_i$ denoting
the $i$th coordinate vector. In the last row the indices are ordered
so that $y_i\le y_j$ on $D$.

\begin{table}[!htbp]
\centering
\renewcommand{\arraystretch}{1.2}
\begin{tabular}{@{}cccc@{}}
 \toprule
 Facet $G$ & Outward unit normal $n_G$ & Jacobian $J_G$ & Flux coefficient $\vartheta_G$ \\
 \midrule
 $y_i=0$   & $-e_i$                & $1$       & $-W_i$    \\
 $y_i=1$   & $e_i$                 & $1$       & $W_i$     \\
 $y_i=y_j$ & $(e_i-e_j)/\sqrt{2}$  & $\sqrt{2}$ & $W_i-W_j$ \\
 \bottomrule
\end{tabular}
\caption{Outward normals and flux coefficients in free coordinates.}
\label{app:tab:facet-flux}
\end{table}

The normals point out of the half-spaces $y_i\ge0$, $y_i\le1$
and $y_i-y_j\le0$, respectively. On the diagonal facet $y_i=y_j$,
varying the common coordinate
gives the tangent vector $e_i+e_j$ of length $\sqrt{2}$. The other
free coordinates give orthonormal vectors perpendicular to it.
Thus $J_G=\sqrt{2}$, which cancels the factor $1/\sqrt{2}$ in $n_G$.

For $f$ continuously differentiable on a neighborhood of $D$, the
divergence of $fW$ is $D_W f=W\cdot\nabla f$. The divergence
theorem and the conversion $dS_G=J_G\,d\mu_G$ give
\begin{equation}\label{app:eq:divergence}
 \int_D D_W f\,dy
 =\sum_G\int_G f\, W\cdot n_G\,dS_G
 =\sum_G\vartheta_G\int_G f\,d\mu_G .
\end{equation}
This also holds for $r=1$, with unit mass at each endpoint. For a
scalar smooth function times a Banach-valued polynomial, apply the
identity to the scalar components in the finite-dimensional span
of the coefficient vectors.

\begin{remark}
When $O(P)=O_F$ represents a face of a larger region, the
normals in this table are taken in the free-coordinate space
of $F$. Its metric need not be the metric induced from the
original ambient space. Formula \eqref{app:eq:divergence}
uses the free-coordinate measures consistently.
\end{remark}

\begin{example}[Integration by parts on a triangle]
\label{app:ex:triangle-ibp}
Let $T=\{0\le u\le v\le1\}$ and $W=(1,-1)$.
Its three facets are $u=0$, $v=1$, and $u=v$, with flux
coefficients $-1,-1,2$, respectively. Thus
\[
 \begin{split}
  \int_T(\partial_u-\partial_v)f\,du\,dv
   ={}&-\int_0^1 f(0,t)\,dt-\int_0^1 f(t,1)\,dt\\
     &+2\int_0^1 f(t,t)\,dt.
 \end{split}
\]
The last integral uses the parameter $t$ on the diagonal.
Its coefficient already includes the conversion from
Euclidean length measure.

For $\Phi(u,v)=1-v$ and $f=e^{-L\Phi}$, we have
$W\cdot\nabla\Phi=1$ and $W\cdot\nabla f=-Lf$.
Substitution gives
\[
 L\int_T e^{-L(1-v)}\,du\,dv
      =1-\int_0^1 e^{-L(1-t)}\,dt.
\]
One positive power of $L$ has been removed. The right side
consists of a constant and a one-dimensional integral.
This illustrates the mechanism of
Lemma~\ref{c3n:lem:step2-normalization}.
\end{example}

\begin{figure}[htbp]
\centering
\includegraphics[width=\linewidth]{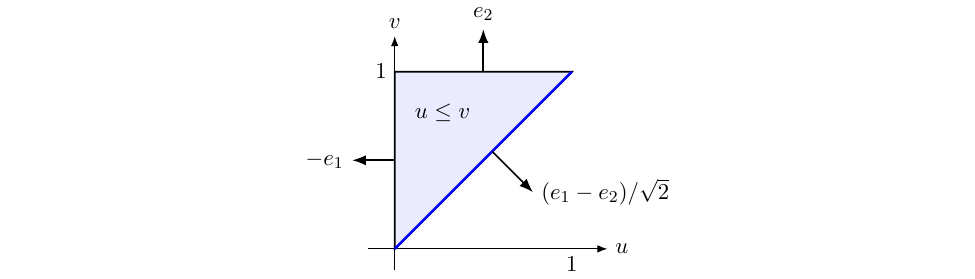}
\caption{Normals for $0\le u\le v\le1$. On the diagonal,
$(u,v)=(t,t)$, the free-coordinate measure is $dt$ and the
Euclidean length measure is $\sqrt2\,dt$. The resulting flux
coefficient is $W_1-W_2$.}
\label{app:fig:normals}
\end{figure}

\Needspace{18\baselineskip}
In \eqref{c3n:eqn:normalization-ibp} we estimate the contribution
of each facet separately before summing. Cancellations among the
$\vartheta_G$ are then lost. The following lemma bounds this sum
in terms of the volume of $D$.

\begin{lemma}[Total boundary contribution]\label{app:lem:absolute-flux}
Let $r\ge1$, $v\in D$, $g>0$ and $W=(\mathbf1-2v)/g$. Then
\[
 \sum_G|\vartheta_G|\operatorname{vol}(G)
 \le\frac{4r}{g}\operatorname{vol}(D).
\]
\end{lemma}
\begin{proof}
For $a\in D$ consider the vector field $y\mapsto y-a$. On a facet
$G$, the supporting half-space containing $D$ gives
$(a-y)\cdot n_G\le0$. Thus its outward flux has the same sign on
every facet. Since $\operatorname{div}(y-a)=r$, we have
\[
 \sum_G\int_G |(y-a)\cdot n_G|\,dS_G
 =\int_D\operatorname{div}(y-a)\,dy=r\operatorname{vol}(D).
\]
The center $m=\mathbf1/2$ of the cube belongs to $D$ because its
coordinates are equal. The identity
\[
 gW=\mathbf1-2v=2\bigl((y-v)-(y-m)\bigr)
\]
allows us to use the preceding formula twice, first with $a=v$
and then with $a=m$. Indeed,
\[
 \begin{aligned}
 g\sum_G|\vartheta_G|\operatorname{vol}(G)
 &=\sum_G\int_G |gW\cdot n_G|\,dS_G\\
 &\le 2\sum_G\int_G
 \bigl(|(y-v)\cdot n_G|+|(y-m)\cdot n_G|\bigr)\,dS_G\\
 &=4r\operatorname{vol}(D).
 \end{aligned}
\]
Dividing by $g$ proves the estimate.
\end{proof}

\section{Polynomial amplitudes and vanishing along faces}
\label{app:sec:polynomials}
\noindent\textit{Use in the paper.} These results justify amplitude bounds and preservation
of vanishing conditions in Lemmas~\ref{c3r:lem:product-faces},
\ref{c3r:lem:green-faces}, and~\ref{c3n:lem:step2-normalization}.

\begin{definition}[Polynomials and their neighborhood norms]
\label{app:def:polynomial-norm}
Let $E$ be a complex Banach space. An $E$-valued polynomial in
$r$ variables is a finite sum $H(z)=\sum_\alpha h_\alpha z^\alpha$,
with $h_\alpha\in E$. It is defined on all of $\C^r$.
For $h>0$, set
\[
 U_h=\{\zeta\in\C:\operatorname{dist}(\zeta,[0,1])<h\},\qquad
 \norm H_h=\sup_{z\in U_h^r}\norm{H(z)}_E.
\]
The empty product $U_h^0$ is a point, and the norm of a
polynomial in zero variables is the norm of its constant value.
The norm $\norm H_h$ always measures $H$ on $U_h^r$, the full
product neighborhood of the cube $[0,1]^r$. Its definition is
independent of the integration domain.
\end{definition}

\begin{example}[A stronger bound than the supremum on the integration region]
Let $D=\{0\le u\le v\le1\}$ and $H_N(u,v)=(1+u-v)^N$.
Then $\sup_D|H_N|=1$, whereas
$H_N(1,0)=2^N$ and $\norm{H_N}_h\ge2^N$.
Thus a degree-independent bound on the full product
neighborhood does not follow from the real supremum on $D$.
\end{example}

\begin{lemma}[Restriction and differentiation]
\label{app:lem:norm-restriction}
Let $F$ be a nonempty face of $D\subset[0,1]^r$, let $H$ be an
$E$-valued polynomial in $r$ variables and let $W\in\C^r$. Write
$D_WH=\sum_i W_i\partial_i H$. Then
\begin{equation}\label{app:eq:cauchy}
 \|H\circ\iota_F\|_h\le\|H\|_h,\qquad
 \|D_WH\|_{h'}\le\frac{\|W\|_\infty}{h-h'}\|H\|_h
 \qquad(0<h'<h).
\end{equation}
Coordinate projections and permutations also preserve the upper
bound $\norm H_h$ under pullback.
\end{lemma}
\begin{proof}
The complex affine extension of $\iota_F$ takes $U_h^{\dim F}$
into $U_h^r$. Indeed, each entry of \eqref{app:eq:embedding} is
a free coordinate or an endpoint. Taking the supremum gives the
first estimate. The same reasoning applies when we select or
permute coordinates.

For the second estimate suppose $W\ne0$, fix $y\in U_{h'}^r$ and set
$R=(h-h')/\|W\|_\infty$. For $|\zeta|\le R$ we have
\[
 \operatorname{dist}(y_i+\zeta W_i,[0,1])
 \le\operatorname{dist}(y_i,[0,1])+R\|W\|_\infty<h.
\]
The polynomial $\zeta\mapsto H(y+\zeta W)$ therefore has norm at
most $\norm H_h$ on this disk. Its derivative at zero is $D_WH(y)$.
Cauchy's estimate gives $\|D_WH(y)\|_E\le R^{-1}\norm H_h$, as
required. For $W=0$ the derivative vanishes.
\end{proof}

The two operations also affect the face condition of
Section~\ref{c3r:sec:spatial}. We give an intrinsic description
of the transverse degree used there, so that we can compare
vanishing orders in different coordinate spaces.

\begin{definition}[Vanishing order along a face]
\label{app:def:vanishing}
For a nonempty face $F$ in $\R^r$, let $I(F)$ be the scalar
polynomial ideal generated by the affine equations of its
affine span. Set
\[
 \operatorname{ord}_FH=\sup\{j\in\N_0:H\in I(F)^j E[z_1,\ldots,z_r]\}.
\]
Here $I(F)^0$ is the whole scalar polynomial ring. The notation
$I(F)^jE[z_1,\ldots,z_r]$ denotes the polynomial module
consisting of finite sums of products of elements of $I(F)^j$
with $E$-valued polynomials. We set $\operatorname{ord}_F0=\infty$.
\end{definition}

\begin{proposition}[Coordinate description of vanishing order]
\label{app:prop:vanishing-coordinates}
Choose affine coordinates $(\eta,w)\in\R^d\times\R^{r-d}$
in which the affine span of $F$ is $\{w=0\}$, and expand
\[
 H(\eta,w)=\sum_\alpha w^\alpha H_\alpha(\eta).
\]
For $H\ne0$,
\[
 \operatorname{ord}_FH=\min\{|\alpha|:H_\alpha\not\equiv0\}\le\deg H.
\]
In particular the order is independent of the coordinate
choice, and the order of a nonzero polynomial along a
full-dimensional region is zero. More explicitly,
\[
 \operatorname{ord}_F H\ge j
 \quad\Longleftrightarrow\quad
 \partial_w^\alpha H(\eta,0)=0\text{ for all }|\alpha|<j
 \text{ and all }(\eta,0)\in F.
\]
Thus each lower bound on vanishing order is a linear condition
on $H$. Order at least one means that $H$ vanishes on all of $F$.
\end{proposition}
\begin{proof}
In these coordinates, $I(F)$ is generated by the components
of $w$. Membership in its $j$th power means exactly that
every term of total $w$-degree less than $j$ is zero.
Also $\partial_w^\alpha H(\eta,0)=\alpha!H_\alpha(\eta)$.
A polynomial coefficient vanishing on the relative interior
of $F$ vanishes identically on its affine span. A small open
box in that span suffices, by applying the one-variable
polynomial identity successively in each coordinate. For
$E$-valued coefficients the same conclusion follows after
applying arbitrary continuous linear functionals on $E$.
This proves both descriptions. The ideal definition is intrinsic,
so any other affine coordinate system gives the same order.
For a full-dimensional region the ideal is zero and the
only transverse multi-index is the empty one.
\end{proof}

\begin{proposition}[Vanishing orders under differentiation, pullback and products]
\label{app:prop:vanishing-rules}
Compute each order in the coordinate space of the indicated face
as in Proposition~\ref{app:prop:vanishing-coordinates}.
\begin{enumerate}[label=\textup{(\roman*)}]
\item For a constant vector $w$,
      $\operatorname{ord}_F(D_wH)\ge\operatorname{ord}_FH-1$.
\item If $K\subset F$ are faces and
      $\widehat K=\iota_F^{-1}(K)\subset O_F$, then
      \[
       \operatorname{ord}_{\widehat K}(H\circ\iota_F)
          \ge\operatorname{ord}_K H.
      \]
\item Let $F$ and $G$ be faces of order regions $D\subset\R^r$
      and $D_0\subset\R^s$, respectively. If an affine map
      $\pi:\R^r\to\R^s$ satisfies $\pi(F)\subseteq G$, then for
      every $E$-valued polynomial $H$ in $s$ variables,
      \[
       \operatorname{ord}_F(H\circ\pi)\ge\operatorname{ord}_G H.
      \]
\item If $B:E_1\times\cdots\times E_s\to E$ is bounded and
      multilinear and $H_i$ are polynomial amplitudes in
      the same variables, then
      \[
       \operatorname{ord}_F B(H_1,\ldots,H_s)\ge\sum_{i=1}^s\operatorname{ord}_FH_i.
      \]
\end{enumerate}
\end{proposition}
\begin{proof}
A derivation sends $I(F)^jE[z]$ into $I(F)^{j-1}E[z]$
for $j\ge1$, by the product rule. For order zero the first
inequality follows from nonnegativity of vanishing orders.
For (iii), every affine equation vanishing on $G$ pulls
back to one vanishing on $F$, so
$\pi^*I(G)\subset I(F)$. Taking powers proves the claim.
Part (ii) is this pullback statement for the embedding of
the larger face, with the smaller face expressed in its
free coordinates. In (iv), expand each $H_i$ using its
ideal factors. Multilinearity multiplies the scalar factors,
placing the output in $I(F)^{\sum_i m_i}E[z]$ whenever
$H_i\in I(F)^{m_i}E_i[z]$. If an input is zero, the
corresponding conclusion follows directly.
\end{proof}

\begin{example}[Order three and a restriction that becomes zero]
On the edge $F=\{x=y,\ z=1\}$ of the region $O$ in \eqref{app:eq:running}, take
$H=(x-y)^2(1-z)a$ with $0\ne a\in E$.
The transverse coordinates $w_1=x-y$, $w_2=1-z$ give
$\operatorname{ord}_FH=3$. The derivative $\partial_xH$ has order two.
Restriction to the facet $x=y$ is the zero polynomial,
whose order along every smaller face is infinite.
\end{example}

\section{Affine slices of an ordered simplex}
\label{app:sec:slices}
We need to understand what happens to a polynomial amplitude when
its integration variables are replaced by the value of an affine
phase. More precisely, let $D\subset[0,1]^r$ be an order region,
let $H$ be a polynomial with values in a complex Banach space $E$,
and let $\Phi$ be nonnegative and integer-affine on $D$. The measure
\[
 \mu=\Phi_*(H\,dy|_D),\qquad
 \mu(B)=\int_{\{y\in D:\Phi(y)\in B\}}H(y)\,dy
 \quad(B\subset\R\text{ Borel}),
\]
records the integral of $H$ at each range of phase values.

For a constant phase $\nu$ the measure is
$(\int_D H\,dy)\delta_\nu$. For a nonconstant phase we need a
density on each $(k,k+1)$ whose expression in $z=\xi-k$ extends
to $U_{\delta/2}$. In Lemma~\ref{c3n:lem:step2-normalized-measure}
we sum the suprema on these complex neighborhoods with exponential
weights. An estimate on the real interval alone would leave the
complex norm uncontrolled. In particular, the estimate must be
independent of the degree of $H$ and the coefficients of $\Phi$.

We first reduce the geometry to one simplex.
Proposition~\ref{app:prop:triangulation} decomposes $D$ into ordered
simplices, each described by a total ordering of its coordinates.
A coordinate permutation identifies each piece with the same
standard ordered simplex. Such a permutation preserves both
Lebesgue measure and the full product $U_\delta^r$, so it preserves
$\norm H_\delta$. We can therefore work on that standard simplex
and sum the resulting measures at the end.

\begin{definition}[Ordered and barycentric coordinates]
\label{app:def:simplex-coordinates}
For $r\ge1$, put
\[
 \Delta_r=\{1\ge s_1\ge\cdots\ge s_r\ge0\}.
\]
Its barycentric coordinates are
\[
 t_0=1-s_1,\qquad t_i=s_i-s_{i+1}\ (1\le i<r),
 \qquad t_r=s_r.
\]
Thus $t_i\ge0$, $\sum_{i=0}^rt_i=1$, and the inverse map is
\[
 s_l=\sum_{i=l}^rt_i,\qquad 1\le l\le r.
\]
Write $e_i$ for the barycentric vertex with $t_i=1$.
In ordered coordinates its first $i$ entries are $1$ and the
others are $0$. If $\Phi$ has value $\lambda_i$ at this vertex,
then
\[
 \Phi(s)=\sum_{i=0}^r\lambda_i t_i.
\]
\end{definition}

\begin{example}[A moving interval]
\label{app:ex:moving-interval}
On $\Delta_2$ take $\Phi(s)=s_1+s_2$. Its values at the three
vertices are $0,1,2$. Put $\xi=\Phi(s)$ and $x=t_1=s_1-s_2$.
Solving for $t_0,t_2$ and $s$ gives
\[
 t_2=\frac{\xi-x}{2},\qquad t_0=\frac{2-\xi-x}{2},\qquad
 s(\xi,x)=\left(\frac{\xi+x}{2},\frac{\xi-x}{2}\right).
\]
The inequalities $t_i\ge0$ give $0\le\xi\le2$ and
$x\in P_\xi=[0,\min(\xi,2-\xi)]$. The absolute Jacobian is $1/2$,
so the real density at $\xi$ is
\[
 \frac12\int_{P_\xi}
 H\left(\frac{\xi+x}{2},\frac{\xi-x}{2}\right)\,dx.
\]
For $H=1$ this is $\min(\xi,2-\xi)/2$.
\end{example}

The inequalities defining $P_\xi$ give no integration domain for
complex $\xi$. We therefore seek a parametrization in which the
integration variables range over a fixed real domain as $\xi$ varies.
The key observation is that, as $\xi$ varies in $(k,k+1)$, the sign
of $\Phi(e_i)-\xi$ remains unchanged for each vertex $e_i$, since
$\Phi(e_i)$ is an integer. We group the barycentric coordinates
according to this sign.

\begin{proposition}[Affine pushforward]\label{app:prop:region-density}
Let $H$ be a polynomial with values in a complex Banach space $E$
and $\Phi$ a nonconstant, nonnegative integer-affine phase on an order region $D\subset[0,1]^r$.
Then $\Phi_*(H\,dy|_D)$ is absolutely continuous. For each $k\in\N_0$
its density on $(k,k+1)$ in the coordinate $\xi=k+z$ is a polynomial
$f_k$, linear in $H$, with
\[
 \|f_k\|_{H^\infty(U_\tau;E)}
 \le r(2+\delta)^{r-1}\operatorname{vol}(D)\|H\|_\delta ,
 \qquad \tau=\delta/2>0 .
\]
\end{proposition}
\begin{proof}
\proofstep{app:step:slice-groups}{Parametrize the slices.}
Consider one of the ordered simplices in the decomposition of $D$
given by Proposition~\ref{app:prop:triangulation}. After permuting
the coordinates, we may assume that this simplex is $\Delta_r$.
Recall that $e_0,\ldots,e_r$ are its vertices and $\lambda_i=\Phi(e_i)$.

Fix $k\in\N_0$. Our aim is to parametrize the slice
\[
 \Phi^{-1}(\xi)\cap\Delta_r,\qquad k<\xi<k+1,
\]
by a domain independent of $\xi$. If the range of $\Phi$ on
$\Delta_r$ misses $(k,k+1)$, this simplex contributes nothing to
the density on that interval. Otherwise, since the extrema of $\Phi$
are attained at vertices and the $\lambda_i$ are integers, the sets
\[
 I=\{i:\lambda_i\le k\},\qquad J=\{j:\lambda_j\ge k+1\}
\]
are both nonempty. They index the vertices with phase values below
and above $\xi$, respectively.

Define the two simplices
\[
 \begin{aligned}
 \Sigma_I&=\left\{(\alpha_i)_{i\in I}:\alpha_i\ge0,\quad
                    \sum_{i\in I}\alpha_i=1\right\},\\
 \Sigma_J&=\left\{(\beta_j)_{j\in J}:\beta_j\ge0,\quad
                    \sum_{j\in J}\beta_j=1\right\}.
 \end{aligned}
\]
Their dimensions are $m=|I|-1$ and $n=|J|-1$, respectively.
We use $\Sigma_I\times\Sigma_J$ as the parameter domain for the slice.
For $(\alpha,\beta)\in\Sigma_I\times\Sigma_J$, put
\[
 a=\sum_{i\in I}\alpha_i e_i,\quad b=\sum_{j\in J}\beta_j e_j,
 \qquad A=\Phi(a),\quad B=\Phi(b).
\]
Along the segment $s=(1-u)a+ub$ we have $\Phi(s)=A+u(B-A)$.
Since $A\le k$ and $B\ge k+1$, the segment meets the slice at
$\xi=k+z$, $0<z<1$, at exactly one point, given by
\begin{equation}\label{app:eq:slice-parameter}
 u=\frac{k+z-A}{B-A}.
\end{equation}
Conversely, let $s$ be any point of the slice with barycentric
coordinates $t_0,\ldots,t_r$. Since $k<\Phi(s)<k+1$, both groups
of coordinates have positive sum. Thus $u=\sum_{j\in J}t_j$ lies
in $(0,1)$, and the formulas
\[
 \alpha_i=\frac{t_i}{1-u}\quad(i\in I),\qquad
 \beta_j=\frac{t_j}{u}\quad(j\in J)
\]
recover the unique pair $(\alpha,\beta)$ giving $s$.

\proofstep{app:step:slice-jacobian}{Compute the volume element.}
Fix $i_0\in I$ and $j_0\in J$. Eliminating $\alpha_{i_0}$ and
$\beta_{j_0}$ using $\sum_{i\in I}\alpha_i=\sum_{j\in J}\beta_j=1$,
we identify $\Sigma_I$ and $\Sigma_J$ with the standard simplices
in $\R^m$ and $\R^n$, respectively, and denote the corresponding
Lebesgue measures by $d\alpha$ and $d\beta$. A zero-dimensional
simplex is a single point of mass one.

By the relation between ordered and barycentric coordinates in
Definition~\ref{app:def:simplex-coordinates},
\[
 ds=dt:=\prod_{\substack{0\le i\le r\\i\ne i_0}}dt_i.
\]
Using
\[
 t_i=(1-u)\alpha_i\quad(i\in I),\qquad
 t_j=u\beta_j\quad(j\in J),
\]
we obtain
\[
 ds=(1-u)^m u^n\,d\alpha\,d\beta\,du.
\]
Indeed, replacing $t_{j_0}$ by $u=\sum_{j\in J}t_j$ has absolute
Jacobian one, and for fixed $u$ the remaining $m$ coordinates in
$I$ and $n$ coordinates in $J$ scale by $1-u$ and $u$, respectively.

\proofstep{app:step:slice-density}{Compute the density on the interval.}
Take a bounded Borel function $\varphi$ supported in $(k,k+1)$.
Substitution gives
\[
 \begin{aligned}
 &\int_{\Delta_r}\varphi(\Phi(s))H(s)\,ds\\
 &\quad=\int_{\Sigma_I\times\Sigma_J}\!\int_0^1
 \varphi(A+u(B-A))H((1-u)a+ub)(1-u)^m u^n\,du\,d\alpha\,d\beta.
 \end{aligned}
\]
For fixed $(\alpha,\beta)$ put $z=A+u(B-A)-k$. As $u$ runs from
$0$ to $1$, $z$ runs from $A-k$ to $B-k$. Since $du=dz/(B-A)$,
we obtain
\[
 \begin{aligned}
 &\int_{\Delta_r}\varphi(\Phi(s))H(s)\,ds\\
 &\quad=\int_{\Sigma_I\times\Sigma_J}\!\int_{A-k}^{B-k}
 \varphi(k+z)H((1-u)a+ub)\frac{(1-u)^m u^n}{B-A}
 \,dz\,d\alpha\,d\beta,
 \end{aligned}
\]
where $u=(k+z-A)/(B-A)$. Since $A\le k$ and $B\ge k+1$, the
interval $[A-k,B-k]$ contains $[0,1]$ for every $(\alpha,\beta)$.
Moreover, $\varphi(k+z)=0$ for $z\notin(0,1)$. We may therefore
restrict the inner integral to $(0,1)$ and apply Fubini's theorem
to obtain
\[
 \int_{\Delta_r}\varphi(\Phi(s))H(s)\,ds
 =\int_0^1\varphi(k+z)f_{k,\Delta}(z)\,dz,
\]
where
\begin{equation}\label{app:eq:slice-density}
 f_{k,\Delta}(z)=\int_{\Sigma_I\times\Sigma_J}
 H((1-u)a+ub)\frac{(1-u)^m u^n}{B-A}\,d\alpha\,d\beta,
 \qquad u=\frac{k+z-A}{B-A}.
\end{equation}
This proves absolute continuity on each open unit interval.
Since $\Delta_r$ has full dimension and $\Phi$ is nonconstant
and affine, each level set $\Phi^{-1}(k)\cap\Delta_r$ has
$r$-dimensional measure zero. Thus the pushforward has no atoms
at the integers and is absolutely continuous on the whole line.

For fixed $\alpha,\beta$, the integrand is a polynomial in $z$ of
degree at most $\deg H+r-1$ when $H\ne0$. Its coefficients are
continuous on the compact parameter domain since $B-A\ge1$.
Integrating the coefficients gives a polynomial in $z$ which
depends linearly on $H$.

\proofstep{app:step:slice-bound}{Estimate the polynomial on the complex neighborhood.}
For $z\in U_\tau$ choose $z_0\in[0,1]$ with $|z-z_0|<\tau$ and put
$u_0=(k+z_0-A)/(B-A)$. Then $0\le u_0\le1$ and
\[
 |u-u_0|=\frac{|z-z_0|}{B-A}<\tau,\qquad
 |u|,\ |1-u|\le1+\tau.
\]
At $u_0$ the argument of $H$ belongs to the real simplex. Its
$l$th coordinate changes by $(u-u_0)(b_l-a_l)$, of modulus less
than $\tau$ since $a_l,b_l\in[0,1]$. The complex argument thus lies
in $U_\delta^r$. This is where the product neighborhood in
Definition~\ref{app:def:polynomial-norm} enters the proof.

The parameter $u$ can now be complex. Since $B-A\ge1$ and
$m+n=|I|+|J|-2=r-1$, the bounds on $|u|$ and $|1-u|$ give
\[
 \left|\frac{(1-u)^m u^n}{B-A}\right|
 \le (1+\tau)^{m+n}=(1+\tau)^{r-1}.
\]
The two parameter simplices have volumes $1/m!$ and $1/n!$,
respectively. Using \eqref{app:eq:slice-density} and
$2(1+\tau)=2+\delta$, we obtain
\[
 \begin{aligned}
 \norm{f_{k,\Delta}}_{H^\infty(U_\tau;E)}
 &\le \frac{(1+\tau)^{r-1}}{m!\,n!}\norm H_\delta\\
 &=\binom{r-1}{m}\frac{(1+\tau)^{r-1}}{(r-1)!}\norm H_\delta
 \le \frac{(2+\delta)^{r-1}}{(r-1)!}\norm H_\delta.
 \end{aligned}
\]
Finally, the overlaps of the simplices have measure zero. We can
therefore sum their densities. By \eqref{app:eq:volume} there are
$r!\operatorname{vol}(D)$ simplices, which gives
\[
 \norm{f_k}_{H^\infty(U_\tau;E)}
 \le r(2+\delta)^{r-1}\operatorname{vol}(D)\norm H_\delta .
\]
\end{proof}

\begin{example}[The two density polynomials on the triangle]
Return to Example~\ref{app:ex:moving-interval} with $H=1$.
On $0<\xi<1$, we have $I=\{0\}$ and $J=\{1,2\}$.
Writing $\beta=(t,1-t)$ gives $A=0$, $B=2-t$, and
\[
 f_0(z)=\int_0^1\frac{z}{(2-t)^2}\,dt=\frac z2.
\]
On $1<\xi<2$, write $\alpha=(1-t,t)$ on $I=\{0,1\}$.
Then $A=t$, $B=2$, and
\[
 f_1(z)=\int_0^1\frac{1-z}{(2-t)^2}\,dt=\frac{1-z}{2}.
\]
Thus on the two intervals we recover the real density
$\min(\xi,2-\xi)/2$, with $\xi=z$ on the first and $\xi=1+z$
on the second. Each formula now makes sense for complex $z$.
The real integrals add to $1/2$, the area of $\Delta_2$.
\end{example}

\chapter{Analyticity of the core equation}
\label{app:ch:core-analyticity}

We verify the analyticity used in Theorem~\ref{c4:thm:core}.
The reference map $\omega$ may meet several target charts, and
its dependence on the point of $K$ need only be smooth. The
analytic variable is the section $V$ in $u(V)=\exp_\omega V$.
For related results on closed source manifolds, see
\cite[Propositions~2.5 and~2.10]{FeehanMaridakis2019}.

We first state the result for the equation and the trace together.
We then prove a Sobolev composition lemma and verify the analytic
dependence of the finite-dimensional geometric maps. The final
section combines these facts in fixed local frames.

\section{The analyticity statement}
\label{app:sec:core-analyticity-statement}

We use the notation of Section~\ref{c4:sec:core-charts}.
Let $K=K_\pm$ be either of the two cores, with metric $h=h_\pm$
and reference map $\omega=\omega_\pm|_K$. Put
\[
 \mathcal E=\omega^*TN,\qquad
 \mathcal E_\C=\mathcal E\otimes_\R\C,\qquad
 q=s+\tfrac12,\quad s\ge4.
\]
The spaces $H^r(K,\mathcal E)$ and $H^r(K,\mathcal E_\C)$ are
defined using fixed smooth local frames and the usual Sobolev norms.

For a small section $V\in H^q(K,\mathcal E)$ set $u(V)=\exp_\omega V$.
The tension field of $u(V)$ takes values in $u(V)^*TN$, which
varies with $V$. To work in one fixed Sobolev space, let
$\mathcal P_V$ denote parallel transport along
$\sigma\mapsto\exp_\omega(\sigma V)$ from $\sigma=1$ back to
$\sigma=0$. As in \eqref{c4:eq:transported-tension}, put
\[
 \mathcal T(V)=\mathcal P_V\tau_h(u(V)).
\]

Let $\chi:U_o\to O_o\subset\R^m$ be the normal coordinate chart
at $o$ used to describe the boundary data. Since
$\omega(\partial K)\subset U_o$, we can choose the collar
$W=\{0\le y_\pm<\delta\}$ of $\partial K$ so that
$\omega(\overline W)\subset U_o$. Sobolev embedding ensures
$u(V)(\overline W)\subset U_o$ for all sufficiently small $V$.

\begin{proposition}[Analyticity of the transported tension and the boundary trace]
\label{app:prop:core-analyticity}
Near zero in $H^q(K,\mathcal E)$ the maps
\[
 \begin{aligned}
 V&\longmapsto(\chi\circ u(V))|_W
           \in H^q(W,\R^m),\\
 V&\longmapsto\mathcal F_K(V)
   =\bigl(\mathcal T(V),(\chi\circ u(V))|_{\partial K}\bigr)
           \in H^{q-2}(K,\mathcal E)\times H^s(S^1,\R^m)
 \end{aligned}
\]
are real analytic and extend holomorphically after complexification.
\end{proposition}

Theorem~\ref{c4:thm:core} uses both conclusions. The inverse
function theorem applies to $\mathcal F_K$ with prescribed value
$(0,a)$. To obtain the normal derivative of the resulting solution
we differentiate $\chi\circ u(V)$ on the collar before taking its
trace. This explains why we need the first assertion in addition
to analyticity of the boundary values.

\section{Holomorphic composition on Sobolev spaces}
\label{app:sec:sobolev-superposition}

On each coordinate patch the reference map $\omega:K\to N$ enters
as a smooth function of the spatial variable $y$. We expand only in the
second variable $z$ and estimate the Sobolev norms in $y$ of
the resulting Taylor coefficients.

\begin{lemma}[Holomorphic Sobolev composition]
\label{app:lem:sobolev-superposition}
Let $q=s+\tfrac12$ as in Section~\ref{app:sec:core-analyticity-statement}.
Let $D$ be a ball or a half-ball in $\R^2$ and let
$B_\rho(0)\subset\C^a$ be a ball about $0$. Suppose that
\[
 F:\overline D\times B_\rho(0)\longrightarrow\C^b,\qquad
 (y,z)\longmapsto F(y,z)
\]
is smooth in $(y,z)$ up to $\partial D$ and holomorphic in $z$
for each $y\in\overline D$.
Then for some $\varepsilon>0$ the map
\begin{equation}\label{app:eq:sobolev-superposition}
 \begin{aligned}
 S_F:\{w\in H^q(D,\C^a):\|w\|_{H^q}<\varepsilon\}
       &\longrightarrow H^q(D,\C^b),\\
 w&\longmapsto F(\cdot,w(\cdot))
 \end{aligned}
\end{equation}
is well defined and holomorphic.
\end{lemma}

\begin{proof}
\proofstep{app:step:sobolev-coefficients}{Estimate the Taylor coefficients.}
Choose $R>0$ so that the closed polydisc
$\{z:\max_i|z_i|\le R\}$ lies in $B_\rho(0)$. For $\max_i|z_i|<R$,
write
\[
 F(y,z)=\sum_{\alpha\in\N_0^a}F_\alpha(y)z^\alpha,\qquad
 F_\alpha(y)=\frac{1}{\alpha!}\partial_z^\alpha F(y,0).
\]
For $|\beta|\le s+1$, differentiating
the Cauchy integral formula in the spatial variables gives
\[
 \sup_{y\in\overline D}|\partial_y^\beta F_\alpha(y)|
 \le R^{-|\alpha|}
      \sup_{\substack{y\in\overline D\\\max_i|z_i|\le R}}
      |\partial_y^\beta F(y,z)|.
\]
The supremum on the right is finite by compactness. Since
$H^{s+1}(D)$ embeds continuously into $H^q(D)$, we obtain
\begin{equation}\label{app:eq:sobolev-taylor-bound}
 \|F_\alpha\|_{H^q(D)}
 \le C\|F_\alpha\|_{C^{s+1}(\overline D)}
 \le C'R^{-|\alpha|}
 \qquad(\alpha\in\N_0^a).
\end{equation}

\proofstep{app:step:sobolev-substitution}{Substitute the Sobolev function.}
Since $q>1=\dim D/2$, Sobolev embedding and multiplication give
\[
 \|w\|_{C^0}\le C_q\|w\|_{H^q},\qquad
 \|fg\|_{H^q}\le C_q\|f\|_{H^q}\|g\|_{H^q}.
\]
For $w=(w_1,\ldots,w_a)$ put $w^\alpha=\prod_i w_i^{\alpha_i}$.
Applying the product estimate $|\alpha|$ times and using
\eqref{app:eq:sobolev-taylor-bound}, we get
\[
 \|F_\alpha w^\alpha\|_{H^q}
 \le C'\left(\frac{C_q\|w\|_{H^q}}{R}\right)^{|\alpha|}.
\]
Choose $\varepsilon>0$ so that $t=C_q\varepsilon/R<1$.
Since $\sum_{\alpha\in\N_0^a}t^{|\alpha|}=(1-t)^{-a}$, the series
\[
 \sum_{\alpha\in\N_0^a}F_\alpha w^\alpha
\]
converges absolutely and uniformly in $H^q(D,\C^b)$ for
$\|w\|_{H^q}<\varepsilon$. Sobolev embedding gives pointwise
convergence and ensures that $\max_i|w_i(y)|<R$. Thus the sum
at $y$ is $F(y,w(y))$. Each summand is a continuous homogeneous
polynomial in $w$. The uniform convergence of the series therefore
implies that $S_F$ is holomorphic.
\end{proof}

\section{Exponential coordinates and parallel transport}
\label{app:sec:analytic-geometric-maps}

We next verify the finite-dimensional analyticity needed in the
composition lemma. These maps are defined on $N$ before composing
them with the fixed spatial map $\omega$.

\begin{lemma}[Analytic geometric maps near the diagonal]
\label{app:lem:analytic-geometric-maps}
Let $N$ be a closed real-analytic manifold with a real-analytic
Riemannian metric. On a neighborhood $\mathscr U\subset TN$ of
the zero section, the exponential map
\[
 \operatorname{Exp}:\mathscr U\longrightarrow N,\qquad
 (p,v)\longmapsto\exp_pv
\]
is real analytic. On a neighborhood $\mathscr W\subset N\times N$
of the diagonal, the map
\[
 \operatorname{Log}:\mathscr W\longrightarrow TN,\qquad
 (p,u)\longmapsto(p,\log_pu)
\]
is real analytic and inverts $(p,v)\mapsto(p,\exp_pv)$.
Parallel transport along $t\mapsto\exp_p(tv)$ from time $1$
back to time $0$ defines
\[
 \mathsf P(p,v):T_{\exp_pv}N\longrightarrow T_pN.
\]
Its matrix in analytic local coordinate frames depends real
analytically on $(p,v)$. Over compact subsets of the coordinate
domains, all these coordinate expressions have holomorphic
extensions to a common complex neighborhood, with bounds for
each fixed finite number of derivatives on smaller neighborhoods.
\end{lemma}

\begin{proof}
Choose an analytic chart $\psi:U\to O\subset\R^m$ and a compact
subset $O_0\Subset O$. The induced coordinates of $(p,v)\in TU$
are $x=\psi(p)$ and $\eta=d\psi_pv$. The metric
matrix $g_{\alpha\beta}(x)$ and its inverse are analytic on $O$.
Therefore the Christoffel symbols
\[
 \Gamma^\alpha_{\beta\gamma}(x)
  =\tfrac12 g^{\alpha\delta}(x)
    \bigl(\partial_\beta g_{\gamma\delta}
          +\partial_\gamma g_{\beta\delta}
          -\partial_\delta g_{\beta\gamma}\bigr)(x)
\]
are analytic on this coordinate domain. The index $\delta$ is
summed from $1$ to $m$, as are repeated target indices below.

The coordinate geodesic $X(t)$ and its velocity $Y(t)$ solve
\begin{equation}\label{app:eq:analytic-geodesic-ode}
 \dot X^\alpha=Y^\alpha,\qquad
 \dot Y^\alpha=-\Gamma^\alpha_{\beta\gamma}(X)Y^\beta Y^\gamma,
 \qquad X(0)=x,\quad Y(0)=\eta.
\end{equation}
Let $Q(t)$ be the matrix of parallel transport from $p$ to the
point with coordinates $X(t)$, using coordinate frames at both
ends. Its columns solve
\begin{equation}\label{app:eq:analytic-transport-ode}
 \dot Q^\alpha{}_{\beta}
   =-\Gamma^\alpha_{\gamma\delta}(X)Y^\gamma
                                  Q^\delta{}_{\beta},
 \qquad Q(0)=I.
\end{equation}
Together, \eqref{app:eq:analytic-geodesic-ode} and
\eqref{app:eq:analytic-transport-ode} form a finite-dimensional
ODE with analytic right-hand side in $(X,Y,Q)$.
As in the proof of \cite[Theorem~4.2]{TeschlODE2012}, the Picard
iterates of this system are holomorphic in the complexified initial
data and converge uniformly on smaller common neighborhoods for
sufficiently short times. This gives holomorphic dependence on the
initial data for each such time.

At $\eta=0$, the solution is $X(t)=x$, $Y(t)=0$, $Q(t)=I$ for
all $0\le t\le1$. For $x\in O_0$ and $\eta$ sufficiently small,
the solution stays in the chosen coordinate chart up to time $1$.
Subdivide $[0,1]$ into finitely many intervals short enough to apply
the analytic dependence theorem for ODEs cited above. On each interval
the terminal data depend analytically on the initial data. Composing
these solution maps gives joint analyticity of $X(1;x,\eta)$ and
$Q(1;x,\eta)$ in $(x,\eta)$ near $O_0\times\{0\}$. Since
\[
 F(x,\eta):=X(1;x,\eta)=\psi(\exp_p v),
 \qquad x=\psi(p),\quad \eta=d\psi_pv,
\]
$F$ is the coordinate expression of $\operatorname{Exp}$. Its joint
analyticity in the initial position and velocity proves that
$\operatorname{Exp}$ is real analytic near the zero section.
The matrix of backward parallel transport is
\[
 P(x,\eta)=Q(1;x,\eta)^{-1}.
\]
Matrix inversion is analytic near $I$, so $P$ is analytic too.

For the inverse exponential, consider
$(x,\eta)\mapsto(x,F(x,\eta))$. At $\eta=0$,
\[
 F(x,0)=x,\qquad D_\eta F(x,0)=I,
\]
the second identity following by linearizing
\eqref{app:eq:analytic-geodesic-ode} along the constant solution.
The full differential of $(x,\eta)\mapsto(x,F(x,\eta))$ is therefore
invertible there. The analytic inverse-function theorem gives an
analytic function $L(x,z)$ satisfying
\[
 F(x,L(x,z))=z,\qquad L(x,F(x,\eta))=\eta.
\]
Thus $L(x,z)=d\psi_p(\log_pu)$ for $x=\psi(p)$ and $z=\psi(u)$.

Finally, real-analytic functions have local holomorphic extensions.
Restricting the real coordinate variables to compact subsets and
taking a finite cover gives a common complex neighborhood of the
relevant compact sets. Shrinking it gives uniform bounds for every
specified finite collection of derivatives, by the Cauchy estimates.
Compactness of $N$ also gives a uniform sufficiently small size
of the tangent vectors in the preceding constructions.
\end{proof}

\section{Proof of the analyticity statement}
\label{app:sec:core-analyticity-proof}

\begin{proof}[Proof of Proposition~\ref{app:prop:core-analyticity}]
We first handle the transported tension on a finite collection
of patches. We then work in the single target chart $\chi$ on the
boundary collar.

\proofstep{app:step:core-localization}{Localize the transported tension.}
Recall that $\omega:K\to N$ is the fixed smooth reference map.
Choose finitely many coordinate patches $W_j$ covering $K$ and
analytic target charts $\psi_j:U_j\to O_j\subset\R^m$ such that
$\overline{\omega(W_j)}\subset U_j$ for every $j$.
Take the source coordinates on a neighborhood of $\overline{W_j}$.
We may choose the patches so that the coordinate image $D_j$ of
$W_j\setminus\partial K$ is a ball for an interior patch and a
half-ball for a boundary patch. In the latter case
$W_j\cap\partial K$ corresponds to the flat face of the half-ball.

Let $\{\chi_j\}$ be a smooth partition of unity subordinate to
$\{W_j\}$. Choose $\rho_j\in C^\infty(K)$ supported in $W_j$ and
equal to $1$ on a neighborhood of $\operatorname{supp}\chi_j$.
Since $\mathcal T$ is a local differential operator of order two
and $\rho_jV=V$ on this neighborhood, for sufficiently small real
$V$ we have
\[
 \chi_j\mathcal T(V)=\chi_j\mathcal T(\rho_jV).
\]
Summing over $j$ gives
\begin{equation}\label{app:eq:core-localization}
 \mathcal T(V)=\sum_j\chi_j\mathcal T(V)
              =\sum_j\chi_j\mathcal T(\rho_j V).
\end{equation}
It suffices to extend each summand holomorphically for $V$ near
$0$ in $H^q(K,\mathcal E_\C)$. We can then sum the extensions
on a common ball since the cover is finite.

\proofstep{app:step:core-coefficients}{The map and its coefficients on one patch.}
Fix $j$ and write $D=D_j$, $\psi=\psi_j$ and $O=O_j$.
In source coordinates $y=(y^1,y^2)$ on $W_j$, put
\[
 \omega_\psi(y)=\psi(\omega(y)),\qquad
 w(y)=d\psi_{\omega(y)}\bigl(\rho_j(y)V(y)\bigr).
\]
Restriction to the patch, multiplication by $\rho_j$ and passage
to the fixed coordinate frame along $\omega$ give a bounded linear
map $V\mapsto w$ from $H^q(K,\mathcal E_\C)$ to $H^q(D,\C^m)$.

Recall the coordinate expressions of the geometric maps in
Lemma~\ref{app:lem:analytic-geometric-maps}. For $p\in U_j$ and
$v\in T_pN$ sufficiently small, let $u=\exp_p v$. In the coordinates
$x=\psi(p)$ and $z=d\psi_pv$, the exponential map and backward
parallel transport $\mathsf P(p,v):T_uN\to T_pN$ are represented by
\[
 F(x,z)=\psi(\exp_p v),\qquad
 P(x,z)=d\psi_p\circ\mathsf P(p,v)\circ(d\psi_u)^{-1}.
\]

We first take $p=\omega(y)$ and leave $z$ free. Set
\[
 F_\omega(y,z)=F(\omega_\psi(y),z),\qquad
 P_\omega(y,z)=P(\omega_\psi(y),z).
\]
Since $\omega_\psi$ is smooth on $\overline D$ and
$\omega_\psi(\overline D)$ is a compact subset of $O$,
Lemma~\ref{app:lem:analytic-geometric-maps} gives a common complex
ball about $0$ in which both functions are holomorphic in $z$
and smooth in $y$ up to $\partial D$.
Extend the target Christoffel symbols $\Gamma^\alpha_{\beta\gamma}$
holomorphically near $\omega_\psi(\overline D)$. Since
$F_\omega(y,0)=\omega_\psi(y)$, after shrinking the ball the
coefficients
\[
 G^\alpha_{\beta\gamma}(y,z)
   =\Gamma^\alpha_{\beta\gamma}(F_\omega(y,z))
\]
have the same regularity.

We now substitute $z=w(y)$. For $A=F_\omega$, $P_\omega$ or
$G^\alpha_{\beta\gamma}$, write $A(\cdot,w)$ for $y\mapsto A(y,w(y))$.
By Lemma~\ref{app:lem:sobolev-superposition}, the maps
\begin{align}
 &w\longmapsto u_\psi(w):=F_\omega(\cdot,w)
      \in H^q(D,\C^m),
      \label{app:eq:local-analytic-map}\\
 &\begin{aligned}
   w&\longmapsto P_\omega(\cdot,w)
       \in H^q(D,\C^{m\times m}),\\
   w&\longmapsto G^\alpha_{\beta\gamma}(\cdot,w)
       \in H^q(D,\C)
  \end{aligned}
      \label{app:eq:local-analytic-coefficients}
\end{align}
are holomorphic on a common neighborhood of $0$ in $H^q(D,\C^m)$.
For real $V$, the substitution amounts to taking $v=\rho_j(y)V(y)$.
Thus
\[
 u_\psi(w)(y)=\psi\bigl(\exp_{\omega(y)}(\rho_j(y)V(y))\bigr).
\]
At $y$, $P_\omega(y,w(y))$ is the matrix of $\mathcal P_{\rho_j V}$
in the coordinate frames, and $G^\alpha_{\beta\gamma}(y,w(y))$ is
the target Christoffel symbol evaluated at $u_\psi(w)(y)$.

\proofstep{app:step:core-local-tension}{Analyticity of the localized tension field.}
Write $\Gamma(h)^k_{il}$ for the source Christoffel symbols.
In the chosen coordinates the tension field has components
\begin{equation}\label{app:eq:local-coordinate-tension}
 \tau_\psi(w)^\alpha
 =h^{il}\Bigl(
     \partial_i\partial_l u_\psi(w)^\alpha
     -\Gamma(h)^k_{il}\partial_k u_\psi(w)^\alpha
     +G^\alpha_{\beta\gamma}(\cdot,w)
          \partial_i u_\psi(w)^\beta
          \partial_l u_\psi(w)^\gamma\Bigr).
\end{equation}
Repeated source indices range from $1$ to $2$ and repeated
target indices from $1$ to $m$. Spatial differentiation gives
bounded linear maps
\[
 \partial_i:H^q(D)\to H^{q-1}(D),\qquad
 \partial_i\partial_l:H^q(D)\to H^{q-2}(D).
\]
Thus the first and second spatial derivatives of $u_\psi(w)$
depend holomorphically on $w$ in the indicated spaces.
Since $q-2>1$, $H^{q-2}(D)$ is a Banach algebra. The inclusions
$H^q(D)\subset H^{q-1}(D)\subset H^{q-2}(D)$ give
\begin{equation}\label{app:eq:core-product-estimates}
 \begin{aligned}
 \|AB\|_{H^{q-2}}
       &\le C\|A\|_{H^q}\|B\|_{H^{q-2}},\\
 \|ABC\|_{H^{q-2}}
       &\le C\|A\|_{H^q}\|B\|_{H^{q-1}}\|C\|_{H^{q-1}}.
 \end{aligned}
\end{equation}
The second estimate applies to the product of $G^\alpha_{\beta\gamma}$
with the two first derivatives in \eqref{app:eq:local-coordinate-tension}.
Since $h^{il}$ and $\Gamma(h)^k_{il}$ are fixed smooth functions,
all three terms depend holomorphically on $w$ in $H^{q-2}(D)$.
The first estimate then gives the same conclusion for
\begin{equation}\label{app:eq:local-transported-tension}
 \mathscr T_\psi(w)=P_\omega(\cdot,w)\tau_\psi(w).
\end{equation}

For real $V$, backward transport expresses the tension field in
the fixed frame at $\omega(y)$. Thus $\mathscr T_\psi(w)$ gives
the components of $\mathcal T(\rho_jV)$ on $W_j$. Multiply by
$\chi_j$, convert the components to a section of $\mathcal E_\C$
in this frame and extend by zero outside $W_j$. Together these
operations define a bounded linear map from $H^{q-2}(D,\C^m)$ to
$H^{q-2}(K,\mathcal E_\C)$, since $\operatorname{supp}\chi_j$
lies inside $W_j$ relative to $K$. Composing with $V\mapsto w$
therefore gives the required holomorphic extension of
$V\mapsto\chi_j\mathcal T(\rho_jV)$. Equation~\eqref{app:eq:core-localization}
proves the assertion for $\mathcal T$.

\proofstep{app:step:core-boundary}{The boundary collar and trace.}
On the collar $W$ take $\psi=\chi$ as the target chart.
In this chart put
\[
 \omega_\chi(y)=\chi(\omega(y)),\qquad
 w(y)=d\chi_{\omega(y)}V(y).
\]
Then $\chi\circ u(V)=F(\omega_\chi(\cdot),w(\cdot))$, with $F$
the coordinate exponential of Lemma~\ref{app:lem:analytic-geometric-maps}.
Cover $\overline W$ by finitely many coordinate patches, using
half-balls at its two boundary circles. On each patch the map
$V\mapsto w$ is bounded linear, and
Lemma~\ref{app:lem:sobolev-superposition} applies to
$(y,z)\mapsto F(\omega_\chi(y),z)$. Multiplication by a partition
of unity and summation give a holomorphic extension with values
in $H^q(W,\C^m)$. The trace on $\partial K$ is bounded from this
space to $H^{q-1/2}(\partial K,\C^m)=H^s(\partial K,\C^m)$.
Composing with the trace gives the second component of
$\mathcal F_K$. Together with the result for $\mathcal T$, this
proves the proposition.
\end{proof}

\begin{remark}[Recovering the section from a nearby map]
The same local argument justifies the use of logarithms in
Lemma~\ref{c4:lem:fixed-coverage}. In a target chart $\psi$ write
$z=\psi\circ u-\omega_\psi$. For $u$ sufficiently close to $\omega$
in $H^q$, Sobolev embedding keeps both maps in the chart on the
chosen patch. The coordinate expression of $\log_\omega u$ is
\[
 L\bigl(\omega_\psi(y),\omega_\psi(y)+z(y)\bigr),
\]
where $L$ is the inverse exponential in
Lemma~\ref{app:lem:analytic-geometric-maps}. This expression vanishes
at $z=0$. Applying Lemma~\ref{app:lem:sobolev-superposition} and
summing over the patches therefore gives
$\log_\omega u\to0$ in $H^q(K,\mathcal E)$ as $u\to\omega$ in $H^q$.
\end{remark}

\clearpage
\phantomsection
\addcontentsline{toc}{chapter}{Bibliography}
\bibliographystyle{amsplain}
\bibliography{references}
\end{document}